%% file: main.tex
\documentclass[11pt,a4paper,onecolumn]{amsart}
\input{preamble}
\title[Nodal symplectic curves and transverse links]{Symplectic isotopy of nodal plane curves\\
and fillings of transverse links}
\author{Jinzheng Li}
\address{Particle Theory and Cosmology Group, Center for Theoretical Physics of the Universe, Institute for Basic Science, Daejeon 34126, Republic of Korea}
\email{jinzhengli@ibs.re.kr}

\author{Yuqi Li}
\address{C. N. Yang Institute for Theoretical Physics, Stony Brook University, Stony Brook, New York 11794, USA}
\email{yuqi.li@stonybrook.edu}

\author{Hao-Yu Sun}
\address{Weinberg Institute, The University of Texas at Austin, 2515 Speedway, C1600, Austin, Texas 78712, USA}
\address{SpaceX, USA}
\email{hkdavidsun@utexas.edu}
\date{December 28, 2026}
\hypersetup{pdftitle={Symplectic isotopy of nodal plane curves and fillings of transverse links},
 pdfauthor={},pdfsubject={Symplectic topology and plane curve singularities},
 pdfkeywords={Symplectic isotopy, nodal curves, local Severi problem, transverse links, braid monodromy}}
\begin{document}
\begin{abstract}
We prove that, in every degree, two positive nodal symplectic curves
in the complex projective plane are symplectically isotopic if and
only if their normalization components can be matched by degree and
number of self-nodes. Each class contains an algebraic curve, and
an isotopy can realize any compatible matching of nodes and branches.
For ambient Hamiltonian isotopy the only additional invariants at each
node are the rank and determinant of the matrix of symplectic pairings
between area-one bases of the two tangent planes.

We concentrate the curve near a union of concurrent lines and prove
a local comparison theorem that identifies the resulting patch, up
to isotopy, with a partial smoothing of a line arrangement. For an arbitrary
reduced plane curve germ, a partition of the branches and a self-node
count for each block classify both the irreducible components of the
local Severi loci and the symplectic fillings of the transverse link
up to isotopy fixing the boundary pointwise.

For general transverse links we identify filling classes with based
Hurwitz orbits. We prove that positive Markov stabilization induces a
bijection on these orbits and compute them for every positive power of
the full twist. In the projective plane we also classify embedded
symplectic curves of fixed degree meeting a fixed smooth symplectic
curve \(D\) positively and transversely. When the intersection set is
prescribed, the isotopy classes form a torsor for \(H_1(D;\Z)\).
\end{abstract}
\maketitle
\markboth{Nodal symplectic curves and transverse links}{Nodal symplectic curves and transverse links}
\input{intro}
\clearpage
\tableofcontents
\input{local}
\input{plane}

\input{relative}

\input{affine}

\input{links}
\input{twists}
\input{groups}
\input{applications}
\input{hamiltonian}
\section*{Acknowledgment}
OpenAI Codex was used in developing and checking the arguments and in
preparing this manuscript.
\begingroup
\raggedright
\bibliographystyle{amsplain}
\bibliography{references}
\endgroup
\end{document}

%% file: preamble.tex
\usepackage[T1]{fontenc}
\usepackage{lmodern,amssymb,mathtools,mathrsfs,bm,booktabs,enumitem}
\usepackage[a4paper,margin=1.02in,includeheadfoot]{geometry}
\usepackage{tikz}
\usepackage{microtype}
\usepackage{needspace}
\AtBeginDocument{\begingroup\footnotesize\fontencoding{OT1}\selectfont\endgroup}
\definecolor{refblue}{HTML}{184B83}
\usepackage[colorlinks=true,linkcolor=refblue,citecolor=refblue,
  urlcolor=refblue,bookmarksnumbered=true,bookmarksdepth=2]{hyperref}
\numberwithin{equation}{section}
\newtheorem{theorem}{Theorem}[section]
\newtheorem{lemma}[theorem]{Lemma}
\newtheorem{corollary}[theorem]{Corollary}
\newtheorem{proposition}[theorem]{Proposition}

\theoremstyle{definition}

\newtheorem{example}[theorem]{Example}

\theoremstyle{remark}

\newcommand{\CP}{\mathbb{CP}}

\newcommand{\C}{\mathbb C}
\newcommand{\R}{\mathbb R}

\newcommand{\Z}{\mathbb Z}

\newcommand{\FS}{\mathrm{FS}}
\DeclareMathOperator{\id}{id}

\DeclareMathOperator{\Sym}{Sym}

\DeclareMathOperator{\supp}{supp}
\DeclareMathOperator{\ord}{ord}

\DeclareMathOperator{\codim}{codim}
\setlist{topsep=.45\baselineskip,itemsep=.18\baselineskip,parsep=0pt}
\setlist[enumerate,1]{label=\textup{(\roman*)}}
\setlist[itemize,1]{label=\textbullet}
\allowdisplaybreaks[1]

%% file: intro.tex
\section{Introduction}\label{sec:intro}

An irreducible quartic with three ordinary nodes and the union of a
smooth cubic with a transverse line have the same degree and the same
number of nodes. Yet no isotopy through nodal curves can join them.
To see why, separate the two sheets at every node. On the irreducible
quartic the two sheets at each node belong to the same component
of the normalization. In the second example one belongs to the
cubic and the other to the line. An isotopy preserves this distinction.

How much of this incidence information do we need to distinguish
symplectic isotopy classes? We prove that in every degree it suffices
to record the degree of each component of the normalization and the
number of nodes at which it meets itself.

\subsection{The plane classification}
We equip \(\CP^2\) with the Fubini--Study form. A \emph{positive nodal
curve} is the image of a symplectic immersion of a disjoint union
of closed oriented surfaces, one-to-one except for transverse double
points of positive sign. The source is the normalization. A node
is a \emph{self-node} if its two preimages lie on the same connected
component of the normalization. By an isotopy we mean a smooth family
of such immersions. Nodes may move, but none may be created, canceled,
or brought together. We prescribe the initial immersion and the final
image, leaving the final parameterization free.

Our main result, Theorem~\ref{thm:plane}, identifies the isotopy
classes in degree \(d\) with the multisets
\[
   \big\{(d_i,\delta_i)\big\}_{i=1}^k,\qquad
   \sum_i d_i=d,\qquad d_i\ge 1,\qquad
   0\le\delta_i\le \frac{(d_i-1)(d_i-2)}{2}.
\]
Here \(d_i\) and \(\delta_i\) are the degree and the number of self-nodes
of component \(i\). Every class contains a complex algebraic curve,
and the isotopy can respect any matching of components with the same
data.

There are no further restrictions on the number of components
or their genera. Positivity forces
precisely \(d_i d_j\) nodes between components \(i\) and \(j\), and
adjunction determines the genus of each component.

We may even prescribe how the nodes and their branches are matched,
subject only to incidence. For an ambient Hamiltonian isotopy there
is a further restriction. Its derivative at each node must carry the
ordered pair of tangent planes to the corresponding pair by a
symplectic linear map. Theorem~\ref{thm:ham} gives a matrix criterion
for this condition and proves that it suffices.

For connected normalization, Theorem~\ref{thm:plane} proves the plane
case of Shevchishin's nodal isotopy conjecture \cite[\S2.1]{ShevLocal}.
Including reducible curves answers Auroux's Question~3.5
\cite{Auroux} in the entire case without cusps. For smooth curves the isotopy problem
\cite[Problem~4.101]{Kirby} was solved through degree 17 by Siebert
and Tian \cite[Theorem~C]{ST} and in all degrees in Gu's preprint
\cite[Theorem~1.1]{Gu}. Our argument gives a
different proof in the smooth case.

\subsection{From a symplectic curve to a line arrangement}
A union of \(d\) lines in general position has one node for each pair
of lines. At any subset of the nodes we can replace the crossing
\(xy=0\) by a small annulus \(xy=t\). Can we isotope an arbitrary
positive nodal symplectic curve to such a partial smoothing? The difficulty is to keep its nodes throughout
the isotopy. Smoothing them all and later recreating the right number
could lose the distinction between the two quartics.

We use a pencil of lines to concentrate the curve near \(d\) distinct complex
lines through a point \(o\) (Proposition~\ref{prop:concentration}).
Outside a shrinking neighborhood of \(o\) the curve agrees with the
lines. Near \(o\) it is holomorphic for an almost complex structure
that converges uniformly to the standard one. We have no corresponding
derivative estimate at \(o\), and the angle between the sheets at a
node may tend to zero. What we do control is a single almost complex
structure that makes \emph{both} tangent planes complex at each node.

Theorem~\ref{thm:comparison}, our local comparison theorem, gives an
isotopy fixed near the boundary of a small box about the point of
concurrence. To describe its endpoint, translate the lines slightly
apart to obtain an arrangement with \(\binom d2\) nodes. The theorem
identifies the patch of our curve with a partial smoothing of this
arrangement. The concurrent lines occur only as a limit, and the
isotopy goes directly to the partial smoothing without introducing
extra nodes. By varying the coefficients of a homogeneous polynomial
we can realize the prescribed smoothings independently in degree \(d\).
This gives the algebraic representative. The plane Severi theorem
then lets us join algebraic representatives with matching component
data.

The comparison theorem applies more generally to any reduced plane
curve singularity. To prove it we close the local sheets by rational
curves in an auxiliary plane. We choose points on the exterior sheets
so that we can continue the closed curves through those points as
the almost complex structure varies (Section~\ref{sec:continuation}).
When continuation leads to a singular limit, the induction in
Section~\ref{sec:comparison} carries the isotopy class across the
limit by comparing patches in smaller boxes. The induction uses
the fact that every component of the nodal deformation locus has in
its closure a deformation with the maximal number of nodes. We prove
the requisite adjacency theorem in Section~\ref{sec:adjacency}.

Readers interested primarily in Theorem~\ref{thm:plane} can proceed
from there directly to Sections~\ref{sec:continuation}--\ref{sec:plane}.
For embedded curves one can also omit the adjacency argument, as
explained in Section~\ref{subsec:planeembedded}.

\subsection{Local branches and transverse links}
The local comparison theorem also relates two classification problems
for a reduced complex plane curve germ. On a small sphere the branches
of the germ cut out distinct circles forming a positive transverse
link \(L\). We can deform the equation of the germ, allowing only
ordinary nodes on the deformed curve. Or we can start with an arbitrary
symplectic filling of \(L\) in the round ball, allowing positive nodes
in its interior. The same finite data classify the irreducible components
of the local Severi locus in the first problem and the isotopy classes
of fillings with boundary fixed pointwise in the second
(Theorems~\ref{thm:severi} and~\ref{thm:links}).

Group the branches according to which ends belong to the same
component of the normalization. For each block \(A\), let \(m(A)\)
be the delta invariant of the union of its branches. Choose a self-node
count \(s_A\) between \(0\) and \(m(A)-|A|+1\). Intersections between
distinct blocks persist as nodes, counted with their original
intersection multiplicities. In particular, a transverse algebraic
link has exactly one embedded symplectic filling up to isotopy
relative to its boundary.

A simple example illustrates why the choice of crossings to smooth
contains more information than the isotopy class. Take three disks
meeting pairwise in three distinct nodes and smooth two of them.
By deforming the disks near a triple intersection we can change
which node remains. This move, together with permutations of the
crossings, reduces the smoothing choices to the blocks and integers
above. We also determine which permutations of the nodes and their
preimages arise along loops (Theorem~\ref{thm:markings}). This yields
the classification of fillings with prescribed matchings.

\subsection{What a braid records}
For a general positive transverse link, choose a transverse transport
to a closed braid and an identification of the reference fiber.
A simple branch point contributes a positive half twist and a node
contributes its square. With these choices, filling classes correspond
bijectively to factorizations of the braid into these two kinds of
factors, modulo Hurwitz moves (Theorem~\ref{thm:ball}). Keeping the
reference fiber marked is essential here. We take no further quotient
by simultaneous conjugation. To prove invariance we construct a
ruling that we can follow through a symplectic isotopy
(Section~\ref{sec:ruling}).

Adjoining one strand and appending the last positive Artin generator
induces a bijection on these orbits (Theorem~\ref{thm:markov}).
If we allow the boundary to move through transverse links, every
filling has a polynomial representative in the same round ball
(Theorem~\ref{thm:polynomial}).

For the \(N\)th power of the full twist, \(N\ge1\), we can compute
the orbits explicitly. Take \(d\) branches \(w=\lambda_i z^N\) with
distinct \(\lambda_i\). The ends are the labeled strands and
\(m(A)=N\binom{|A|}{2}\), so the classification for algebraic links
gives all the based orbits (Theorem~\ref{thm:twists}). At \(N=1\),
forgetting the strand labels recovers precisely the multisets in
the plane theorem and answers the case without cusps of
\cite[Question~4.1]{Auroux}. Compare Datta's study of powers of
half twists on three strands \cite[\S4]{Datta}.

On a ruled surface every such orbit has an algebraic representative
with distinct critical values. The conclusion can fail if we require
nodes that originally lie in one fiber to stay together. We exhibit six sections for which no algebraic curve in the
same ruled surface realizes the prescribed groups of nodes, even
when the fibers are free to move (Theorem~\ref{thm:groups}).

\subsection{Fixing intersections in the plane}
Return to the projective plane and fix an embedded symplectic curve
\(D\) of degree \(r\). Embedded symplectic curves of degree \(d\)
meeting \(D\) positively and transversely form a single isotopy class.
If we also fix the \(rd\) intersection points, the resulting classes
form a torsor for \(H_1(D;\Z)\)
(Theorem~\ref{thm:relative}). To measure the difference between two
classes, join their representatives by an isotopy that allows the
points to move and sum the paths they trace on \(D\). The homology
class of this sum is independent of the chosen isotopy.

We can also prescribe contacts of total order \(b\le rd\) when
\(b<3d\), leaving the remaining transverse crossings free
(Theorem~\ref{thm:contacts}). This includes every contact partition
on a line or conic. Sections~\ref{sec:count}--\ref{sec:relative-ball}
develop the relative argument and apply it to adding a nodal component
to a fixed arrangement and to constructing fillings by capping at
a line. Section~\ref{sec:applications} gives enumerative formulas,
computes complement groups, and constructs disjoint Lagrangian disks.

%% file: local.tex
\section{Reaching a maximal nodal deformation}\label{sec:adjacency}

A partial smoothing of a nodal union of disks is specified by the
crossings at which we insert annuli. To bring an arbitrary nodal
deformation of a plane curve germ into this picture, we need to know
that every component of the locus with a given number of nodes has
a maximal nodal deformation in its closure. We prove the form of
Shevchishin's adjacency theorem needed here, paying particular
attention to the passage from deformations with a chosen projection
to the ordinary deformation space.

Let \(F=0\) be a reduced plane curve germ over \(\mathbb C\), with \(b\) branches and delta invariant \(m\), the length of the normalization quotient.
We use the embedded miniversal deformation, without a section at the singular point.
Write \(D_\nu^\circ\) for the locus of curves with exactly \(\nu\) ordinary nodes and no other singularities on a fixed small representative, and \(D_\nu\) for its reduced analytic closure.
All these loci are taken as germs at the central point.

\begin{theorem}[Analytic adjacency {\cite[\S0, Main Theorem]{ShevLocal}}]\label{thm:adjacency}
For \(\nu>m\) the germ \(D_\nu\) is empty.
For \(0\le\nu\le m\) the germ \(D_\nu\) has pure codimension
\(\nu\), its nodal part is dense, and every component contains \(D_m\).
The germ \(D_m\) is irreducible.
\end{theorem}

Our proof follows Shevchishin's idea of concentrating the projected
branch values \cite[\S1.3]{ShevLocal}. See also his theorem for proper
curves \cite[Theorem 1.15]{ShevSeveri}. We work directly over a
finite-dimensional base. Besides Weierstrass division we use two
local facts. An isolated fiber defines a finite map germ, and finite
maps have analytic images of the same dimension as their source.
We choose boxes with no solutions on the boundary. The resulting
maps are proper and have finite fibers, since a compact analytic
subset of a Euclidean domain is finite.

Here is the argument. Write \(d\) for the degree of a generic projection.
On a finite graph over the chosen component, mark the divisor of
the projections of the \(\nu\) nodes. Subtract twice this divisor
from the discriminant divisor and require the remainder to have
multiplicity \emph{at least \(d\)} at a fixed base point.
These \(d\) equations force the total delta invariant to increase,
since ramification alone cannot account for \(d\) zeros over one point.
The key estimate bounds the dimension of the locus on which
\emph{all} the discriminant zeros lie over that point.
Outside this locus each new singularity has smaller discriminant
degree, so we can argue by induction. If the residual degree is
less than \(d\), the normalization is already disconnected and we
apply induction to its factors separately. In either argument we
must follow one local branch at a time. A germ irreducible at the
origin may have several local branches at a nearby point.

\subsection{The discriminant and the normalization}\label{subsec:disc}

Choose a generic projection \(x\) for the central germ and a fiber
coordinate \(y\). Let \(F\) be the distinguished monic Weierstrass
equation of degree \(d\) in \(y\). We work on a bidisk slightly
larger than the one on which we compare curves, keeping all roots
away from the boundary of the fiber disk. We call this extra room
a buffer. Over every sufficiently small outer circle in the base
there are \(b\) circles. The sheets are locally separated there and
remain so under small perturbations. We shrink representatives as
needed and may assume the germ is singular, since the regular case
is immediate.

For a nearby reduced monic curve, the discriminant at a base value \(a\) satisfies
\begin{equation}\label{eq:disc}
\operatorname{ord}_a \operatorname{disc}_y F
   = 2\sum_{p\,:\,x(p)=a}\delta_p
       +\sum_{q\,:\,x(q)=a}(e_q-1).
\end{equation}
In the last sum, taken over the normalization, \(e_q\) is the local degree.
To see the formula, work over the discrete valuation ring in \(x-a\).
The free algebra of the curve embeds in that of its normalization.
The valuation of the determinant of this inclusion is the sum of the
lengths appearing in the first sum. The trace discriminant changes
by the square of the determinant. On a normalization disk
\(x-a=t^e\) the polynomial discriminant has order \(e-1\), and
locally the normalization is the direct sum of these disk algebras.
This proves \eqref{eq:disc}. For the central curve the total order is
\begin{equation}\label{eq:degree}
n=2m+d-b .
\end{equation}
By the argument principle this order is the same for all sufficiently
close equations. These equations are automatically reduced, since their
discriminants do not vanish on the outer circle. Monicity excludes
vertical components.

For such a curve let \(\mu\) be the sum of its delta invariants and
\(S\) its compact normalization over the base disk. Riemann--Hurwitz gives
\begin{equation}\label{eq:euler}
\chi(S)=d-(n-2\mu)=b-2(m-\mu).
\end{equation}
Every component has boundary by properness of the projection, and
there are \(b\) boundary circles in all. Hence \(\mu\le m\),
with equality precisely when \(S\) consists of \(b\) disks.
The bound also applies in disjoint small boxes about the singularities
of \emph{any} nearby curve, even for nongeneric finite projections,
since we can use \eqref{eq:disc}--\eqref{eq:euler} locally.
Thus the total delta invariant is upper semicontinuous.
In particular, at a limit of \(\nu\)-nodal curves it is at least \(\nu\).

\subsection{Two deformation spaces}\label{subsec:split}

A change of coordinates need not preserve the projection.
We therefore work with two smooth finite-dimensional deformation
spaces, one for each notion of equivalence.

\begin{itemize}
\item For contact equivalence, use the linear perturbation by polynomials giving a basis modulo \((F,F_x,F_y)\).
\item For equivalence preserving \(x\), perturb by a basis modulo \((F,F_y)\), taken of degree less than \(d\) in \(y\).
Denote this second base by \(H\).
Its dimension is \(n\), since the determinant of multiplication by \(F_y\) on the free algebra of \(F\) is the discriminant up to sign.
\end{itemize}

We explain why these choices of bases give the local analytic descriptions we need.
For polynomial representatives \(P_a\) and \(F_\lambda=F+\sum\lambda_aP_a\) the change of equation is given by
\[
   (\lambda,v,\xi)\longmapsto (1+v)F_\lambda\circ(\id+\xi).
\]
For \(H\) we vary only \(y\). At the central data the derivative
maps the finite span and the function multiples of the indicated
generators to holomorphic functions by addition. It has a bounded
linear right inverse in the algebra of absolutely summable series
weighted by sufficiently small fixed polyradii. Indeed, since
the ideal of the generators has finite colength, for some degree \(l\)
we can express all monomials of that degree in the ideal
and all lower monomials in the indicated span modulo the ideal.
Choose polyradii for which these expressions converge absolutely.
From each higher monomial factor out a chosen degree-\(l\) divisor
and sum the corresponding expressions. The norm increases by at most
a fixed constant times the largest reciprocal of the radius weights
of the degree-\(l\) monomials. Since the fixed functions are holomorphic
on a larger polydisk, composition with them is analytic on small
open sets in this algebra. The analytic implicit function theorem
now gives a local section whose coordinate changes are close to the
identity and invertible on a smaller bidisk. By Cauchy estimates,
a supremum bound on a buffer gives the required norm bound.

It follows that \(H\) maps submersively to the first base near zero.
The derivative is the quotient map. Since the singularity conditions
pull back under this map of bases, the corresponding germs in \(H\)
are products of the original germs with a smooth factor. Small
coordinate changes preserve the labeled ends, as each end remains
a graph over its initial collar on an intervening annulus.

We also need simultaneous control at the special points of a nearby
equation. The span of the parameter derivatives still maps onto
the direct sum of the corresponding local quotients. Indeed, the
multiplication map above remains split surjective, and polynomial
interpolation of finite jets realizes arbitrary classes in the sum.
For contact equivalence this gives a submersion near a member with
several singularities to the product of their miniversal bases.
Indeed, take the local section in each box and compute its
derivative modulo the corresponding ideal. On the projected base,
if the entire projected critical scheme is supported at a single
point, the same argument identifies the tangent space of the base
with the length-\(n\) quotient there. The product assertion for
ordinary singularities imposes no condition on the projection.

The singular scheme is finite over a small parameter neighborhood.
The minors of a presentation show that the fiber length is upper
semicontinuous with analytic jump loci. Degeneracy of the Hessian
is a closed analytic condition on the finite incidence space and
hence has analytic image. The \(\nu\)-node locus is the locus of
length \(\nu\) with no degenerate Hessian. Its closure is analytic.
It is the union of those components of the locus of length at least
\(\nu\) that meet this open part. On the open part the independent
miniversal parameters of the nodes give smoothness and codimension
\(\nu\). This proves purity whenever the closure is nonempty and
shows that the nodal part is open and dense.

Locally at any point of the closure the germ is a finite union of
products of individual nodal closures with counts adding to \(\nu\),
times the smooth factor. Indeed, the counts distribute among the
finitely many boxes, and each such product is the closure of the
product of its nodal parts.
We work with representatives small enough to discard all components
that miss the original base point.

\subsection{The maximal locus}\label{subsec:maximal}

We first construct maximal nodal members arbitrarily close to the central curve.
Write the branches as \(u_i(t)=(t^{a_i},H_i(t))\) in local normalization coordinates, one disk per branch.
Perturb their two coordinate functions by small independent polynomials of degree at most five.
At up to three distinct points of any disk, values and first derivatives vary independently by Hermite interpolation.
At fixed source points, a vanishing derivative, a coincidence of
two values with proportional nonzero derivatives, and a coincidence
of three values have complex codimensions \(2,3,4\), respectively.
These exceed the dimensions \(1,2,3\) available for the locations.
Covering the distinct-point loci by countably many smooth charts
shows that the images of the incidences have measure zero.
A generic perturbation therefore gives an immersion with only
nodes in the box. The preimages of the base disk remain disks by
the radial collar of the original projections.

To obtain a monic holomorphic equation for the image, take the
product of \(y-Y_i(t)\) over the roots of \(X_i(t)=x\) for the
perturbed coordinates \((X_i,Y_i)\). Integrating
\(Y_i^l X_i'/(X_i-x)\) on fixed circles and dividing by
\(2\pi\mathrm i\) gives the power sums, which thus vary
holomorphically in the parameters. The outer sheets are separated,
so the maps are generically injective and the chosen disks give
the normalization. Equation \eqref{eq:euler} now gives \(m\) nodes.
Varying their local smoothing coordinates also produces every
smaller count.

\subsubsection{Why the parameterizations remain close}
To prove irreducibility we must also reach the maximal nodal
members that we did not construct by perturbing the disks.
Consider any sequence of maximal nodal members tending to zero in
the ordinary miniversal base. We claim that on common smaller
source disks we can choose their parameterizations to converge to
the original ones.

To prove the claim, normalize over a fixed buffered base disk,
rescaled to the unit disk. By \eqref{eq:euler} the sources are
disks, labeled by the outer boundary. Uniformize their interiors
by the unit disk.
Each projection is proper of degree \(a_i\), hence a finite Blaschke
product. Indeed, divide out the factors corresponding to the zeros
and apply the maximum principle to the remaining zero-free function
and its inverse. Precompose with an automorphism taking zero to
one of the zeros. Along a subsequence the products converge on
compact sets to a finite Blaschke product of positive degree, since
zero remains a zero and any factors escaping to the boundary tend
to constants of modulus one.

In fact no zeros escape.
For any fixed small \(0<\epsilon<1\), all critical values are
eventually in \(|x|<\epsilon\). The outer covering shows that the
monodromy on this source disk over the complementary annulus has
one cycle. The preimage of \(|x|<\epsilon\) is therefore connected.
Its boundary is a single regular circle, and the closure of every
component must meet it. Now choose an interior source circle on which the
limiting product has modulus greater than \(\epsilon\). For all
large indices this circle separates zero from any escaping zeros,
a contradiction.
Thus the limiting degree is \(a_i\).
All critical values of the limit in the disk are zero, by convergence of derivatives and persistence of interior zeros.
Its preimage of the punctured disk is connected, so there is one preimage of zero of degree \(a_i\).
The map is \(t^{a_i}\) after rotation.

The second coordinate is bounded, so it has a subsequential holomorphic limit.
On a regular outer subannulus compactly contained in the buffered disk,
the end label determines the central branch on which this limit lies.
There the limiting parameterization agrees with the original one up
to a deck rotation, hence it does so throughout. Rescaling gives the
desired convergence on smaller disks. The subsequence argument suffices,
since otherwise we could choose a sequence for which no such close
parameterizations exist.

Fix one small maximal nodal perturbation from the polynomial
construction. Join its parameterizations to those of any sufficiently
close maximal member by linear interpolation, allowing the parameter
to vary in a bounded open complex disk containing the real interval.
Use fixed smaller source disks and a buffered base disk farther
inside. All the maps then remain close to the originals and have
regular cuts. The product construction again gives monic image
equations holomorphic in the parameter.
Section~\ref{subsec:split} gives a small holomorphic family in the
ordinary base. The inverse image of \(D_m\) is a closed analytic
set containing a neighborhood of the first endpoint by transverse
persistence and \eqref{eq:euler}. It therefore contains the whole
disk. The inverse image of the complement of the nodal open part in
\(D_m\) is at most discrete. A path avoiding it joins the endpoints
within the smooth nodal part.

\emph{Identifying the endpoints.} We must check that this path
reaches the prescribed member at its original parameter.
We can choose the local section of Section~\ref{subsec:split} to
return the original parameter whenever its input is an equation
in the ordinary linear family. In constructing the right inverse
and the implicit section, keep the polynomial basis summand and
choose the function-variable complement on the kernel of the map
to the finite quotient.
If preparation changes a defining equation by a small unit, use
a path of units close to one before applying the section.
In fact, by choosing representatives from the projected basis we
can ensure that the polynomials in the ordinary linear family have
degree less than \(d\) in \(y\). For a member of this family the
monic equation on each smaller cut is then precisely that polynomial.
For the perturbation constructed from polynomial changes of the disks we use the same section throughout.
These choices remove any dependence on local automorphisms of the germ.

It follows that all sufficiently close maximal nodal members lie on one component, since at such a member the closure is smooth.
Every component has such members arbitrarily close.
This proves irreducibility, also in \(H\) by the product assertion.
We record one further consequence. Every nearby member of total
delta \(m\) belongs to \(D_m\), since the product submersion lets
us construct maximal nodal perturbations in the individual
singularity boxes simultaneously.

\subsection{Concentration over one point}\label{subsec:concentration}

In the projected base \(H\), let \(Z\) be the analytic set where all \(n\) zeros of the discriminant are at \(x=0\), with multiplicities counted.
The coefficients of the monic polynomial of these zeros are holomorphic, for instance by contour integration.
The estimate we need is
\begin{equation}\label{eq:concentration}
\operatorname{codim}_H Z\ \ge\ m+d-1+\epsilon ,
        \qquad
 \epsilon=\begin{cases}
   1 &\text{if some original branch is singular},\\
   0 &\text{otherwise}.
 \end{cases}
\end{equation}

To bound the dimension of \(Z\), we first describe the normalization
of any curve in it. Over the punctured disk it consists of the
\(b\) connected covers of degrees \(a_i\) determined by the outer
circles. Each cover extends by one point over zero, so each normalized
disk has the form \((t^{a_i},Y_i(t))\).

For any two disks the total intersection number equals the original
intersection multiplicity and is positive. Indeed, on the outer
annulus the original labels determine the monic factors. These
factors are close to the original ones there and extend by symmetric
functions.
The winding number of the resultant is therefore unchanged.
Its order is the sum of the intersection lengths, as we see by
taking the determinant of multiplication by one equation on the
free algebra of the other.
All intersections must lie over zero, so all the disks pass through
a common point \(p\) there. This conclusion also holds for a single
disk. Formula \eqref{eq:disc} gives total delta invariant \(m\).
Applied to each factor separately, it recovers the original delta
invariant of that factor, since the outer discriminant winding is
unchanged and the ramification is still \(a_i-1\). In particular,
a disk corresponding to a singular branch still parameterizes a
singular branch, so \(a_i\ge2\) and \(Y_i'(0)=0\).

Now choose a smooth point of a component of \(Z\) away from the
other components. Near this point on the smooth stratum, we can
choose the \(Y_i\) holomorphically in the parameter. Start with
a local root on a regular outer sheet, pull it back by \(x=t^{a_i}\)
and continue over the punctured disk. The cycle length makes the
continuation single-valued, also over a small contractible parameter
neighborhood. Boundedness gives the joint extension over zero.
Put \(A=\mathcal O_{C,p}\) and let \(\widetilde A=\bigoplus_i\mathbb C\{t_i\}\) be its normalization at this point.
If \(G\) is the equation of this member and \(\dot G\) the variation of its equation along that stratum, differentiation at fixed \(t_i\) gives
\[
                         \dot G=-G_y\,\dot Y\quad\text{in }\widetilde A .
\]
The element \(G_y\) is a nonzero divisor in \(\widetilde A\) because the projection is generically unramified on every branch.
Thus the image of the tangent space in \(A/G_y A\) injects into \(\widetilde A/A\) by division by \(G_y\) modulo \(A\).
The map to \(A/G_y A\) from the full projected parameter space is an isomorphism by Section~\ref{subsec:split}, since all its length is at \(p\).

The constants \(\dot Y_i(0)\) are equal. For a chosen originally
singular branch we also have \(\dot Y_i'(0)=0\). These give
\(b-1+\epsilon\) independent linear conditions on \(\widetilde A\)
that vanish on \(A\), since ambient functions take the same value
at the common point and have zero first derivative along the
singular parameterization. Hence the smooth stratum has dimension
at most \(m-(b-1+\epsilon)\).
Subtracting this bound from \(n\) proves \eqref{eq:concentration}.
The division by \(G_y\) above applies only to tangent vectors to
the smooth stratum.

\subsection{Forcing an increase in the total delta invariant}\label{subsec:induction}

\noindent\emph{Proof of Theorem~\ref{thm:adjacency}.} We use two
inductions. The outer induction is on \(n=2m+d-b\) for a
\emph{generic} projection, so that \(d\) is the multiplicity of
the germ. For each germ with fixed \(n\) we then descend in
\(\nu\), starting with the maximal locus of
Section~\ref{subsec:maximal}. The case \(\nu=0\) follows from
the density of regular perturbations in a smooth base.
Take \(0<\nu<m\) and an irreducible component \(Y\) of \(D_\nu\) at zero.
We may work in \(H\) by Section~\ref{subsec:split}. Put
\[
                             r=n-2\nu .
\]
We first treat \(r\ge d\). This includes every case in which a
nodal member has connected normalization. Indeed, in that case
\(\chi\le 2-b\), and \(\chi\le 0\) unless the normalization is
a disk. For a disk, \eqref{eq:euler} together with \(b=1\) would
force \(\nu=m\).

Write \(D_s(x)\) for the degree-\(n\) monic polynomial of projected discriminant zeros.
On the nodal part of \(Y\) form
\[
            P_s(x)=\prod_{j=1}^{\nu}(x-x_j(s)),\qquad
            T_s(x)=D_s(x)/P_s(x)^2 ,
\]
where \(x_j\) are the projections of the nodes.
We count repeated projections with multiplicity.
By \eqref{eq:disc} the quotient is a polynomial of degree \(r\).
To keep track of \(T_s\) even at limits of nodal curves, form
the finite graph of these data over \(Y\). Take the \(\nu\)-fold
fiber product of the finite singular incidence, retain the
components obtained by closing up the locus of distinct ordered
nodes over the nodal open part, and map to the coefficients of
the polynomial of their projections. Finiteness and openness of
the distinct-point condition ensure that removing the diagonals
over the open part and taking the closure selects analytic
components. The coefficients of \(T_s\) are then holomorphic
by monic division, since the remainder vanishes on a dense open set.
The graph has dimension \(\dim Y=n-\nu\), is finite over \(Y\),
and has just the point \(P=x^\nu,T=x^r\) over the center.
Equivalently, uniqueness over the dense nodal part selects the
dominating component.

On this graph impose the \(d\) equations on the coefficients
expressing \(x^d\mid T_s\).
This analytic intersection contains the central point and has dimension at least \(n-\nu-d\) by the dimension theorem for \(d\) equations.
Its finite image \(W\subset Y\) has at least that dimension.
We claim that every parameter in \(W\) has total delta \(\mu>\nu\).
Otherwise upper semicontinuity gives \(\mu=\nu\). In each
singularity box the number of limiting nodes is at most the local
delta invariant, so equality of the sums forces equality in every
box. Thus \(P_s\) records the projections of exactly these lengths.
By \eqref{eq:disc}, \(T_s\) then represents the pushforward of the
ramification divisor of the normalization. Its multiplicity at any
one base value is at most \(d-1\), a contradiction.

By \eqref{eq:concentration}, \(W\) cannot be contained in \(Z\) if
\begin{equation}\label{eq:extra}
m-\nu+\epsilon>1 .
\end{equation}
Suppose first that this inequality holds. Choose \(s\in W\setminus Z\)
sufficiently near the center. The discriminant at \(s\) vanishes
both at the origin and at some other base value.
Consequently each singularity at \(s\) has generic discriminant
degree strictly less than \(n\). Indeed, the
contribution of a singularity to the order for the actual projection
is \(2\delta_p+d_p-b_p\), with \(d_p\) the local degree of this
projection, by \eqref{eq:disc}. This contribution is bounded by the total order at the
same base value, which is strictly less than \(n\). A generic
local projection has degree at most \(d_p\).

Choose \emph{one} local irreducible branch of \(Y\) at \(s\).
By purity and dimension, this branch is a component of the local \(D_\nu\).
Section~\ref{subsec:split} expresses this branch as a product of
chosen components of the individual \(D_{\nu_p}\) and a smooth
factor, with \(\sum\nu_p=\nu\).
By the outer induction each chosen component contains its local
maximal locus. Consequently \(Y\) contains \(\mu\)-nodal curves
arbitrarily close to \(s\), with \(\mu=\sum\delta_p>\nu\).
These curves are nodal throughout the comparison box.

To return from this local statement to the germ at the origin,
choose fixed small representatives of all \(D_j\), \(0\le j\le m\).
Keep only the components through the origin and choose the
representatives of these components to be irreducible. We may
take \(s\) and the resulting \(\mu\)-nodal point in their common
neighborhood.
At a \(\mu\)-nodal point in \(Y\), every local branch of \(D_\nu\) is given by retaining \(\nu\) of the \(\mu\) independent zero coordinates, and contains the local \(D_\mu\).
Thus \(Y\) contains a relatively open part of a component of \(D_\mu\), and the whole component as a germ by analytic continuation.
The descending induction on the node count now gives \(D_m\subset Y\).
In particular, the argument did not require \(Y\) to be locally
irreducible at \(s\).

\emph{When \eqref{eq:extra} fails.} In this case \(m-\nu=1\),
every original branch is smooth, and \(r\ge d\) gives \(b\le2\).
Since \(m>0\), there are exactly two branches.
For a generic projection both branches are graphs. Completing
the square and dividing by a unit gives \(y^2=x^{2m}\), since their
contact order is \(m\). The projected family is
\(y^2=P(x)\) with \(P\) monic of degree \(2m\) near \(x^{2m}\),
since \(1,\ldots,x^{2m-1}\) give the required quotient basis.
The exact nodal stratum consists of polynomials with \(\nu\)
double roots and \(2m-2\nu\) simple roots, all at distinct locations.
Moving these locations in a small open disk shows that the stratum
is connected in arbitrarily small neighborhoods defined by keeping
the roots in that disk. To obtain maximal nodal members in the
closure, pair the simple roots, move the pairs into disjoint small
disks and let the roots in each pair coalesce. Equivalently, the
closure is the image under the finite coefficient map of the
irreducible root space with the specified repetitions.
This proves the desired containment in the exceptional case.

\subsection{Induction on the components of the normalization}\label{subsec:factors}

Suppose \(r<d\).
Equation \eqref{eq:euler} gives positive Euler characteristic.
A connected normalization would have to be a disk, forcing \(b=1,\nu=m\).
Thus a sufficiently close nodal member of \(Y\) has at least two
normalization components. We can now argue by induction on the
corresponding factors. The point to check is that deforming these
factors independently keeps us in the chosen component, even where
the deformation locus fails to be locally irreducible.

Return to the ordinary miniversal base, with polynomial
representatives of fiber degree less than \(d\). The smooth
product in Section~\ref{subsec:split} identifies its components
with those on the projected base, so we keep the notation \(Y\).
Each component of the normalization of a nearby nodal member of
\(Y\) determines a block \(A\) of outer circles, since every
component has boundary. Take a sequence of such members tending
to zero along which both the partition and the number \(\nu_A\)
of self-nodes in each block are constant.
Each monic equation factors as \(\prod_A G_A\). To form the
factors, take the roots on each normalization component and
extend their symmetric functions over its critical values.
By separation on the outer annulus and the maximum principle,
each \(G_A\) converges on a common buffer to the original monic
subgerm \(F_A\) formed by the branches in that block. For two
blocks the total intersection number remains \(k_{AC}\), since
the winding number of the resultant on the outer annulus is
unchanged. Hence
\[
 \nu=\sum_A\nu_A+\sum_{\{A,C\}}k_{AC},\qquad
 m=\sum_A m_A+\sum_{\{A,C\}}k_{AC},\qquad \nu_A\le m_A=\delta(F_A).
\]
The second identity follows also from the discriminant of a product, and the inequality is \eqref{eq:euler} for the factor.
Each proper nonempty block has strictly smaller discriminant order \(n_A\) than \(n\), since the pairwise intersection contributions between blocks are positive.
The chosen projection is generic for each.

For each \(A\) take the ordinary miniversal equation of \(F_A\).
On a smaller fixed common buffer, Section~\ref{subsec:split}
writes \(G_A\) as a small unit times a member of this family at
a parameter \(t_A\), composed with a small change of coordinates
\(\Phi_A\). These data tend to the central ones.
In a small representative through zero, the parameter \(t_A\) lies
in the \(\nu_A\)-nodal open part of a component \(Y_A\) of the
nodal closure for this subgerm. By induction \(Y_A\) contains the
corresponding maximal locus.

We now vary the factors while keeping the product in \(Y\).
Fix small irreducible representatives for the finitely many possible
\(Y_A\). Vary each \(t_A\) in its representative, keeping the unit
and coordinate change from the chosen member of the sequence.
Allow also an independent small translation of each resulting
factor in the ambient plane.
Applying the local section for \(F\) from Section~\ref{subsec:split}
to the product equations on the common buffer gives a holomorphic
map to the ordinary miniversal base. We choose the section to
fix its own linear family. At the initial parameters and zero
translations the map therefore returns the given nodal member.
Choose the representatives, translation balls and initial member
small enough that the map takes values in the domain of a fixed
representative of \(Y\). We may fix the cuts and buffers first,
since at the center only regular separated sheets occur outside
the designated inner region.

The parameter domain is irreducible, being a product of the
\(Y_A\) and smooth balls. Near the input, each factor remains in
its nodal open set, the mutual intersections remain transverse
and there are no further singularities. Thus a neighborhood
of the input maps into \(Y\), since the \(\nu\)-nodal part
of the original closure is smooth there and lies on just one
component. By the identity principle the entire product maps
into \(Y\).
In each factor choose arbitrarily close maximal nodal parameters.
Small generic independent translations make the factors transverse,
avoid triple points and keep each factor away from the nodes of the
others. Indeed, on regular local sheets the difference of two
translated values has surjective derivative in the translation
variables. With translations free, a triple coincidence imposes
four independent complex equations on three source locations.
Passing through a prescribed node of another factor imposes two
equations on one location. The self-nodes of each factor persist,
and separation on the compact regular exterior prevents changes at
the cuts. Winding therefore preserves the intersection counts
between factors.
We obtain a member of \(Y\) with precisely \(m\) nodes.
The same argument with a relatively open subset as in
Section~\ref{subsec:induction}, or irreducibility from
Section~\ref{subsec:maximal}, now gives \(D_m\subset Y\).

This completes both inductions and proves Theorem~\ref{thm:adjacency}.\nobreak\hfill\hbox{\quad\qedsymbol}

The proof applies to the ordinary complex analytic germ with arbitrarily small embedded deformations.
It requires neither a fixed multiplicity at the original point nor constancy of the projection data along nodal paths.
In particular, its use of the projected deformation base does not give a theorem for separately constrained critical fibers.

\section{Components of the local Severi loci}\label{sec:severi}

Consider three smooth branches meeting pairwise transversely.
A maximal perturbation has three nodes, one for each pair of ends.
Since the ends distinguish the nodes, no loop of maximal
perturbations can exchange them. Yet all three ways of smoothing
two of the nodes lead to the \emph{same} one-node component.
To see why, we must leave the maximal stratum. Near an ordinary
triple point we can change which two intersections are smoothed
while keeping one node throughout. We will also need this move
when two of the three local disks belong to the same branch.

Work over \(\mathbb C\) with a reduced plane curve germ \(B=\bigcup_{i\in I}B_i\) at \(0\), its branches distinguished on a fixed small regular outer collar.
Put
\[
 d_i=\delta(B_i),\qquad k_{ij}=(B_i\cdot B_j)_0\quad(i\ne j),\qquad
 m(A)=\sum_{i\in A} d_i+\sum_{\{i,j\}\subset A} k_{ij}
\]
for \(A\subseteq I\), and \(m=m(I)=\delta(B)\).
Here \(d_i\) denotes the length of the normalization quotient of a single branch and \(k_{ij}\) is the local intersection multiplicity.
Indeed, for relatively prime local equations \(f,g\) in the ring
\(\mathcal O=\C\{x,y\}\), the sequence
\[
  0\longrightarrow\mathcal O/(fg)\longrightarrow
  \mathcal O/(f)\oplus\mathcal O/(g)\xrightarrow{\, (u,v)\mapsto u-v\,}
  \mathcal O/(f,g)\longrightarrow0
\]
is exact. The normalization of the union is the sum of the two
normalizations. Taking lengths of the corresponding quotients and
adding one branch at a time gives the formula for \(m(A)\).
In particular \(k_{ij}\ge1\), and \(k_{ij}\ge2\) if either branch is singular.
Indeed, the equation of the other branch vanishes to order at least
two on the normalization of a singular branch. Equivalently,
intersection multiplicity one requires two regular transverse branches.

We use \(D_\nu^\circ\) and \(D_\nu\) as in Section~\ref{sec:adjacency}.
There is no section at the origin and no quotient by automorphisms of the germ.
Each original branch labels one boundary circle of the normalization.
The disjoint outer collars preserve these labels even when the sheets
over a projected annulus are only locally single-valued.

\begin{theorem}\label{thm:severi}
For each integer \(\nu\ge0\) the irreducible components of \(D_\nu\) are indexed exactly by

\begin{itemize}
\item a partition \(\mathcal P\) of \(I\) into nonempty blocks, and
\item an integer \(s_A\) for each block \(A\in\mathcal P\) with
\begin{equation}\label{eq:data}
0\le s_A\le m(A)-|A|+1,\qquad
     \nu=\sum_{A\in\mathcal P}s_A+
           \sum_{\substack{\{i,j\}\subset I\\i,j\ \text{in different blocks}}} k_{ij}.
\end{equation}
\end{itemize}

Here \(A\) is the set of boundary circles in one connected component of the normalization of a nodal member.
Its self-node count is \(s_A\) and its genus is \(m(A)-|A|+1-s_A\).
Between two distinct blocks \(A,C\) the number of nodes is \(\sum_{i\in A,j\in C}k_{ij}\).
In particular for one branch all the nonempty \(D_\nu\) are irreducible.
The number of components for general \(B\) is the coefficient of \(x^\nu\) in
\begin{equation}\label{eq:polynomial}
\sum_{\mathcal P}
       x^{m-\sum_{A\in\mathcal P}m(A)}
        \prod_{A\in\mathcal P}
             (1+x+\cdots+x^{m(A)-|A|+1}).
\end{equation}
\end{theorem}

For the three branches above the polynomial is \(1+x+3x^2+x^3\).
The coefficient of \(x^2\) counts the three choices of the two
ends that lie on the same component. The coefficient of \(x\)
records a single possibility, with all three ends on one component
and one self-node.

Shevchishin's adjacency theorem bounds the number of components by the
number of subsets of the maximal set of nodes \cite[pp.~1--2]{ShevLocal}.
We must determine when two subsets give the same component.
Our use of permutations and triangles is related to the argument for
sections of a ruled surface in \cite[Lemma~2.4]{ShevSeveri}.
Here a single branch can have self-intersections after deformation,
and the intersection multiplicities for different pairs need not agree.

\subsection{From components to choices at one curve}\label{subsec:common}
The product submersion of Section~\ref{subsec:split} gives one
coordinate per node. Setting it to zero retains the node, and
taking it nonzero smooths the node. Choose a sufficiently small
irreducible representative of each irreducible germ, with connected
regular locus. Its nodal part is path connected, since paths in
the regular locus can avoid the exceptional analytic sets of
positive complex codimension. Conversely, a nodal path stays on
one component because every point of the path is smooth in \(D_\nu\).

The partition, genera and self-node counts are constant along
such a path. Locally, use the two branch disks in a Morse chart
at each persistent node and regular implicit graphs elsewhere.
Along a short smooth parameter path these charts give a smooth
family of compact normalizations whose boundary circles are
identified in disjoint outer collars. The data are thus locally
constant, which suffices also for continuous paths.

At a maximal nodal member \(Q\), each local branch of \(D_\nu\)
is a coordinate subspace obtained by keeping \(\nu\) of the \(m\)
coordinates zero. Thus a choice of retained nodes determines a
component of \(D_\nu\) through the origin on our fixed small
representatives. By Theorem~\ref{thm:adjacency}, after we shrink
the representatives for the finitely many components, each
component contains every sufficiently close maximal member and
at least one local branch there. Conversely, each local branch
lies on just one component, since its open \(\nu\)-node part
consists of smooth points of \(D_\nu\). This also applies to
\(\nu=m\) and \(\nu=0\) with the evident conventions.
It suffices, then, to compare subsets at a single sufficiently small
maximal member. We identify choices by continuation and local
changes within the representative. Since the constructions below
can be made in arbitrarily small neighborhoods, the resulting
identifications hold for the germs themselves.

\subsection{Perturbing the normalization disks}\label{subsec:perturb}

Write the distinct primitive parameterizations as
\[
             u_i(t)=(t^{a_i},H_i(t)),\qquad a_i\ge1 .
\]
On each normalization disk vary the parameterization independently
by \((X_i,Y_i)=u_i+\sum_{b=0}^{24}c_{ib}t^b\), with
\(c_{ib}\in\mathbb C^2\). Take a sufficiently small ball \(V\)
about zero in this finite-dimensional parameter space. The precise
degree 24 is immaterial. What we need is that at any collection of
at most six distinct points on one source, the differential in the
coefficient directions realizes arbitrary jets through order three.
Hermite interpolation gives this surjectivity at fixed distinct
points. We need no uniform bound on the right inverses as the
points coalesce.

Choose the base disk and its buffer strictly inside all the
original projected boundaries. Under small perturbations the
preimage of the closed base disk on each source remains a disk
with regular boundary, and the projection has degree \(a_i\).
Indeed, away from a collar the quantity \(|t^{a_i}|-r\) is
bounded away from zero for base radius \(r\), and on the collar
the regular levels persist as graphs. No new outer preimages
appear in the buffer.

Take the product of \(y-Y_i(t)\) over the roots of \(X_i(t)=x\)
and all \(i\), counting multiplicities. This gives a monic
equation \(G_c\) close to \(F\), holomorphic in \((x,c)\).
For instance, on a fixed enclosing contour the required power
sums have the form
\[
                   \frac{1}{2\pi\mathrm i}
                   \int \frac{Y_i(t)^l X_i'(t)}{X_i(t)-x}\,dt.
\]
The outer regular sheets remain distinct, so \(G_c\) is reduced
and the image retains the original end labels. The source disks
give the normalization. Indeed, the map is finite by the projection
and generically one-to-one, as we see on the outer annulus. Each
disk image is irreducible and the images are distinct.
The section constructed in Section~\ref{subsec:split} maps the family holomorphically to the chosen deformation base, after restricting the comparison region once.
All special incidences tend to the origin when \(c\to0\).

\subsubsection{The number of intersections of each type}
Before studying the monodromy, we need the number of nodes of
each type. We compute these numbers by comparing the algebra of
the image with that of the normalized disks.
Over the base the algebra of the normalized disks is locally free
of rank \(\sum a_i\). On its \(i\)-th summand take the basis
\(1,t,\ldots,t^{a_i-1}\). Indeed, the monic polynomial whose
\(a_i\) roots solve \(X_i(t)=x\) depends holomorphically on \(x,c\),
and division by this polynomial gives the basis. Near several
roots one can equivalently divide on the separate clusters and
apply the Chinese remainder isomorphism.

The graph algebra of \(G_c=0\) has basis \(1,y,\ldots,y^{\sum a_i-1}\).
Evaluation in the algebra of the normalized disks gives a square
matrix holomorphic in \(x,c\), with determinant nonzero on the outer
circle. This also follows from the contour division formula on the
enclosing disk. For fixed parameter, elementary divisors over the
discrete valuation ring in the base coordinate show that the order
of the determinant at a fiber is the sum over that fiber of the
lengths of the local normalization quotients. Conservation of the
number of zeros therefore gives total length \(m\), as at \(c=0\).
The same argument applies to any subset of the source disks.
In particular, if all singularities are nodes, each contributes
one to the length. Applying the calculation to single disks and
then to pairs gives exactly \(d_i\) self-nodes and \(k_{ij}\)
intersections, respectively.

\subsubsection{Finite covers of pairs}\label{subsec:pairs}

To follow the intersections as the parameter varies, first consider
two distinct sources \(i,j\). In the two source variables and
\(c\in V\) the incidence is given by
\[
                       (X_i,Y_i)(t)=(X_j,Y_j)(t').
\]
For a single source use unordered pairs, including the diagonal, in local coordinates \(a=(t+t')/2,\ b=(t-t')^2/4\).
With \(U=(X_i,Y_i)\), use the equations
\begin{equation}\label{eq:pairs}
H(a,b)=\frac{U(a+\sqrt b)-U(a-\sqrt b)}{2\sqrt b}=0.
\end{equation}
These equations extend holomorphically to \(b=0\), with value \(U'(a)\).
In each case the derivative in the coefficient directions is onto.
For two sources we vary the constant displacement, and for
\eqref{eq:pairs} we vary the linear term.

At the central parameter the fiber of each nonempty incidence is
supported at the origin of its pair space. Indeed, distinct branch
germs are disjoint off 0, and a primitive parameterization is an
injective immersion on a punctured neighborhood with no other
preimage of the origin. A smooth branch has empty self-pair
incidence near zero, so we omit it. Choose small pair boxes and
then a common sufficiently small \(V\) so that there are no zeros
on their boundaries. These boxes capture all coincidences and
derivative zeros in the inner comparison region. Otherwise
compactness would give a limiting pair outside the boxes, using
\eqref{eq:pairs} if the limit lies on the diagonal.

Each nonempty incidence is smooth of dimension \(\dim V\) and
finite over \(V\). It is also connected. Every connected component
maps properly with full-dimensional image, hence onto the ball,
and the central fiber consists of just one point. Alternatively,
one may solve for the two coefficient directions above and use
the open mapping theorem for finite maps.

\subsubsection{Independent permutations of the maximal nodes}\label{subsec:perm}

We will compute the permutations of the nodes by following the
pair covers around their exceptional values. Remove from \(V\) the
images of the following configurations.

\begin{itemize}
\item A zero of a source derivative.
\item A coincidence of distinct source points with dependent derivatives.
\item A coincidence of three distinct source points.
\end{itemize}

We count points in the disjoint union of the source disks, so points
on different disks are always distinct. After taking closures,
these conditions define a proper analytic exceptional set \(D\).
To see analyticity, use the finite pair spaces above.
For ordered pairs on a single disk first adjoin the roots of the quadratic for \(t,t'\).
For triples use products of such spaces over \(V\) with the shared source variables identified.
Impose the indicated analytic equations.
When points must be distinct, keep just the components meeting
the open distinct-point locus before taking images. Finiteness
and properness then give the analytic closures. We use the same
construction below for several simultaneous conditions. The
derivative vanishes precisely on the diagonal of \eqref{eq:pairs}.
Any limit that no longer involves distinct points either has a
vanishing derivative or satisfies one of the other listed conditions.
Thus \(V\setminus D\) parameterizes immersed disks with ordinary
nodes only. Conversely, a nodal immersion has a neighborhood of
nodal immersions by separation near the source diagonal and
persistence of transverse pairs, so it belongs to this open set.

To show that the exceptional set is proper, count complex dimensions. Equality of two
values and vanishing of a derivative each impose two equations.
Dependence of two nonzero derivatives imposes one more equation,
and equality of three values imposes four. Each moving source
point contributes one parameter. By interpolation these counts
hold even when several points lie on the same disk. Thus each
of the three exceptional loci has codimension at least one in the
base. At a generic point of a divisorial component of \(D\)
there is at most one exceptional event, of one of the following
types.

\begin{enumerate}
\item A derivative zero with independent second and third derivatives, at a point with no other preimage of its image.
\item A single tangency of two immersed disks with contact exactly two.
\item An ordinary triple of three immersed disks with different tangent lines.
\end{enumerate}

Indeed, at a zero of the derivative, dependence of the next two
derivatives imposes one further condition. An additional preimage
of the same value imposes two equations and contributes only one
parameter. At a tangency of immersed sheets, equality of the
second derivatives of their graphs in a common transverse projection
imposes another independent condition by jet interpolation. At
a triple point, equality of two tangent directions imposes at
least one further condition, and four distinct preimages of one
value already impose six equations on four locations.

Two disjoint exceptional configurations have codimension at least
two by independent interpolation. Two sharing a point give either a
derivative zero with another preimage, a nonordinary triple point or
at least four coincident preimages. Thus all additional cases lie in
analytic subsets of codimension at least two. For the second-derivative
test, choose among two independent projections one on which the
common direction projects nontrivially. Clear the nonzero denominators
in that chart and retain the components meeting it. Taking closures
from the distinct-point loci in finite products preserves these
dimension bounds.

We now compute the action of a meridian in each case.
At an ordinary triple point the three pair incidences are unramified,
since the differences have invertible derivatives in the two source
coordinates. At a derivative zero in case (i) the columns of the
derivative of \eqref{eq:pairs} in \(a,b\) are \(U''(a),U'''(a)/6\),
hence independent. A local meridian in either case fixes every pair
label.

At an ordinary tangency we can follow the two distinct preimages in
separate local coordinates, even on the same disk. Write the two
sheets as graphs over a common projection.
The difference has a double zero with nonzero second derivative.
By preparation it is a unit times \((x-c')^2-\lambda\) in a shifted coordinate, and \(\lambda\) has nonzero differential by an independent normal displacement of one sheet at the contact.
A meridian therefore transposes exactly these two roots on this pair
cover. All other roots on all the covers are simple there.
These computations apply near generic smooth points of every divisor, with no genericity assumption on the central germ.

Let \(V^\circ=V\setminus D\).
The pair spaces over it are finite unramified covers of degrees
\(d_i\) and \(k_{ij}\) by Section~\ref{subsec:perturb}. The inverse
image of \(D\) in a connected smooth pair space is a proper complex
analytic subset, so its complement is still connected. Thus each
nonempty pair cover has transitive monodromy.

To determine the combined permutation group, it suffices to consider
conjugates of generic meridians. Indeed, contract a loop in the ball
by a disk and perturb the disk relative to its boundary to miss the
strata of complex codimension at least two and meet the smooth parts
of the divisors transversely.
This uses ordinary transversality on the smooth parts, with the smaller-dimensional analytic pieces stratified by successively removing singular loci.
Compactness gives finitely many intersections away from the lower strata.
Cut around the punctures to obtain the normal generation statement.

Every generator therefore acts either trivially or by a single
transposition in one pair set. On each pair set, transitivity
makes the graph of available transpositions connected, so these
transpositions generate the full symmetric group. Since each
transposition fixes all the other sets pointwise, we obtain the full
direct product, including independent permutations of the
self-node sets. Separate transitivity alone would not suffice.
These loops transfer by Section~\ref{subsec:split} to maximal nodal members of the miniversal family.
Any loop there preserves each pair type, since the separate normalization disks are distinguished by their outer circles.
Thus the product is also the exact node monodromy on the small maximal stratum.
All the constructions work after arbitrarily shrinking the neighborhood of the original equation.

\subsection{The triangle move}\label{subsec:triangle}

Fix a sufficiently small nodal perturbation from
Section~\ref{subsec:perturb}. Regard the nodes as edges of a graph
with \(k_{ij}\) parallel edges joining \(i,j\) and \(d_i\) loops
at \(i\). A subset \(S\) of edges to \emph{smooth} specifies a local
branch of \(D_\nu\) at this maximal point, with \(|S|=m-\nu\).

Along a path of maximal nodal perturbations we can transport the
branch by following \(S\). Indeed, the product coordinates of
Section~\ref{subsec:common} follow the individual intersections, so
the choices agree on overlapping charts. To realize this transport
by a path of nodal curves, cover the compact path by finitely many
product charts. In each chart keep the parameters of the retained
nodes zero and the others sufficiently small and nonzero. At a
common parameter the smoothings in a smaller chart form a product
of punctured disks, hence are connected. We can therefore join
the local paths. The size of the smoothing may depend on the
compact path. In particular, Section~\ref{subsec:perm} gives
arbitrary independent permutations of edges of each type.

\subsubsection{Changing the smoothed pair}
The permutations above preserve pair types. To change the types
of the smoothed edges, consider the triangle formed by three
distinct local disks. They may lie on three different sources
\(i,j,k\), or two may lie on \(i\) and the third on \(j\).
In the latter case the edges are a loop at \(i\) and two distinct
edges \(ij\). We then require \(d_i>0\), which gives \(k_{ij}\ge2\).

If two edges of the triangle belong to \(S\) and the third does
not, we can change \emph{which} two belong to \(S\) without leaving
the component of \(D_\nu\) or changing any other choices.

\subsubsection{Bringing three crossings together}\label{subsec:reach}

In the family of Section~\ref{subsec:perturb} we first arrange
an ordinary triple point on the indicated disks, with no derivative
zeros and only ordinary nodes elsewhere. For three distinct sources,
give their origins a common image and choose three distinct immersed
directions by arbitrarily small changes of the first jets. For two
disks on \(i\), start with a nodal perturbation of that source
having at least one self-node, as guaranteed by \(d_i>0\) and
Section~\ref{subsec:perturb}. Choose the two preimages of a
self-node. Their common value tends to 0 as the perturbation
shrinks. Translate the disk of \(j\) to put its origin at that
value and choose a nonzero derivative in a direction distinct
from the other two.
In both cases the remaining generic choices can be made arbitrarily small in the affine subspace fixing the three specified values.
A fourth preimage of the common value imposes two equations on one
variable. Away from the three fixed points, the tests of
Section~\ref{subsec:perm} exclude all other degeneracies. For this
density argument, exhaust the distinct-point configurations
avoiding the fixed points by countably many relatively compact
patches and apply the finite-dimensional estimates on each.
Interpolating at the three fixed points and up to three further
points uses at most six source locations.
Each of the three pair intersections at the triple is transverse.
Hence it persists separately for nearby maps, and nearby good maps split the triple into exactly three nodes there.
The other transverse nodes persist and no extra ones enter, by compactness and local injectivity.

Join the initial nodal perturbation to such a splitting in \(V^\circ\).
By the independent permutations of Section~\ref{subsec:perm} we
may arrange that the prescribed edges are exactly the three
involved in the splitting. In particular, we can choose the loop
and the two parallel edges independently. To do this, precede the
transport by a loop at the starting point and reverse both path
and loop on the way back.

\subsubsection{The local discriminant at a triple}\label{subsec:triple}

At the triple point, the product description in
Section~\ref{subsec:split} separates the local deformation space
of the ordinary triple point from the other node parameters and
a smooth factor. We claim that in this local deformation space the
closure of the one-node stratum is irreducible at the triple point.
A local defining function \(G\) of the triple has order three, so \(1,x,y\) are independent modulo \((G,G_x,G_y)\).
Include them in a basis.
The incidence \(G_\lambda(p)=0,\ dG_\lambda(p)=0\) is smooth at the central pair and irreducible as a germ, since these three parameter directions give independent equations.
Its projection is finite near that pair by isolatedness of the critical point.
Its image is therefore irreducible.
To obtain a one-node curve arbitrarily near the center, split the
triple point and use independent node coordinates to smooth two of
the three crossings. The local product argument of
Section~\ref{subsec:common} applies to the miniversal equation of
the triple point as well. At each such one-node curve the
discriminant is a smooth hypersurface. The closure of the
one-node stratum is therefore the entire irreducible discriminant
germ. Its open one-node part is connected in a sufficiently small
representative.

Choose the splitting sufficiently small for this comparison.
In the local product, keep the same zero and nonzero parameters
at all the other nodes. The connected one-node stratum now gives
paths between the three choices of the remaining node. Hence all
three choices lie on the same component. Transporting back along
the reverse path proves the move. The argument takes place in
the analytic one-node locus of an ordinary triple point and so
also works when two local disks have the same global source.

\subsection{Connecting the smoothing patterns}\label{subsec:graph}

We can now read the invariants from the graph. For a subset \(S\)
of nodes to smooth, keep all the original vertices and just the
edges in that subset, including loops. Each normalization disk
starts with one boundary circle. Smoothing a node removes two
open interior disks and inserts an annulus. At a retained node
the two points on the normalization remain separate. Thus the
components of the graph give the blocks, and for a block \(A\)
with \(q_A\) edges of \(S\) we obtain
\[
             \chi_A=|A|-2q_A,\qquad
             g_A=q_A-|A|+1,\qquad s_A=m(A)-q_A .
\]
Every edge between different blocks remains a node.
This gives \eqref{eq:data} and all its bounds, since a connected graph on \(A\) needs at least \(|A|-1\) edges.
Conversely for each allowed choice take any spanning tree on each nonsingleton block and then any required number of the other edges in that block, including loops.
This is possible because every pair of different vertices has at least one available edge.

To prove that the data suffice, we work one block at a time.
Call the edges in \(S\) occupied. For a singleton,
Section~\ref{subsec:perm} gives the result. Otherwise choose a
root \(r\). Our first goal is to arrange that the occupied edges
contain a star centered at the root. If some vertex has no occupied
edge to \(r\), take the first three vertices \(r,u,v\) on a shortest
occupied path from \(r\) to that vertex. By minimality \(rv\) is
unoccupied. Replace \(uv\) by \(rv\) using the occupied \(ru\)
as in Section~\ref{subsec:triangle}. This gives the root one more
neighbor and preserves connectivity. Repeat until we have a star,
using Section~\ref{subsec:perm} to choose a particular copy of each
spoke.

Reserve these copies and call the remaining edges slots.
We will connect all choices of a fixed number of occupied slots.
In doing so we may temporarily change the star.

\begin{itemize}
\item Parallel slots can exchange occupancy, as can loops on the same vertex, by Section~\ref{subsec:perm}.
\item Any two slots joining leaves with one common endpoint, say \(ij,ik\), can exchange occupancy.
For \(ij\) occupied and \(ik\) vacant, replace the reserved \(ri\) by \(ik\) using the reserved \(rk\), then replace \(ij\) by \(ri\) using the reserved \(rj\).
The star is restored.
\item Any spare spoke \(ri\) exchanges occupancy with a leaf pair \(ij\) using the reserved \(rj\).
\item A loop at a leaf \(i\) exchanges occupancy with a spare spoke \(ri\) using the reserved \(ri\), by the repeated-source case of Section~\ref{subsec:triangle}. A loop at the root has the same exchange with any spare spoke.
In both cases the needed extra copy exists by \(k_{ri}\ge2\) when an endpoint is singular.
\end{itemize}

Each exchange restores the original pattern outside the two
indicated slots. The graph of possible exchanges is connected
whenever there are slots. For at least three vertices the leaf
pairs are connected by common endpoints, and the preceding rules
connect every spare spoke and every loop to them. For two vertices,
the spare parallel edges form a single family, possibly empty, and
any loops attach to that family. With at most one slot,
there is nothing to prove. Otherwise transpositions along the edges
of this connected graph generate the full symmetric group of the
slots, as one sees by following paths. To act on occupancy patterns,
simply omit exchanges of slots that are both occupied or both vacant.
This proves the assertion for arbitrary multiplicities.

Consequently local branches at the chosen maximal member giving the same invariants in \eqref{eq:data} lie on the same irreducible component.
By Section~\ref{subsec:common} every component occurs and different data cannot lie on the same component.
This proves Theorem~\ref{thm:severi}, including the count obtained by summing over the independent choices of \(s_A\).\nobreak\hfill\hbox{\quad\qedsymbol}

The classification takes place in the ordinary embedded deformation space.
Imposing critical fibers, working over the reals or identifying the ends by
a group action changes this space.

\section{Monodromy on nodes and their preimages}\label{sec:markings}

The classification leaves a question about markings. As we follow
a nodal curve around a loop, which nodes can we permute, and at
which nodes can we interchange the two local branches?

On one component fix the open stratum of curves with precisely
\(\nu\) ordinary nodes and no other singularities. Write \(\mathcal P\)
for its partition of the original branches. For each block \(A\),
let \(s_A\) count the nodes whose two preimages lie on the corresponding
normalization component.
Put
\[
                         k_{AC}=\sum_{i\in A,\ j\in C} k_{ij}
                       \quad(A\ne C).
\]
We follow the nodes and, at each node, the pair of preimages on
the normalization. The holomorphic Morse chart at a persistent
node makes these into finite covers of the open stratum. We seek
the permutation group induced on these data by the fundamental
group of the stratum in a sufficiently small representative.
We use the convention \(\mathfrak S_0=\mathfrak S_1=1\).

\begin{theorem}\label{thm:markings}
The monodromy group is the full group
\begin{equation}\label{eq:monodromy}
\prod_{A\in\mathcal P}
       \left((\mathbb Z/2)^{s_A}\rtimes\mathfrak S_{s_A}\right)
       \ \times\
     \prod_{\{A,C\}\subset\mathcal P}\mathfrak S_{k_{AC}} .
\end{equation}
The symmetric group in the first product acts by permutation of the binary coordinates.
Thus we can prescribe independent permutations of each set of nodes of the same type and independently switch the two preimages at each self-node.
At a node joining two normalization components the preimages are distinguished by the components.
\end{theorem}

The ends distinguish the normalization components throughout a
loop, so \eqref{eq:monodromy} is the largest possible group. We
realize it in arbitrarily small representatives. The formula
\eqref{eq:monodromy} alone gives no conclusion about the entire
mapping class of the normalization.

We first generate the quotient obtained by forgetting the two
preimages at each node. A loop realizing a given permutation
may also reverse the order of the preimages at other nodes.
We then construct independent switches in the kernel to correct
these reversals.

\subsection{Transport of the markings}\label{subsec:marks}

Fix a smoothing pattern at the maximal perturbation of
Section~\ref{subsec:perturb}. Recall that we smooth the occupied
edges. Mark the remaining edges and transport the pattern along
a path of maximal perturbations as in Section~\ref{subsec:triangle}.
In a product chart, set the parameters of the retained nodes to
zero. Each such node and both of its preimages then extend as
separate sections, even across the loci where other nodes
reappear. Hence paths joining different choices of smoothing
parameters in this chart preserve these labels. A permutation
preserving the pattern therefore lifts to a loop of partial
smoothings. In particular we may exchange two retained parallel
edges while fixing all other node labels.

When a perturbation has a single non-nodal singularity, the product
submersion of Section~\ref{subsec:split} allows us to deform that
singularity independently of the nodes. At the other nodes we keep
the parameters fixed, either zero or small and nonzero as required.
Continuation in this chart preserves the labels of the unaffected
retained nodes and of both preimages at each. We spell out two
details of this construction.

\begin{itemize}
\item Choose the split perturbation close enough to the special
point to stay in the chart and to have a regular collar around
the singularity. Begin with smaller partial smoothings there,
using the maximal chart to join them to the previous choices.
Within the special factor we can work in the miniversal family
itself. The analytic section in Section~\ref{subsec:split} takes
a small path of local equations into that family. We can arrange
that the section fixes the linear parameter family. To do so,
choose the right inverse of the derivative to map the basis
summand to itself and restrict to the resulting complemented
subspace. A path starting at a member of this family then retains
its initial parameter. Small coordinate changes and units preserve
the continuation of labels.
\item Transport to a local model and back conjugates the local
permutation by the transport. On the return trip we reverse the
transport, including the paths used to adjust the sizes of the
smoothings. We specify only the action on the finite data.
For a path between different patterns we use the same convention
on every unaffected edge.
\end{itemize}

\subsubsection{One retained node at a triple}\label{subsec:markone}

Section~\ref{subsec:reach} brings together any three specified
edges of a triangle, including one loop and two parallel edges in the
case of a repeated source.

If we retain just one edge, we can change which edge we retain and
carry its mark to the new edge. The required path lies in the
connected one-node stratum of Section~\ref{subsec:triple}. By our
convention for inverse transport, every other mark stays on its edge.

There is also a loop interchanging the preimages of the retained
node. In coordinates straightening the three branches, write \(F\)
for the homogeneous cubic product of the three lines.
Such coordinates exist by making two of the germs the axes and absorbing the unit in \(y=xu(x)\) for the third.
Use equations
\[
                          F+\eta(L^2-vM^2)=0 ,
\]
where \(L,M\) are independent linear forms and the direction of \(L\)
differs from that of every factor of \(F\). Let \(v\) traverse a
sufficiently small positively oriented circle about zero and keep
\(\eta\) small, constant and nonzero. The quadratic is nondegenerate
and has no direction in common with \(F\). Euler's identity excludes
singularities away from zero, since both homogeneous pieces would
have to vanish there. At the origin the two tangent lines of the
node are distinguished by the choice of square root of \(v\).
As this square root changes sign, the two preimages are exchanged.
The connected local one-node stratum provides a path to the loop
and back.

\subsubsection{Two retained nodes at a triple}\label{subsec:marktwo}

Suppose we smooth the crossing of the first two disks and retain
both crossings with the third. We will construct a loop transposing
the two retained nodes and fixing every other node.

For a split triple, take the first two sheets as coordinate axes.
The third sheet in these coordinates is \(y=f(x)\) near the crossing, close to \(y=x\), with \(f(0)=c\ne0\).
To justify this normalization in a fixed small chart, use two defining functions of the nearby smooth transverse sheets as coordinates, chosen close to the ones used at the central triple.
These three sheets are actual small displacements of separate immersed disks, also after the near-identity changes to miniversal coordinates.
Interpolate from \(f(x)\) to \(x+c\) with \(c\) fixed. A derivative
bound and the argument principle on a small fixed disk show that
each graph meets each axis once and transversely. The nonzero
constant keeps the two intersections distinct. Thus we may first
deform the split arrangement by this interpolation and carry its
partial smoothing along the path. The local section and the
preceding transport rule apply in the triple factor. To stay within
the charts, first choose the splitting small, then the smoothing.

Now use the union of
\[
                              xy=t,\qquad y=x+c .
\]
For fixed \(t\ne0\) sufficiently small compared with \(|c|^2\),
this union represents a smoothing of the first crossing by the
three independent node coordinates at \(t=0\). The two intersections
satisfy \(x^2+cx-t=0\). From the chosen starting value, let \(c\)
follow a loop around exactly one of the two points where
\(c^2+4t=0\), keeping the loop in a small disk and avoiding both
points. The intersections remain ordinary and exchange places.
The hyperbola and the line are smooth, so no other singularity
occurs. The root bound keeps both intersections in the small box.
Reversing the transports completes the loop, also when two local
disks belong to the same original source.

\subsection{Permuting the nodes}\label{subsec:markedslots}

Fix distinct blocks \(A,C\).
All edges between these blocks are retained.
For any occupied edge \(uv\) inside \(A\) joining different vertices and any vertex \(w\in C\), Section~\ref{subsec:marktwo} exchanges a chosen \(uw\) with a chosen \(vw\).
We can do the same at the other end.
Parallel edges can be exchanged directly.
Since the occupied graph connects each block, these transpositions
form the edges of a connected graph on the \(k_{AC}\) retained
edges. They generate the full symmetric group on this set while
fixing every other node.

Now consider the nodes within a block. For a singleton these are
the original loops that remain, and we already have the required
permutations. In a larger block reserve an occupied star centered
at \(r\) as in Section~\ref{subsec:graph}. We need no particular
choice of label transport to this pattern, since we can conjugate
the full symmetric group back along the path. Each unreserved
edge, or slot, is either occupied or carries a distinct retained
mark. We show that the transpositions on the connected graph of
slots in that proof still work \emph{with marked vacant slots}.

\begin{enumerate}
\item We may permute parallel copies arbitrarily, including loops
at a common vertex, by Section~\ref{subsec:marks}.
\item A spare spoke \(ri\) and a leaf pair \(ij\) can exchange
contents using the reserved \(rj\). If one slot is occupied,
change the two smoothings as in Section~\ref{subsec:markone},
carrying the mark along. If both are marked, use
Section~\ref{subsec:marktwo}. The same exchanges work for a loop
at \(i\) or \(r\) and a spare spoke \(ri\), using the reserved
\(ri\) and the repeated-source versions of the moves.
\item Two leaf pairs \(ij,ik\) with distinct \(j,k\) can exchange
occupancy or marks. If the first is occupied and the second marked,
replace the reserved \(ri\) by \(ik\) using \(rk\), then replace
\(ij\) by \(ri\) using \(rj\). Both steps use
Section~\ref{subsec:markone}. The mark moves first to \(ri\),
then to \(ij\). Reverse this procedure for the opposite occupancy.

If both are marked, replace the reserved \(ri\) by \(ij\) using
\(rj\). The mark from the first leaf pair now lies on the
temporarily retained \(ri\). Exchange this mark with the one on
\(ik\) using \(rk\) as in Section~\ref{subsec:marktwo}, then
reverse the first change. This restores the star and fixes all
other marks.
\end{enumerate}

Two occupied slots require no move. For at least three vertices,
the leaf pairs are connected by shared endpoints, every spare
spoke is attached to them and every loop is connected by such a
spoke. For two vertices all spare spokes are parallel, and the
same rule for loops applies because an original singular branch
has intersection multiplicity at least two with any other branch.
With no slots there are no marks. In all cases we can therefore
realize every permutation of the contents of the slots.

In particular, a permutation of the marks that restores the
initial occupancy pattern gives a loop in the nodal stratum by
Section~\ref{subsec:marks}. Together with the loops permuting
nodes that join distinct blocks, these loops give the full quotient of
\eqref{eq:monodromy} acting on node labels.

\subsection{Switching the preimages independently}\label{subsec:switch}

In each block with self-nodes it suffices to switch the preimages
at one self-node while fixing all the others. Conjugation by the
permutations just constructed then gives every such switch.
Indeed, a conjugate of a single switch acts on just one pair of
preimages, even if the conjugating path itself reverses some pairs.

For a block with at least three vertices,
Section~\ref{subsec:markedslots} lets us put a retained mark on
a leaf pair with both spokes occupied. The quadratic loop of
Section~\ref{subsec:markone} then gives the desired switch.
If the block contains an originally singular branch \(i\), even
if the block is a singleton, we can instead put a mark on a loop
at \(i\). We construct the switch at this loop by deforming a cusp.

In the perturbation family of Section~\ref{subsec:perturb}, produce
a simple cusp on \(i\) by keeping \(U_i'(0)=0\) and choosing
independent \(U_i''(0),U_i'''(0)\) arbitrarily close to their original
values. Here \(U_i\) denotes the perturbed pair of coordinate
functions on disk \(i\). The first condition already holds for
the original singular branch. We can make all remaining choices
generically subject to this condition, with no other preimage of
the cusp value and only ordinary nodes elsewhere.
Indeed, we may fix the value and all jets through order three at
this point and apply the interpolation tests of
Section~\ref{subsec:perm} at the other points. An extra preimage
of the same value imposes two equations on one variable. We can
cover the incidences away from zero on this disk by countably many
local charts, and the interpolation degree still suffices when
we include the fixed point.

At the diagonal solution \(a=b=0\) of the divided-difference equation
\[
       \frac{U_i(a+\sqrt b)-U_i(a-\sqrt b)}{2\sqrt b}=0
\]
its derivative columns in \(a,b\) are \(U_i''(0)\) and \(U_i'''(0)/6\).
Thus the unordered pair gives a single regular section, and \(b\)
varies submersively because the two components of the linear term
of \(U_i\) are free. A small meridian \(b\ne0\) about zero switches
\(a\pm\sqrt b\) and nothing else. All other node preimages are
separate holomorphic sections near this perturbation. Before reaching
the meridian, use the independent permutations of
Section~\ref{subsec:marks} to select the desired retained edge.
At every other site we can keep the transported partial smoothing
small enough for the retained preimages to stay in separate charts.
The loop therefore makes exactly one switch and restores the pattern.

It remains to treat a two-vertex block of regular branches with
\(s_A>0\). Since at least one edge must be occupied, the intersection
number \(k\) of the two branches is at least two. Choose one occupied
and one retained copy of the pair.

In the family of perturbations of the normalization, arrange that the
two disks have contact exactly two at the origin and only ordinary
nodes elsewhere. The original regular disks have a common tangent,
so we can fix their values and first derivatives at the origin and
vary the second derivatives of the two graphs over a common projection
to make them distinct. The same interpolation argument, with two
fixed points on separate sources, excludes an additional preimage
of the origin and all other degeneracies. By the local graph difference
a small splitting produces exactly two nearby ordinary crossings.
Section~\ref{subsec:marks} lets us bring the two chosen copies to them.

The local equation of this contact in suitable coordinates is \(y^2=x^4\).
In the projected base \(y^2=P(x)\) for a monic quartic, the one-node stratum with distinct other roots is connected in small root disks and is described by
\[
                     P(x)=(x-a)^2(x-b)(x-c),
                     \qquad a,b,c\text{ distinct}.
\]
By the quotient calculation in Section~\ref{subsec:split}, this
projected base is a smooth extension of the ordinary miniversal
base. One can also see this directly by translating \(x\) to
remove the cubic term and taking \(1,x,x^2\) as a basis. The
ordinary local one-node stratum is therefore connected as a small
germ, since the quartic root incidence for one double root is
irreducible and the extra translation gives a smooth factor.
Thus we can join our one retained node and one smoothing to
this model in the local product.

Keep \(b,c\) fixed and take \(a\) once around \(b\) alone.
This changes the sign of \(\sqrt{(a-b)(a-c)}\), which orders
the two tangent slopes at the node. Translating away the cubic
term is single-valued and preserves the two branches under
continuation. This gives the last required switch independently
of all other nodes.

All these constructions work on arbitrarily small representatives.
Since the nodal open part of the chosen component is connected,
we can join the starting member to any of the required models.
Relabeling along such a path preserves the full group in
\eqref{eq:monodromy}. This proves Theorem~\ref{thm:markings}.\nobreak\hfill\hbox{\quad\qedsymbol}

\begin{corollary}\label{cor:localmarks}
Given a bijection between the nodes of two members and a bijection
of their preimages covering it, there exists a path between the members
realizing both bijections precisely when the labeled partitions and the
incidences with the normalization components agree. The positions
are free, with no section or tangent direction fixed.
\end{corollary}
\begin{proof}
Theorem~\ref{thm:severi} supplies an unmarked path. Compose it with
a loop from Theorem~\ref{thm:markings} to realize the prescribed
bijections. Conversely, the component data are constant along any
such path.
\end{proof}

%% file: plane.tex
\section{Continuation through fixed points}\label{sec:continuation}

To compare a symplectic surface with a deformation of a plane
curve germ, we first close the surface in an auxiliary projective
plane.  Points
chosen on the exterior of the closed curve constrain its motion as
the almost complex structure varies.  A singularity may develop
along the way.  Can we still continue past the corresponding time?
We address that question here and return to the isotopy class of
the surface inside the ball in Section~\ref{sec:comparison}.

Write $X=\CP^2$, with standard complex structure $I$ and Fubini--Study
form $\omega$ of line area one.  Let $J_t$, $0\le t\le1$, be a smooth
path of $\omega$-tame almost complex structures, smooth jointly in space
and time.  Consider a nonempty finite tuple of simple $J_t$-holomorphic
maps $u_i:Y_i\to X$ from closed connected Riemann surfaces, with
pairwise distinct images.  The degrees $e_i>0$ and genera $g_i$ are
fixed.  Assign $m_i$ fixed target points to the $i$th map, with all
targets distinct.  We require the map to take these values at
distinct marked points free to move on the source.  We vary the
source structures and divide by
reparameterization, imposing no singularity condition on the images.

Fix an open set $U\subset X$.  We consider solutions for which each
map has an injective immersed patch in $U$ separated from all other
sheets and disjoint from the marks.  Such patches allow independent
variations of the structure on different components.

\begin{lemma}[Marked continuation]\label{lem:continuation}
One can perturb the path arbitrarily little in $C^\infty$, fixing
the ends and with change flat on $X\setminus U$ at every time, so
that the following assertions hold simultaneously for countably many
choices of data with this $U$.
\begin{enumerate}
\item At interior times the problem including time is transverse, of
real dimension $D+1$, where
\[
                     D=2\sum_i(3e_i+g_i-1-m_i).
\]
\item At any such solution where each immersed component is regular
for its own fixed-time marked problem, every neighborhood of the
solution projects onto a neighborhood of its time.  In particular
this holds if $m_i\le 3e_i-1$ for every $i$.  A regular endpoint
solution persists on the available side.
\item At interior times a rational tuple with $m_i=3e_i-1$ and
the targets on separate regular sheets is immersed with only
ordinary transverse double points.  At these times no simple rational
curve of degree $e$ passes through $3e$ specified distinct targets.
\end{enumerate}
\end{lemma}

Flatness allows the closed support to meet $\partial U$.  To obtain
support in an open set $U_0$, it suffices to have the patches in a
fixed $U$ with $\overline U\subset U_0$.

The key point is (ii).  At a critical point of the time projection
there is just one real obstruction at fixed time.  Under the
hypotheses of (ii), we will find an ordinary cusp away from the
marks on a component carrying this obstruction.  Variations concentrated at the cusp
give both signs of the second derivative of time, so solutions
occur on both sides of the critical time.  This is Shevchishin's
saddle point method \cite[\S\S4.1--4.3]{ShevSaddle}.  We give the
transversality argument with the obstruction field and the
prescribed targets included.

\subsection{The universal equation and jets}\label{subsec:planejets}
We use the Fredholm theory of simple maps in
\cite[Chs.~2--4]{Wendl}.  We take $W^{l,p}$ maps with equation in
$W^{l-1,p}$, where $2<p<\infty$.  For each finite collection of
conditions we choose $l$ at least five larger than every jet order
and at least ten larger than every positive Fredholm index involved.
We use finite-dimensional slices for the marked source structures.
The local Beltrami equation with parameters allows us to fix
holomorphic coordinates on smaller disks about the marks in local
trivializations.
In low genus we stabilize the source by adding moving marks whose
images lie on transverse real disks of codimension two at injective
points.  The implicit function theorem eliminates these auxiliary
parameters together with their constraints.  A simple map has
trivial stabilizer.  For invariant conditions at a solution we
may vary the source structure in all directions.  Indeed, the
directions omitted by a slice are Lie derivatives along fields
fixing the marks, and we can absorb them into the map variation.
This uses reparameterization only at smooth solutions.

We need a single separable space of smooth perturbations for all
the transversality arguments.  In a chart of tame structures along
the path choose countably many smooth tangent tensors $s_j$ on
space and time, supported spatially in compact subsets of $U$.
By separability and exhaustion we may take their span dense for
localized variations in each finite norm.  Rescale each tensor by
a positive constant so that $\|s_j\|_{C^j}\le2^{-j}$.  Use the family
\[
             t(1-t)\sum_j b_j s_j,\qquad b\in\ell^2
\]
on a small Hilbert ball.  The Hilbert norm controls each finite
norm, and convergence with all derivatives gives the required
flatness, even after applying the chart.  At interior times the
derivative of the family approximates all localized structure
variations in any prescribed finite norm, since the derivative
of the chart is pointwise invertible and the variations extend
in time.  For a single varying structure we omit the time factor.

We first prove simultaneous transversality for the map equation and
the pure jets, including values, at finitely many distinct source
points.  A pure jet records derivatives in $z$ alone, in target
coordinates complex linear at the image point.  For the moment fix
the sources.  An annihilator of the linearization consists of
distributional functionals on the equations and finitely many jet
covectors.  Elliptic regularity makes the functionals smooth off
the test points.  On a separated patch the variation
$Y(u)\,du\,j/2$, with $YJ+JY=0$ and $j$ the source structure, can
be prescribed arbitrarily in the equation bundle.  We may choose
these patches to avoid all the tested images.  The functionals
therefore vanish on open sets and hence, by unique continuation,
everywhere off the test points.  To see the latter step, in a
complex frame rewrite
a real-linear lower order term $F(v)$ on a solution as $Cv$, with
$C=F(v)v^*/|v|^2$ off the zeros and $C=0$ there.  For this bounded
matrix coefficient a Cauchy transform contraction on a small disk
gives an invertible $W^{1,p}$ frame reducing the equation to the
holomorphic one.  The argument applies also in transposed frames.

It remains to rule out an annihilator supported at the test points.
A distribution supported at one point is a sum of derivatives of
point masses, here of order at most $l-2$.  Indeed, a homogeneous
polynomial testing a highest derivative of order $k$, cut off at
radius $\rho$, has $W^{l-1,p}$ norm $O(\rho^{k-l+1+2/p})$, which
tends to zero if $k\ge l-1$.  In a frame with principal part
$\partial_{\bar z}$ the output jet of order $k-1$ determines all
order-$k$ input terms with a $\bar z$ derivative once the lower
orders are set.  The pure term remains free.  Cutoff polynomials
therefore realize independent output jets through order $l-2$ and
pure input jets through order $l-1$, forcing the annihilator to
vanish.  For the invariant conditions below, the frames may depend
on the value and on $J$ at that value.  The same triangular argument
by jet order still applies.  The map part is Fredholm, with closed
range of finite codimension, so finitely many additional directions
give a split surjection.

For a fixed source the real index of the map equation is
$4-4g_i+6e_i$.  Varying the marked source modulo automorphisms
adds $6g_i-6+2m_i$, and prescribing the values imposes $4m_i$
conditions.  Thus, after reduction modulo the fixed-parameter
range, the projection from the universal solutions including
time to the perturbation ball has index $D+1$.  Apply Sard--Smale
\cite[Theorem~1.3]{Smale} in countably many charts.  The choice
of $l$ gives the required differentiability for composition and
moving jet evaluations.  At regular solutions elliptic regularity
and uniqueness in the implicit function theorem, with the same
smooth kernel projections, identify the local families at higher
orders.  This proves (i).  At a critical point of the time
projection the fixed-time cokernel has dimension one, spanned by
the class of the time derivative of the equation.

For (iii), the rational tuples have $D=0$.  A critical point of
a map imposes four real equations and contributes two parameters.
For immersed maps a tangential pair imposes four equations for
coincidence and two for equality of the complex lines, with four
parameters for the preimages.  A triple point imposes eight
equations with six parameters.  In each case we consider distinct
preimages, possibly on different components.  The regular sheet
assumption excludes the marked preimages from these events.  All
the resulting indices are negative even with time included.  For
a simple rational map through $3e$ targets the path index itself
is $-1$.  The same generic choice therefore gives all the
exclusions.

\subsection{The obstruction on a marked component}\label{subsec:planeobstruction}
We next describe the obstruction at fixed time.  For one
component $u:Y\to X$ write $E=u^*T^{1,0}X$, $e=\deg u$ and
$g=g(Y)$, and let $Z$ be the divisor of its $m$ marks.  Choose
a complex connection determined on mixed inputs by
$\nabla_{\bar V}W=[\bar V,W]^{1,0}$ for $(1,0)$ fields $V,W$
and the conjugate prescription, extending it arbitrarily on the
other inputs.  Its torsion vanishes on mixed inputs.  Since the two mixed
derivatives are equal and have opposite types, we obtain
$\nabla_{\bar z}u_z=\nabla_z u_{\bar z}=0$.  The $(0,1)$
connection on $E$ admits local holomorphic
frames, obtained by solving the frame equation by Cauchy transform
on a small disk.  The derivative has a finite zero divisor
$A=\sum_\nu a_\nu x_\nu$.  Dividing out its zeros gives the
saturated tangent line $T_u\simeq TY(A)$.

Represent a real variation by its $(1,0)$ part $v$.  Commuting
the covariant derivatives of the variation and the map gives the
linearization
\[
             \nabla_{\bar z}v+T^{1,0}(\bar v,\overline{u_z})
\]
up to the source structure term tangent to the image, with a
choice of sign for torsion $T$.  Alternation makes the torsion
term zero on $T_u$.  The induced real Cauchy--Riemann operator
$D_N$ on the quotient line acts on
\[
 N=E/T_u\simeq K_Y\otimes(\det E)(-A),\qquad
 \deg N=3e+2g-2-a,\quad a=\deg A .
\]
For the incidence problem twist to $N(-Z)$.  At a mark in a
centered coordinate the operator becomes
$D_Zv=z^{-1}D_N(zv)$.  The antilinear coefficient acquires the
bounded factor $\bar z/z$.  Use the real part of the Serre pairing
for the transpose, so in local coefficients the equation
$s_{\bar z}=B s+C\bar s$ has transposed equation
$t_{\bar z}=-B t-\bar C\bar t$.

The dual of the fixed-time marked cokernel consists precisely of
\begin{equation}\label{eq:planeadjoint}
 D_Z^*\psi=0,\qquad
 \psi\in W^{1,p}\bigl(K_Y\otimes N^*(Z)\bigr),\qquad
 \deg\bigl(K_Y\otimes N^*(Z)\bigr)=a-3e+m .
\end{equation}
To verify this description, remove the auxiliary stabilizations.
The unrestricted variations have independent values at the marks,
so we may restrict to variations vanishing there.  Start with
the first-order problem $W^{1,p}\to L^p$.  Since the source
structure varies freely, the $L^{p/(p-1)}$ functional on the
equation must annihilate $T_u$ almost everywhere.  Test lifts
of normal variations multiplied at a mark
by the local defining function.  Multiplying the dual field there
by this same function gives \eqref{eq:planeadjoint} weakly.  The
quotient line remains smooth even at a marked zero of $du$.
Elliptic regularity with bounded coefficients first gives one
derivative in the dual exponent, then integrability above two by
Sobolev embedding and finally continuity and $W^{1,p}$ regularity.
Conversely, undoing the multiplication gives at most a simple
pole at each mark, locally in $L^{p/(p-1)}$.  The boundary terms
against smooth variations vanishing there tend to zero, so density
gives the annihilator at order one.  Higher-order data are dense
at order one.  By elliptic regularity, solutions for such data
gain the corresponding derivatives, so the cokernel is unchanged
at higher orders.

A homogeneous line equation with bounded zeroth-order coefficients
has the usual similarity principle.  Divide the lower-order term
by the solution off its zero set and extend the resulting coefficient
by zero on that set.  Set $\bar\partial h$ equal to this bounded
coefficient and solve locally.  The original solution is then
$e^h$ times a holomorphic function, with $h$ continuous.  Thus a
nonzero solution has zeros of positive order summing to the degree
of the line.  In particular an immersion
with $m\le 3e-1$ is regular by \eqref{eq:planeadjoint}.  The line
operator has the real Riemann--Roch index, since its lower-order
terms are compact perturbations on $W^{1,p}\to L^p$.  Writing
$D_i=2(3e+g-1-m)$ for this component's contribution to $D$, we have
\[
                 \operatorname{ind}_{\R} D_Z=D_i-2a .
\]

\subsection{Generic singularities at a critical time}
The fixed-time problem is a product.  At a critical time choose a
component with a nonzero obstruction.  Its obstruction extends by
zero to the tuple, and its own problem with time is transverse.
Thus its fixed-time cokernel has dimension one.  We apply the
following tests to each \emph{single} marked component and include
all assignments in the generic choice.  This way the index of
one component cannot affect the exclusions for another.

Prescribe the critical points of this map and their orders
$a_\nu$.  If there are $r$ critical points and $c$ of them are
marked, we add $2(r-c)$ parameters and impose $4a$ equations.
At each point we set the first $a_\nu$ pure derivatives to zero.
The map equation determines the other derivatives of these orders,
and Section~\ref{subsec:planejets} gives transversality.  Exact orders
and absence of further zeros are open on this incidence space,
by local constancy of the zero count of a component of $du$ of
the precise order in a holomorphic frame.  At a simple zero, in
coordinates with central structure $i$, we have
\begin{equation}\label{eq:planecusp}
              u(z)=b_2z^2+b_3z^3+O(|z|^4),\qquad b_2\ne0 .
\end{equation}
The mixed terms vanish through order three since
$\bar\partial u=O(|z|^3)$.  The condition $b_3\in\C b_2$ imposes
two further real equations.

We now include the obstruction itself as an unknown.  Adjoin the
field and equation of \eqref{eq:planeadjoint} with normalization
$\|\psi\|_{L^2}^2=1$.  We also consider the extra condition
$\psi(x_\nu)=0$ at one critical point.  These equations depend on the
incidence parameters with at least $C^1$ regularity.  In pointed disk coordinates the holomorphic
frames vary smoothly by the small-disk construction.  Division of
the components of $du$ by $z^{a_\nu}$ on the prescribed vanishing
space is continuous with the needed derivatives on smaller disks by
Cauchy's formula.  Hence the saturated line and quotient vary
smoothly.  The angular factors at the marks are fixed functions
in these coordinates.  Increase $l$ as needed and use $W^{1,p}$
fields with $L^p$ outputs and continuous point evaluations.

To prove transversality, first vary the scale of $\psi$ to
separate the normalization equation, even at a prescribed zero.
On a separated injective patch where $\psi\ne0$, vary $J$ by a
tensor $Y$ vanishing on the image.  We can prescribe both normal
derivatives freely by multiplying local antilinear tensors by
normal coordinate functions and cutoffs.  This leaves the map
and jet equations fixed to first order.  The normal projection of
\[
                          (\nabla_vY)\,du\,j/2
\]
is an arbitrary real-linear change of the normal zeroth-order term.
Its transpose applied to the nonzero field gives arbitrary
variations of the equation on a smaller patch.  In the Hilbert
family, approximate these tensors in sufficiently high finite
norms, then use the bounded right inverse of the first equations
to correct the residual.  The corrections tend to zero.  Since
the derivatives of the added equations involve only finite
smooth norms of the induced tensors, we need no Hilbert norm
bound on the approximating directions.

Thus for any annihilator of the added equations the
$L^{p/(p-1)}$ functional vanishes on this patch.  Free variations
of the field give a homogeneous dual equation away from the point
of the optional test.  Unique continuation on the source punctured
there and at the marks implies vanishing everywhere, since a
Lebesgue space functional cannot carry point masses.  Field
variations also separate the optional value equation.  Fredholmness
in the field variable again gives a split surjection.  Including
time but before imposing either optional test, the projection
index is
\[
          D_i+1-4a+2(r-c)+(-D_i+2a)-1=-2(a-r)-2c .
\]
The index of the transpose here is the negative of the line index.
At a critical time the one-dimensional obstruction space gives
$-D_i+2a\le1$.  Sard--Smale excludes higher orders and coincidences
with marks.  A degenerate cubic and a zero of the field at a simple
critical point each impose two further real conditions, so both
are absent.  These negative-index tests require only $C^1$
dependence.

\subsection{The two signs at a cusp}
Under the hypothesis of (ii), the obstructed component cannot be
immersed.  At one of its critical points we therefore have
\eqref{eq:planecusp} with $[b_3]\ne0$ modulo $\C b_2$ and
$\psi(0)\ne0$.  Choose a disk small enough to contain no mark.
On the punctured disk take a real vector field $V$ with complex
coefficient $\chi(z)c_0/z$, where $c_0\in\C$ and the cutoff is
one near zero and zero near the boundary.  The variation
\[
                      \xi=du(V),\qquad \dot j=\mathcal L_V j
\]
extends smoothly, since $u_z$ has a smooth factor $z$ and $\dot j$
vanishes near zero.  Off zero it is an infinitesimal
reparameterization.  By extension it lies in the kernel of the marked
equation.  Passing to a slice adds a smooth infinitesimal
reparameterization, whose mixed second derivative with any kernel
direction vanishes in the cokernel by differentiated equivariance.

We use the substitutions $z\mapsto z+\tau V(z)$, also pulling
back $j$, only to differentiate at $\tau=0$ at each point of the
punctured disk.  The structure acceleration vanishes near zero.
The map acceleration in fixed target coordinates is
\[
             \eta=2b_2c_0^2/z^2+6b_3c_0^2/z+O(1).
\]
The saturated tangent is spanned to first order by
$2b_2+3b_3z+O(|z|^2)$.  Subtracting this vector times
$c_0^2/z^2$ leaves the normal principal part
$3[b_3]c_0^2/z$.  The frame correction from $J(u)-J(0)=O(|z|^2)$
and the connection corrections are bounded.

Differentiating the equation twice off zero shows that its second
derivative in our kernel direction is minus the linearization
applied to the acceleration.  Outside a disk of radius $\rho$,
pair with the obstruction extended by zero on the other components.
The omitted integral of the smooth second variation tends to zero.
Integration by parts in the normal equation cancels the interior
term by \eqref{eq:planeadjoint}.  In the limit the boundary term
pairs the principal part times $dz$ with $\psi(0)$.  Since
$\int dz/z=2\pi i$
around a positive circle, the real pairing is
\[
                        \operatorname{Re}(\gamma c_0^2),
                 \qquad \gamma\ne0 .
\]
The Hessian of time differs from this expression by a nonzero
real factor, obtained by pairing the time column with the
obstruction.  The real part above takes both signs.  Hence
arbitrarily small connected solution charts project onto
neighborhoods of the critical time.  At regular solutions,
including the one-sided endpoint case, the implicit function
theorem suffices.  This proves Lemma~\ref{lem:continuation}.

\section{Local comparison with analytic deformations}\label{sec:comparison}

Even when a surface is close to a curve away from one
singular point, the topology of the surface near that point can
be concentrated on arbitrarily small scales.  We will show how
to recover the local patch by smoothing a selection of nodes on
an analytic curve.  Our model is Shevchishin's comparison with
a maximal nodal deformation \cite[Theorem~2.4]{ShevLocal}.
We give a proof that keeps the collar fixed and controls the
tangent planes throughout.  We use the local Severi theorem only
in the complex analytic setting.

\subsection{The local problem}\label{subsec:planepatch}
Let $B$ be a reduced pseudoholomorphic curve germ at $o$ for a
smooth almost complex structure $J$ in real dimension four.  Its
branches are embedded and disjoint off $o$ near the center, which
may itself be regular.  We use the local structure theorem of
Micallef and White \cite{MW} in the form stated in
\cite[Lemmas~1.2.1--1.2.2]{ShevSaddle}.  For the union of the
normalization disks, locally proper with finite preimages near
$o$, a single $C^1$ change of ambient coordinates takes the germ to
a reduced complex analytic plane germ.  Its derivative at $o$
identifies $J(o)$ with $i$.  The local number $m=\delta(B,o)$
is the sum of the individual delta invariants and the pairwise
intersection multiplicities in this model.  In particular, by
adjunction \cite[(1.2.1)]{ShevSaddle}, for a reduced closed
pseudoholomorphic cycle $C$ of degree $e$ in $X$, with $\ell$
normalization components of genera $g_j$,
\begin{equation}\label{eq:planeadj}
      \sum_{p\in C}\delta(C,p)
           =\frac{e^2-3e}{2}+\ell-\sum_{j=1}^{\ell}g_j .
\end{equation}
Here the normalization maps are embedded almost everywhere, and
the sum includes intersections between distinct components.

In coordinates with $J(o)=i$, define the error of an oriented
plane to be the infimum of $\|J'-i\|$ over linear complex
structures $J'$ preserving the plane and inducing its orientation.
At a crossing we take the infimum over \emph{one and the same}
$J'$ for both planes.  The condition that the error be
$<\epsilon$ is open.  Indeed, for a transverse pair we transport
$J'$ by a linear isomorphism close to the identity taking each
summand to its perturbation.  Requiring a common structure will
let us smooth crossings even when their angles tend to zero.

A nodal patch is a proper $C^1$ immersion of an oriented surface
with only positive transverse double points and embedded boundary
on a regular outer collar.  There is no boundary in the interior.
We say that a sequence of such patches \emph{approaches} $B$ if,
in a neighborhood extending slightly past the collar,
\begin{enumerate}
\item the supports converge to $B$, with single $C^1$ graphs
converging on compact regular pieces away from $o$ and no extra
pieces, and
\item along every sequence of points on the patches tending to
$o$ the plane error tends to zero, with the simultaneous convention
at double points.
\end{enumerate}

On a fixed regular collar, cut off each sufficiently close graph
so that it agrees with $B$ near the outer edge.  We compare the
resulting patches by paths of nodal immersions fixed there, with
error $<\epsilon$ throughout.  A fixed symplectic form taming $J(o)$
is positive on all these planes if we take $\epsilon$ and the
neighborhood sufficiently small.

\begin{theorem}[Local comparison]\label{thm:comparison}
Fix a sufficiently small tolerance $\epsilon$ and then a sufficiently
small regular collar.  In an analytic model of $B$ as above choose
a sufficiently small maximal analytic nodal deformation, with $m$
nodes.  Every sufficiently late patch approaching $B$ is isotopic
in the specified sense to a small smoothing of a subset of these
nodes, pulled back and joined on the collar.  The maximal deformation
can be fixed for all late members or chosen arbitrarily small for
each.  The subset can vary.

The same assertion holds with any sufficiently late member of a
second sequence approaching $B$ with $m$ nodes in place of the
maximal analytic deformation.  At its moving nodes choose common
structures tending to $i$, and use straightening coordinates with
complex-linear derivative for those choices.  In particular every
late node count is at most $m$, the maximal patches are mutually
isotopic, and embedded patches correspond to smoothing all nodes.
\end{theorem}

The second assertion concerns choices close to the central structure.
A prescribed structure far from it at a crossing need not give the
plane bound during surgery.  The theorem yields relative isotopies
in a ball as well as in a bidisk.  On a fixed compact regular region
between cuts, both surfaces consist of small disjoint graphs, so
we can restore the ends by interpolation.  We fix the cutoffs
before choosing the allowed graph errors to account for derivatives
of the cutoffs.  The same argument gives independence of the collar
up to small graph isotopy.  For $C^1$ pieces we use graph charts
or smooth approximations to the complementary planes.

We allow paths continuous in $C^1$ and a final reparameterization.
If the ends and the fixed collar are smooth, these paths give
smooth paths on the original normalization.  Indeed, nodality is
open on a compact source.  We have uniform local injectivity near
the diagonal of the source square, persistence near each transverse
pair and separation on the remaining compact set.  Together with
the strict plane condition, these properties allow smooth
approximation, finite subdivision and interpolation relative to
the ends and collar.  The argument also applies after extension
to a closed image.  The required accuracy may depend on the member
of the sequence.  Conjugation by a $C^1$ coordinate change transfers the
simultaneous condition by continuity of its derivative, using a
smaller tolerance and neighborhood in the new coordinates.  Thus
we can prove the result for analytic $B$ and apply it in turn to
smooth almost complex germs.

We argue by induction on $m$.  First we close each branch by a
rational curve.  We choose exterior points that isolate this union
among rational curves of the same individual degrees.  In a small
neighborhood of the union in the space of cycles, we require all
exterior crossings to persist.  Adjunction then bounds the total
delta invariant in the central box by $m$.

Continuation with the exterior points fixed either leads to an
analytic central patch or reaches the boundary of the neighborhood.
In the latter case isolation forces the invariant to drop strictly
in the limit.  The difficulty in both cases is that the intervening
curves can acquire singularities.  To carry the original nodal
isotopy class past such a curve, we will compare partial smoothings
of nearby nodal curves in smaller boxes around its singularities.

\subsection{Transporting a partial smoothing}\label{subsec:planesurgery}
We first explain how to carry a chosen smoothing along a nodal
isotopy.  At a node choose complex frames on the two lines for
the common structure $J_0$ and parameterize the disks with these
derivatives.  Adding the parameterizations in local affine
coordinates with the node at the origin gives a chart taking the
two disks to the axes.  Replace $xy=0$ by $xy=\eta$ for small
$\eta\ne0$ and cut the ends back to the axes on fixed annuli.
On these annuli the change in slope is $O(|\eta|)$, with a
constant depending on the chart and the annuli.  In the interior,
shrinking the chart makes the smoothing complex for a structure
arbitrarily close to $J_0$.  We first choose the chart for this
pair and then the smoothing parameter.  The small nonzero
parameters form a connected set.

Along a fixed compact nodal isotopy, transversality lets us follow
each double point in a pair of source disks.  Locally we transport
the common structure using the two summands.  On overlaps we can
join two choices $J_1,J_2$ preserving both planes by conjugating
$J_1$ by the path
\[
           (1-s)\id+s(\id-J_2J_1)/2,\qquad 0\le s\le1 .
\]
At $s=1$ this operator intertwines $J_1$ and $J_2$.  The path
preserves both planes and stays invertible for sufficiently small
errors.  Its deviation from the identity is bounded by a constant
times the errors, independently of the angle of intersection.
Use finitely many subintervals with disjoint transition intervals.
We can continue the frames and adjust them at the endpoints since the
choices on each complex line are connected.  Interchanging axes
interchanges $x,y$.  Once derivatives agree, an axes-preserving
transition tangent to the identity deforms to the identity by
rescaling, with arbitrarily small derivative error on small balls.
Different cutoffs give small graph changes.

Thus we can transport surgery on any chosen subset of the nodes,
taking the radii and parameters sufficiently small for the fixed
path.  We start with a smaller comparison tolerance to absorb
the uniform constant above.  Once we have proved the first
assertion of Theorem~\ref{thm:comparison}, a second sequence with
$m$ nodes must correspond to the maximal analytic deformation
with no nodes smoothed.  Transporting the selected surgeries along
this comparison proves the second assertion.  The holomorphic
Morse lemma with parameters identifies analytic smoothing at a
crossing with the same cutoff construction.

\subsection{Analytic perturbations on a fixed box}\label{subsec:planebox}
Choose a Weierstrass bidisk with projection transverse to all
tangent lines and no critical values near the boundary circle.
Leave a buffer beyond each boundary.  Suppose a nearby reduced
analytic curve misses the fiber wall and is close to the given
curve in separate graphs on the outer annulus.  Then it has a
monic equation of the same degree on a slightly smaller box.
Indeed, the projection is proper and its degree can be read on
the annulus.  A vertical component would meet the wall.  The
elementary symmetric functions of the roots extend across the
branch values by boundedness.  By the maximum principle their
errors on the annulus control the coefficients everywhere, and
Cauchy estimates control derivatives on smaller boxes.  Conversely
the roots on a regular projected collar are separated and vary
smoothly under small changes of coefficients.

Section~\ref{subsec:split} takes these equations to the ordinary
finite-dimensional deformation space.  To account for small units
and coordinate changes on the inner box, we use isotopies through
small coordinate changes and interpolate the graphs farther out.

We will also need to perturb several isolated singularities of one
analytic curve in the box independently.  By interpolating jets
of sufficiently high order, choose a polynomial family surjecting
onto the direct sum of the local Tjurina algebras.  The same
splitting, now with individual units and coordinate changes,
realizes all the prescribed sufficiently small local perturbations
by a single small perturbation of the equation on the enlarged
compact box.  No new singularities appear on the compact regular
complement.  This requires no analytic continuation outside the box.

By Theorem~\ref{thm:adjacency} every component of $D_\nu$ contains
$D_m$.  At a small maximal nodal member the independent critical
values give local branches of $D_\nu$ by retaining $\nu$ zeros.
On suitable small representatives the smooth nodal part of each
irreducible germ is connected, since it is obtained from the
connected regular part by excluding a proper analytic subset.
Thus we can join any sufficiently close analytic nodal perturbation
to a partial smoothing of any sufficiently small maximal one while
keeping the node count fixed.  Representatives of the same class
exist arbitrarily close to the original germ.  Along a piecewise
smooth path in the nodal part, regular graphs and Morse coordinates
give a path of immersions.  The collar cutoff removes the boundary
motion.  For $m=0$ we use small regular graphs.

\subsection{Compactness of the closed curves}\label{subsec:planecompact}
To use continuation after closing the patches, we need compactness
under uniform convergence of the almost complex structures.  By a
cycle we mean a finite sum of distinct simple images with positive
integer weights.  For simple factorization and positivity of
intersections see \cite[Theorem~2.120, Corollary~2.122 and
\S2.15]{Wendl}.  Fix the total degree and suppose the tame
structures converge uniformly to a smooth tame structure.
Positivity bounds the component counts, weights and degrees,
and \eqref{eq:planeadj} bounds the genera.  Pass to a subsequence
with fixed data and apply the stable compactness theorem of
Ivashkovich and Shevchishin
\cite[Definitions~1.5--1.7, Theorem~1.1]{ISCompact} separately to
the simple normalizations.  They are nonconstant and stable, the
target is compact, there is no boundary, and uniform tameness
bounds the area for a fixed metric.

The maps converge uniformly on common domains with circles
collapsed, and locally in $W^{1,p}$ off those circles for finite
$p$.  Collapsing takes the fundamental class to the sum of the
component classes and hence preserves homology.  Compact regular
pieces exhaust the limiting symplectic area, so by the same
tameness bound the omitted pieces have arbitrarily small mass in
the limit.  We obtain Hausdorff convergence of supports and weak
convergence of currents with weights.  Since the masses are
bounded, a countable dense family of tests suffices to metrize
this joint convergence.  The argument applies to positive
subcycles as well.  In particular, if a sequence converges to a
reduced cycle, no subsequence can have a repeated component
throughout.

On compact regular pieces of multiplicity one where the structures
converge smoothly, the curves converge smoothly as single graphs.
We give the local argument to make clear where smooth convergence
of the structures enters, since their derivatives may be uncontrolled
at the center.  Recenter at a regular point and rescale.
Foliations by transverse holomorphic disks for the
nearby structures can be obtained near the affine disks $(x_0,w)$
by restricting the linear $\bar\partial$ to the range of a Cauchy
right inverse and applying the implicit function theorem on a
slightly larger disk.  Subtracting the affine jets of the right
inverse allows prescribed centers and holomorphic first derivatives.
The family is $C^1$ close to the product and converges smoothly on
smaller domains by regularity with parameters.  In these coordinates
the vertical structure is $i$.

Each smaller fiber disk meets the curve with intersection number
one.  Its boundary misses the supports, and a cutoff Thom form
computes the intersection number, which is unchanged under small
displacements and preserved in the limit.  A coincident disk
patch would extend to the boundary by uniqueness.  Positivity
therefore rules out critical preimages, multiple sheets and
tangencies.  For the single graph $w=g(x)$ the
structure and equation have the form
\[
             J=\begin{pmatrix}A&0\\ B&i\end{pmatrix},\qquad
             dg\,A=i\,dg+B .
\]
For $\|A-i\|<\eta$ this gives
$|\bar\partial g|\le C\eta |dg|+C|B|$.  After shrinking, a cutoff
$L^p$ estimate for $\bar\partial$ absorbs the first term for one
$p>2$.  The bounded graphs are now uniformly H\"older on smaller
domains, as are the coefficients restricted to them.  Interior
estimates and bootstrapping give the claimed smooth convergence.
We will use this graph argument only where we have smooth
convergence of the structures.

\subsection{Closing the patches and choosing a path}\label{subsec:planeclosing}
Suppose the analytic germ lies on a reduced projective curve
$A$ with only ordinary crossings elsewhere.  We construct such
curves in Section~\ref{subsec:planecaps}.  Cut the approaching
patches back to $A$ on shrinking regular annuli about $o$.  Choose
a fixed nested sequence of annuli and increase its index so slowly
that the graph errors multiplied by the cutoff derivative bounds
tend to zero, keeping small separate graphs up to the original
collar.  The class after cutting on any fixed outer collar is then
unchanged.  Glue in the exterior of $A$ and approximate in $C^1$
relative to a region of agreement with $A$.  We obtain smooth
closed nodal immersions with images $C_n$, of the degree of
$A$ since all replacements lie in a ball.  Their inner plane
errors tend uniformly to zero, including the simultaneous errors.
All components have positive degree for large $n$ and none is
contained in the ball, where the form is exact.

We now choose smooth tame structures $J_{n,0}$ preserving $C_n$,
equal to $I$ outside shrinking balls and converging uniformly to
$I$.  At inner crossings choose common structures tending to $i$
and extend them over sufficiently small balls using the
straightening charts of Section~\ref{subsec:planesurgery}.  On embedded pieces
one can discard the off-diagonal blocks of $i$ relative to the
tangent plane and its orthogonal complement and normalize each
diagonal block $Q$ to $Q(-Q^2)^{-1/2}$.  This stays close to $i$
for planes close to complex lines.  Interpolate on regular
overlaps in the chart expressing the new $(0,1)$ space as a graph
over that of a nearby preserving structure.  Preservation of a
given real tangent plane is linear in this chart, since its
$(0,1)$ subline must map into its $(1,0)$ subline.  Thus the
choices can agree with the crossing charts on smaller balls and
with $I$ on the unchanged collar.  Extend the coefficients in the
chart about $I$ by tubular retractions and cutoffs, using the
ambient crossing charts near the nodes and a partition of unity.
This controls the values of the structures without requiring
uniform bounds on the tube widths or the derivatives.

Fix a larger closed central bidisk containing the comparison box
and its collars in its interior.  In the graph chart join
$J_{n,0}$ to $I$, reaching $I$ before the midpoint of the path
and staying there thereafter.  Apply Lemma~\ref{lem:continuation}
with $U$ the open exterior of this larger bidisk.  Include all
assignments of subsets of a fixed finite target list among simple
components of the relevant degrees and genera.  We choose the list
before perturbing each path.  Exactness in the bidisk, simplicity
and isolation of intersections give separated exterior patches on
every component.  Make the perturbations small in increasingly many
derivatives.  The resulting paths $J_{n,t}$ converge to $I$
uniformly on $X$ and smoothly off $o$ in spatial norms, uniformly
in $t$.  At
\[
                             t_*=\tfrac34
\]
the structures are standard on the enlarged bidisk.  Choosing
an interior time ensures that the generic exclusions still apply.

\subsection{A disk and a transverse crossing}\label{subsec:planedisk}
We begin with the two cases in which lines suffice to close the
patch.  Straighten the analytic germ to one or two axes and take
as $A$ one or two projective lines.  Choose two distinct fixed
regular exterior targets on each.  In degree one
\eqref{eq:planeadj} forces the capped image to be an embedded
sphere.  In degree two the image is either one embedded sphere or
two degree-one spheres meeting transversely once.  In the latter
case each sphere contains one exterior piece, since each remainder
is connected and neither sphere fits inside the ball.  In the
embedded degree-two case choose a fifth target on $C_n$ on the
shrinking regular annuli.  This target tends to $o$ as the index
increases but remains fixed along the chosen path.

Continue each line through its assigned pair of points, or the
conic through the five targets.  At interior times the two lines
cannot coincide, since that would put three targets on a line.
They meet in exactly one transverse crossing by positivity.  A
split or multiple conic in the limit would likewise put at least
three targets on a line.  A simple conic is embedded by adjunction.
For fixed $n$ we therefore have smooth convergence of each sphere
up to reparameterization.  One simple component accounts for the
entire degree and genus, leaving no stable tree of constant
components after we forget the marks.

As $n\to\infty$ the cycles converge to $A$ uniformly over the
solutions under consideration.  Otherwise take a limiting cycle
for $I$.  Two targets determine each limiting line.  In the
conic case the limiting quadratic has three distinct zeros on
each line, namely the two targets and $o$.  Thus its cycle is
the union of the lines.  This proves the claimed convergence.
Section~\ref{subsec:planecompact} gives smooth graphs on the
fixed regular collar, and uniform closeness of the structures
gives the strict plane bound in the central box.

Fix a large $n$ and consider the times in $[0,t_*]$ at which some
solution has cut patch in the relative nodal class of the initial
patch.  This set contains zero.  It is closed by the fixed-$n$
compactness at positive times just proved and the existence of
small isotopies between close immersions.  Regularity for
immersions and continuous collar identification make it open.
Thus at $t_*$ we obtain an analytic patch in the same class,
with equation as close to the original as desired for large $n$.
Regular graphs and the Morse lemma give exactly a disk, a retained
crossing or $xy=\eta\ne0$.  This proves both starting cases,
including transport of smoothings by Section~\ref{subsec:planesurgery}.

\subsection{A rational curve for each branch}\label{subsec:planecaps}
Assume now that comparison holds for every smaller local delta
invariant.  We have already treated the ordinary crossing, so the
present step includes a cusp of delta invariant one.  The essential
property of the cap is that point conditions on the exterior
isolate its individual rational images, even if the normalization
maps ramify at $o$.  Shevchishin
\cite[\S6.2, especially Lemma~6.2.6]{ShevSaddle} closes the branches
by rational curves and assigns $3e-1$ points to each component of
degree $e$.  See also Siebert and Tian
\cite[\S8.3 of the lecture notes]{STLectures} on the use of point
conditions.  We keep the cap algebraic and prove isolation by
counting the dimension of the family of images.

Write the $h$ branches in a common generic projection as
$(x,y)=(z^{a_i},H_i(z))$ at distinct normalization origins.
Take maps from $h$ projective lines given by homogeneous triples
of degrees $E_i$ agreeing at the origins through a high order $M$
with $(1,z^{a_i},H_i(z))$.  For all degrees sufficiently large
compared with $M$, interpolation on each projective line leaves
values and first jets free at up to three other distinct points,
including infinity.  At a freely varying location, a base point
imposes three complex equations, while a prescribed projective
value or a zero derivative imposes two.  The location contributes
one parameter.
A tangential pair imposes three conditions on two locations and
a triple point four on three.  The counts also apply to points
on different domains.  Thus general triples have no base points,
no further preimage of $o$, no other critical points and only
transverse double points off $o$.  Excluding tangencies on the
regular loci rules out multiple covers and coincident images.
The resulting rational curves $A_i$ have degrees $E_i$.

We claim that their union $A$ realizes the entire germ up to a
holomorphic change of coordinates tangent to the identity.  Begin by
restoring the first coordinate on each branch to $z^{a_i}$ by
taking a holomorphic root of the unit.  The order of agreement of
the second coordinates with $H_i$ still tends to infinity with
$M$.  Write $F,G$ for the old and new monic equations.  Multiplying
the linear factors in $y$ over the roots $z^{a_i}=x$ shows that
each coefficient difference vanishes to arbitrarily high order
in $x$, since these roots stay bounded.  Thus we may take $H=G-F$
in $\mathfrak m^k$ for arbitrarily large $k$, where
$\mathfrak m=(x,y)$.

Some power $\mathfrak m^b$ lies in $(F_x,F_y)$.  Indeed, on a
curve of gradient zeros through zero we would have $F=0$ throughout,
contrary to reducedness.  Express $H$ in this ideal with
coefficients in $\mathfrak m^{k-b}$ and its derivatives with
coefficients in $\mathfrak m^{k-b-1}$.  For $k>b+2$ we obtain
the gradient of $F+tH$ from that of $F$ by a matrix $1+tB$
invertible near zero throughout $0\le t\le1$.  Hence there is a
time-dependent holomorphic vector field vanishing to second order
that solves
\[
                            d(F+tH)(V_t)=-H .
\]
Its local flow identifies the two equations.  This constructs the
cap without extending the given analytic germ across the exterior.

It remains to choose the exterior points.  On regular exterior
pieces of $A_i$, away from all other sheets, choose $3E_i-1$
distinct targets so that only finitely many irreducible rational
algebraic images of degree $E_i$ contain them all.  To see that
this is possible, observe that the family of such images has
dimension at most $3E_i-1$.  Polynomial triples modulo scalar
have dimension $3E_i+2$, and a birational parameterization has
a three-dimensional orbit.  Constructibility follows by considering
the incidence with irreducible equations of degree $E_i$ vanishing
on the base-point-free parameterizations.

Each image other than $A_i$ meets $A_i$ in finitely many points.
Consequently the incidence of these images with ordered lists of
targets on $A_i$ has dimension at most $3E_i-1$.  By the fiber
dimension theorem its fibers are finite over a dense open set
of the product of $3E_i-1$ copies of $A_i$.  We may include $A_i$
itself and use the Zariski density of the open exterior pieces.
This isolates the images without assuming infinitesimal rigidity.

\subsection{The delta invariant near the cap}\label{subsec:planedelta}
Take a small central bidisk $W$ with extra room on either side of
its regular collar.  The $N$ exterior crossings of $A$ and all
targets are outside the enlarged bidisk of
Section~\ref{subsec:planeclosing}.  Put disjoint boxes with regular
collars about these crossings.  If $E=\sum_i E_i$, then
\[
                        m+N=(E^2-3E)/2+h .
\]
Use the paths of Section~\ref{subsec:planeclosing}.  In a small
closed metric ball $\mathcal B$ of degree-$E$ cycles centered at
$A$, consider cycles for $I$ or $J_{n,t}$ with $n$ large and
$0\le t\le t_*$.  By shrinking the ball and increasing the starting
index we can impose the following conditions uniformly.

All these cycles are reduced, with separate arbitrarily small
graphs on the fixed compact regular pieces outside the interiors
of the boxes.  Singularities in the boxes lie in smaller boxes
away from the collars.  Moreover the simple components partition
the $A_i$ into nonempty groups $S_j$, with the component of degree
$e_j=\sum_{i\in S_j}E_i$ carrying the regular sheets in that group.
To see this, suppose otherwise and take a sequence of radii
tending to zero with $n\to\infty$ (also allowing $I$).  Limits
of positive subcycles give the desired partition.  Each limit is
nonzero and consists of components of the reduced cycle $A$ with
weight one.  Graph convergence identifies the corresponding
sheets, including those at the targets.  Thus a component satisfying
the assigned incidences carries
\begin{equation}\label{eq:planemarks}
                      3e_j-|S_j|\le3e_j-1
\end{equation}
marks.  The $C_n$ themselves lie in the interior of $\mathcal B$
for large $n$.  They agree with $A$ outside shrinking balls, and
that exterior exhausts the fixed total area in the limit.

In each exterior crossing box the curve is smooth or has just
one ordinary crossing.  To prove this, suppose again that we
have a sequence violating the assertion.  In holomorphic
coordinates taking the two limiting branches to the axes, the
structures converge smoothly to $i$.  Cut the graphical ends back
to the axes on regular annuli and close them by two projective
lines in another plane.  Keep the given structure in the interior,
including at possible singularities.  On the collars interpolate
to structures preserving the cut graphs and then to the standard
structure by the graph chart and tube construction of
Section~\ref{subsec:planeclosing}.  The errors there tend to zero.
The resulting degree-two curve is reduced, since each exterior
sheet occurs once and no component fits inside the box.
Adjunction gives an embedded sphere or two embedded lines meeting
once transversely, as claimed.  The condition that the crossing
persist is closed under convergence in $\mathcal B$, both for
fixed $n$ and for $n\to\infty$.  Indeed, a limiting crossing
lies in the smaller closed box.  If the limit were regular
there, smooth convergence in a single graph would preclude
the crossings.

Require all target incidences and retain all $N$ exterior
crossings.  For any such cycle $Z$ the total delta invariant inside
$W$ is, by \eqref{eq:planeadj},
\begin{equation}\label{eq:planedrop}
                 \delta_W(Z)=m-(h-\ell)-\sum_{j=1}^{\ell}g_j
                       \le m .
\end{equation}
Equality forces $\ell=h$.  Each component is then rational, with
one original degree and its full list of targets.  For $I$ only
finitely many such unions are possible by
Section~\ref{subsec:planecaps}.  We shrink $\mathcal B$ so that
$A$ is the only equality case for $I$.  At interior times along
the path, equality forces a nodal tuple by
Lemma~\ref{lem:continuation}(iii).  Thus each central singularity
at such a time is either an ordinary crossing or has local delta
invariant strictly smaller than $m$.  The same alternatives hold
on the boundary of $\mathcal B$ for $I$, where the inequality in
\eqref{eq:planedrop} is strict.

\subsection{Carrying the relative class through singular limits}
\label{subsec:planetransfer}
A singular limit need not itself be a nodal immersion.  To remember
the relative class at such a limit, we will use nodal patches
approaching it.  Fix the tolerance $\epsilon$ in the analytic
coordinates on $W$.  We can take the preceding graph errors small
enough that every collar cutoff and interpolation has plane error
below $\epsilon/4$, with room to spare on an inner collar.
Require the structures in the enlarged box to be within
$\epsilon/10$ of $i$.  For a cycle analytic throughout this box,
require its monic equation on a slightly smaller box to be within
the neighborhood of $A$ used in Section~\ref{subsec:planebox},
with room for one further small perturbation.  This follows from
avoidance of the fiber wall and closeness of the separated roots
on the annulus.  These requirements can all be met before fixing
a sufficiently large $n$.

Let $\Gamma_n$ be the path component of the cut patch of $C_n$
through nodal immersions fixed on the outer collar with error
$<\epsilon$.  For $t\in[0,t_*]$, consider cycles $Z$ for $J_{n,t}$
in $\mathcal B$ satisfying all the incidence and exterior crossing
conditions.  Say that $Z$ \emph{carries} $\Gamma_n$ if there is
a sequence of nodal patches $P_k$ in and slightly beyond $W$ such
that
\begin{enumerate}
\item the supports converge to the central support of $Z$, with
single $C^1$ graphs and no additional pieces on compact regular
regions, including the collar,
\item uniformly on $P_k$, the distance from $J_{n,t}(x)$ to
structures preserving the oriented plane at $x$, simultaneously
both planes at a crossing, tends to zero, and
\item after the fixed collar cutoff the patches lie in $\Gamma_n$.
\end{enumerate}
We impose the first two requirements before cutting off.  The
approximating patches need not satisfy the marked equations.
For a nodal cycle whose cut patch lies in $\Gamma_n$, we may
use the constant sequence.  In particular $C_n$ carries
$\Gamma_n$ at time zero.  As we continue this condition we
require only that each new path stay within the specified
tolerance.  We never have to modify the paths already constructed.

For fixed $n$ the times admitting such a cycle form a closed set.
By compactness we obtain a limiting cycle in the closed ball,
still satisfying the incidences and the closed crossing condition.
The structures converge smoothly, so on each compact piece of the
regular locus of the limit the cycles are eventually single smooth
graphs.  Exhaust this locus by compact pieces and choose a sufficiently
late approximating patch for each, making the support and structure
errors tend to zero as well.  The diagonal sequence satisfies
all three requirements.

For $n\to\infty$ the same argument gives graph convergence away
from the limiting singularities \emph{and $o$}, with uniform
simultaneous plane control relative to $i$.  The diagonal patches
then belong to their respective classes $\Gamma_n$.

\smallskip
\noindent\emph{Nodal approximation.}
To prove openness, we will first approximate singular tuples by
nodal ones.  A reduced tuple of simple maps for a smooth structure
admits arbitrarily close nodal tuples of the same individual
degrees and genera for nearby smooth tame structures, in the
smooth topology.  For this approximation we impose neither
incidences nor the path restriction.

Apply Section~\ref{subsec:planejets} with structure variations on
separate injective patches.  By Fredholmness, a common finite
list of smooth directions gives surjectivity for the map and
derivative tests at the finitely many critical points.  These
surjections persist for nearby maps and test locations.  In the
resulting finite-dimensional universal solution manifold, the
critical point incidence imposes four equations before we vary
the point, so its projection has measure zero.  Elsewhere the
maps are already immersed.  At a resulting immersion
all coincidences stay away from a neighborhood of the source
diagonal.  There are finitely many coincidence configurations by
simplicity and isolated intersections.  Repeat the finite-direction
argument with value and tangent tests on pairs and value tests on
triples.  The counts in the proof of Lemma~\ref{lem:continuation}(iii)
again exclude the bad configurations generically.  Compactness
prevents new ones outside the tested neighborhoods.  High-order
slices give closeness in any prescribed finite set of smooth norms.
The separate patches preserve simplicity and distinctness.

\smallskip
\noindent\emph{Why the approximation is maximal in every box.}
Take $Z$ carrying $\Gamma_n$ at an interior path time, or take the
initial $C_n$.  Put disjoint small boxes around its central
singularities.  By \eqref{eq:planedrop} and the ordinary crossing
case, comparison is available in each of these boxes.  Use a
sufficiently small local tolerance so that it gives the desired
bound in $W$ after the coordinate change.

Consider any sequence of nodal tuples converging smoothly to the
tuple of $Z$, with smoothly converging structures and unchanged
individual degrees and genera.  Each exterior crossing persists
once by transversality of the parameterized disks, and no nodes
appear on compact regular pieces.  By \eqref{eq:planeadj} this
leaves $\delta_W(Z)$ nodes.  In each central singularity box the
sequence approaches the corresponding germ.  Local comparison
bounds the eventual node count in that box by its delta invariant.
These bounds sum to $\delta_W(Z)$, so every box must eventually
attain its bound.  If the central patch is regular there are no
nodes to treat.

\smallskip
\noindent\emph{Transfer to nearby solutions.}
In each smaller box compare the patches $P_k$ for $Z$ with the
maximal approximations just constructed.  In that box the second
assertion of Theorem~\ref{thm:comparison} identifies sufficiently
late $P_k$ with partial smoothings of the approximations.  Use
the actual common structures at the moving nodes, which converge
to the structure at the center of the box.  Identify both patches
with the germ on inner collars, then interpolate the small separate
graphs on the compact regular pieces between these boxes and the
fixed outer collar.  This gives the bound $<\epsilon$ along the
entire path.
It follows that on \emph{every} sufficiently close nodal tuple of
this type, arbitrarily small surgeries at a suitable subset of the
central nodes give the class $\Gamma_n$.  Otherwise a sequence of
counterexamples would contradict the preceding comparison with the
fixed sequence $P_k$.  The subset may depend on the tuple.

Now take a sufficiently close solution of the marked path problem
with unchanged individual degrees and genera.  Its marks and
exterior crossings persist.  If $Z$ was in the interior of
$\mathcal B$, the new cycle remains in the ball.  Approximate the
new tuple by nodal tuples within the neighborhood above.  Perform
the corresponding surgeries with individually shrinking radii and
errors.  At each selected node use the common structure of that
approximant.  The errors then tend uniformly to zero relative to
the \emph{new} structure, as they already do on the unchanged
pieces.  Since we have single graph convergence on regular pieces
of the new tuple, the surgery locations can accumulate only at
its singularities.  The resulting patches therefore converge in
support everywhere and as graphs on compact regular pieces.  They
show that the new cycle carries $\Gamma_n$.

By \eqref{eq:planemarks} and Lemma~\ref{lem:continuation}(ii),
the set of times is therefore open at any interior time admitting
a cycle in the interior of $\mathcal B$ that carries $\Gamma_n$.
It is relatively open at zero by the same argument with $C_n$.
Since the set is closed, we obtain a cycle carrying $\Gamma_n$
either at $t_*$ or on the boundary of $\mathcal B$ at some time
in $[0,t_*]$.

\subsection{Returning to an analytic patch}\label{subsec:planeexits}
We treat the two outcomes in turn.  If a cycle carrying
$\Gamma_n$ occurs at $t_*$, its central patch is analytic.
Take the approximating sequence exhibiting that class.  At each
singularity we have either the induction hypothesis or the crossing
case.  For a sufficiently late member make these comparisons in
disjoint boxes, using the identity as analytic coordinates at the
analytic germs.  We can choose arbitrarily small local analytic
nodal deformations representing these classes by
Section~\ref{subsec:planebox}.  The simultaneous polynomial
perturbation there realizes the choices by \emph{one} analytic
perturbation of the central equation up to small local coordinate
changes.  Accommodate the coordinate changes and intervening regular
pieces by graph collars, fixing the outer cutoff.  The resulting
nodal patch represents $\Gamma_n$ and its equation is close enough
for Section~\ref{subsec:planebox} to compare it to a partial
smoothing of the chosen maximal analytic deformation of $A$.

If instead boundary cycles occur for infinitely many $n$, take a
limit along this subsequence.  The limit is algebraic, with the
assigned incidences and exterior crossings.  It lies on the boundary
of the fixed ball and hence differs from $A$.  By isolation and
\eqref{eq:planedrop} its central delta invariant is strictly below
$m$.  The diagonal patches of Section~\ref{subsec:planetransfer}
have the required simultaneous plane control and converge regularly
except possibly at $o$ and the singularities of the limit.  If
$o$ lies off the support, the patches eventually avoid it.  If it
is regular we apply the disk case of Section~\ref{subsec:planedisk}
there.  At every singularity we can now use induction.  The same
simultaneous replacements and graph interpolations work for every
sufficiently late diagonal patch, each in its own class $\Gamma_n$.
We can take the analytic perturbation arbitrarily close to the
limiting central equation, so the same analytic comparison with
$A$ finishes the argument.

If comparison failed arbitrarily late, applying the two alternatives
to the failing subsequence would give a contradiction.  All
restrictions to smaller comparison boxes extend by small regular
graphs up to the original collar.  Returning by the $C^1$ change
of coordinates and transporting smoothings as in
Section~\ref{subsec:planesurgery} proves Theorem~\ref{thm:comparison}.

\subsection{The embedded case}\label{subsec:planeembedded}
For embedded patches we can dispense with analytic adjacency and
irreducibility.  In the transfer argument, closing the analytic
model with the rational cap gives a direct upper bound on the
number of nodes in an approaching sequence.  Each closed component
contains at least one connected exterior branch remainder.  Since
the exterior crossings are unchanged, adjunction gives the bound
in \eqref{eq:planedrop}.  Thus the approximating tuples are still
maximal in each box.  Smooth \emph{all} their local nodes
with shrinking radii and the common structures of the approximants.
This gives an embedded sequence to compare with the original
embedded one by induction, starting with disks and embedded
replacements of ordinary crossings.  The diagonal patches at the
last step are then embedded too.

On the analytic side, smooth perturbations exist by a small
regular-value shift.  In the finite equation family the singular
parameters form a proper complex analytic set by the finite
critical scheme on a slightly larger box, with no critical points
on its boundary.  Two smooth parameters in a small ball are joined
in the complement, for instance by avoiding the discrete bad set
on the complex line through them.  This replaces every use of
nodal adjacency in the embedded argument.  Consequently all late
embedded patches have the relative class of a small smooth analytic
perturbation.

\section{Positive nodal curves in the projective plane}\label{sec:plane}

To apply local comparison to a projective curve, we need to
concentrate its topology near a single point while keeping its
sheets separate near infinity.  A pencil of lines lets us do
both.  The curves approach a union of distinct concurrent lines.
We apply comparison to curves
sufficiently far along this deformation, stopping short of the limit.

\begin{theorem}[Plane classification]\label{thm:plane}
Let $u$ be an immersion of a finite disjoint union of closed
connected oriented surfaces in $(\CP^2,\omega_{\FS})$ with
$u^*\omega_{\FS}>0$, injective except for positive transverse
double points.  Then a smooth family of such immersions starting
at $u$ ends at a map with complex algebraic nodal image.

Two such images are isotopic in this sense precisely when their
normalization components can be matched with the same pairs
$(d_i,\delta_i)$ of degree and number of self-nodes.  Any such
component matching can be respected.  The possible data are
arbitrary finite multisets of integer pairs with
\[
       d_i\ge1,\qquad 0\le\delta_i\le p_a(d_i),\qquad
       p_a(e)=\frac{(e-1)(e-2)}2 .
\]
The nodes may move.  The final parameterization is free.
\end{theorem}

For connected normalization the first Chern number is \(3d>0\),
and the degree and genus determine the pair in the theorem.
Shevchishin \cite[Theorem~2.5(i)]{ShevLocal} states the irreducible
case in genus at most four.  The symplectic regular homotopy of
Auroux, Kulikov and Shevchishin
\cite[Corollary~0.2 and \S4.2]{AKS} permits creation and cancellation
of pairs of opposite signs.  Here all nodes remain positive and
their number stays constant throughout the path.  Starkston
\cite[Theorem~1.5]{Starkston} relates nodal isotopy to the
existence of disjoint Lagrangian disks and uses partial smoothings
of line arrangements.  We obtain the smoothing directly from
Theorem~\ref{thm:comparison}.  For an embedded input the weaker
comparison of Section~\ref{subsec:planeembedded} suffices.

Write $d=\sum_i d_i\ge1$, the empty case being immediate.  As
before $\omega=\omega_{\FS}$ gives area one to a line.

\begin{proposition}\label{prop:concentration}
In the given isotopy class there are nodal images $C_\tau$ and
smooth tame structures $J_\tau$ making them holomorphic, depending
smoothly on $0<\tau\le1$.  As $\tau\to0$ the images converge in
support and as currents to a union $A$ of $d$ distinct complex
lines concurrent at $o$.  Outside a shrinking neighborhood of $o$
the pair equals $(A,I)$, and $J_\tau\to I$ uniformly.
\end{proposition}

The proof of the proposition has two stages.  First we construct
a path controlling the projection to a moving pencil.  Wherever
the projection degenerates, the tangent plane has the positive
fiber orientation.  This lets us add area from the base and later
recover the original symplectic form while keeping both endpoint
maps unchanged.  A second contraction then gives the required
convergence without any positive H\"older bound at $o$.

\subsection{Transporting a pencil of lines}\label{subsec:planepencil}
First straighten the nodes in disjoint balls.  In submanifold
Darboux coordinates $(v,w)$ with split form, the first disk is
$w=0$.  The second is a graph $v=f(w)$, and the crossing sign
makes its projection orientation preserving.  Thus positivity
of the second disk reads $1+\det Df>0$.  We cut $f$ to zero on
an inner disk, varying the cutoff slowly in $\log |w|$.  For a
scalar factor $0\le s\le1$ the margin
\[
             1+s^2\det Df\ge\min(1,1+\det Df)>0
\]
is uniform on a small closed disk.  Since $f=O(|w|)$, a constant
times the slope in log radius bounds the additional derivative
error.  This gives a symplectic isotopy retaining the single
transverse crossing.  Choose a compatible structure $J^a$
preserving the sheets and standard near the axes.  To construct
it, extend the standard metrics by compatible metrics on the
tangent and symplectic normal planes of the remaining sheets,
extend the resulting metric to $X$ and polarize.

We recall the properties of lines for tame structures on $X$,
as in \cite[preprint, \S\S2.F and 3.A]{SikoravLines}.  A
degree-one sphere is embedded by adjunction.  Its normal degree
is one and its real normal index is four.  Two point constraints
impose four real conditions and leave zero kernel, since by
similarity a nonzero normal solution has just one zero counted
with multiplicity.  This gives regularity.  Continuation from
$I$, compactness by degree and uniqueness by positivity give a
unique line through two distinct points, depending smoothly on
the data.  Letting the second point approach the first along a
prescribed tangent ray gives a line with the required tangent by
smooth compactness.  This line is unique, since tangency has
intersection multiplicity greater than one.  For a point and
a tangent in a standard ball the same order-two zero test gives
regularity for the value and first jet.

Choose $P$ off the curve and off the finitely many $J^a$-lines
tangent to either sheet at a node.  Using compatible metrics,
modify $J^a$ near $P$ to equal $I$, avoiding those lines and the
curve.  By uniqueness the exceptional tangencies remain excluded.
Join the modified structure to $I$ by a smooth compatible path
fixed on a ball about $P$.  At each time the lines through $P$
define a pencil $p_t$ with base the sphere of complex directions
at $P$.  In the standard ball the lines take the form
$(u,u(a+O(u)))$ in a direction chart with parameter $a$, smoothly
in the data.  Dividing by $u$ shows that $p_t$ is a smooth
submersion on the fixed complex blowup near the exceptional sphere
and restricts to the identity there.  Away from that sphere the
two-point charts give the submersion property.

Lift $-\partial_t p_t$ by a smooth right inverse of $dp_t$ on
the blowup.  Its flow $F_t$ fixes the exceptional sphere and
satisfies $p_t F_t=p_0$.  The compact trace of the transported
surface misses that sphere, so we can blow down along the trace.

Two properties of the projection will be important.  Initially
its differential on the holomorphic source is complex linear for
the point-dependent quotient structure, positively oriented by
continuation to $I$.  Thus projected area is nonnegative, and
where it vanishes the sheet is a positive vertical plane.  Both
properties persist under transport, as do the positive transverse
nodes.

In a base chart the initial projection on a source disk satisfies
$v_{\bar z}=a(z)\overline{v_z}$ with $|a|<1$ by the quotient
complex structure.  Differentiation gives
\[
       (1-|a|^2)(v_z)_{\bar z}
          =a_z\overline{v_z}+a\,\overline{a_z}v_z .
\]
By scalar similarity the zeros are isolated and of finite order
unless the component is vertical.  The latter is impossible,
since a vertical component would have compact open image in a
punctured sphere.  Thus the critical points are finite in number
and lie off the nodes.  After a horizontal real-linear change
making $a(0)=0$, the equation forces the first nonconstant term
to be $cz^k$ with $k\ge2$.  Transport leaves the projected germs
unchanged.

\subsection{Making the exterior a union of lines}
Choose unitary coordinates $[X_0:X_1:W]$ with $P=[0:0:1]$
and final projection $[X_0:X_1]$.  Choose a regular fiber
missing all the nodes as the fiber at infinity.  Write
$x=X_1/X_0$, $y=W/X_0$.  In the following changes we preserve
the two projection properties above.  At a vertical tangency
the parameterization has the form
\[
         (x,y)=\bigl(x_0+A(z^k)+O(|z|^{k+1}),
                       y_0+D(z)+O(|z|^2)\bigr),
\]
where $A,D$ are orientation-preserving real-linear isomorphisms.
Cut off the higher-order terms in a small disk.  On an annulus of
radius $r$ the derivative errors are $O(r^k)$ and $O(r)$,
respectively, smaller than the least singular values of orders
$r^{k-1}$ and one.  On an inner disk damp the conjugate
coefficients with a cutoff varying slowly in log radius.  For
an isomorphism $az+b\bar z$ the uniform lower bound $|a|-|b|>0$
persists during this change up to an arbitrarily small relative
derivative error from the cutoff.  By degree and the unchanged
boundary, the vertical map remains an orientation-preserving
diffeomorphism onto the same disk image.  We make these changes
in isolated patches, each now analytic near its center.

At a node both sheets are graphs over the base.  Their difference
has positive real Jacobian by the crossing sign.  Cut off the
quadratic remainders on a small disk.  The linear difference has
a positive lower bound times $|x-x_0|$.  Damping the conjugate
parts of both affine maps by the same radial factor in $[0,1]$
keeps the difference nonzero off $x_0$.  Indeed, if the linear
difference is $a u+b\bar u$ with $u=x-x_0$, the lower bound
$(|a|-|b|)|u|$ persists throughout the damping.  Thus no new
intersection appears.  Near the center the sheets are now analytic
with distinct tangents, and both still project regularly.

Near infinity use $x'=1/x$, $y'=y/x$.  The projection has
degree $d$, and all regular preimages have positive sign.  Hence
there are $d$ graphs through distinct values $c_j$.  Cut the
graphs back to the constants $c_j$ in disjoint neighborhoods
of these values.  This gives exactly the lines $y=c_jx$ for
$|x|\ge R$ and slightly farther in.  Now contract the fibers by
\[
           [X_0:X_1:W]\longmapsto[X_0:X_1:\lambda W]
                   \qquad (0<\lambda\le1)
\]
until $\lambda$ is small and positive.  Away from the analytic
neighborhoods the compact inner part has a finite cover by graphs
$y=\lambda f(x)$ with $f$ bounded in $C^1$.  The final curve is
therefore symplectic for $\omega$.  It is complex near the
exceptional points, and its tangent planes are close to those of
complex graphs elsewhere.  The estimate persists under further
fiber contraction and simultaneous Euclidean dilation of the
compact piece by a factor in $(0,1]$.  We absorb this first
$\lambda$ into the graph functions and slopes $c_j$.

\subsection{Returning to the fixed form}\label{subsec:planeform}
Both ends of the preliminary path are now symplectic.  To control
the intermediate curves we add area pulled back from the base of
the pencil.  Write $u_t$ for the preliminary path after straightening
the nodes, keeping the pencil constant in the later stages and
smoothing the joins in time.  We seek closed forms $\beta_t$ equal
to $p_t^*\sigma$ near $u_t$, for a positive area form $\sigma$ on
the direction sphere, such that $\omega+s\beta_t$ is symplectic
for every $s\ge0$.

The pullback needs modification only near the center of the
pencil.  In polar coordinates near $P$, smoothness on the blowup
gives $p_t(r,\theta)$ with limit the Hopf direction $h(\theta)$
at $r=0$.  Lift the short base geodesic from $h(\theta)$ to
$p_t(r,\theta)$ horizontally in the Hopf bundle, starting at
$\theta$.  If $\theta_{t,r}$ is the endpoint, the change
$r\theta\mapsto r\theta_{t,r}$ straightens the pencil to the
Hopf direction.  Its derivative is $\id+O(r)$, since the angular
change and its angular derivatives are $O(r)$ and its radial
derivative is bounded.  Take $\sigma$ to be the curvature of the
normalized Hopf connection.  In the straightened coordinates on
the punctured ball set
\[
       \alpha=\frac{\sum_j(x_j\,dy_j-y_j\,dx_j)}{2\pi r^2},
             \qquad d\alpha=p_t^*\sigma .
\]
Use a ball disjoint from the compact trace.  Replace the pullback
there by $d(\chi(r)\alpha)$ for a smooth nondecreasing cutoff
zero near zero and one before the outer edge.  The two terms
$\chi d\alpha$ and $\chi' dr\wedge\alpha$ are semipositive for
the standard structure in the straightened coordinates, which
$\omega$ tames on a small ball uniformly in $t$.  The modification
vanishes near the center.  Outside the ball the pullback has
square zero and $\omega\wedge p_t^*\sigma>0$ by positivity on
oriented fibers.  This proves the required symplecticity.

On the moving surface $\beta_t$ is nonnegative, and it is strictly
positive wherever $\omega$ is nonpositive.  By compactness on the
disjoint source domains we can choose a single $K>0$ such that
$u_t^*(\omega+K\beta_t)>0$ throughout.  Write
$[\beta_t]=b_t[\omega]$ and set
\[
                     \Omega_{t,s}=\frac{\omega+s\beta_t}{1+sb_t}.
\]
The integral of the square of the numerator is positive, so the
denominator stays positive by continuity.  The parametric Moser
argument in $s$ gives $\phi_{t,s}^*\Omega_{t,s}=\omega$ with
$\phi_{t,0}=\id$.  Here a fixed Hodge inverse provides smoothly
varying primitives of $\partial_s\Omega_{t,s}$.  Concatenate the paths
\[
   \phi_{0,s}^{-1}u_0\quad(0\le s\le K),\qquad
   \phi_{t,K}^{-1}u_t,\qquad
   \phi_{1,s}^{-1}u_1\quad(K\ge s\ge0).
\]
Both endpoints of the preliminary path are positive for $\omega$
and nonnegative for the added forms.  Thus the two end segments
are symplectic throughout, and the concatenation gives an isotopy
for the original form with the prescribed endpoint maps.  The
ambient diffeomorphisms preserve transverse positive crossings.

\subsection{Concentrating the inner piece}\label{subsec:planeconcentration}
We now shrink the inner piece in both coordinates, contracting
more in the fiber direction to control the tangent
planes.  For $L\ge0$ put $a=e^{-2L}$ and $b=K_1/(K_1+L)$ with
$K_1$ a large fixed positive constant.  On $|x|\le R$ apply
the scaling $(x,y)\mapsto(ax,ab y)$.  Join this smaller piece
to the original exterior on the annulus $aR\le |x|\le aR e^{L+1}$
by the graphs
\[
   y=\gamma c_jx,\qquad
   \gamma=b+(1-b)H\left(\frac{\log(|x|/(aR))}{L+1}\right),
\]
where $H$ is smooth and nondecreasing, zero near zero and one
near one.  These formulas agree on collars and recover the
prepared surface at $L=0$.  Since $x\ne0$ and $\gamma>0$ on
the annulus, the graphs remain disjoint.  The outer radius
$R e^{1-L}$ stays bounded and tends to zero.  The antiholomorphic
slopes on the annulus have norm at most
\[
             \tfrac12\max_j|c_j|\,\|H'\|_\infty
                         \frac{1-b}{L+1}.
\]
This is uniformly small for large $K_1$ and tends to zero as
$L\to\infty$.  On inner regular graphs the antiholomorphic slopes
are multiplied by $b$, while the analytic cores stay complex.
All these planes remain positive for $\omega$.

To obtain the required structures take the $(0,1)$ space spanned by
\[
                \partial_{\bar y},\qquad
                \partial_{\bar x}+B(x,y)\partial_y .
\]
Prescribe $B$ on each regular graph to be the antiholomorphic
derivative of its height and take it zero on the analytic cores,
including both branches of each node, and on the exterior lines.
Wherever this prescription is nonzero, the surface consists of
separate embedded graph pieces.  Extend by tubular projection
and cutoff, retaining the uniform value bound but allowing the
tube widths to shrink.  On overlapping choices use a locally
finite partition of unity in the positive parameter
$\tau=(1+L)^{-1}$.  Since the unscaled inner piece was compact,
we can support the extensions within a constant times $aRe^{L+1}$
of $o=(0,0)$.  The resulting structures are tame, converge
uniformly to $I$ and eventually agree with $I$ outside any
neighborhood of $o$.

The inner Euclidean area is $O(a^2)$ by linear scaling and the
annular area is $O((aRe^{L+1})^2)$ by bounded slopes.  This proves
convergence of both currents and supports to the $d$ lines with
multiplicity one.  At positive parameter use the scaled maps on
the inner piece and the base coordinate on each outer sheet,
matching on the collars by reparameterization.  This proves
Proposition~\ref{prop:concentration}.  No smooth parameterization
at $\tau=0$ is needed.

\subsection{Realizing the smoothing algebraically}\label{subsec:planerecovery}
On a fixed small comparison box at $o$, the images of
Proposition~\ref{prop:concentration} approach the concurrent
lines in the sense of Section~\ref{subsec:planepatch}.  They
eventually agree with the lines on the outer collar and beyond.
Choose the plane tolerance to ensure positivity of $\omega$.
For $d=1$ the disk case joins a late image to the line.  For
$d\ge2$ the local delta invariant is $\binom d2$.  Translate
the lines by small general constants in the affine chart.  This
produces precisely $\binom d2$ distinct ordinary crossings in the
box, hence a maximal analytic nodal deformation.  By
Theorem~\ref{thm:comparison} a late image is isotopic relative to
the collar to a partial smoothing of this arrangement.  The
surgeries on the auxiliary arrangement describe the endpoint.
Throughout the isotopy every patch has the original number of nodes.

It remains to realize this particular choice of smoothings by a
single homogeneous polynomial.  Write the translated arrangement
as $\prod_i l_i=0$ in homogeneous coordinates.  The degree-$d$ sections
\begin{equation}\label{eq:planesections}
                        L_{ij}^2\prod_{k\ne i,j}l_k
\end{equation}
vanish at every node except the corresponding one, where we
choose the linear form $L_{ij}$ to be nonzero.  In the plane
linear system the implicit function theorem lets us follow the
nearby critical point of each local defining equation.  The
derivative of its critical value is evaluation at the point, up
to a nonzero scalar.  Thus \eqref{eq:planesections} lets us vary
the critical values independently.  Set them to zero at the
retained nodes and to sufficiently small nonzero values at the
others.  Compactness of the regular complement precludes new
singularities.

The holomorphic Morse lemma with parameters gives $xy=\eta$
in small moving coordinates at each node, including $\eta=0$
for retained nodes.  Join the new coordinates to the old by
small maps on smaller boxes.  On the annuli the ends are small
regular graphs.  Section~\ref{subsec:planesurgery} identifies
these local changes with the cutoff surgeries up to nodal isotopy.
Restore the small displacements of the regular parts by graph
interpolation, including at infinity in projective coordinates.
The order of the choices matters here.  First choose translations
small enough to give separate graphs close to the original lines
outside the comparison box.  With the translations fixed, choose
disjoint node boxes and then smoothing parameters small relative
to the boxes and the compact regular complement.  We need no
separation bound uniform in the translations.  All the
interpolations preserve strict positivity.

This gives the algebraic endpoint.  On short time intervals,
regular graphs and the two transverse disks at each crossing
identify the normalizations up to reparameterization, with the
two preimages tracked separately.  To concatenate on the given
normalization, precompose by a fixed diffeomorphism at each join,
smooth the $C^1$ paths as in Section~\ref{subsec:planepatch}
and flatten the time parameters at the joins.  The family starts
at the prescribed immersion.

\subsection{Matching the components}\label{subsec:planeclassification}
We first check necessity.  Each degree $d_i$ is positive by
symplectic area and constant by homotopy.  By the implicit
function theorem and compactness off a neighborhood of the
diagonal, each transverse double point persists locally with
the same pair of source components.  Applying \eqref{eq:planeadj}
to each component after preparation gives genus $p_a(d_i)-\delta_i$.
By positivity two components have $d_i d_j$ mutual crossings.

For existence and sufficiency we can now work with algebraic
curves.  For each pair take the complex Severi locus of irreducible
nodal plane curves of degree $d_i$ and genus $p_a(d_i)-\delta_i$.
It is nonempty and irreducible by the plane Severi theorem and
generic nodality, in the form of
\cite[Main Theorem and Corollary~5.3]{CHT} over $\C$.  The ordered
product of these loci is irreducible.  In this product require
distinct images meeting transversely, with no component passing
through another's self-node and no triple points.  These conditions
define a nonempty open subset.  Independent general projective
transformations give nonemptiness.  The excluded incidences are
closed by the equations and minors at a point and proper projection
from the product with the projective plane.

We also need smoothness of the loci with the exact node counts.
For an integral nodal curve $D$ of degree $e$ and normalization genus $g$, the
kernel of the map from $\mathcal O_D(e)$ to the local smoothing
spaces is the conductor times $\mathcal O_D(e)$, the pushforward
of the normal line of the normalization immersion.  In $xy=0$
one requires the constant term to vanish and divides by the other
branch coordinate on each branch.  The normal line has degree
$3e+2g-2>2g-2$, hence vanishing $H^1$.  Ambient sections surject
onto $H^0(\mathcal O_D(e))$ since $H^1(\mathcal O_X)=0$.  Thus
all critical values are independent parameters in the linear
system, proving smoothness.

The irreducible complex open locus is therefore a connected
manifold.  Order the factors at the two algebraic endpoints
according to the chosen matching transported to those endpoints
and join the resulting tuples by a smooth path in this manifold.
Morse coordinates at the nodes and regular implicit graphs
elsewhere give smooth local normalizations and hence a symplectic
isotopy.  Concatenating with the two isotopies to algebraic images
proves Theorem~\ref{thm:plane}.

%% file: relative.tex
\section{Deforming a curve with prescribed intersections}\label{sec:count}

Fix a smooth symplectic curve \(D\) of degree \(r\) in the plane.
Requiring a moving curve to meet \(D\) at prescribed points can
change the isotopy problem even for lines. Take a smooth complex
cubic and mark the three points cut out by a transverse line. With
these points fixed, the isotopy classes of symplectic lines are
indexed by \(\Z^2\), with the complex line as origin. If the points
can move, there is only one class. We first prove connectivity under
sufficiently few conditions on the intersection divisor. The distinction
in the example will then follow from the braids traced out on \(D\).

Throughout the relative problem, \(D\) and the moving curve are closed,
connected and embedded unless we explicitly allow nodes. Write \(d\)
for the degree of the moving curve, with \(d,r\geq 1\), and prescribe
\[
 P=\sum_i a_i p_i,\qquad p_i\in D\ \text{distinct},\qquad
 a_i\in\Z_{>0},\qquad b=\sum_i a_i\leq rd.
\]
At a simple mark we require a positive transverse crossing. At a multiple
mark we require an isolated intersection of oriented local index \(a_i\).
All other intersections must be positive transverse crossings and may
move. The empty divisor is allowed.

In product symplectic coordinates with \(D=\{w=0\}\), a sheet of index
\(a\geq2\) is a graph \(w=f(z)\) with \(f(0)=df(0)=0\). To see this,
consider the normal projection of the sheet, which has local degree
\(a\). An invertible derivative would give absolute degree one. At
rank one the projection takes the form \((x,y)\mapsto (x,h(x,y))\)
in local coordinates. Up to sign, its degree is then the local degree
of \(h(0,\cdot)\), of absolute value at most one. The sheet is therefore
tangent to \(D\), with the \(z\)-orientation. We say the contact has
\emph{regular order} if the
first nonzero Taylor term of \(f\) is homogeneous of degree \(a\) and
nonzero off the origin. Its winding is necessarily \(a\). This condition
is intrinsic, since the leading term transforms by the oriented linear
maps on the tangent plane and the normal quotient. In particular it holds
for smooth complex branches of intersection multiplicity \(a\).

\begin{proposition}\label{prop:relative-regular}
If \(b<3d\), any two degree-\(d\) symplectic curves satisfying these
conditions, with regular order at every multiple mark, are isotopic
through such curves, with \(D\) and the prescribed points fixed.
\end{proposition}

Theorem~\ref{thm:contacts} will remove the Taylor condition and prove
existence. We devote this section to Proposition~\ref{prop:relative-regular}.
We count pseudoholomorphic curves through auxiliary points modulo two
in each relative isotopy class. The count is independent of the
choice of good data. By choosing the points on one of the given
curves, we will show that its class is the only one with odd count.
Repeating the calculation with the other curve proves the result.

For this calculation we subtract the prescribed divisor from the
intersections with a chosen representative \(C\). Two facts make this
possible. Even when several branches pass through a single mark in
the limit, the intersection with \(C\) contains the entire prescribed
divisor. After subtraction, the degree of the normal line bundle
still exceeds the canonical degree, precisely because \(b<3d\).

We adapt Gu's two parity arguments \cite[\S\S2--4]{Gu}. Under the
hypotheses of the relative case of \cite[Theorem~1.2]{Gu}, the
surfaces stay disjoint from a negative sphere. Here \(D\) meets
every moving surface. We must control tangencies and collisions with
marked points and allow \(D\) itself to occur with multiplicity in
limits. We formulate the argument so that it also applies to the
blowups in Section~\ref{sec:relative-nodes}.

\subsection{Local coordinates and motions}\label{subsec:relative-local}

We first put the intersections in a common local form. Near a marked
transverse crossing, take symplectic product coordinates \((z,w)\)
with \(D=\{w=0\}\) and both area forms standard. The second curve is
\(z=f(w)\), with \(f(0)=0\). Positivity of the crossing means that
\(w\) gives its orientation, so \(1+\det df>0\). Multiply \(f\) by
\(a_t=1-t\chi(|w|)\), where \(0\leq\chi\leq 1\) is one near zero and
zero near the outer rim. For \(a_tdf\) we have the lower bound
\[
 1+a_t^2\det df\ \geq\ \min(1,1+\det df)>0.
\]
The bound is uniform on a small closed disk. Since \(f=O(|w|)\),
the derivative error \(f\,da_t\) is uniformly small if
\(\sup_s s|\chi'(s)|\) is small. It suffices to let the cutoff vary
over a long interval of \(\log s\). This makes the sheets coincide
with the coordinate axes on a smaller disk while preserving the
crossing point and symplecticity. The same estimates apply uniformly
to compact families of isolated patches.

At a multiple mark of order \(a\), we seek a symplectic chart
in which the pair takes the form
\begin{equation}\label{eq:relative-model}
 C=\{w=0\},\qquad D=\{w=z^a\}.
\end{equation}
To obtain the chart, identify the actual \(D\) with the model graph by
symplectic submanifold coordinates on each, choosing matching tangent
and normal frames at zero. Such coordinates follow from area coordinates
on the disk, a symplectic normal trivialization and the relative Moser
argument. In the original product coordinates with \(D\) horizontal,
the desired sheet is thus a graph \(g\) of regular order \(a\). It
remains to replace \(f\) by this germ while fixing the outer collar.

Cut off the terms of \(f\) beyond its homogeneous part \(P_a\) on a small
disk. Since \(|P_a(z)|\geq c|z|^a\) there for some \(c>0\), no zero
appears off the center. Write \(P_a=z^a Q(\bar z/z)\) with \(\deg Q\leq a\).
The winding is \(a-2Z(Q)\), where \(Z(Q)\) counts roots in the unit disk.
There are no roots on its boundary and the winding equals \(a\), so
\(z^a Q(t\bar z/z)\), as \(t\) decreases to zero, deforms the homogeneous
part to a nonzero multiple of \(z^a\). Join the coefficients in
\(\C^\times\) and reverse the deformation for \(g\). Localize this smooth
path of homogeneous parts by multiplying its time parameter by a radial
cutoff, one on an inner disk and zero near the rim, with derivative
\(O(1/|z|)\). The spatial derivatives stay \(O(|z|^{a-1})\). Insert the
higher terms of \(g\) on a still smaller disk. Small first derivatives
keep the graphs symplectic, and all changes are supported in isolated
patches. This constructs \eqref{eq:relative-model} without requiring a
holomorphic change of coordinates to preserve the symplectic form.

\begin{lemma}[Hamiltonian extension]\label{lem:relative-Ham}
An isotopy of compact embedded symplectic surfaces is realized on images
by a Hamiltonian isotopy. If the surfaces are stationary on a neighborhood
of a closed set, the Hamiltonians can have common compact support away
from that set. For surfaces with boundary we assume a stationary collar.
\end{lemma}

\begin{proof}
As in \cite[Proposition~0.3]{ST}, represent the velocity modulo
tangential motion by the unique vector \(v_t\) in the symplectic
normal plane. Prescribe the value zero for the Hamiltonian on the
surface and the differential \(-\omega(v_t,\cdot)\) there. This
covector annihilates tangent vectors, so a fiberwise linear function
on a normal tube, multiplied by a cutoff, realizes the data smoothly
in time. On stationary neighborhoods \(v_t=0\), and compactness lets
us cut off away from a smaller such neighborhood.
With \(\iota_{X_H}\omega=-dH\) the resulting field has the specified
normal velocity. Its tangential difference from the original velocity
only changes the parameterization.
\end{proof}

\subsection{Simultaneous constraints on simple curves}\label{subsec:relative-jets}

We use almost complex structures compatible with the fixed form and
prescribe them on \(TX|_D\), preserving \(TD\), and on certain closed
sets, including small complex coordinate balls at the fixed contacts.
The next lemma allows the points of incidence to lie outside the
open set where the structure varies. For the usual theory of simple
curves, see \cite[Chapters~2--4]{Wendl}. Compare the
point-supported adjoint calculation in \cite[\S4]{ZhuJets} and the
localized holomorphic jet evaluation of
\cite[Appendix~A, Lemma~A.3]{WendlJets}. We give the argument for
imposing all the normal conditions simultaneously along a path.

\begin{lemma}\label{lem:relative-jets}
Let \(X\) be a closed symplectic four-manifold and \(V\) an open set
disjoint from the prescribed loci. Start with a compatible structure or
a smooth path of them, with fixed ends in the path case. For arbitrarily
small generic perturbations on \(V\) the following constraints are jointly
regular with the curve equation on simple closed curves having an injective
immersed point in \(V\). Use distinct variable source marks, allowing
coincident targets.
\begin{enumerate}
\item A fixed point, possibly varying smoothly with time, costs one.
\item Meeting a specified smooth holomorphic sheet at an unspecified
point costs zero. Requiring the normal derivative to vanish there costs
one more.
\item At a specified point of a complex sheet in a fixed integrable
chart, incidence of order at least \(a\) costs \(a\).
\end{enumerate}
Here a cost is measured in half the real dimension. If the total cost
is \(c_{\mathrm{tot}}\), the resulting dimension in class \(B\) and domain genus \(k\)
is
\[
 2(\lambda(B,k)-c_{\mathrm{tot}})+\dim T,\qquad
 \lambda(B,k)=c_1(TX)\cdot B+k-1,
\]
where \(T\) is a point or an interval. Regularity for an interval holds
in its interior and up to regular ends. A single choice works for
countably many such problems.
\end{lemma}

\begin{proof}
For the second condition we evaluate the normal coordinate of the map
and, for tangency, the normal projection of \(du\) in a nonzero real
source direction, where \(u\) denotes the map. Complex linearity then
gives the condition in both directions on solutions. In the third case
we prescribe the value at the mark and require the first \(a-1\)
derivatives of the holomorphic defining function composed with \(u\)
to vanish. We compute these derivatives with a local \((1,0)\) field.
Vanishing at lower orders makes each test independent of the choice of
field. We can choose the fields smoothly in local families of domain
structures.

We take maps in \(W^{l,p}\) for \(p>2\), with the equation in
\(W^{l-1,p}\). For each problem choose \(l\) large enough that the
differentiability of the jet evaluations with moving marks exceeds
the positive part of the Fredholm index before quotienting by
automorphisms. We need a single separable parameter space for all
these choices. In the vertical tangent bundle of compatible structures
along the reference family, take a
countable collection of smooth sections \(s_j\) compactly supported
spatially in \(V\). Include families dense in smooth sections supported
in each relatively compact member of a countable basis of \(V\), by
compact exhaustion and separability at every finite order. For paths
make these choices on the product with time. Rescale by positive constants
so that \(\|s_j\|_{C^j}\leq 2^{-j}\). Apply a smooth local addition to
\(\sum b_j s_j\) for \(b\) in a small ball in \(\ell^2\), multiplying the
sum by \(t(1-t)\) for paths. This series depends boundedly linearly on
\(b\) in every finite norm. The parameter derivatives span a dense
space of variations on each such patch at an interior time, by extension
in time and invertibility of the fiber derivative of the local addition.
In particular we may test with variations supported away from all marked
values.

In the universal differential, fix the marks, domain structure
and time. The derivative in the
map variable is Fredholm even with the finitely many constraints.
An element of the annihilator consists of a distribution \(T_0\)
dual to the equation space and a covector on the constraints. Off
the marks, \(T_0\) solves the homogeneous adjoint equation and hence
is smooth. Choose an injective immersed patch
in \(V\) missing the marked values. A compatible variation \(Y\) of the
structure gives \(\tfrac12Y(u)du\,j\) in the equation. In unitary
coordinates such variations are symmetric complex matrices applied to
conjugate vectors. Their first column is arbitrary, so these contributions
span the equation fiber at an immersed point. If \(T_0\) were nonzero
there, a variation with positive pairing localized in a sufficiently
small image ball would detect it. There are no other sheets in that ball
by injectivity at the point and compactness. The density of localized
variations therefore gives a contradiction even if \(T_0\) has singular
terms at the marks. Unique continuation on the connected punctured
domain now gives \(T_0=0\) off the marks.

A distribution supported at finitely many points is a sum of derivatives
of point masses. Indeed, subtract the Taylor polynomials through the
distribution order and cut off on shrinking disks to see that only these
jets matter. Here the derivatives have order at most \(l-2\). Indeed,
if a term of highest order \(q\geq l-1\) occurred, we could isolate it
with a homogeneous polynomial cut off at radius \(\epsilon\). Pairing
with this test function would give a nonzero constant, whereas the
function has \(W^{l-1,p}\) norm \(O(\epsilon^{q-l+1+2/p})\).

In a complex frame the principal part of the map derivative is
\(\partial_{\bar z}\). We can specify all its output jets through order
\(l-2\) independently of the value and pure \(\partial_z\) jets of the
variation through order \(l-1\). Once the lower jets are known, the
order \(q-1\) derivatives of the equation determine precisely the order
\(q\) derivatives involving at least one \(\bar z\) derivative. For
complex vector-valued variations the two first derivatives are
independent. The pure jets thus give an arbitrary normal directional
derivative for the tangency test and arbitrary successive complex
normal derivatives in the integrable charts. At each order the leading
functional is a
nonzero normal projection. Polynomials times disjoint domain cutoffs
realize all these jets simultaneously. Consequently the entire
annihilator vanishes. Since the map derivative has closed range of
finite codimension, adding finitely many parameter directions gives
surjectivity and a right inverse.

The universal solution space is locally a Banach manifold. Its projection
to the parameter ball is Fredholm, since the obstruction to lifting a
parameter vector is its image in the cokernel of the fixed-parameter
derivative and that obstruction map is onto. Sard--Smale
\cite[Theorem~1.3]{Smale} in countably many charts gives simultaneous
regularity. At the ends use regularity of the end problems. The map
index is \(4-4k+2c_1(TX)\cdot B\). In genera \(0,1,\geq2\) we add
\(0,2,6k-6\), respectively, for domain structures and subtract
\(6,2,0\) for infinitesimal automorphisms. In low genus, auxiliary
transverse disks at three or one injective points give slices, and
simplicity excludes stabilizers.
The four types of conditions (point, free intersection, free tangency,
fixed order) have real codimensions \(4,2,4,2a+2\) before adding two
real dimensions per mark. This proves the formula. Elliptic bootstrapping
gives smooth solutions and the same surjectivity at higher Sobolev
orders. Take a common projection onto the smooth finite-dimensional
kernel as a local coordinate. Uniqueness in the implicit function
theorem then identifies the higher-order charts. In particular, the
local families with marks are smooth.
\end{proof}

\subsection{The count in a relative isotopy class}\label{subsec:relative-invariance}

Apply the local changes to the two given curves at every intersection
with \(D\), using common charts at shared points and disjoint patches
elsewhere. Fix a compatible structure along \(D\) that makes it
holomorphic and is standard on the model patches. Also fix the
standard structure on small disjoint closed balls at the prescribed
marks. We may shrink the balls in advance to fit inside both tubes
constructed below. To obtain these structures, choose metrics on the
tangent and symplectic normal planes,
extend the metrics and use polar decomposition. Interpolating the
metrics in this construction joins any two compatible extensions
while preserving the prescribed data.

Write \(X=\CP^2\) and put
\begin{equation}\label{eq:relative-dim}
\begin{gathered}
 N_e=e(e+3)/2,\quad m=d^2,\quad h=(d-1)(d-2)/2,\\
 s=m-b,\qquad s-(2h-2)=3d-b>0,\qquad n=N_d-b=s+1-h\geq0 .
\end{gathered}
\end{equation}
Here \(h\) is the genus by adjunction. Choose \(n\) distinct auxiliary
points \(q_j\) away from \(D\) and the closed balls. We count embedded
\(J\)-holomorphic curves through these points modulo two, separately
in each symplectic isotopy class \(K\) of images satisfying the
prescriptions and the regular order condition.

The class is locally constant on the constrained holomorphic locus.
Indeed, near a multiple mark the difference between the graph and \(D\)
is \(z^{a_i}\) times a holomorphic unit. On a smaller disk, nearby
units can be joined linearly without introducing zeros. We can thus
scale a small tubular graph displacement, choosing vertical fibers on
these disks and zero displacement over simple marks. The other
crossings persist by openness and compactness.

For the compactness argument we need a condition that survives when
several branches share the prescribed order at a mark. A cycle is a
positive integral sum of distinct simple images of closed connected
domains. For a degree-\(d\) cycle without \(D\), we require at \(p_i\)
that the weighted sum of the orders of all branches against \(D\)
there be at least \(a_i\). If \(D\) occurs, we impose no such
condition.

Call the data \((J,q)\) good if every cycle meeting these conditions
and containing \(q\) is a single weight-one embedding different from
\(D\), with the exact orders, transverse to \(D\) elsewhere and
regular for the joint contact and point conditions. The following
lemma is the analogue of \cite[Proposition~2.2]{Gu} for prescribed
contacts.

\Needspace{5\baselineskip}
\begin{lemma}\label{lem:relative-invariance}
For good data the count is finite and independent of the data in
each \(K\).
\end{lemma}

\begin{proof}
We begin by showing why generic data are good. Vary the structure
off \(D\) and the closed balls. Each simple image different from \(D\)
has an injective immersed point there. Indeed, intersections with \(D\)
are isolated, the balls are exact and disjoint, and a simple map is
injective and immersed off a finite set
\cite[Theorems~2.120 and~2.123]{Wendl}. For a simple
image of degree \(e\) and domain genus \(k\),
\[
 \lambda=3e+k-1\leq N_e,
\]
with strict inequality for a nonembedding by adjunction
\cite[Proposition~2.5]{McDuff}. Apply Lemma~\ref{lem:relative-jets}
to all subtuples of \(q\) and all lists of positive lower bounds on
the orders at the fixed marks. Apply it also to each of these problems
with one further free tangency. If the orders on a simple domain sum
to \(u\), the image can contain at most \(\lambda-u\) auxiliary points.
This bound must be nonnegative even for the empty subtuple. The same
bounds hold along a generic path, since a single real time parameter
cannot offset a deficit of two dimensions.

First suppose \(D\) is absent. For each simple image in the cycle,
record a mark at every preimage of every \(p_i\), with its actual order.
Write \(u_j\) for their sum on the \(j\)-th image, \(w_j\) for the
weight and \(e_j\) for the degree. We have
\[
 \sum_j w_j u_j\geq b,\qquad
 \sum_j(\lambda_j-u_j)\leq\sum_j w_j(\lambda_j-u_j)
 \leq\sum_j w_j N_{e_j}-b\leq n.
\]
If expanding the weights gives more than one summand, the last
inequality is strict because \(N_{x+y}-N_x-N_y=xy\). For a single
singular simple image the preceding inequality is strict by adjunction.
Assign each auxiliary point to just one image through it. Only a single
weight-one embedding can account for the full list. Increasing a
prescribed order or adding a tangency elsewhere would cost another
complex dimension, so both are excluded.

If \(D\) occurs, then \(d\geq r\), and all auxiliary points must lie
on the other images. Even if \(D\) accounts for the entire prescribed
divisor, the other images can contain at most \(N_{d-r}\) auxiliary
points. This falls short of the required number, since
\begin{equation}\label{eq:relative-fixed}
 n-N_{d-r}=rd-\tfrac12r(r-3)-b>0.
\end{equation}
For \(r=1,2\) the difference is \(rd+1-b\). For \(r\geq3\) it is
\(3d-b+(r-3)(d-r/2)\). This excludes the fixed component even if the
remainder is empty.

For compactness, forget the marks before taking a stable limit.
The target is compact, the domains have genus \(h\), and the areas
in a fixed metric are uniformly bounded since the compatible
structures converge smoothly. By \cite[Definition~1.6 and
Theorem~1.1]{ISCompact} we have uniform convergence on a common
surface after collapsing circles for the limit. Factor the nonconstant
components through simple curves \cite[Theorem~2.120]{Wendl} and
add their covering degrees over equal images. The resulting cycle \(Z\)
retains the auxiliary points. Moreover, in \emph{every fixed open
neighborhood} of its support, the approximating surfaces eventually
represent \([Z]\) in integral homology. Indeed, short geodesics give
a homotopy in that neighborhood, and the collapse sends the domain
class to the sum of the component classes.

When \(D\) is absent from \(Z\), take disjoint small open disks on \(D\)
around the limiting intersections. In the complement of the rest of
\(D\), the preceding homology equality gives equality of intersection
numbers in each disk by the oriented normal Thom class. The intersections
are positive. Hence the lower bounds on orders persist even when free
crossings converge to a mark. When \(D\) occurs, no condition on
orders remains. For good data the limiting embedding accounts for the
entire genus. Extra components would form trees of constant spheres,
and a leaf would be unstable.
Thus convergence is smooth up to reparameterization, with the unique
marks recovered on the embedding.

The full problem is zero-dimensional. At a good endpoint, compactness
gives finiteness and the constrained derivative on a slice is invertible.
Each solution continues uniquely under small perturbations. Any further
nearby solutions would converge along a subsequence to one of these,
contradicting local uniqueness. We may therefore perturb both endpoints
to achieve regularity for all smaller lists and extra conditions without
changing the counts. Join the ordered auxiliary lists off the balls
and \(D\) by general position, and take a generic compatible path with
these endpoints fixed.
The dimension argument and compactness now give a compact one-manifold
of solutions, with every class \(K\) open and closed. Its boundary
has even cardinality in each class, as claimed.
\end{proof}

\subsection{Choosing the points on one of the curves}\label{subsec:relative-tube}

We now put the auxiliary points on one of the two curves, denoted
by \(C\) after the local normalizations. We will arrange that no
other curve in a small tube around it contributes to the count.

Choose a complex structure on \(C\) that is standard on the model
disks, and a holomorphic structure on its symplectic normal line
\(L\), also standard there. For the latter, take a compatible fiber
structure and a unitary connection trivial on the disks. Its
\((0,1)\) part is integrable on a curve. The form
\[
 \pi^*(\omega|_C)+i\partial\bar\partial\|v\|^2
\]
is Kähler on a tube about the zero section, with the Hermitian metric
normalized to give the prescribed vertical area along \(C\). Choose
a smooth tubular map inducing the symplectic normal splitting and
agreeing with the product coordinates on smaller model disks. For
example, use the exponential map of a metric that is Euclidean there.
The two forms agree as tensors along the zero section and throughout
those product patches. Fiber contraction gives a primitive of their
difference vanishing there. On a smaller tube, Moser's equation
therefore identifies the forms while fixing \(C\) and leaving the
patches unchanged. Shrink the tube so that it meets \(D\) only in
these patches.

Choose an open disk bundle \(U\) with closure inside this model. The
fixed balls lie inside \(U\), and the model complex structure agrees
with the given one along \(D\) where they meet. Extend by metrics
and polar decomposition, varying the extension generically on
\(V=X\setminus(\overline U\cup D)\).
Now regard \(P\) as a divisor on \(C\), with the same points and
orders. Set \(L'=L(-P)\). By \eqref{eq:relative-dim}, duality and
Riemann--Roch,
\[
 H^1(C,L')=H^1(C,L)=0,\qquad h^0(C,L')=n,\qquad h^0(C,L)=N_d .
\]
Restriction to the length-\(b\) divisor \(P\) is surjective on
sections of \(L\). Choose the \(q_j\) successively on \(C\) away from
\(D\) and the balls. At each step, take a nonzero section of \(L'\)
vanishing at the points already chosen and choose the next point
away from its zeros. For \(Q=\sum q_j\) this gives \(H^0(C,L'(-Q))=0\).

As in \cite[Lemma~3.1]{Gu}, any nonconstant component contained in
\(\overline U\) projects holomorphically to \(C\) with positive
degree, since a fiber disk contains no closed nonconstant curve.
By retraction its area is the projection degree times the area of
\(C\). Thus this component accounts for the entire cycle and has
weight and projection degree one. Its section must vanish along
\(P\) by the contact conditions. Indeed, in \eqref{eq:relative-model}
vanishing of \(w-z^{a_i}\) through order \(a_i-1\) is equivalent on
a section to the corresponding vanishing of \(w\). Thus only the zero
section passes through \(q\). Its normal operator is Dolbeault.
After using the marks to supply the tangent directions, the linearized
constraints are precisely the normal Taylor coefficients along \(P\)
and evaluations at \(q\). The isomorphism onto these data established
above gives regularity. Every other simple image except \(D\) meets
\(V\), so Lemma~\ref{lem:relative-jets} and the dimension argument
apply. The chosen data are therefore good.

\subsection{The residual divisor and its periods}\label{subsec:relative-lift}

It remains to count the curves that leave the tube. Let \(M\) be the
moduli space of embedded curves in \(K\) meeting \(V\), with the
prescribed contacts but before imposing the point conditions at \(q\).
It is a smooth manifold of real dimension \(2n\). To show that the
curves in \(M\) through \(q\) contribute an even number, we will
subtract the prescribed divisor from their intersection divisors
on \(C\) and deform the resulting divisors into the linear system
\(|L'|\). By our choice of points, no divisor in this system contains
\(q\).

For each simple image other than \(C\), form its intersection divisor
\(I_C\) on \(C\) using the local vanishing orders on the smooth
domain in the complex tube. For a cycle take the weighted sum. Every
cycle \(Z\) without \(C\) that satisfies the limiting conditions has
\[
 I_C(Z)\geq P .
\]
Indeed, a copy of \(D\) supplies \(P\) by itself. Otherwise, consider
a branch through a multiple mark \(p_i\). Measuring orders on the
domain of the branch, we obtain from \eqref{eq:relative-model}
\[
 \ord w\ \geq\ \min\{a_i,\ord(w-z^{a_i})\}.
\]
Summing with weights gives at least \(a_i\), even for critical branches.
A simple mark requires only incidence.

This already settles the case \(h=0\). Passing through \(q\) as well
would require \(b+n=m+1\) intersections with \(C\), which is
impossible. This includes the case \(n=0\) or \(s=-1\).

Henceforth \(h\geq1\). The residual divisor of a degree-\(d\) cycle and
the desired incidence locus are
\[
 I'(Z)=I_C(Z)-P\in Y=\Sym^s C,\qquad
 \Lambda=Q+\Sym^{h-1}C\subset Y .
\]
In disjoint coordinate disks around the support of a divisor, use as
coordinates the coefficients of the monic polynomials whose roots are
its points \cite[\S3]{DonaldsonSmith}. Adding a fixed divisor amounts
to multiplying by fixed factors and gives a closed embedding. On its
image, polynomial division leaves zero remainder. Thus \(\Lambda\) is
smooth of real codimension \(2n\), and subtraction is smooth even at
collisions.

To verify smoothness and transversality after subtraction, we use the
local calculation of \cite[Lemma~3.2]{Gu}. For a family of simple maps
take small disjoint disks \(\Delta\) around the inverse images of
\(C\) in a fixed differentiable domain. Their boundaries avoid \(C\),
and the disks map to complex charts with \(C=\{w=0\}\). For nearby
maps all zeros stay inside the disks. Their power sums in the \(z\)
coordinate on \(C\) are
\[
 \frac{1}{2\pi i}\int_{\partial\Delta}z^\ell\,\frac{dw}{w}
 \qquad (\ell\geq1),
\]
with the coordinates pulled back by the map. The residue formula holds
in each varying domain complex structure. The boundary integrals are
smooth, so Newton's identities give smoothness of \(I_C\) even for
singular images.

At a solution through \(q_j\), choose \(z\) centered there so that
it is a coordinate on both embedded branches, tilting the projection
if necessary. Write the moving graph as \(w=f(z)=P_f(z)u_f(z)\), with
\(P_f\) the local monic polynomial and \(u_f\) a unit, smooth in the
parameters by boundary division and Cauchy's formula. Incidence requires
\(P_f(0)=0\), whose differential is \(u_f(0)^{-1}\) times that of
\(f(0)\), even at a multiple root. The latter is normal evaluation
modulo tangential motion. Joint regularity allows arbitrary such values
with the contacts held fixed. Thus \(I'\) on \(M\) is transverse to
\(\Lambda\).

We now translate the Abel--Jacobi map by \(L'\). We obtain
\begin{equation}\label{eq:relative-aj}
 a(I'(Z))=[\mathcal O_C(I'(Z))\otimes (L')^{-1}]
         =[\mathcal O_C(I_C(Z))\otimes L^{-1}]
          \ \in\operatorname{Pic}^0 C .
\end{equation}
This identity lets us compute the lift of \cite[Proposition~4.1]{Gu}
using the full intersection divisor. In particular, when branches
meet at a mark, we need never decide which of them supply the points
to be subtracted.

\begin{lemma}\label{lem:relative-lift}
The map \(a\circ I'\) on \(M\) lifts smoothly to a bounded map
\(v\) to \(\R^{2h}\), in real period coordinates. Along stable
convergence to a cycle \(Z\) the pair \((I',v)\) converges to the
corresponding pair for \(Z\).
\end{lemma}

\begin{proof}
We construct the lift by integrating along a relative homology
class with prescribed boundary. As reference curve
\(B_*\) take the graph of a small nonzero section in \(H^0(C,L')\),
viewed in \(L\), and put \(E_*=I_C(B_*)\).
For \(E=I_C(Z)\) choose disjoint open disks \(S\) in \(C\), one about
each point of \(F=\supp(E+E_*)\). Write \(W=X\setminus(C\setminus S)\).
In integral homology there is a unique \(\beta\in H_3(X,W)\) with
\(\partial\beta=[Z]-[B_*]\) in \(H_2(W)\), by equality of the classes
in \(X\) and \(H_3(X)=0\). In a normal tube \(T\) of \(C\) with projection
\(\pi\), let \(T^\times=T\setminus C\) and let \(\tau\) be the oriented
Thom class relative to \(T^\times\). Apply
\begin{equation}\label{eq:relative-cap}
 H_3(X,W)\simeq H_3(T,T^\times\cup\pi^{-1}S)
 \xrightarrow{\ \cap\tau\ } H_1(T,\pi^{-1}S)
 \xrightarrow{\ \pi_*\ } H_1(C,S).
\end{equation}

Both subsets in the union are open. The relative cap product has
positive sign in the boundary formula in degree two
\cite[\S3.3 and Theorem~4D.10]{Hatcher}. Thus to compute the boundary
we pass \([Z]-[B_*]\) to \(H_2(W,X\setminus C)\), excise to the tube
over \(S\) and take the degrees in the normal disks. These are the
local vanishing orders on the smooth domains, counted with weights
and signs. Under \(H_1(C,F)\simeq H_1(C,S)\) we obtain a class
\(\gamma_Z\) with boundary \(E-E_*\). Naturality, uniqueness and
passage to a common refinement show that the class is independent
of the disks. For harmonic representatives \(\alpha_j\) of
an integral basis of \(H^1(C;\Z)\), put
\[
 v(Z)=\left(\int_{\gamma_Z}\alpha_j\right)_{j=1}^{2h}.
\]
The integrals depend only on the relative class since \(F\) is finite.
Reduction modulo \(\Z^{2h}\) gives \eqref{eq:relative-aj} by Abel's
theorem \cite[\S3]{DonaldsonSmith}.

Suppose \(B_j\in M\) converge stably to \(Z\). A component \(C\)
would account for the entire area, so uniform convergence would force
all sufficiently late images into \(U\). Thus \(E\) is defined. For
the fixed disks above, \([B_j]=[Z]\) eventually in \(H_2(W)\) by the
neighborhood argument
in Lemma~\ref{lem:relative-invariance}. Computing the classes for \(B_j\)
first on smaller disks inside \(S\), we obtain equality in \(H_1(C,S)\).
Taking boundaries gives equality of total multiplicities in each disk.
Arbitrarily small choices of disks give \(I_C(B_j)\to E\), hence
\(I'(B_j)\to E-P\).

Join the centers to the nearby points by short arcs of total
length tending to zero. Orient the arcs so that their sum \(\delta_j\)
satisfies \(\partial\delta_j=I_C(B_j)-E\). On chain representatives,
the absolute cycle \(\gamma_{B_j}-\gamma_Z-\delta_j\) vanishes in
\(H_1(C,S)\). Since \(H_1(S)=0\), it already vanishes in \(H_1(C)\).
The period difference is therefore exactly the integral over the
short arcs. This rules out a jump by a lattice vector, which
convergence of divisors alone would fail to detect. Every sequence
has a stable subsequence, so the lift is bounded. On \(M\) the same
argument proves continuity, and smoothness follows
by the covering property.
\end{proof}

\subsection{The second parity argument}\label{subsec:relative-parity}

Since the moduli space need not be compact, we must control limits
along the deformation of \cite[\S4]{Gu}. For this we need an analogue
of Gu's Lemma~4.2 on the residual symmetric product.

We construct countably many smooth maps to \(Y\) whose sources have
real dimension at most \(2n-2\) and whose \emph{entire images} miss
\(\Lambda\). For every sequence escaping compact sets in \(M\), these
images must contain at least one subsequential limit of the residual
divisors. Take a stable limit and consider the following possibilities.
\begin{enumerate}
\item A component contained in \(\overline U\), even if it touches
the boundary, gives a nonzero section graph. Its residual divisor
belongs to \(|L'|\), of complex dimension \(n-1\) since scalar
multiples give the same divisor. The choice of \(Q\) excludes incidence.
\item If \(D\) occurs with weight \(w\), take
\(w I_C(D)-P\) and add the weighted divisors on the product of the
unmarked moduli spaces for the other simple images meeting \(V\).
The fixed contribution misses \(q\), and the other factors have total
half-dimension at most \(N_{d-r}\leq n-1\) by \eqref{eq:relative-fixed}.
\item For the remaining types, apart from a single weight-one embedding,
take products of moduli spaces of simple curves subject to the lists
of orders at the fixed points as in Lemma~\ref{lem:relative-invariance}.
Impose these orders as lower bounds. We can sum the weighted divisors
and subtract \(P\)
on the whole product, even where the order increases.
The bound \(\sum_j(\lambda_j-u_j)\leq n-1\) holds by the same calculation.
In both product cases, membership in \(\Lambda\) would assign more
auxiliary points to some factor than its bound allows. We impose no
matching condition between factors, even when some images coincide.
\item A single weight-one embedding meeting \(V\) would give smooth
convergence in \(K\) unless a prescribed order increases or a further
tangency occurs. Raise the order by one at the relevant mark or
impose one extra free tangency mark. Either space has real dimension
\(2n-2\) and excludes full incidence by Lemma~\ref{lem:relative-jets}.
\end{enumerate}
Countability follows from the finite discrete lists of degrees, genera,
weights and orders. This construction uses only smooth divisor maps
on moduli spaces of simple curves and on the linear system. It requires
no smooth compactification.

Pull these maps back along the covering
\[
 \widetilde Y=\{(A,v)\in Y\times\R^{2h}\mid a(A)=[v]\}\longrightarrow Y.
\]
The pullback includes all lifts and preserves dimension and second
countability. By Lemma~\ref{lem:relative-lift}, the image of
\(\widetilde I=(I',v)\) on \(M\) has compact closure in the covering
space, and its limits along the preceding subsequences belong to the
lifted images.

We can now deform the divisors into the linear system. Since \(s>2h-2\), the map \(a\) is a submersion. At \(A\) its differential
is the connecting map
\(H^0(A,\mathcal O_A(A))\to H^1(C,\mathcal O_C)\) from the divisor
sequence. This map is surjective by \(H^1(C,\mathcal O_C(A))=0\).
Indeed, differentiating the transition functions of the local equations
gives the connecting map. Even at a multiple root we retain the
coefficients modulo the entire local equation. Choose a horizontal
distribution for \(a\). Starting at \(A\), lift the constant torus
vector \(-v\) horizontally and flow for time \(t\). Compactness of \(Y\)
gives a smooth map on \([0,1]\times\widetilde Y\) that starts at the
projection and ends in \(a^{-1}(0)=|L'|\).

To achieve transversality, postcompose with the flows of finitely many
smooth vector fields spanning \(TY\), with independent small times
multiplied by \(t(1-t)\). The parameter derivative is surjective at
every interior time. After dividing out the nonzero factor, compactness
makes this uniform for small parameters. Parametric transversality
gives a single choice transverse to \(\Lambda\) on \((0,1)\times M\)
via \(\widetilde I\) and on the product of \((0,1)\) with each of the
lifted sources.

Including time, these last products have dimension at most \(2n-1\),
less than \(\codim_{\R}\Lambda=2n\). Their images therefore miss
\(\Lambda\) in the interior and, by construction, at both endpoints.
On \([0,1]\times M\) the incidence set is now a one-manifold with
boundary exactly \(\{0\}\times(I')^{-1}(\Lambda)\). It is compact.
Otherwise, passing to a subsequence on which time converges, an
escaping sequence would give an incidence on one of the excluded
lifted images. Thus the contribution from \(M\) is even.

\begin{proof}[Conclusion of the proof of Proposition~\ref{prop:relative-regular}]
Adding the unique graph through \(q\) gives an odd count precisely
in the class of \(C\). Choose the data in turn for each of the two
curves after local normalization. By Lemma~\ref{lem:relative-invariance}
the class with odd count is the same for both choices.

Undo the local normalizations, flattening the time parameter at the
joins. A fixed precomposition gives any specified initial map. By
embeddedness the marked preimages vary smoothly even at tangencies.
Extend their velocities in disjoint source disks and integrate. By
precomposing with this isotopy we keep all the initial preimages over
their prescribed targets.
\end{proof}

\section{Fixing the transverse intersection set}\label{sec:relative}

We return to the question raised by the cubic and the line. If the
intersection points are free to move, we can join two curves by an
isotopy. When can we choose the isotopy to keep every intersection
point fixed?

Let \(\mathcal T\) be the space of degree-\(d\) symplectic images
meeting \(D\) only in positive transverse crossings, with the
\(C^\infty\) topology on images. Tubular graph charts allow us to
smooth paths even when the intersection points are fixed. In this
section write \(b=rd\) for the total number of crossings and
\(U_b(D)\) for the unordered configuration space of \(b\) distinct
points of \(D\). Consider the map
\[
 \rho:\mathcal T\longrightarrow U_b(D),\qquad C\longmapsto C\cap D .
\]
Write \(\mathcal T_P=\rho^{-1}(P)\). The sum of the oriented strands
of a configuration loop is a cycle on \(D\), even if the strands
permute. Taking its homology class gives a homomorphism
\[
 \eta:\pi_1(U_b(D),P)\longrightarrow H_1(D;\Z).
\]

\begin{theorem}\label{thm:relative}
The space \(\mathcal T\) is nonempty and path connected, and
\(\rho_*\pi_1(\mathcal T,C)=\ker\eta\) at every \(C\in\mathcal T_P\).
For every \(P\), the set of isotopy classes in \(\mathcal T_P\)
is a torsor for \(H_1(D;\Z)\). More precisely, choose a reference
\(C_0\in\mathcal T_P\). For \(C_1\in\mathcal T_P\), the strand sum
\(\Gamma(C_0,C_1)\) along any path in \(\mathcal T\) between them
gives a well-defined bijection
\[
 \pi_0(\mathcal T_P)\longrightarrow H_1(D;\Z)
 \simeq\Z^{(r-1)(r-2)} .
\]
One may prescribe the initial parameterization and keep the preimages
of \(P\) fixed in a fixed-set isotopy.

Every class has a representative agreeing with \(C_0\) near \(D\).
Among representatives with the same germs there, equality of classes
is equivalent to Hamiltonian isotopy with compact support in
\(\CP^2\setminus D\).
\end{theorem}

When the crossings are free, the prescribed divisor in
Proposition~\ref{prop:relative-regular} has degree zero. This gives
connectivity for every \(r\) and \(d\). The proof with fixed crossings
turns on two facts. Every loop of curves traces out a braid of zero
strand sum. Conversely, every such braid comes from a loop of curves.
For this second assertion, once we move \(D\) to a complex curve, we
can use algebraic curves alone.

\subsection{Intersection braids of a pencil}\label{subsec:relative-pencil}

\begin{lemma}\label{lem:relative-braid}
Suppose \(D\) is complex. Let \(\mathcal A\) be the open set of smooth
degree-\(d\) algebraic curves transverse to \(D\) in the projective
space of plane equations. At every base curve of \(\mathcal A\) the
intersection map on fundamental groups has image \(\ker\eta\).
\end{lemma}

For \(b\geq3\) the pencil calculation is due to Banerjee and Salter
\cite[Definition~4.3, Proposition~4.4, Lemma~6.9 and
Proposition~7.1]{BanerjeeSalter}. We give the plane argument, including
a direct proof that the twists along the edges of a graph generate
the required group. This allows us to work throughout in the fundamental
group of the configuration space, even in genera zero and one, where
passage to a mapping class group can lose information.

\begin{proof}
For \(b=1\) the surface is a sphere and the assertion is immediate.
For \(b\geq2\), inclusion in \(Y=\Sym^b D\) induces \(\eta\) under
the identification \(\pi_1(Y)\simeq H_1(D;\Z)\). To see this, first
take \(bx\) as basepoint. Represent loops by paths avoiding the diagonal
at interior times, using short radial paths near the basepoint and
general position elsewhere. Lift each path on the open interval to
\(D^b\). Continuity of roots lets us extend the lift at both ends by
\((x,\ldots,x)\). Thus the product surjects on \(\pi_1(Y)\). All
coordinate maps agree and different factors commute, giving a
surjection from \(H_1(D;\Z)\). To construct the inverse, sum
circle-valued maps representing an integral basis of \(H^1(D;\Z)\)
over the points of the divisor. On configuration loops this gives
the strand sum, independently of the change of basepoint.

The only stratum of real codimension two in the diagonal consists of
divisors with a single double root. All other strata have codimension
at least four. A bounding disk in \(Y\) can be made transverse to these
strata relative to its boundary, so it meets only the first stratum,
in finitely many points. The square of the difference of the two roots
is a local coordinate normal to this stratum, so its meridians are half
twists. Transport to the base configuration carries their arcs by a
surface isotopy obtained by moving disjoint small disks. Consequently
\(\ker\eta\) is generated by the twists on all embedded arcs joining
distinct marked points and otherwise missing the marks.

\smallskip
\noindent\emph{Generation by edges.}
For \(b\geq3\), suppose a connected embedded graph has the marked
points as vertices, disk faces and no loop edges. Parallel edges are
allowed. We claim that the twists along the edges generate all arc
twists.

We use an observation in a disk. Suppose two arcs share just one
endpoint and are otherwise disjoint. Conjugating the twist on the
second arc by the twist on the first or its inverse gives the twist
on their join, passing to one side or the other of the common point.
Indeed, apply the corresponding half turn in a thin disk around the
first arc to the second arc. In particular, for an embedded
\(Y\) with three marked tips, any two of the three pairwise connections
give the third.

We induct simultaneously for all such graphs on the number of
transverse interior crossings between a test arc from \(A\) to \(B\)
and the edges. Suppose a crossed edge has an endpoint \(T\) other than
\(A,B\). Follow that edge from \(T\) to its first crossing with the
arc. This segment and the two parts of the arc form a \(Y\). The two
connections from \(T\) have fewer crossings, since we can run just
beside the segment and turn before reaching the crossing. The claim
now follows by induction and the disk observation.

It remains to treat arcs that cross only \(AB\) edges, including
arcs with no crossings. As long as such an edge exists, connectivity
gives an edge from one of \(A,B\) to a third vertex. In the cyclic
order at that endpoint there are at least two sectors bounded by
consecutive edges of different kinds. Choose a sector avoiding the
single ray of the test arc. Through this sector, slide the end of
the \(AB\) edge along its neighbor to the third vertex. By the disk
observation the new twist belongs to the old group. The graph remains
connected and cellular. In a thickening by vertex disks
and edge strips, the foot of the strip slides along an unoccupied
boundary interval of the thickening of the other edges. Thus the
regular neighborhood changes by isotopy. Since the neighboring edge
was uncrossed, a sufficiently close slide transfers exactly the old
crossings to the new edge. If any are transferred, the preceding \(Y\)
argument applies at once, with induction only at smaller crossing
counts. Otherwise we continue, reducing the number of \(AB\) edges
at each step.

When no crossings and no \(AB\) edges remain, the test arc is a chord
of a disk face. Regard the face as an abstract polygon with possibly repeated
vertex labels. The chord and either boundary route between its ends
bound a polygon with adjacent labels different and at least three
labels. It can be triangulated with three different labels in every
triangle. Indeed some three consecutive labels are distinct, since
otherwise the labels alternate. Cut off that ear if three labels remain,
or finish if it is already a triangle. The only obstruction is a unique
middle label among exactly three labels. Its neighbors then bound an
alternating path on the other two labels. In a polygon larger than a
triangle this path has at least four vertices, so an adjacent ear
instead removes a repeated label. Induction proves the assertion.
Apply the disk observation successively from the boundary route to
the chord. Every triangle used has distinct vertices and embedded
interior after the face identifications. This proves generation.

\smallskip
\noindent\emph{Producing the graph.}
Restriction of plane equations to \(D\) is surjective, since
\(H^1(\CP^2,\mathcal O(d-r))=0\) \cite[Lemma~30.8.1]{Stacks}.
The system on \(D\) is very ample and has projective dimension
\(\ell\geq2\) for \(b\geq2\). Consider pairs consisting of a section
up to scale and a marked point at which the section has at least a
double zero. Independence of the value and first derivative makes this
incidence variety a projective bundle over \(D\) of total dimension
\(\ell-1\). The projection to sections has finite fibers, so its image
is an irreducible hypersurface. In characteristic zero the projection
has full rank generically. At a
full-rank point the order is exactly two, since higher order would give
a vertical tangent from moving the marked point. Over a general smooth
image point every preimage has full rank, and the tangent hyperplane
is \(\delta s(p)=0\) by differentiating the value equation. Distinct
points would give different hyperplanes by very ampleness. Thus a
general pencil has only isolated simple tangencies, one per exceptional
parameter, and has no base point on \(D\) since two general sections
have disjoint zeros.

Now take a general pencil of plane lifts. It has a smooth member,
since smoothness is a nonempty open condition and restriction of pairs
of equations dominates pairs of sections. Only finitely many members
are singular in the plane. Assigning to each point of \(D\) the pencil
member through it defines a simply branched cover \(D\to\CP^1\) of
degree \(b\). Choose paths with disjoint interiors from a regular
base value to the branch values. The two converging lifts of each path
form an arc between points of the base fiber. By the quadratic model
a based meridian gives
the half twist on that arc. The meridians can also avoid all parameters
singular in the plane, by small perturbations in the complement of
the branch values.

These arcs form the edges of the desired graph. Their interiors are
disjoint, and the associated transpositions generate transitive
monodromy since \(D\) is connected. To see that the graph is cellular,
observe that the complement of a thickening of the star of paths
is a disk with unbranched inverse image. Deleting the extra lifts
ending at unramified points over branch values removes only leaf
edges and preserves the thickening up to isotopy. The graph argument
now gives the entire kernel if \(b\geq3\). For \(b=2\) the surface is
a sphere. Its ordered two-point space fibers over the sphere with
contractible fiber, so an exchange generates the unordered fundamental
group.

Conversely, the intersection map into \(Y\) factors through the
simply connected complete projective linear system on \(D\), so
every loop in its domain has zero strand sum. Finally, \(\mathcal A\)
is connected as a nonempty Zariski open set in projective space. A
change of basepoint preserves the kernel because the forward and
backward chains cancel.
\end{proof}

\subsection{The trace and the fixed points}\label{subsec:relative-trace}

\begin{proof}[Proof of Theorem~\ref{thm:relative}]
By the embedded case of Theorem~\ref{thm:plane} and
Lemma~\ref{lem:relative-Ham}, a Hamiltonian diffeomorphism takes
\(D\) to a smooth complex curve. Pulling back a generic smooth plane
curve transverse to it gives a member of \(\mathcal T\).
We already know that this space is connected. A path of configurations
on \(D\) can be followed by Hamiltonians preserving \(D\). In disjoint
geodesic disks, prescribe the differential
\(-\omega_D(\dot p,\cdot)\) at each moving point using a linear
function in exponential coordinates multiplied by a cutoff. Extend
the sum by symplectic normal projection and a cutoff with zero normal
derivative, so that the ambient field is tangent to \(D\). This proves
nonemptiness over every
\(P\).

For \(C_0,C_1\) over \(P\), we first compute the strand sum intrinsically.
Take disjoint open disks \(S\) on \(D\), one per point of \(P\), and
\(W=X\setminus(D\setminus S)\). The difference \([C_1]-[C_0]\) in
\(H_2(W;\Z)\) has a unique preimage in \(H_3(X,W;\Z)\), as in
\eqref{eq:relative-cap}. Apply the cap product and projection there
with \(D\) in place of \(C\). The resulting class in \(H_1(D,S;\Z)\)
has zero boundary because both endpoints have multiplicity one at
each point. It therefore comes from an absolute class, unique since
\(H_1(S)=0\).

The trace of a path of curves between the endpoints represents the
relative preimage. It is transverse to \(D\), also on the boundary.
The inverse image of \(D\) projects locally diffeomorphically to time,
with positive orientation by positivity of the crossings. The Thom cap
product therefore gives exactly the sum of the tracks. This proves
that \(\Gamma\) is independent of the path, additive under concatenation
and zero on loops of images. Conversely, by Lemma~\ref{lem:relative-braid}
and Hamiltonian transport we can realize the whole kernel at the
pullback of an algebraic base curve. Changing basepoint along a path
in \(\mathcal T\) identifies the kernels, again because the two strand
chains cancel.

Suppose now \(\Gamma(C_0,C_1)=0\). Prepend to the given path a loop
of images realizing the inverse of its configuration braid. The new
configuration loop has a based nullhomotopy \(P_{t,s}\), starting with
the loop at \(s=0\) and ending at the constant \(P\) at \(s=1\).
Use smooth approximation relative to the boundary after flattening
the paths near the ends. Label its points over the simply connected
square. For each \(t\), carry them in the \(s\) direction by the
construction above, using disjoint disks of uniform small radius.
The resulting diffeomorphisms are the identity at \(t=0,1\) since
the velocities vanish there. Applying the diffeomorphism at \(s=1\)
to each corresponding curve gives an isotopy with fixed intersection
set. We can fix the marked preimages as in
Proposition~\ref{prop:relative-regular}.

Conversely, any path with fixed intersection set has zero trace. To
realize every homology class, move just one point around loops on
\(D\) avoiding the others, using the same Hamiltonian construction.
This proves the bijection. Changing the reference translates the
bijection by a fixed class, and the rank follows by adjunction on \(D\).

It remains to control the germs at the crossings. To restore the
prescribed germs to any representative, flatten the graphs
\(z=f_1(w)\) at the crossings and insert the reference graphs \(f_0\)
on still smaller disks by reversing the cutoff of
Section~\ref{subsec:relative-local}. These changes have zero trace.

If the endpoints of an isotopy with fixed intersection set already
agree near \(D\), take uniform graph patches \(z=f_t(w)\) with
\(f_0=f_1=f\) there.
Transversality, compactness and embeddedness give uniform radii,
positive determinant margins and exclusion of all other sheets.
Replace the graphs by
\[
 z=\alpha(|w|)f_t(w)+\beta(|w|)f(w)
\]
with \(\alpha=1\) near the rim, \(\beta=1\) near zero, disjoint
supports, values in \([0,1]\) and slow transitions in \(\log|w|\).
The determinant estimate applies uniformly. At both endpoints,
interpolate the scalar \(\alpha+\beta\) back to one. The inner graph
stays fixed, and by compactness the swept images outside the patches
stay away from \(D\). Lemma~\ref{lem:relative-Ham} now gives a
Hamiltonian isotopy with compact support in the complement.
Conversely, every such flow leaves the germs fixed, so equality of
classes is necessary.
\end{proof}

\begin{corollary}\label{cor:relative-alg}
For complex \(D\), all smooth algebraic solutions over a reduced \(P\)
lie in one class, if any exist. The condition
\(\mathcal O_D(P)\simeq\mathcal O_D(d)\) is necessary and suffices for
\(d\geq r\). For \(d<r\) the unique plane lift up to scale must also
be smooth. For a line or conic every \(P\) occurs and there is only
one symplectic class. For \(r\geq3\), even if \(P\) is realized
algebraically, infinitely many classes have no algebraic representative,
also when one prescribes the germs of an algebraic solution.
\end{corollary}

\begin{proof}
A section on \(D\) with divisor \(P\) exists precisely under the
stated line bundle condition and is unique up to scale. Extend it
to a polynomial \(G\) as in Lemma~\ref{lem:relative-braid}. If
\(F_D\) defines \(D\), the extensions are \(G+F_D H\), where \(H\)
has degree \(d-r\) and is zero for negative degree. The simple zeros
give smooth transverse crossings on \(D\). For \(d\geq r\), the
variations span the values everywhere off \(D\), so a generic \(H\)
gives smoothness there. Any two smooth members can be joined on their
complex parameter line by avoiding finitely
many singular parameters. Smooth positive-degree curves are connected
by the intersection form. A unique lift of smaller degree can be
singular, as for two general lines cutting \(D\) when \(r\geq3\).
For \(r\leq2\) the line bundle condition is automatic and the only
smaller-degree case is the secant of a conic. The class assertions
now follow from Theorem~\ref{thm:relative}.
\end{proof}

\section{Adding a nodal component to a fixed arrangement}\label{sec:relative-nodes}

Suppose that we have already matched all but one component of two
nodal arrangements. Can we isotope the last component while holding
the others fixed? The counting argument answers this question in a
restricted range and gives a second proof of the plane classification
in that range. Compare the addition of a line under incidence
conditions in \cite[Proposition~5.1]{GollaStarkston}. Here the new
component may have arbitrary degree. We resolve its self-nodes and
keep track of its intersections with the exceptional spheres.

\begin{theorem}\label{thm:relative-bounded}
Let \(D\) be a possibly empty positive nodal arrangement in the plane
with symplectically orthogonal branches at its nodes. Suppose \(C_0,C_1\)
are nodal symplectic images with connected normalization, degree \(d\)
and \(\delta\) self-nodes, with \(2\delta<3d\), and each forms a positive
nodal arrangement together with \(D\). Then \(C_0,C_1\) are isotopic
with \(D\) fixed, maintaining these conditions. The crossings with
\(D\) may move in its smooth locus. There is no degree or genus bound
on \(D\).

Consequently the classification in Theorem~\ref{thm:plane} follows
also by this method when \(2\delta_i<3d_i\) on each component, without
a bound on the number of mutual nodes.
\end{theorem}

\subsection{Orthogonal branches and ambient transport}

To carry an additional component along an isotopy of the others, we
need the following extension of Lemma~\ref{lem:relative-Ham}. A path
of symplectic arrangements with orthogonal branches at every node can
be realized on images by a Hamiltonian isotopy.

Follow the nodes and the two tangent planes at each node. First move
the nodes by Hamiltonians with prescribed differentials in disjoint
coordinate disks. With the nodes fixed, choose smooth symplectic
frames adapted to the two orthogonal planes along each path.
Quadratic Hamiltonians multiplied by cutoffs realize the corresponding
linear paths at the centers. Pull back by these preliminary motions
so that all node positions and ordered tangent planes are constant.

The symplectic normal velocity \(v_t\) on each branch now vanishes
to second order at its nodes, since the value and first derivative
of the local graph are fixed there. As in Lemma~\ref{lem:relative-Ham}
prescribe zero Hamiltonian value and differential \(-\omega(v_t,\cdot)\).
In smooth coordinates straightening the two moving transverse branches
to axes \(z,w\), the covectors on them have the form
\(a_t(z)\,dw\) and \(b_t(w)\,dz\) in real vector notation. Both rows
of coefficients and their first derivatives vanish at zero. Thus
\[
                 a_t(z)w+b_t(w)z
\]
realizes both prescriptions. Use the ordinary normal extension
elsewhere and glue with a partition of unity in space and time.
Since the Hamiltonians vanish on the sheets, the differentials glue
as well. The field carries each sheet up to tangential motion, even
at the marked preimages. Composing with the preliminary motions proves
the assertion.

A positive nodal arrangement can be made orthogonal by the transverse
cutoff of Section~\ref{subsec:relative-local} on one sheet at each
node. At an orthogonal node this cutoff preserves orthogonality,
since the graph has zero derivative there. In particular, by the
ambient transport just proved, we may arrange that the fixed \(D\)
coincides with the coordinate axes near its nodes and conjugate
back afterwards.

A path with orthogonal endpoints can likewise be made orthogonal
throughout. Follow the branches and use area coordinates, symplectic
normal frames and the relative Moser argument with parameters for
the first sheet. Apply the cutoff to the other sheet. By compactness
we may choose disjoint patches and positivity bounds uniformly while
excluding all other sheets. At the endpoints, restore any altered
higher terms by the cutoff interpolation, which preserves
orthogonality there. Flatten the time parameter at the joins.

\subsection{Resolution and the index bound}\label{subsec:relative-resolution}

Move the self-nodes of \(C_0,C_1\) to the same distinct centers off \(D\)
and off a chosen projective line. For any chosen matching, general
position gives paths of centers avoiding \(D\), and local Hamiltonians
off \(D\) realize their velocities. Choose common Darboux charts at
the centers. We can arrange that each of the two curves coincides
with a pair of coordinate disks on a smaller ball. Indeed, since the
symplectic group is connected, a path of symplectic linear maps takes
one tangent plane to the first coordinate plane. Realize this path
by quadratic Hamiltonians with cutoffs. Flatten the first sheet by
applying a scalar cutoff to its graph, whose derivative vanishes at
the center, with the change supported
on a small disk. Its \(O(|z|^2)\) bound keeps the deformation symplectic.
The normal velocity construction carries the other sheet along and
fixes the center. Once the first sheet is flat, the slow cutoff of
Section~\ref{subsec:relative-local} changes the second sheet alone
to the other coordinate disk. All these changes avoid the fixed arrangement.

Blow up these centers with the same small sizes for both curves.
Explicitly, on the disk bundle of the tautological line over \(\CP^1\),
send a nonzero vector \(\rho u\), \(u\in S^3\), to
\(\sqrt{a^2+\rho^2}\,u\) outside an excised ball of radius \(a\).
Writing the standard primitive as \(r^2\alpha\) in radial coordinates,
the pullback of the form is
\[
 d(\rho^2\alpha)+a^2d\alpha.
\]
The first term is the ordinary form pulled back by complex blowdown,
and \(d\alpha\) descends to a positive area form on the base. Thus
this extends symplectically across the zero section with base and
fiber orthogonal there. The coordinate disks lift to fiber disks.

On the blowup \(X\), write \(H,E_1,\ldots,E_\delta\) for the line and
exceptional classes. Excision gives an orthogonal basis with squares
\(1,-1,\ldots,-1\) and gives \(H_3(X;\Z)=0\). Adjunction on the
spheres gives Chern numbers \(3,1,\ldots,1\). The proper transforms
are embedded in the class
\[
 A=dH-2\sum_jE_j,\qquad m=A^2=d^2-4\delta,\qquad
 c=c_1(TX)\cdot A=3d-2\delta .
\]
Thus \(h=(m-c)/2+1=(d-1)(d-2)/2-\delta\) is their genus, and
\(n=(m+c)/2=m+1-h\). We have \(c>0\) and \(m>0\). For \(d\geq6\)
use \(m>d^2-6d\), and for degrees one through five the genus bound
gives lower bounds \(1,4,5,4,1\) on \(m\), respectively.

Keep the arrangement \(F=D\cup\bigcup_j E_j\) holomorphic by prescribing
the structure along it. Call a simple image \emph{free} if it is
not a component of \(F\). Only free images can pass through our
auxiliary points. To bound the number of points they can account
for, we need a version of \cite[Lemma~2.1]{Gu} allowing fixed
components. For a connected cycle of class \(A\) whose free simple
images have nonnegative half-indices \(\lambda_i\), we claim
\begin{equation}\label{eq:relative-blowup}
 \sum_{\text{distinct free images}}\lambda_i\leq n-1
\end{equation}
unless the cycle consists of one free embedding of weight one.

Put \(\nu(B)=(B^2+c_1(TX)\cdot B)/2\). For a free simple image of class
\(B\) and genus \(k\), adjunction gives \(\lambda(B,k)\leq\nu(B)\),
strictly for a nonembedding. If \(B^2<0\), then
\[
 0>B^2\geq c_1(TX)\cdot B+2k-2\geq k-1.
\]
It follows that \(k=0\), \(B^2=-1\) and \(c_1(TX)\cdot B=1\).
Thus the image is an embedded exceptional sphere of index zero.
Write \(B=lH-\sum b_j E_j\). Intersections with the fixed exceptional
spheres give \(b_j\geq0\). Therefore
\[
 \sum b_j=3l-1,\qquad \sum b_j^2=l^2+1,\qquad
 l\geq1,\qquad A\cdot B=(d-6)l+2 .
\]
This last number is nonnegative. Indeed, for \(d=5,4,3\) the bound
\((3l-1)^2\leq\delta(l^2+1)\) with \(\delta\leq6,3,1\) forces
\(l\leq2,1,0\), respectively. For \(d=1,2\) there are no such classes.
Each fixed exceptional sphere has \(A\cdot E_j=2\).

Let \(R\) be the weighted sum of the components of nonnegative square,
including all components of the original arrangement of classes \(eH\).
If the exceptional part \(A-R=\sum a_iB_i\) is nonempty, we have
\[
 2(\nu(A)-\nu(R))=\sum_i a_i(1+A\cdot B_i+R\cdot B_i)>0
\]
by the preceding estimate and positivity of intersections. Writing
\(R=\sum r_iR_i\) with distinct images, we obtain
\[
 \nu(R)=\sum_i r_i\nu(R_i)+\sum_i\binom{r_i}{2}R_i^2
             +\sum_{i<j}r_ir_j R_i\cdot R_j .
\]
All terms are nonnegative. Each component of the original arrangement
contributes \(\nu(eH)=N_e>0\) but no free index. If all components are free and have nonnegative square, then
two or more distinct images give a positive cross term by connectedness.
A single repeated image has positive square since
\(m>0\). For a single nonembedding, the adjunction inequality is
strict. Since \(\nu(A)=n\), this proves \eqref{eq:relative-blowup}.

\subsection{Counting upstairs and returning to the nodes}

We seek embedded representatives of \(A\) that avoid the nodes of
\(F\) and meet its smooth locus positively and transversely. All
these intersections may move. Straighten the crossings of the given
curves in common product patches away from the nodes of \(F\).
Prescribe the standard structure along \(F\) in these patches and
at its nodes, where the branches are coordinate axes. Elsewhere use
the tangent and normal splittings and extend by metrics. Since
intersections are isolated, every free simple image has an injective
patch off \(F\).

Choose \(n\) auxiliary points off \(F\) and use the count of
Section~\ref{subsec:relative-invariance} in each isotopy class subject
to these open conditions. It suffices to test connected cycles, since
unmarked limits have connected support. Vary the structure off \(F\).
For every subtuple, consider also the two problems obtained by imposing
either one tangency to a smooth sheet of \(F\) or incidence at one of
its nodes. Each extra condition costs one in
Lemma~\ref{lem:relative-jets}. The problem without marks gives
\(\lambda_i\geq0\) even over an interval.

Assign the auxiliary points to free images. The bound
\eqref{eq:relative-blowup} excludes all possibilities except a single
free embedding, and the two extra conditions exclude both ways in
which it could fail our open conditions. General position gives paths
between the ordered point lists off \(F\). With area \(\omega(A)\)
and genus \(h\) fixed, the compactness and endpoint perturbation
argument of Lemma~\ref{lem:relative-invariance} now applies. Embedded
limits again account for the entire genus, and small graph isotopies
preserve the open conditions. Thus the parity is invariant.

We next adapt the data to one of the proper transforms \(C\), as in
Section~\ref{subsec:relative-tube}, with empty prescribed divisor.
The tube meets \(F\) only in the product patches. The identity
\(m-(2h-2)=c>0\) gives vanishing first cohomology and \(n\)
independent evaluations on the normal line at points off \(F\).
A component in \(\overline U\) exhausts the area and is the graph
of a section. Only \(C\) passes through the entire list. The other
free images meet \(V=X\setminus(\overline U\cup F)\), where we impose
the same generic conditions.

For the exterior moduli space \(M\), intersection numbers again
settle the genus zero case. Otherwise, use \(Y=\Sym^m C\),
\(\Lambda=Q+\Sym^{h-1}C\). The contour integral and normal
evaluation calculations of Section~\ref{subsec:relative-lift} are local,
and Lemma~\ref{lem:relative-lift} uses only equality of classes, area
and \(H_3(X;\Z)=0\) on this target.

There are three sources of limiting divisors for sequences escaping
compact sets. Graphs give \(|L|\). For each type in
\eqref{eq:relative-blowup}, take the product of the unmarked moduli
spaces of free simple curves meeting \(V\). Sum their weighted divisors
and add the constant contributions from fixed images. Connectedness
was used only to select the types, so the numerical bound holds on
the entire unrestricted product. The remaining possibility is a single
free embedding with an extra tangency or incidence at a node of the
fixed arrangement. In this case use the corresponding marked space.
By the choice of points and the conditions on subtuples, tangencies
and nodes, all these sources have dimension at most \(2n-2\) and
miss \(\Lambda\). Thus the homotopy on the period covering in
Section~\ref{subsec:relative-parity} gives an even exterior count.
Adding the contribution of \(C\) and comparing the two adapted counts
proves connectivity on the blowup.

We must still recover a path of nodal curves in the plane. Undo the
local normalizations at the endpoints on the blowup, so the two
curves again coincide with fiber disks near the exceptional spheres.
Each intermediate curve meets each such sphere in two distinct
positive transverse points. Label these points over the interval
and use moving unitary frames to obtain smooth local bundle
coordinates along them. The sheets are graphs
\(z=p_t+f_t(w)\) over a fiber coordinate with \(f_t(0)=0\).
After normalizing the two area scales at the center we have
\(1+\det df_t(0)>0\). On a sufficiently small common disk we retain
a uniform positive lower bound on the area density computed with
the constant form at the center.
Apply the slow cutoff of Section~\ref{subsec:relative-local} to \(f_t\).
Along these graphs the actual form differs from its value at the center
by \(O(|w|)\). Since the graph derivatives are uniformly bounded,
shrinking the disk preserves symplecticity. Compactness
and transversality give disjoint patches avoiding other sheets and
\(D\). The endpoints are unchanged since they are already fiber disks
on smaller patches.

Use the radial identification above and fill the two resulting line
annuli by the corresponding complex line disks inside each excised ball.
Their directions are distinct, giving just one positive node at the
center. By making the sheets coincide with fiber disks on a common
neighborhood, we avoid any question of regularity for the blowdown
of a general graph. The domains obtained by cutting along a circle
bundle and gluing the two disks along the radial collars form a smooth
bundle over the interval. Trivialize it by a lifting vector field
tangent to the seams. This keeps the two preimages of each node
separate. Reversing the local changes and
center motions, with \(D\) fixed, gives the first assertion of
Theorem~\ref{thm:relative-bounded}.

For the second assertion we induct on the number of components,
starting with the empty arrangement. Make both arrangements orthogonal
and omit the last component of each. Isotope the matched subarrangements,
make the path orthogonal, and realize it by the ambient transport
above, carrying the omitted component along. The two subarrangements
now agree, so the first assertion joins the remaining components
while keeping the common subarrangement fixed. Undo the endpoint
changes. Algebraic examples
are obtained independently by the line smoothing in
Section~\ref{subsec:planerecovery}. Smoothing a spanning tree joins the
normalizations, and independent smoothing of further nodes leaves the
desired number of self-nodes. General projective motions of the resulting
components give transverse mutual intersections away from every old
node. This concludes the second proof.

\section{Positive contacts and common germs}\label{sec:contacts}

At a prescribed multiple point the local index still makes sense
and is stable even if the graph is flat. We can therefore ask for
an isotopy through arbitrary smooth tangencies of that index. Keeping
the entire germ \emph{stationary} raises a further difficulty. Even
when the initial and final germs agree, the graphs can wind around
the fixed curve during the isotopy. When the relevant normal
derivatives can be varied independently, we will insert algebraic
loops to cancel these windings.

\begin{theorem}\label{thm:contacts}
Let \(D\) be a smooth embedded symplectic curve of degree \(r\), and let
\(P=\sum a_i p_i\) have distinct support points on \(D\) and positive
multiplicities, with \(b=\sum a_i\leq rd\) and \(b<3d\).
There exist smooth embedded degree-\(d\) symplectic curves meeting \(D\)
at the \(p_i\) with positive transverse crossings for \(a_i=1\) and
isolated local intersection index \(a_i\) for \(a_i\geq2\), with all
remaining \(rd-b\) crossings positive transverse. Any two are isotopic
with these conditions, fixing \(D\) and the marks and allowing the
remaining crossings to move. One may keep the initial parameterization
at time zero and the preimages of the marks throughout. If both ends
have regular order at the multiple contacts, this property can be kept
throughout.

For complex \(D\) any smooth algebraic solution may serve as endpoint.
If \(r=1,2\), the entire divisor can be prescribed and for complex \(D\)
a smooth algebraic solution always exists.

Suppose \(b=rd\) and the two given curves agree near \(D\). There is
a Hamiltonian isotopy on images supported in a compact subset of the
complement if all contacts are simple, if \(d>r\), or if \(d=r\)
and there is only one multiple contact.
\end{theorem}

The compact support conclusion covers every full prescription on a
line. We make no such claim for a line tangent to a conic or for a
conic meeting a fixed conic in two double contacts. For a full simple
divisor in higher degree, see Theorem~\ref{thm:relative}.

\subsection{Smooth graphs of a given index}

To apply Proposition~\ref{prop:relative-regular}, we need to replace
each multiple contact by one of regular order while fixing the outer collar
of the local graph. In the original product chart with \(D\)
horizontal, let \(w=f(z)\) be the given sheet and \(w=g(z)\) the
desired germ corresponding to \eqref{eq:relative-model}. Since the
indices agree, \(g/f\) has winding zero on a small punctured disk
and admits a smooth logarithm \(L\). Take a radial cutoff \(\chi\)
equal to one on the disk of radius
\(R/8\) and zero outside radius \(R/4\), and set
\[
 H_t=f\exp(t\chi L).
\]
This interpolation never vanishes on the punctured disk, and
\(|H_t|\leq\max(|f|,|g|)=O(|z|^2)\). The problem is that the
derivatives of \(H_t\) may be unbounded. Before extending the family
across zero, we damp it on successively smaller annuli.

Choose a smooth radial partition of unity on \(0<|z|\leq R\), of bounded
overlap on annuli of scales \(R2^{-j}\), \(j\geq0\), with derivatives
of order \(k\) bounded by \(C_k(R2^{-j})^{-k}\). Include a one-sided
outer piece. Form a weighted sum \(\beta\) of the pieces, with
positive constant weights at most one. At the rim use weight one
on pieces supported where \(\chi=0\). On each remaining piece choose
the weight small enough that the weighted piece multiplied by \(H_t\)
has all mixed derivatives through order \(j+1\) bounded by
\(\epsilon 2^{-j^2}\). This is possible by compactness on the product
of each annulus with a slightly enlarged parameter interval. Thus
\(\beta H_t\) extends smoothly and flatly at zero, jointly in \(z,t\).
By bounded overlap its spatial derivative is uniformly small, provided
we take \(R\) small on the outer pieces where \(H_t=f\). Also
\(\sup_s s|\beta'(s)|\) is bounded independently of the weights.

Scale \(f\) to \(\beta f\), follow \(\beta H_t\), then restore the
factor to one on a smaller disk by a cutoff supported where \(\chi=1\).
Near zero this last interpolation joins a flat graph to a smooth
multiple of \(g\). The \(O(1/|z|)\) cutoff
derivatives are absorbed by the quadratic bounds on \(f,g\).
The first derivatives thus stay small enough to keep the graphs
symplectic. The positive rescalings away from zero preserve the
local index and introduce no extra crossings. Flatten time at the joins.
The isotopy assertion now follows from the regular case, with the same
argument for the marked points on the source.

\subsection{Constructing a pair}\label{subsec:relative-existence}

For existence we first construct a pair of algebraic curves, allowing
the contact points to vary. We then move the pair to match the
prescribed curve and marks.

Put \(a=\min(r,d)\), \(\ell=\max(r,d)\), and take a smooth algebraic
curve \(B\) of degree \(a\) and genus \(g\). For distinct \(x_i\in B\)
put \(P_B=\sum a_i x_i\). In genus zero, add distinct points away from
the marks to complete this divisor to a member of
\(|\mathcal O_B(\ell)|\). For \(g>0\) we have \(a\geq3\) and
\[
 M=\mathcal O_B(\ell)(-P_B),\qquad
 \deg M=a\ell-b\geq a(a-3)+1=2g-1 .
\]
For \(a=d\) use \(b\leq3a-1\), and for \(a=r\) use \(b\leq3\ell-1\)
and \((a-3)\ell\geq(a-3)a\).

In degree at least \(2g\), duality shows there are no base points.
In degree \(2g-1\), Riemann--Roch shows that \(x\) is a base point
precisely when \(M\simeq K_B(x)\). We can choose the \(x_i\) so that
none is a base point. Indeed, each forbidden equality for \(x=x_i\)
defines a proper locus, since varying \(x_i\) varies its Abel class
multiplied by \(a_i+1\) nontrivially. If \(M\simeq K_B(x)\) for
another \(x\), equality of dimensions identifies the linear system
with \(x+|K_B|\). The canonical system is base point free, including
the trivial system in genus one. Thus a general
section has only simple residual zeros and misses the marked points.
Multiplication by the prescribed factor gives exactly the required
orders.

Lift the section to a plane equation of degree \(\ell\) as in
Corollary~\ref{cor:relative-alg}. The variations \(F_B H\) span the
values off \(B\) and the normal derivative at each multiple mark
separately. Avoiding finitely many hyperplanes and applying
transversality off \(B\) makes the second curve smooth. For a fixed
complex line or conic with \(d\geq r\), this construction works
directly with the prescribed points on that rational curve. For
\(d=1,r=2\), complete the list if necessary and take the appropriate
secant or tangent line.

In the general case carry the degree-\(r\) curve of the pair onto
the given \(D\) by Theorem~\ref{thm:plane} and
Lemma~\ref{lem:relative-Ham}. Transport the marked points to their
specified positions on \(D\) by Hamiltonians as in
Section~\ref{subsec:relative-trace}. This preserves the contact data
and proves existence.

\subsection{Making the germs stationary}\label{subsec:relative-germs}

Suppose the entire divisor is prescribed and the germs agree. Then
\(r\leq2\). Theorem~\ref{thm:relative} settles the case of simple
intersections. Make a common Hamiltonian change of coordinates so
that \(D\) is a complex line or conic. Near a multiple contact,
choose holomorphic coordinates with \(D\) horizontal and the form
standard at the center. By tangency and compactness we can write the
sheets along the isotopy as graphs \(w=f_t(z)\) on a common disk,
with \(f_0=f_1=f\) on a smaller disk. For fixed small \(z\neq0\),
the winding of the loop \(f_t(z)\) is independent of \(z\) and
additive under concatenation.

Under the stated degree and contact hypotheses we can change these
integers one at a time. Join the initial curve
to a smooth algebraic solution, insert loops there and return along
the reverse path. The contributions of the two connecting paths to
the winding cancel at any sufficiently small fixed \(z\).

In the family \(G+F_D H\) with fixed nonzero restriction to \(D\),
smoothness at a multiple mark \(p_i\) is equivalent to nonvanishing
of the normal derivative \(L_i(H)\), a nonconstant affine functional
for \(d\geq r\). The resulting zero hyperplanes are pairwise distinct
for \(d>r\) by separation of points. When \(d=r\) we use this only
for one multiple mark.

Choose a parameter on one such hyperplane and off all the others.
Take the complex line joining it to a parameter for a smooth curve.
The discriminant restricts to a nonzero polynomial on that line, so
we can take a based meridian around the chosen parameter avoiding
every singular member. The selected derivative winds once along this
meridian, and all the others have winding zero.

Since the restriction is fixed, the leading graph coefficient is a
fixed nonzero number divided by \(L_i(H)\). Compactness of the loop
ensures that at small radius the higher terms do not alter the
winding. Thus we obtain either sign in the chosen coordinate by
taking the meridian or its reverse, even if the center of the meridian
represents a curve with further singularities. Composing these loops
cancels the winding in time at every multiple mark.

On a small compact annulus the ratio \(f_t(z)/f(z)\) now has a smooth
logarithm starting and ending at zero. Indeed, its winding around the
annulus vanishes because the local indices agree, and its winding in
time has just been canceled. Interpolate across the annulus using
\[
 f(z)\exp\!\left(\chi(|z|)\log(f_t(z)/f(z))\right)
\]
with \(\chi=0\) near the inner boundary and \(\chi=1\) near the outer
one. After fixing this annulus, multiply by a sufficiently small
positive constant there to control the first derivatives. Restore the
factor to one on adjacent annuli where the graph is already \(f\) or
\(f_t\). Scalar derivatives there are \(O(1/|z|)\), uniformly in the
small constant. The graphs have uniform quadratic bounds and first
derivatives \(O(|z|)\), so the resulting sheets are symplectic on
sufficiently small patches. No zeros occur off the origin and the inner
germ stays fixed. At both ends join the same rescaled graph back to
\(f\) by scalar interpolation. At simple crossings use the two
disjoint cutoffs from Section~\ref{subsec:relative-trace} in symplectic
product charts. All these changes take place on disjoint patches.
Since there are no other intersections, compactness gives a common
stationary neighborhood of \(D\). Lemma~\ref{lem:relative-Ham} now
gives the required compact support, completing the proof of
Theorem~\ref{thm:contacts}.

\section{Capping a transverse link at a line}\label{sec:relative-ball}

A full contact divisor on a line determines a family of transverse
links. The connection between the transverse \(T(d,d)\) problem and
adding a line in the plane is described in
\cite[Problem~4.104, Remark~2]{Kirby}. We allow arbitrary contact
multiplicities and keep the given boundary fixed in the round ball.
The difficulty in passing back to the ball is that even a projective
isotopy stationary near infinity may move the sphere
where we attached the caps.

For a partition \(d=m_1+\cdots+m_k\), choose \(k\) different Hopf fibers
in \(S^3\). Retain each fiber for which \(m_i=1\). For a part
\(m=m_i\geq2\), use unitary coordinates taking its fiber to the second
coordinate circle and replace it by
\[
 \theta\longmapsto
 \frac{(\epsilon_i e^{i(m-1)\theta},e^{im\theta})}
      {\sqrt{1+\epsilon_i^2}} .
\]
Choose the radii positive and small enough that the replacements lie
in disjoint fiber neighborhoods. Let \(L\) be any link positively
transversely isotopic to the resulting link. A filling is a compact
properly embedded symplectic surface in the closed standard unit ball,
transverse to the boundary sphere, with oriented boundary \(L\).

\begin{theorem}\label{thm:relative-cap}
Such fillings exist. Each is connected of genus \((d-1)(d-2)/2\)
with \(k\) boundary components. Any two are symplectically isotopic
with the boundary fixed pointwise after parameterization. If their
germs agree along \(L\), the path can be stationary on a collar and
realized on images by a compactly supported Hamiltonian isotopy of
the open ball.
\end{theorem}

The partition into ones gives the positive transverse \(T(d,d)\),
as one sees by spacing the points of the Hopf base equally along
the equator. A single part \(d\geq2\) gives the standard positive
transverse \(T(d-1,d)\), since the frequencies are coprime and
varying the ratio of radii is a transverse isotopy. These descriptions
specify transverse classes. Theorem~\ref{thm:links} will treat the
more general algebraic link problem by a different method.

\subsection{Collars and rates of motion}\label{subsec:relative-collar}
To attach a cap we let the link vary with the radius. We need to
know how fast it can move while sweeping out a symplectic annulus.

Let \(u=\log r\) for Euclidean radius \(r\), and let \(\alpha\) be
the restriction of the standard radial primitive to the unit sphere.
The form is \(d(e^{2u}\alpha)\). Given a smooth family of positively
transverse links \(\Lambda_v(\theta)\), place the link
\(\Lambda_{\phi(u)}\) at level \(u\). Evaluating the form on the
ordered radial and angular directions gives, after division by
\(e^{2u}\), the symplecticity condition
\begin{equation}\label{eq:relative-speed}
 2\alpha(\partial_\theta\Lambda)
 +\phi'(u)d\alpha(\partial_v\Lambda,\partial_\theta\Lambda)>0,
 \qquad v=\phi(u).
\end{equation}
Only the velocity modulo the link tangent matters. A compact transverse
isotopy therefore gives a symplectic annulus if we traverse it slowly
enough in log radius, with constant collars at both ends if desired.
If the original path is already symplectic at speed one, the expression
is strictly positive at speeds zero and one. Since it is affine in
the speed, on any compact parameter subinterval there is a uniform
interval \([-\eta,1+\eta]\) of allowed speeds with \(\eta>0\).

By transversality every filling has a short such collar with \(v=u\leq0\).
Replace \(v\) by \(u\chi(|u|)\), where \(\chi\) is zero near zero, one
near the inner rim, nondecreasing and \(0\leq s\chi'(s)\leq\eta\).
A long transition in \(\log s\) suffices. Linear interpolation of the
parameters keeps the speeds in \([0,1+\eta]\). This gives a symplectic
isotopy relative to the boundary that makes the collar radial, so it
coincides with the cone on the link. To make the collar radial near
an interior level \(u_0\), use \(u_0+(u-u_0)\chi(|u-u_0|)\) instead,
fixing both ends of the collar.

\subsection{The projective disks}\label{subsec:relative-disks}

Rescale the projective form to line area \(\pi\), which changes neither
symplecticity nor the Hamiltonian group. With \(D\) the line at infinity,
\[
 \CP^2\setminus D\longrightarrow\mathring B^4,\qquad
 x\longmapsto x/\sqrt{1+|x|^2}
\]
is symplectic in the standard affine chart. It pulls the radial primitive
back to that primitive divided by \(1+|x|^2\), the affine primitive of
the rescaled form. At the direction \([0:1:0]\) take the disks
\[
 [z:1:z^m]\quad(m\geq2),\qquad [0:1:z]\quad(m=1),
\]
rotated by unitary transformations for the other directions. They
are smooth at \(D\) with the indicated orders. For \(m\geq2\) the
affine point is \((z^{1-m},z^{-m})\), so \(z=s e^{-i\theta}\) gives
the specified angular link with \(\epsilon=s\) at ball radius
\[
 R(s)=\sqrt{\frac{1+s^2}{1+s^2+s^{2m}}}.
\]
The radius increases to one as \(s\) decreases to zero. This gives
the stated positive angular orientation for the annulus, and the
simple disks give constant angular links. Near radius one the annuli
are disjoint and symplectic at speed one in log ball radius.

To attach these annuli to a filling, choose a common logarithmic
level \(u_0<0\) sufficiently near zero. Connect \(L\) to the angular
link at that level by a compact transverse isotopy, adjusting the
small radii within the disjoint neighborhoods. Run the isotopy slowly
in log radius, with constant collars. To join it smoothly to the
projective annuli, choose \(u_2<u_0<u_1<0\) and a smooth \(\phi\)
equal to \(u_0\) up to \(u_2\) and to \(u\) from \(u_1\) on, with
\(0\leq\phi'\leq1\).
For this, choose a derivative between zero and one with integral
\(u_1-u_0\) over \([u_2,u_1]\), constant near both ends. Finish the
slow isotopy by \(u_2\) and use the angular links of the projective
annuli at \(\phi(u)\) thereafter. Equation~\eqref{eq:relative-speed}
guarantees positivity. Shrinking the initial filling by a positive
dilation gives as much room in log radius as needed.

We have constructed a common cap from radius \(r_0\) to \(D\), radial
over \(L\) near its start, with one disk per component. Make the
collar of a filling radial, dilate to \(r_0\) and attach the cap.
Each component of the resulting closed symplectic surface has
positive degree by area. Two such components cannot be disjoint by the
intersection form, so the capped surface and hence the filling are
connected. The capped surface has degree \(d\) by intersection
with \(D\). Capping the boundary circles separately preserves genus, so adjunction gives
the asserted value.

Conversely Theorem~\ref{thm:contacts} supplies a smooth algebraic
curve with these contacts at the chosen points of the line. Put
its disks into the displayed models by symplectic isotopies. In
\([z:1:w]\) a multiple contact is \(w=c z^m+O(|z|^{m+1})\) with
\(c\ne0\). Remove the remainder and join \(c\) to one in \(\C^\times\)
with the local cutoffs of Section~\ref{subsec:relative-local}. At a
simple contact flatten the graph over the transverse direction by
the slow cutoff there. The form is standard up to scale at the center
in these coordinates and differs from that value by \(O(\text{radius})\).
On smaller disks the strict positivity bounds absorb this error.
Truncate at a common ball level, make the collars radial, dilate and
attach a slow reverse transverse isotopy to \(L\). This proves existence.

\subsection{Returning to the given boundary}\label{subsec:relative-return}

Take two fillings with radial collars. By the common-germ conclusion
of Theorem~\ref{thm:contacts} for a line, their capped curves are
isotopic by a path stationary in a common neighborhood of \(D\).
By compactness the curves therefore agree with the cap at all
sufficiently large radii. We can truncate the path there, but we
must then recover the original boundary link.

Measure log radius relative to \(r_0\), and write \(\Lambda_v\),
\(0\leq v<S=\log(1/r_0)\), for the angular links of the common cap.
They are constant at \(L\) near zero. Choose \(0<v_*<v_1<S\) so
that the path agrees with the cap from a short collar below \(v_*\)
onwards. Truncate the path at \(v_*\).

We extend the truncated surfaces by following the angular links of
the cap a little farther, then traversing them slowly in reverse.
Use the speed bound \eqref{eq:relative-speed} on the compact interval
\([0,v_1]\). Choose a smooth map \(\psi:[0,M]\to[0,v_1]\) equal to \(u\)
through a neighborhood of \(v_*\), slowing to a stop before \(v_1\),
then returning slowly to zero and constant there near \(M\), with
\(-\eta\leq\psi'\leq1\). For this it suffices to take the first
deceleration interval short and \(M\) large. Extend each truncated
surface by \(\Lambda_{\psi(u)}\) for \(v_*\leq u\leq M\). The
stationary collar gives a smooth join. The annulus may extend outside
the original ball in Euclidean space. Dilate the whole family by
\((r_0e^M)^{-1}\) to the unit ball.

At each endpoint the entire shell \(0\leq u\leq M\) is now given by
\(\Lambda_{\psi(u)}\), since up to \(v_*\) it came from the original
cap. Replace it by \(\Lambda_{t\psi(u)}\) for \(t\) decreasing from
one to zero, fixing the scaled inner filling. The speeds \(t\psi'\)
remain admissible at every visited parameter, and both joins stay
radial at \(L\). Now the shell is a radial product. Expand the inner
filling from radius \(e^{-M}\) back to one, shortening the product
accordingly. The original radial collar makes this smooth even when
the added shell disappears and supplies a uniform stationary collar
at the unit sphere.

For general fillings, first make the boundary collar radial and
undo the change at the other endpoint. To continue a given initial
parameterization with the boundary fixed pointwise, cancel the
tangential boundary velocities by a source isotopy extended over a
collar.

If the germs agree but are nonradial, make the common collar radial
on both sides of an interior level, away from the boundary. Cut there
and rescale to apply the radial case to the transverse link at that
level. Keep the common outer shell fixed and undo the collar change.
The resulting path is stationary near the original sphere, so
Lemma~\ref{lem:relative-Ham} gives the compactly supported Hamiltonian
realization. This proves Theorem~\ref{thm:relative-cap}.

%% file: affine.tex
\section{Braiding a symplectic surface with its end fixed}\label{sec:ruling}

The projection of a symplectic surface onto a complex line can
reverse orientation. To braid the surface, we first replace the
parallel lines by a ruling. Wherever a fiber meets the part of the
surface we wish to braid, we arrange that both are holomorphic for
the same almost complex structure. We then straighten the ruling.
For the classification, we also need to follow the projection
through an arbitrary symplectic isotopy while keeping the
singularities in distinct fibers.

This use of pseudoholomorphic curves is related to the braiding
argument of Boileau and Orevkov \cite[Definition~1 and Theorem~2]{BO}.
For embedded symplectic surfaces with positive transverse boundary
in a pseudoconvex ball, they obtain quasipositivity using an ambient
diffeomorphism to a rounded bidisk. Here we work with the Euclidean
form, prescribe the end, and allow positive nodes. In the round ball
we will need both the construction for a single surface and its
extension to families.

\subsection{The end and the braid group}

We use coordinates $(z,w)$ on $\C^2$ with the standard complex
structure $I$ and the form $\omega_0=\omega_z+\omega_w$, the
sum of the two Euclidean area forms. Let $b(\theta)$ be a smooth
loop in the space $U_d$ of $d\ge1$ distinct unordered points
of $\C$. Its local sheets $b_j$ may be permuted after one turn.
Consider the cone
\[
 z=re^{i\theta},\qquad w=r b_j(\theta)=z h_j(\theta),\qquad
 h_j(\theta)=e^{-i\theta}b_j(\theta).
\]
We assume
\begin{equation}\label{eq:affine-cone}
  1+\operatorname{Im}(\overline b_j b_j')>0,\qquad
  \max_{j,\theta}|h_j'|<1/10 .
\end{equation}
Multiplying the first expression by $r$ gives the area on the ordered
radial and angular vectors. Its sign is also the contact sign on the
round link. Under a constant positive contraction in $w$ this
expression varies affinely with the square of the scale, so it stays
positive. The same contraction can make the second bound arbitrarily
small.

We consider proper symplectic immersions of oriented surfaces
\emph{without boundary}, embedded except at finitely many ordinary
positive transverse double points, and equal outside a compact set
to this cone with no further sheets. The projection onto $z$ is then
proper on the surface. Exactness excludes closed components.
Isotopies start at the given map, allow a final reparameterization,
and preserve these conditions and the number of nodes. They fix the
end outside a single compact set, with common product coordinates on a
smaller end collar. All statements about the source refer to the
normalization, on which the two preimages of a node are distinct.

We call such a surface \emph{braided} if its projection onto $z$ is an
oriented degree-$d$ branched covering on the normalization with only
simple branch points, both sheets at each node are unbranched, and the
branch and node values are all distinct. We require the exceptional
sheets to have holomorphic local models $w^2=z$ and $w^2=z^2$,
respectively, in centered holomorphic coordinates respecting the
projection. The other sheets need only be smooth. On the regular
graphs $w=f(z)$, including the end, our additional \emph{slope bound}
is the uniform estimate
\begin{equation}\label{eq:affine-slope}
                         \sup |f_{\bar z}|<1/4.
\end{equation}
This suffices for symplecticity, since the graph area density is
$1+|f_z|^2-|f_{\bar z}|^2$ and the branch disks are complex. The
holomorphic derivative can be unbounded near a branch value.

Choose a point $z_*$ on a large outer base circle. To
define $B_d$ we use the configuration in the fiber over $z_*$
as the base point for the fundamental group of $U_d$. In a product
we traverse the loops in the order written. To specify Artin
generators we choose a path from a standard real row to this
configuration. Numbering the points alone would
leave the path undetermined.
We use the positive generator $\sigma_j$ exchanging neighbors $j,j+1$
by a counterclockwise half turn and call any conjugate a \emph{positive
half twist}. The Artin relations for geometric braids are recalled in
\cite[\S1]{MoritaBraid}. When we increase the outer radius on the
cone, we identify configurations by common radial scaling.

Choose arcs from $z_*$ to the exceptional values, disjoint except at
$z_*$. Order the associated positive meridians so that their product
is the outer circle. Following the $d$ points in the fibers along
these meridians factors the outer braid $\beta$, represented up to
radial scaling by the loop of the $b_j$. A branch contributes a
positive half twist and a node its square. Changing the arcs acts
by Hurwitz moves
\begin{equation}\label{eq:affine-exchange}
                      (a,b)\longleftrightarrow(aba^{-1},a).
\end{equation}
Indeed, cutting the disk along the arcs shows that a boundary-fixed
orientation-preserving diffeomorphism, allowed to permute the interior
points, takes one such system to another. Adjacent exchanges generate
the punctured disk mapping class group and act on the meridians by
\eqref{eq:affine-exchange}. Changing the fiber identification
conjugates all factors together \cite[\S4]{Auroux}. We retain the
\emph{based} Hurwitz orbit, with no quotient by simultaneous conjugation.

\begin{theorem}[Braiding and invariance]\label{thm:ruling}
Fix a cone satisfying \eqref{eq:affine-cone}.
\begin{enumerate}
\item Every immersion as above is symplectically isotopic with its end
fixed to a braided surface satisfying \eqref{eq:affine-slope}.
\item Two such braided surfaces joined by a symplectic isotopy with
fixed end have the same based Hurwitz orbit, using the same geometric
identification at $z_*$.
\end{enumerate}
\end{theorem}

Both assertions begin with the same construction of a ruling, for
a single surface or for a whole isotopy. For (ii) it then suffices to
follow the meridians through the family of rulings. For (i) we move
the surface with the ruling until the fibers are vertical. The
surface may lose symplecticity along the way. We recover a symplectic
path by adding area from the base and applying Moser's argument
with control at infinity.

\subsection{A tame structure along the sheets}

Choose $R_0$ large enough that the given surfaces agree with the cone
on $|z|\ge R_0-3$. The part over $|z|\le R_0+2$ is uniformly compact.
We construct $\omega_0$-tame structures $J$ making the sheets
holomorphic over $|z|\le R_0+1$ and the vertical fibers holomorphic
over $|z|\ge R_0$. They equal $I$ outside a common compact set. For an
isotopy we choose them smoothly in time, with every vertical fiber
holomorphic at both braided endpoints of (ii).

On the cone we have $f_{\bar z}=ie^{2i\theta}h'_j/2$. Here and at
the braided endpoints we use the structure given by
\begin{equation}\label{eq:affine-J}
 T^{0,1}_J=\operatorname{span}_{\C}
 \{\partial_{\bar w},\ \partial_{\bar z}+B(z,w)\partial_w\},
 \qquad B(z,f(z))=f_{\bar z}.
\end{equation}
The graph tangent is invariant. In real notation $J(v,u)=(iv,
iu-2iB\bar v)$, so the mixed term in the taming inequality has
absolute value at most $2|B||v||u|$. We extend $B$ with $|B|<1$ in
tubes around the separated graphs, setting it to zero near the
holomorphic branch and node points. We cut it off beyond the required
portion of the cone and outside a compact set, making the
prescriptions agree on the common end strip. All these structures
preserve the vertical planes.

At a general node we need to preserve two planes at once. Write
$U$ for the first tangent plane and put $V=U^{\omega_0}$. The second
plane is the graph of $F:V\to U$. The positive intersection sign
gives $1+\det F>0$ in symplectic bases. We take
\[
 J=\begin{pmatrix} j_1&Fj_2-j_1F\\0&j_2\end{pmatrix},
 \qquad g_i=\omega_i(\,\cdot\,,j_i\,\cdot\,),
\]
where $\omega_i$ are the two restrictions and the $j_i$ are positive
complex structures. In unitary coordinates write $F(v)=a v+b\bar v$.
The mixed term has maximum absolute value $2|b|$ on pairs of unit
vectors and attains either sign. Tameness is therefore equivalent
to $|b|<1$, or
\begin{equation}\label{eq:affine-trace}
 \operatorname{tr}(g_2^{-1}F^Tg_1 F)<4+2\det F .
\end{equation}
For positive determinant we make $F$ complex linear. For negative
determinant we make it antilinear, with $|b|=\sqrt{-\det F}<1$.
In rank one a symplectic rescaling makes its norm small. In rank
zero the inequality is automatic.

These choices persist locally along a path by openness. To interpolate
between two pairs of determinant-one metrics, use on each plane
\[
 g(s)=g(0)^{1/2}
 \bigl(g(0)^{-1/2}g(1)g(0)^{-1/2}\bigr)^s g(0)^{1/2}.
\]
Choose bases orthonormal at zero that diagonalize the respective
endpoint metrics. In these bases the trace in
\eqref{eq:affine-trace} is a sum of exponentials of real linear
functions of $s$ with nonnegative coefficients. Convexity preserves
the bound, so we can interpolate on successive intervals to obtain
smooth choices with prescribed endpoints.

Choose small disjoint disks in the source around the two preimages
of each node and follow them along the path. Adding the two local
parameterizations and subtracting their common value gives a chart
that straightens both disks, by the inverse function theorem.
Push forward constant structures on the two parameter disks that
induce the chosen structure at the crossing. The result remains
tame on a small neighborhood. At a braided endpoint we choose
holomorphic disk parameterizations so that the extension agrees
with $I$ on a smaller ball, and continue them smoothly along the
interval. Here and below we may take the original path to be
constant near its endpoints.

It remains to extend the structures over the embedded sheets.
On such a sheet use the symplectic orthogonal splitting to choose
a compatible reference structure preserving its tangent plane.
Relative to this reference the $(0,1)$ spaces of tame structures
are graphs of strict contractions from the $(0,1)$ to the $(1,0)$
space. Indeed, the Hermitian form $i\omega_0(\cdot,\overline{\cdot})$
has opposite signs on the two summands. Definiteness on the graph
with the reference sign is precisely tameness and separates the
graph from its conjugate. Preserving the tangent plane imposes
the linear condition that its $(0,1)$ line map into its $(1,0)$
line. A smooth reference structure is obtained
by polar decomposition on the summands. In this convex chart we
extend the collar and endpoint data slightly in moving frames and
interpolate with zero, keeping the data fixed on smaller nodal
neighborhoods and on the end strip. Off the sheets we use the graph
chart of $I$. We extend by retraction from tubes and use a partition
of unity to combine this extension with those already given at the
nodes, on the strip and at the endpoint times. Outside a common
compact set we may take the extension to be zero in this chart.

\subsection{The ruling and its local degrees}

We compactify the two coordinate planes to spheres of the same
total area $A$, leaving the surface itself in the affine chart.
On each sphere choose a smooth positive area form that agrees with
Euclidean area on a large disk. The product of the two disks should
contain in its interior both the region where $J$ differs from $I$
and the sheets over $|z|\le R_0+2$. The product form then tames $J$.

The $J$-holomorphic spheres in $F=[\{\mathrm{pt}\}\times S^2]$ form a
smooth ruling. In fact every positive spherical area is at least $A$,
so a sphere in $F$ cannot split or be multiply covered. Since
$F^2=0$ and $c_1F=2$, adjunction gives embeddedness
\cite[preprint, Proposition~2.5]{McDuff}. Distinct spheres are
disjoint by positivity of intersections \cite[Theorem~2.88]{Wendl}.
The normal bundle is a line bundle of degree zero over the sphere,
so the normal Cauchy--Riemann operator has real index two. By scalar
similarity a nonzero kernel section could have only positive zeros
and hence has none. Thus point evaluation on the kernel is an
isomorphism and the operator is onto
\cite[Theorems~2.78, 3.17, 3.22 and~3.23]{Wendl}. Allowing one mark
to move accounts for the tangent directions as well.

To find a sphere through a prescribed point, continue from $I$
through tame structures. The regularity just proved gives openness,
and compactness gives closedness by
\cite[Definition~1.6 and Theorem~1.1]{ISCompact} applied to unmarked
spheres. The target is compact, the structures converge uniformly
along a convergent parameter subsequence, the area is
bounded by uniform tameness, and there is no boundary. With a single
nonconstant sphere no stable tree of unmarked constant components
can remain. The limiting sphere contains the required point.
Disjointness gives uniqueness, and the regular local charts give
smooth dependence on points and parameters since normal evaluation
is invertible everywhere. For the parameterized regular theory see
\cite[\S\S4.3 and 4.5, in particular Theorem~4.5.1]{Wendl33}.

Label each leaf by its intersection with $w=\infty$, a holomorphic
section meeting it once transversely by intersection number one.
This gives a submersion $p$ to the $z$-sphere with $p(z,\infty)=z$.
The verticals over $|z|\ge R_0$, including infinity, are leaves.
Thus $p=z$ there and all other leaves stay over $|z|<R_0$. Removing
the point on the section gives the affine fibers, symplectic for
$\omega_0$ by tameness.

The quotient by the tangent plane of a leaf is a complex line. Its
orientation agrees with that of the base along the section at
infinity, hence everywhere by continuity. Thus the restriction of
$p$ to a sheet has nonnegative Jacobian. Where the Jacobian vanishes,
the tangent plane of the sheet is the positively oriented tangent
plane of the leaf. No interior leaf can coincide locally with a
sheet. Indeed, the set of points of local coincidence is open and
also closed in that affine leaf by properness,
finiteness of the local branches and isolation of intersections
of noncoincident holomorphic disks. It would follow that the
entire leaf lies on the surface. Yet the surface is bounded in
$w$ over $|z|<R_0$, whereas the leaf approaches its puncture. The
exterior verticals meet the cone transversely. Consequently the
restriction of $p$ to the surface is proper, with degree $d$ as
read on the exterior.

In a holomorphic coordinate $\zeta$ on the sheet write $v=p\circ u$
in an oriented base coordinate. The varying quotient structure gives
$v_{\bar\zeta}=a(\zeta)\overline{v_\zeta}$ with $|a|<1$. Hence
\[
 (1-|a|^2)(v_\zeta)_{\bar\zeta}
   =a_\zeta\overline{v_\zeta}
       +a\,\overline{a_\zeta}v_\zeta .
\]
Scalar similarity gives isolated zeros of $v_\zeta$ of finite order.
There are only finitely many, by compactness of the nonconical part
and exterior transversality. A positive real-linear coordinate change
on the base makes $a(0)=0$. Taylor expansion in the equation then
shows that the first nonconstant term is $c\zeta^k$, $c\ne0$.
Projection onto a normal disk identifies the local degree $k$ with
the intersection multiplicity with the leaf. For $k=2$ the zero of
$v_\zeta$ is transverse as a real map and persists smoothly under
small parameter changes.

\subsection{Separating the exceptional fibers}\label{subsec:affine-jets}

We now choose the structures so that all tangencies are simple,
none occurs at a node, and no two tangencies or nodes lie in one
fiber. We need these conditions throughout an interval, with the
vertical rulings at the two braided endpoints prescribed.

We vary the spheres while keeping the sheets fixed at each time.
The isolation of intersections gives us an open patch on each
interior leaf meeting a sheet, disjoint from the sheets but
arbitrarily close to the intersection. We can take the patch to
miss all marks, lie in $|z|<R_0$, and stay inside a fixed bounded
$w$-disk containing the relevant sheets in its interior. We allow
tame variations in this open region away from the closed trace of
the sheets in space and time, restricting to interior times in the
parameterized case.

We apply the jet test of Section~\ref{subsec:planejets} with these
support conditions. Choose a countable family of smooth localized
tensors whose span is dense for local tests in every required
finite norm. Vary the coefficients in a small Hilbert ball.
Rescale tensor $j$ to have $C^j$ norm at most $2^{-j}$ and include
a factor $t(1-t)$ for a path. Convergence in every finite norm
gives smooth variations flat along the excluded spatial trace.
We can still approximate arbitrary local tests at every interior
time. In $W^{l,p}$, with $p>2$ and $l\ge5$, the equation takes
values in $W^{l-1,p}$, and evaluation of the second jet at a moving
point is at least $C^1$.

On the free patch the anticommuting variations of $J$
give arbitrary equation tests because the sphere is embedded. The
equation component of any annihilator therefore vanishes on the
patch. Adjoint unique continuation confines its support to the
marks, and the cutoff monomial test bounds its order by $l-2$.
In a complex frame the principal part $\partial_{\bar\zeta}$ lets
us prescribe the equation jets through order $l-2$ inductively
using mixed derivatives, leaving pure $\zeta$ derivatives free.
Testing with cutoff polynomials at the distinct marks eliminates
the remaining multipliers. Since the map part is Fredholm, we
obtain split surjectivity after including the variations.

To remove sphere automorphisms, impose three auxiliary transverse
slice conditions at fixed distinct source points. Evaluation followed
by projection normal to these slices is an isomorphism on the six
real automorphism directions, since a holomorphic vector field that
vanishes at all three points is zero. Moving the event marks by
the inverse reparameterization gives zero variation normal to the
invariant constraints. Thus the unrestricted jet test applies on
the slice.

We compute the real codimensions with the marks free to move.
Incidence with a given node has codimension $4-2=2$, and contact
with a smooth sheet has codimension $2+2-2=2$, accounting for
incidence and tangency. Tangency at a given node adds two to the
codimension of incidence. Contact of multiplicity at least three
adds two to the codimension of simple tangency. To see the last
assertion, flatten the sheet to $y=0$ and take $J=I$ at the contact point in
these coordinates. In the sphere equation
$\bar\partial u=Q(u)\overline{\partial u}$ we have $Q(0)=0$.
The normal row vanishes on tangent inputs along the sheet. At
tangency we have $y=O(|\zeta|^2)$ and $dy=O(|\zeta|)$, so the normal
component of the right hand side is $O(|\zeta|^2)$. The quadratic
normal term is holomorphic and must
vanish for multiplicity at least three. The value and the first
and second pure normal derivatives thus give independent constraints
in triangular form.
These coordinates can vary with the contact point and time.

Since distinct marks give independent tests, every excluded event
has codimension at least four. The ruling contributes just two
parameters and time at most one. The projections to the perturbation
ball therefore have negative
Fredholm index, so $C^1$ suffices for Sard--Smale
\cite[Theorem~1.3]{Smale} in countably many charts. A common regular
parameter avoids them all, and elliptic regularity gives smooth
spheres. The required conditions already hold at the fixed endpoints.

\subsection{Following the meridians}

\begin{proof}[Proof of Theorem~\ref{thm:ruling}\textup{(ii)}]
On the compact product lift $-\partial_t p_t$ by a smooth right inverse
of $dp_t$ and integrate from the identity to obtain
\[
                              p_t F_t=p_0 .
\]
The flow fixes the horizontal section at infinity and the region over
$|z|\ge R_0$. It restricts to $\C^2$, and $p_0=p_1=z$. Thus the
surfaces $F_t^{-1}S_t$ project to the same base with simple branching
and separated exceptional values. Locally these values vary
smoothly, by transversality of $v_\zeta$ at each critical point
and by smooth motion of the two preimages of each node.
Compactness and the fixed end prevent any additional values from
entering the family. As we carry the meridians along with the
values, the configuration loops vary by based homotopies. Hence the
tuple stays constant.

At time one we must still compare $F_1^{-1}S_1$ with $S_1$. Write
$F_1^{-1}(z,w)=(z,H_z(w))$. Over any based regular loop $\lambda(s)$
apply
\[
               H_{(1-a)\lambda(s)+a z_*},\qquad 0\le a\le1,
\]
to the configurations of $S_1$ over $\lambda(s)$. Only the base
parameter of \(H_z\) moves to \(z_*\). The configurations
are still read over the regular loop. Since \(H_{z_*}=\id\), this
gives a based homotopy even if the parameter of \(H_z\) passes
through an exceptional value. Thus the terminal map preserves every
factor, and changing the final meridians gives precisely the
allowed Hurwitz moves.
\end{proof}

\subsection{Straightening the ruling}

For part (i) start with a single generic adapted structure and join
it to $I$ by scaling its contraction in the graph chart of $I$.
Since preservation of the vertical planes is a linear condition,
every exterior vertical remains holomorphic. The structures still
equal $I$ outside the same compact set, though they need no longer
preserve the surface. We now use the rulings $p_t$ and the lifts
$F_t$ to transport the original immersion \emph{forward} by $F_t$.
The moving part of the surface traces a compact set in the affine
chart because the flow on the compactification preserves the
sections at infinity. The projection on the normalization is
unchanged. Where the projected area vanishes, the transported tangent
plane is still the positively oriented tangent plane of the leaf.
The crossing signs also stay fixed. At the end we have $p_1=z$.

The exceptional sheets must next be made holomorphic. At a branch,
in the source coordinate used for the local degree calculation, the
transported disk has the form
\[
 z=z_0+A(\zeta^2)+O(|\zeta|^3),\qquad
 w=w_0+D(\zeta)+O(|\zeta|^2),
\]
where $A,D$ are orientation-preserving real-linear isomorphisms,
the latter by the vertical orientation at the center. On a small
disk we remove the remainders by interpolating to their cutoff
multiples. At radius $r=|\zeta|$ the resulting derivative errors of
orders $O(r^2)$ and $O(r)$ are small compared with the respective
least singular values, of orders $r$ and $1$. On a smaller disk we
damp the conjugate terms of $A,D$ to zero with a cutoff that varies
slowly in $\log r$ and is constant near the center. For a map
$a x+b\bar x$ the margin $|a|-|b|>0$ persists under damping. The
errors from differentiating the cutoff are bounded by a constant
times its logarithmic slope times $r$ and $1$, respectively. The
vertical map stays a positive
local diffeomorphism with the same simple boundary. By degree, every
point inside that boundary has one preimage and each point outside
has none. Openness prevents an interior point from mapping to the
boundary. The disk therefore remains embedded and acquires a
holomorphic core with a single branch.

At a node the difference of the two graphs has positive Jacobian by
the crossing sign. Cut off the quadratic errors, then damp both
antilinear parts with the same radial cutoff. The difference has a
lower bound $c|z-z_0|$ for some $c>0$ throughout and positive
Jacobian at the center. The cores are now complex graphs with
distinct slopes. These operations keep the projection fixed and
can be confined to disjoint neighborhoods missing all other sheets.

We can now enforce the slope bound by contracting the fiber
coordinate. We state this step for families, since later we will
apply it to paths of braided surfaces given without an area condition.

\begin{lemma}[Contraction of the fiber coordinate]\label{lem:affine-scale}
For a compact smooth path of braided data with common conical end
as in \eqref{eq:affine-cone} and holomorphic exceptional pairs on
common local neighborhoods, one positive contraction in $w$ over a
large disk, tapered to the identity on the cone, gives
\eqref{eq:affine-slope} throughout. The based factors are unchanged.
If a member already satisfies \eqref{eq:affine-slope}, the contraction
on it can be performed by a symplectic isotopy with fixed end.
\end{lemma}

\begin{proof}
Choose $R>R_0+2$ beyond all changes. Over $|z|\le R$ the
antiholomorphic derivatives are uniformly bounded by compactness
away from the holomorphic cores. On the exceptional pairs in those
cores they vanish. A small constant factor $b>0$ therefore suffices
over this disk.
On $R\le r\le R e^M$ return to one by a factor $\tau(r)$ with
constant collars and $|d\tau/d\log r|\le C/M$. On $w=z\tau h_j$,
\[
 |w_{\bar z}|\le \tfrac12 |h_j'|+
             \tfrac12 |h_j|\,|d\tau/d\log r|.
\]
For large $M$ the bound holds even as we interpolate the factor
linearly from one. On the inner disk the interpolation only
decreases antiholomorphic slopes and is complex linear on the
models. The fiber maps remain diffeomorphisms throughout. With
meridians based beyond the annulus the regular configurations
therefore vary by based homotopies.
\end{proof}

\subsection{Returning to the Euclidean form}

\begin{proof}[Completion of the proof of Theorem~\ref{thm:ruling}\textup{(i)}]
Let $u_t$ denote the preliminary path just constructed, including
the local changes and contraction, with the ruling held constant
during these last steps. Reparameterize time to be flat at the
joins. On the normalization we have $u_t^*p_t^*\omega_z\ge0$, and
wherever this form vanishes we have $u_t^*\omega_0>0$. Choose
$R_1>R_0$ so that $|z|<R_1$ contains all changes. The corresponding
closed cylinder cuts out a uniformly compact part of the path.
Testing on oriented unit area frames there gives $K>0$ with
\[
                      u_t^*(\omega_0+Kp_t^*\omega_z)>0 .
\]
Indeed, on the compact set where the first term is nonpositive,
the second form before multiplication has a positive minimum.
Outside the cylinder both forms are positive on the cone.

To keep the end fixed we need a base form with compactly supported
primitive. Write $m=\min_{j,\theta}(1+\operatorname{Im}(\bar b_j b_j'))$.
Take a radial smooth function $f$ equal to one through radius $R_1$,
compactly supported, with
\[
             \int_{\C}f\omega_z=0,\qquad
             K\|f_-\|_\infty<\tfrac12\min(1,m),
             \qquad f_-=\max(0,-f).
\]
To arrange this, first cut off with a nonnegative function and
then subtract a sufficiently low bump on a large exterior annulus.
The primitive
$\eta=(\int_0^r x f(x)\,dx)\,d\theta$ is smooth at zero and compactly
supported. Set
\[
 \Omega_{t,s}=\omega_0+s p_t^*d\eta,\qquad 0\le s\le K .
\]
On $|z|\le R_1$ the label $p_t$ stays in the same disk. The added
term has square zero and $\omega_0\wedge p_t^*\omega_z>0$ by the
symplectic fibers. Outside, $\Omega_{t,s}=(1+s f)\omega_z+\omega_w$
with $1+s f>1/2$. Thus the forms are symplectic. The bound on the
height of the bump also ensures positivity on the cone, whose area
divided by $r$ becomes
$1+\operatorname{Im}(\bar b_j b_j')+s f$. Hence $u_t$ is positive
for $\Omega_{t,K}$ everywhere. Both endpoints are positive for
every $s$ by affine dependence.

Solve $\iota_{Y_{t,s}}\Omega_{t,s}=-p_t^*\eta$ and integrate in $s$
from the identity. Although the field vanishes outside a fixed base
cylinder, we still need to control it along the noncompact fibers.
On bounded base cylinders $p_t$ and its first derivatives are
uniformly bounded by smooth extension across $w=\infty$ in the
coordinate $1/w$. The skew matrices of the
forms have bounded entries and uniformly bounded inverses, since
$\Omega_{t,s}^2\ge\omega_0^2/2$. Thus the fields are uniformly
bounded, with complete flows over the required times. The resulting
maps satisfy $\phi_{t,s}^*\Omega_{t,s}=\omega_0$. Concatenate
\[
 \phi_{0,s}^{-1}u_0\ (s:0\to K),\qquad
 \phi_{t,K}^{-1}u_t\ (t:0\to1),\qquad
 \phi_{1,s}^{-1}u_1\ (s:K\to0).
\]
This path starts and ends at the prescribed maps and is positive for
$\omega_0$ throughout. The cylinder where the maps change cuts out
only a compact part of the surfaces, uniformly in time. Since
diffeomorphisms preserve the nodes and their signs, smoothing the
joins gives the required symplectic isotopy with fixed end.
\end{proof}

\section{Fillings of a fixed transverse link}\label{sec:ball}

By a \emph{filling} of a positive transverse link $L\subset S^3$
we mean a compact oriented surface properly immersed in the standard
closed unit ball in $\C^2$, symplectic for $\omega_0$ and transverse
to the sphere. Its boundary is embedded and agrees with $L$ as an
oriented link. Its only multiple points are ordinary positive
transverse double points in the interior. An isotopy preserves all
these conditions and the number of nodes. It starts at the given map
and allows a final reparameterization. The source may be disconnected,
but exactness excludes closed components.

To assign a factorization to a filling, we first fix how we will
move its boundary. For $L\ne\varnothing$ choose a transverse isotopy
to the closure of a braid on $d$ strands, thin enough for
\eqref{eq:affine-cone}. The transverse Alexander theorem
\cite[preprint, Theorem~3.2]{Pavelescu} supplies the braid. Indeed,
the open book with
binding $z=0$ and pages $\arg z=\mathrm{const}$ supports the standard
contact structure. The radial primitive is positive on the binding
and its differential restricts to positive area on the interior of
each disk page in the $w$ coordinate. A closed braid has the form
\[
    (e^{i\theta},b_j(\theta))/\sqrt{1+|b_j(\theta)|^2}.
\]
Transversality gives the first inequality in \eqref{eq:affine-cone}.
We obtain the second by a constant contraction of $b$, including
this motion in the chosen isotopy.

Fix also a geometric identification at the outer fiber as in
Section~\ref{sec:ruling}, and let $\beta\in B_d$ be the resulting
braid. Write $\mathcal H_\nu(\beta)$ for the set of ordered
factorizations of $\beta$ into positive half twists and exactly
$\nu$ squares of positive half twists, modulo
\eqref{eq:affine-exchange}. Each square counts as one factor.
The empty tuple is allowed for the identity.

\begin{theorem}[Fixed transverse boundary]\label{thm:ball}
With these choices, the classes of fillings of $L$ with $\nu$
nodes, up to isotopy fixing the boundary pointwise, are in
bijection with $\mathcal H_\nu(\beta)$. The case $\nu=0$ classifies
embedded fillings. For fillings with the same germ along $L$,
equality of classes is also equivalent to isotopy stationary on a
common collar. If the fillings are embedded and have the same germ,
it is equivalent to compactly supported Hamiltonian equivalence in
the open ball.
\end{theorem}

Even a single braid can give rise to many different fillings.
Baykur and Van Horn-Morris \cite[Theorem~B]{BaykurVH}
give four-strand braids with infinitely many Hurwitz classes of
quasipositive factorizations, that is, factorizations with $\nu=0$.
For positive nodes, half twists and their squares also appear in
the immersed disk criterion of \cite[preprint, Theorem~2.12 and its
proof]{MarkTosun}. The correspondence here distinguishes individual
isotopy classes for every normalization.

We use the \emph{same} transverse transport and fiber identification
for all the surfaces we compare. Changing the identification
conjugates all tuples together. We need no assumption that a loop
of transverse links acts trivially. The following example illustrates
why the choice of marking matters.

\begin{example}\label{ex:affine-marking}
In $B_4$ consider
\[
    (\sigma_1,\sigma_1,\sigma_3^2)
    \qquad\text{and}\qquad
    (\sigma_3,\sigma_3,\sigma_1^2).
\]
Rotating the row by a half turn conjugates the first tuple to the
second. The products agree since $\sigma_1$ commutes with $\sigma_3$.
But the permutation subgroups generated by the factors are
$\langle(12)\rangle$ and $\langle(34)\rangle$, respectively.
A Hurwitz move preserves the generated subgroup, so these are
distinct based orbits even for the same product.
\end{example}

\subsection{Transport by a shell of transverse links}

\begin{lemma}\label{lem:affine-shell}
A chosen transverse isotopy of actual links induces a bijection on
filling classes that preserves the number of nodes. For a cone link as
above, extending by the cone identifies these classes with the
affine classes of Section~\ref{sec:ruling}. The stationary collar and
Hamiltonian assertions of Theorem~\ref{thm:ball} hold for the
fixed-boundary relation.
\end{lemma}

\begin{proof}
Let $u$ denote the logarithm of the \emph{round} radius. In these
coordinates the form is $d(e^{2u}\alpha)$, where $\alpha$ is the
standard radial primitive on the unit sphere. Given a path
$\Lambda_v(\theta)$ of positive transverse links, trace it on
successive spheres at $v=\phi(u)$. The sign of the form on this
annulus is the sign of
\[
  2\alpha(\partial_\theta\Lambda_v)+
     \phi'(u)d\alpha(\partial_v\Lambda_v,\partial_\theta\Lambda_v)
\]
by \eqref{eq:relative-speed}. Along a compact path this expression
is uniformly positive for sufficiently small speeds of either sign.
If the annulus is already symplectic at speed one, affine dependence
on the speed and compactness give positivity throughout
$[-\eta,1+\eta]$ for some $\eta>0$.

A short collar of any filling gives such an annulus at speed one.
For a family, a single shell works throughout the interval. Indeed,
the radial function together with time is a submersion near the
boundary and the rest of the compact source stays away from the
sphere. Local injectivity and embedded boundary exclude any nodes
approaching the boundary. The level links remain transverse by
openness. Replace $v=u$ near the unit sphere by
$v=u\chi(|u|)$, where $\chi$ increases from zero to one, is constant
near both ends and satisfies $0\le x\chi'(x)\le\eta$. A long
transition in $\log x$ suffices. Linear interpolation stays within
the speed bounds. In this way we can make the collar radial while
fixing the boundary. If the endpoints of a family already have
radial collars, we take the shell inside their common radial collar.
Precomposing with a source isotopy extended over the collar cancels
any tangential boundary velocity.

Now attach the chosen path slowly, with constant collars at both
ends, and dilate the result to the unit ball. The construction works
in families. To see that the reverse path gives the inverse map,
attach it as well. With the starting parameter set to zero, we can
contract this excursion by replacing $\phi(u)$ with $s\phi(u)$ as
$s$ decreases from one to zero. The uniform speed bound holds
throughout. Expanding the core to its original radius removes the
extra radial collar. Starting at the opposite end gives the other
inverse identity.

More generally, a symplectic shell of positive transverse links
with radial joins gives the same bijection as slow transport along
its level links. Stretch the shell in log radius until the traversal
is slow, scaling the core accordingly. The interpolating speeds
lie between zero and one.

For a cone link, extend a radial filling to infinity. To go back,
truncate at a sufficiently large round sphere and dilate. A common
sphere works for an affine isotopy. Increasing the truncation radius
merely lengthens the radial collar and changes the dilation.
Dilating an affine surface with conical end gives an isotopy fixing
its image outside a common compact set for scales in a compact
subinterval
of $(0,\infty)$. For scale $a$, correct the source coordinate on
the tail by $u\mapsto u-\chi(u)\log a$, with a sufficiently slow
transition to $\chi=1$. This fixes the parameterization on a
smaller end collar.

It remains to keep a common boundary germ fixed, even when it is
not radial. Modify the shared collar on both sides of an interior
level $u_0$ using $v=u_0+(u-u_0)\chi(|u-u_0|)$, leaving the outermost
collar unchanged. Attaching the resulting common outer shell to a
radial inner filling is injective on classes. Indeed, if we
temporarily make the outer boundary radial as well, the modified
shell acts by the stretching bijection above. Equality of the outer
classes therefore implies equality of the inner classes, even if
the original isotopy moved the cut. Make the inner isotopy radial
on its common collar, glue back the unchanged outer shell, and undo
the interior modification. The resulting isotopy is stationary near
the original boundary.
For embedded fillings apply Lemma~\ref{lem:relative-Ham} to the
symplectic normal velocity with this stationary collar. The
Hamiltonian has compact support in the open ball. The converse
follows by using its flow.
\end{proof}

\subsection{Extending the motion of one exceptional pair}

Theorem~\ref{thm:ruling} now assigns a well-defined based orbit to
each filling. To go in the other direction we must construct and
deform surfaces from maps into configuration space. Compare the
monodromy description of braided embeddings up to fiber-preserving
isotopy in
\cite[Definition~1.7, Theorem~2.3 and Corollary~2.6]{FunarPagotto}.
Here we must keep the reference configuration fixed and extend
the deformation over both preimages of each node.

We temporarily drop the area and slope bounds. A configuration map
on the regular part of a base disk extends to our local models over
an exceptional value $z_j$ by taking a pair
\begin{equation}\label{eq:affine-pair}
 \{c(z)\pm\sqrt{D(z)}\},\qquad
 D(z)=(z-z_j)^k u(z),\quad u(z_j)\ne0,\qquad k=1,2,
\end{equation}
with $c,u$ holomorphic there and the other $d-2$ sheets given by
separate smooth graphs. Conversely, taking symmetric functions of
the holomorphic pair gives this description. A smooth family of
these data has a smooth family of normalizations. Indeed, after
taking a local square root of the unit, use $z-z_j=\zeta^2$ for
$k=1$ and two separate graphs for $k=2$. Elsewhere covering charts
suffice. On a compact truncation the total normalization projects
to the time interval by a proper submersion with product collars.
Lifting time thus identifies all the sources.

By cutoff interpolation make $c,u$ and the other points constant
near $z_j$, keeping $u$ nonzero and all other points separated.
On a sufficiently small circle, the pair makes $k$ positive half
turns. Write $E_d$ for the space of configurations with a distinguished
unordered pair $\{c\pm q\}$, $q\ne0$ up to sign, and all other points
at distance $>4|q|$ from $c$. For $d\ge2$ this space is connected,
by shrinking the pair and moving its center and the other points.
Write $\mu_k(e)$ for the rotating loop starting at $e\in E_d$,
viewed in $U_d$. A path in $E_d$ gives a path of filled local models
by setting $D=q^2((z-z_j)/s_j)^k$, where $s_j$ points from the
center to the chosen starting point on the circle.

In comparing two surfaces we will need to know which changes of
the path to the exceptional pair extend across the model disk.
The relevant group is the centralizer of the local monodromy.

\begin{lemma}\label{lem:affine-centralizer}
For $e\in E_d$ let $h$ be the half twist of the distinguished pair
inside its small disk. The image of $\pi_1(E_d,e)$ under forgetting
the distinction is the centralizer of $h^k$ in $B_d$, both for $k=1$
and for $k=2$.
\end{lemma}

\begin{proof}
Moving the rotating loops along a path gives one inclusion. For
$d=2$, rotating $q$ through $\pi$ already generates $B_2$. For
$d\ge3$ we use the disk mapping class description and the canonical
reduction system of \cite[preprint, \S\S2 and 5]{GMW}. The boundary
$a$ of the pair disk is an invariant essential circle, and $h^k$
is nonperiodic.
Indeed, squaring and comparing pairwise linking numbers shows that
no nonzero power can be a power of the full twist. The canonical
reduction system is therefore nonempty. Each of its circles is fixed
by some power and cannot be crossed essentially by a circle fixed
by any power. Hence each is disjoint from $a$ up to isotopy.

There is no other essential class inside the pair disk. To rule
out additional circles outside it, collapse the disk to a puncture
in the exterior. Any candidate that remains essential and
nonperipheral encloses at least two punctures and leaves another
outside. Join an inside puncture to an outside one by an arc
crossing the candidate once. The boundary of a small neighborhood
of the arc and its endpoints encloses a set of punctures that
overlaps the first set, with neither set containing the other.
This remains true when we expand the collapsed disk. Thus a circle
fixed by $h^k$ crosses the candidate essentially, ruling it out.
The system consists of $a$ alone, so every commuting braid preserves
$a$ up to isotopy.

Represent such a braid by a homeomorphism preserving the pair disk.
After adjusting in a collar we may assume that it fixes the boundary
of the disk pointwise. To remove the internal $B_2$ class, compose
with a power of $h$, already in the indicated image. An isotopy
inside the disk then makes the representative the identity there.
By the Alexander trick there is an isotopy of the unmarked outer
disk from the identity to this representative, fixed on the outer
boundary. Shrink the pair, carry it and the other points along this
isotopy, then expand the pair. The amount of shrinkage does not
affect the based braid, since the final map fixes the pair disk
pointwise. By uniform continuity and compact separation of the moving
center from the remaining points, shrinking sufficiently keeps the
whole path in $E_d$.
\end{proof}

\subsection{Realizing and comparing factorizations}

\begin{lemma}\label{lem:affine-models}
On a base disk, prescribe smooth regular graphs on an outer annulus.
Every tuple of positive half twists and their squares whose product
is the marked boundary braid is realized by braided data
\eqref{eq:affine-pair} with that collar. If two such tuples are
Hurwitz equivalent, the corresponding realizations can be joined
through braided data relative to a smaller collar. We impose no
slope bound here.
\end{lemma}

\begin{proof}
Take disjoint small model disks in the base. Join their marked rim
points to the outer base point by arcs meeting only at that base point,
in the meridian order. We may start on the inner rim of the prescribed
annulus using radial transport. For each factor choose its model
$e_j$ and an inward path $\gamma_j$ in $U_d$ along the arc, so
that the factor is
\[
                  \gamma_j\mu_{k_j}(e_j)\gamma_j^{-1}.
\]
Such a path exists because we can prepend an arbitrary based loop
to any initial path to the model. Prescribe thin model collars as
well. Cutting the remaining disk with holes along the arcs gives
a disk whose boundary map into $U_d$ is nullhomotopic by the product
identity. The map therefore extends, including when the list of
factors is empty. To smooth the extension on the regular part, use
symmetric coefficients to identify $U_d$ with the open set of monic
polynomials with nonzero discriminant. A sufficiently close uniform
approximation on the glued compact regular domain preserves the
homotopy class of the configuration map and can fix smaller collars.

To compare two realizations, first align the exceptional values by
a base isotopy fixed near the outside. After any initial alignment,
adjacent exchanges let us arrange that the two lists agree on a
single system of meridians. Use vector fields equal to the velocities
of the centers on small disjoint moving disks. The motion there is
by translation and hence preserves the holomorphic models. The
exponent sum distinguishes $k=1$ from $k=2$. As above, make the
coefficients of the models constant on common smaller disks.

On one arc write $\gamma_0,\gamma_1$ for the two paths ending
at $e_0,e_1$. Choose $\lambda$ in $E_d$ from $e_0$ to $e_1$.
The rotating homotopy identifies $\lambda\mu_k(e_1)\lambda^{-1}$
with $\mu_k(e_0)$. Equality of the based factors therefore says
that the loop
\[
                      \gamma_0^{-1}\gamma_1\lambda^{-1}
\]
at the first configuration commutes with $\mu_k(e_0)$. By
Lemma~\ref{lem:affine-centralizer} we can represent this loop in
$E_d$ and insert it at the \emph{start} of $\lambda$. With this
choice, $\gamma_0\lambda$ and $\gamma_1$ are homotopic relative to
their endpoints. This gives the homotopy along the arc with the
moving inner endpoint required by the filled models. We make these
choices independently on all arcs.

The two disk maps and the boundary homotopy on the cut domain now
give a map of a sphere to $U_d$. It extends over the product of the
cut disk with the interval because $\pi_2(U_d)=0$. Indeed, for
ordered configurations the map forgetting the last point is a
locally trivial bundle with fiber a punctured plane. Moving the
other points inside disjoint disks gives local trivializations.
The homotopy sequence gives the vanishing by induction starting
with one point, and the finite covering passes it to unordered
configurations. The two copies of each cut have identical data, so
the maps glue. Along the compact paths of models, strict separation
lets us enlarge the disks slightly and run the same argument with
prescribed model collars. We smooth relative to the ends and smaller
collars as above, making time flat at the joins.
\end{proof}

\begin{proof}[Proof of Theorem~\ref{thm:ball}]
By Lemma~\ref{lem:affine-shell} we can work in the affine plane with
the chosen end. Theorem~\ref{thm:ruling} gives a braided representative
whose orbit is invariant under isotopy. For surjectivity, realize a
tuple on a disk with conical collar by Lemma~\ref{lem:affine-models}
and contract by Lemma~\ref{lem:affine-scale}. For injectivity, apply
a single contraction to the entire comparison path of
Lemma~\ref{lem:affine-models}. Both original braided surfaces satisfy
the slope bound. We may therefore begin with the contraction at one
endpoint and finish by reversing it at the other, obtaining a
symplectic isotopy between the given representatives. Every step
fixes the end. Each node contributes one square, and the remaining
factors come from simple branches.
\end{proof}

\begin{proposition}\label{prop:affine-labels}
The orbits of the group generated by the strand permutations of the
factors are the components of the normalization, viewed as sets of
sheets. For an orbit of size $e$ supporting $s$ half-twist factors,
the compact normalization component has Euler characteristic $e-s$.
Its boundary circles correspond to the cycles of the outer permutation
on that orbit. The unique pair of labels with nonzero linking number
in a square determines the two orbits incident to that node.
\end{proposition}

\begin{proof}
The meridians generate the monodromy of the covering of the
punctured disk. Neither completing the covering over a simple
branch nor filling the two distinct preimages of a node joins
different orbits. The branched covering formula gives the Euler
characteristic. Each square is a pure braid conjugate to a full
turn of a single pair, so its pairwise linking vector has one
nonzero entry. Changing a meridian transports that pair by a
permutation of the covering, preserving its incident orbits. We
can thus read off the self-nodes and mutual intersections as well
as the grouping of boundary circles and the genera.
\end{proof}

\section{A polynomial representative in the round ball}\label{sec:polynomial}

Realizing the boundary link by a polynomial curve would still
leave open which filling the curve represents. To realize the
\emph{given surface}, we will prescribe its entire based
factorization and then let the boundary move.

\begin{theorem}\label{thm:polynomial}
Every filling as in Section~\ref{sec:ball} is isotopic through such
symplectic immersions, with boundary moving through positive transverse
links, to the intersection of the closed unit ball with a complex
polynomial curve. The curve is smooth near the closed ball except for
ordinary nodes in its interior, one per original node. The isotopy
starts at the prescribed map on the normalization. In the embedded
case it is through embeddings.
\end{theorem}

For embedded surfaces with positive transverse boundary this answers
the isotopy question of \cite[Conjecture~3.12]{ACRZ} in the standard
ball. Both the symplectic form and the complex structure at the
endpoint are standard. The isotopy itself is symplectic. The question
of connecting two specified complex curves through complex curves
is separate.

Rudolph \cite[Theorem on p.~192]{Rudolph} characterized quasipositive
closed braids using algebraic functions without poles. Orevkov
proved that prescribed braid monodromy can be realized over a disk
\cite[Propositions~1 and~2]{OrevkovDisk}. Kharlamov and Kulikov
obtained further control of the polynomial
\cite[preprint, Theorem~2.1]{KK}. We give the disk construction for
our two local models, keeping track of the paths to the reference
configuration. To pass from the disk to the round ball, we extend
the polynomial sheets to the prescribed affine end and check
transversality on every intermediate round sphere.

\subsection{Disk realization with the reference path}

Choose a braid for the filling. Scale the fiber coordinates so that
$\max(|b|+|b'|)$ on its local sheets is as small as needed below.
Transport the filling to the resulting cone and choose a tuple
as in Theorem~\ref{thm:ball}, using scaling to take $b(0)$ as the
reference configuration. In an auxiliary base plane, join disjoint
closed disks to a regular vertex $v$ by separate smooth arcs in
meridian order. Leave a path to $v$ in the sector between the last
and first arcs. Use the models
\[
                  (w-c)^2=q^2((z-z_j)/s_j)^k
\]
on the disks with the remaining points constant at distance $>4|q|$
from $c$. On the arcs use the conjugating paths of
Lemma~\ref{lem:affine-models} starting at $b(0)$. Take them smooth,
constant close to $v$, and agreeing with the continued models on a
short interval next to each disk. These collars amount to short
extensions in the regular configuration space. For the empty
product use just constant distinct points.

Let $K$ be the union of the disks and arcs. Its complement is
connected. Over $K$ the symmetric functions of the points give a
monic equation. We want to approximate its coefficients uniformly
by polynomials while preserving the values and first derivatives at
the centers and the values at $v$.

Extend each coefficient to a compactly supported smooth function
on the plane, holomorphic near the closed disks and constant near
$v$. For this we use tubes along the arcs and a partition of unity
where they overlap the given extensions. In the Cauchy--Green
representation of the extension, discard the part
of the $\bar\partial$ integral within distance $\delta$ of $K$.
The area $a$ of the support of the integrand in this region tends
to zero since the arcs have zero area. Splitting at distance
$\sqrt a$ shows that the integral of $1/|z-\zeta|$ over any such set
is $O(\sqrt a)$ uniformly in $z$. Approximate the remaining integral
uniformly on $K$ by a
finite sum of simple fractions with poles outside $K$. The set
of poles for which the corresponding reciprocal can be approximated
by polynomials on $K$ is open by a geometric series in reciprocal
powers and relatively closed by uniform convergence. It
contains all sufficiently distant poles and hence the whole
complement. The errors in the jets at the centers tend to zero by
the interior Cauchy estimates. Finite Hermite interpolation corrects
these jets and the vertex values with uniformly small error.

To check that the approximation preserves the tuple, interpolate
linearly between the coefficients. The roots remain separate on
$K$ outside smaller disks about the model centers. On each smaller
disk a contour separates the pair from the other roots. Power sums
computed by contour integration give its center and squared
half-difference $D$ as holomorphic functions of the coefficients.
Thus $D$ retains its first jet at $z_j$ during
interpolation. Its zero there is simple for $k=1$ and of order at
least two for $k=2$. On the rim it is uniformly close to the original
model, so Rouch\'e's theorem fixes the total multiplicity at $k$.
There are no other collisions. The meridians based at $v$ therefore
still give the prescribed tuple.

Compact separation and the disk models allow us to take a thin
bounded simply connected neighborhood of $K$ with no further
collisions. Map the unit disk conformally onto this neighborhood.
Precompose with a dilation of factor just below one, chosen so
that the image still contains $K$ in its interior. The resulting
univalent map extends across the closed disk. Rotate the disk so
that the access arc to $v$ starts at $1$. Parallel copies of this
arc give a common approach to the meridians. In the new variable
we approximate the coefficients by Taylor polynomials on a slightly
larger disk and again correct the first jets at the exceptional
values. The same separation and Rouch\'e argument applies. In this
last approximation the reference configuration moves along a short
path.

We now have a polynomial $P(z,w)$, monic of degree $d$ in $w$, with
all prescribed exceptional values in $|z|<1$ and no others in
$|z|\le1+\epsilon_0$ for some $\epsilon_0>0$. At a simple zero of
$D$ the pair equation has nonzero base derivative. A double zero
gives two complex graphs with distinct slopes. All remaining roots
are simple. Let $P_*(\theta)$ be the loop of roots over
$e^{i\theta}$. Follow the access path in reverse and then the
reference path in the last approximation. The resulting path
$\gamma$ from $b(0)$ to $P_*(0)$ carries the entire polynomial
tuple back to the given tuple by conjugation. In particular,
\[
                     [\gamma P_*\gamma^{-1}]=[b].
\]

\subsection{Matching the cone and changing the round radius}

To keep track of all the conjugations, we need an annular homotopy
from $b$ to $P_*$ whose marked radius represents $\gamma$. Cut the
annulus along this radius. By the displayed identity the boundary
map is nullhomotopic in $U_d$, so we can fill the rectangle, glue,
and smooth with constant collars. A free homotopy of the products
alone would leave the conjugations of the individual factors
undetermined.

For small $a>0$ take the sheets $w=a w'$ of $P(z,w')=0$ over
$|z|\le1$ and a short exterior collar. We continue them by regular
graphs over a fixed finite annulus. For the moment, describe these
graphs before multiplying by $a$. First hold the radial argument of
the polynomial constant and then return it smoothly to one, always
evaluating in $1\le |z|\le1+\epsilon_0$ at the same angle. This adds
a contractible excursion to the marked path. Traverse the annular
homotopy in reverse to reach $b$ and pass to $r b_j(\theta)$ by
smooth positive
scaling. On a further annulus take $w=r s(\log r)b_j(\theta)$ with
$s$ increasing from $a$ to one, constant near the ends and
$|s'|\le1$, then continue by the original cone. Reading inward from
the cone, we now traverse the homotopy in the direction of $\gamma$.
Positive scalings preserve this identification. Indeed, scaling a
path by positive factors gives a homotopy whose endpoint paths are
precisely the scaling identifications. We have therefore obtained
the prescribed based orbit.

Choose $\epsilon>0$ so the exceptional values are in
$|z|<1-2\epsilon$. For small $a$ all heights over $|z|\le1-\epsilon$
lie inside the round unit ball, by boundedness of the unscaled roots.
On the remaining compact regular annulus including the polynomial
collar the heights and first derivatives are $O(a)$. On the final
scaling annulus and the cone the three quantities
\begin{equation}\label{eq:affine-M}
             |w|/r,\qquad |w_r|,\qquad |w_\theta|/r
\end{equation}
are bounded by a constant times the initially small
$\max(|b|+|b'|)$. We can thus make them uniformly small on the
entire exterior. In particular \eqref{eq:affine-slope} holds there,
and the inner polynomial is complex.

We will also need the following estimate on round spheres in
Section~\ref{sec:markov}. If the three quantities in
\eqref{eq:affine-M} are bounded by $M<1/\sqrt2$, then
\[
 \partial_r(r^2+|w|^2)=2r+2\operatorname{Re}(\bar w w_r)
      \ge 2r(1-M^2),\qquad
 \frac{|\partial_\theta r|}{r}\le\frac{M^2}{1-M^2}
\]
where $r$ in the second inequality varies on a round sphere.
Up to a positive scalar the contact evaluation on the positive
angular tangent satisfies
\begin{equation}\label{eq:affine-round}
 r^2+\operatorname{Im}\bigl(\bar w(w_\theta+w_r\partial_\theta r)\bigr)
       \ \ge\ r^2\left(1-\frac{M^2}{1-M^2}\right)>0 .
\end{equation}
Thus every round sphere of radius at least one meets the surface
in a regular positive transverse link. The cut at radius one gives
exactly $a^d P(z,w/a)=0$ inside the ball. Indeed, no point over
$|z|>1$ can lie in the ball, and the polynomial description extends
across the unit sphere.

\begin{proof}[Completion of the proof of Theorem~\ref{thm:polynomial}]
The two affine surfaces have the same based orbit and the same end.
By the affine correspondence in Theorem~\ref{thm:ball} they are
isotopic with the end fixed. Truncate the isotopy at a single large
round sphere beyond all changes and scale back to the unit ball.

To join the given filling to the start of this isotopy, first make
its collar radial. Then take successively larger round cuts of its
extension, including the annulus of slow transport, scaling each
cut back to the unit ball. At the other end, decrease the round
radius to one using \eqref{eq:affine-round}. Each moving cut gives
a smooth family on a fixed compact source. On the regular collar,
lift the radial velocity of the cut using a vector field with radial
derivative one. Cut off the lift away from the collar before applying
the dilation. We match parameterizations at the joins and smooth time
there, preserving the specified initial map and every node. The
last surface is the required polynomial intersection. For the empty
surface we can take $w-2=0$.
\end{proof}

\section{Positive Markov stabilization}\label{sec:markov}

Orevkov \cite[author's version, Theorem~1]{OrevkovMarkov} proved
that quasipositivity descends under a positive Markov move. Thus
one knows when $\mathcal H_0$ is nonempty after destabilization.
We ask what happens to each based orbit, allowing any fixed number
of squares. We use the standard ordered row and the inclusion
$\iota:B_d\to B_{d+1}$ on the first $d$ points.

\begin{theorem}\label{thm:markov}
For every $d\ge1$, $\beta\in B_d$ and $\nu\ge0$, the map
\begin{equation}\label{eq:affine-Markov}
 \begin{aligned}
 \mathcal H_\nu(\beta)&\longrightarrow
                   \mathcal H_\nu(\iota(\beta)\sigma_d),\\
 [(g_1,\ldots,g_\ell)]&\longmapsto
           [(\iota(g_1),\ldots,\iota(g_\ell),\sigma_d)]
 \end{aligned}
\end{equation}
is a bijection. In particular every tuple on the right can be
brought to the displayed form by Hurwitz moves alone.
\end{theorem}

A transverse isotopy of the closures would already give a bijection
by Lemma~\ref{lem:affine-shell}. The issue is to identify it with
the particular map in \eqref{eq:affine-Markov}. We construct two
shells starting at the same small sphere. The first continues the
old braid. The second adds one sheet and one simple branch. Below
the common sphere we can insert a surface realizing any given old
tuple. On the second exterior the order and marking of the factors
will force the extra letter to be $\sigma_d$.

\subsection{A parabola and a sector carrying the old braid}

We need a surface whose projection branches without introducing
a critical point at any positive round radius. Set $c=5/2$
and take the complex parabola
\begin{equation}\label{eq:affine-parabola}
                              z=cw-w^2.
\end{equation}
Its projection has one simple branch at $z=c^2/4$. For
$w=u e^{i\gamma}$ with $u>0$ the derivative of the squared round
norm divided by $2u$ is
\[
             1+c^2-3cu\cos\gamma+2u^2
                    \ge 1-c^2/8=7/32 .
\]
Thus every positive round level is regular, even at the projection
branch and at $(0,c)$. Within a complex curve, rotating the normal that
points toward increasing radius gives the oriented level tangent,
on which the contact form is positive.

Put $z=r e^{i\theta}$. On $\operatorname{Re}z<0$ use the root
\[
 a(z)=\tfrac12(c-\sqrt{c^2-4z}),\qquad s(r)=r/\sqrt{1+r},
\]
where the square root has positive real part. Then
$\operatorname{Re}a<0$, $|a|\le r/c$ by \eqref{eq:affine-parabola}
and $|a'|\le 1/c$. The other root is $c-a$. The same choice of $a$
extends across a small disk about zero.

To make room for the old braid, choose a smooth periodic real
function $\phi$ with values so close to $\pi$ that $\cos\phi<-1/2$,
equal to $\theta$ near $\pi$ and satisfying $-1/20\le\phi'\le1$.
For instance, take a smooth periodic bump between zero and one,
equal to one near $\pi$ and supported on a short interval. Denote
its small mean by $\lambda$ and integrate
$(\mathrm{bump}-\lambda)/(1-\lambda)$ with value $\pi$ at $\pi$.
Then
\[
       |\phi(\theta)-\pi|\le|\theta-\pi|,\qquad
       \cos\phi(\theta)\le\cos\theta\qquad(0\le\theta\le2\pi).
\]
Choose a smaller interval $J=[\theta_0,\theta_1]$ about $\pi$
where $\phi$ is the identity. Represent $\beta$ by a smooth loop of
configurations $p_j(\theta)$ on $J$, constant as a configuration
near both ends at a real row $p_1<\dots<p_d=0$.

For sufficiently small common $\varepsilon>0$ use the following
$d+1$ sheets over the punctured plane.
\begin{itemize}
\item Outside $J$ take both roots of \eqref{eq:affine-parabola} and
the $d-1$ graphs
\begin{equation}\label{eq:affine-left}
            w=a(r e^{i\phi(\theta)})+\varepsilon s(r)p_j,\qquad j<d .
\end{equation}
\item In $J$ take $c-a(z)$ and the $d$ graphs
\begin{equation}\label{eq:affine-cluster}
            w=a(z)+\varepsilon s(r)p_j(\theta),\qquad 1\le j\le d .
\end{equation}
\end{itemize}
They agree on collars of the joins. At small radius call the sheets
other than $c-a(z)$ the old sheets. The extra root extends analytically
across $z=0$ at $w=c$.

To check separation outside $J$, observe that the smaller of the
real parts of the two roots is
\[
 \frac12\left(c-
  \sqrt{\frac{|c^2-4z|+c^2-4r\cos\theta}{2}}\right).
\]
It increases with $\cos\theta$. The inequality for $\cos\phi$ and
the strictly negative displacement in \eqref{eq:affine-left}
therefore keep each of those graphs strictly to the left of both
roots. In $J$ the gap in real part between $c-a$ and $a$ is
$\operatorname{Re}\sqrt{c^2-4z}\ge\sqrt{c^2+2r}$. As $s(r)\le\sqrt r$,
the extra point remains on the right of \eqref{eq:affine-cluster}.
The points of the cluster are distinct. Hence the only exceptional
value over the punctured plane is the original simple branch.

\subsection{Round levels and based products}

For the graphs in \eqref{eq:affine-left} and
\eqref{eq:affine-cluster}, the three quantities in
\eqref{eq:affine-M} are at most $0.43$. Indeed, the contribution
of the first term in either graph is at most $1/c=0.4$, the loop
and its derivatives are bounded, and $s/r,|s'|\le1$. The first term of
\eqref{eq:affine-left} has antiholomorphic derivative of modulus
\[
            |a'(r e^{i\phi})|\,|1-\phi'|/2\le0.21 ,
\]
and the first term of \eqref{eq:affine-cluster} is holomorphic.
Choose $\varepsilon$ so the total antiholomorphic slope is less than
$0.22$. This gives symplecticity and, by \eqref{eq:affine-round},
positive transverse intersections with round spheres. The complex
calculation above applies on the unmodified parts of the parabola.
As the level links pass through the projection axis, they need
not remain closed braids.

At small radius the same $0.43$ bound holds on all old sheets by
$a(z)=z/c+O(z^2)$. At large radius the quantities in
\eqref{eq:affine-M} are $O(r^{-1/2})$ for every sheet, since the roots of
\eqref{eq:affine-parabola} have size $O(\sqrt r)$ with derivatives
$O(r^{-1/2})$, and $s=O(\sqrt r)$, $s'=O(r^{-1/2})$.

We now compute both products with the same marking. Base all
circles at angle $\theta_0$, where the points have strictly ordered
real parts. The space of configurations with this real ordering
is contractible. We may therefore identify the fiber with the
standard row by paths in this space, compatibly along the ray. On
$J$ the old cluster reads $\beta$, or $\iota(\beta)$ with the extra
point. To see this, shrink the displacements to a common small scale,
move the extra point farther right if present, and straighten the
path of the translating center. The endpoints retain their prescribed
real ordering throughout.

On the complementary interval at small radius, the old points
retain their real ordering and contribute the identity. At large
radius the graphs in \eqref{eq:affine-left} stay in order to the
left of the pair. For each position of the pair, the ordered
points on its left range over a convex set, and a row on the left
can be chosen continuously as the pair moves. Thus only the pair
contributes. Close its path by the omitted parabola segment over
$J$, which has distinct real parts and contributes trivially. The
squared difference
of the roots is $c^2-4z$, which has winding number one on a
large circle. Thus the marked outer product is exactly
$\iota(\beta)\sigma_d$. This includes $d=1$, when the pair is
the entire large configuration.

\subsection{Two fixed exteriors}

It remains to make each end conical while preserving its marked
product. We do this by making the normalized heights independent
of the radius.
For the old exterior choose $\rho>0$ very small. For $r\le4\rho$
write the old graphs as $w=rP(r,\theta)$ on each sheet. We have
$\partial_{\log r}P=O(r)$ by the expansion of $a$ and the formula
for $s/r$. Continue the old sheets unchanged through $2\rho$, then
replace $P(r,\theta)$ by $P(l(r),\theta)$ with $l=r$ initially and
$l$ constant before $4\rho$. Integrating a cutoff gives
$0\le d\log l/d\log r\le1$. The radial derivative of the graph
differs from the derivative at the evaluation radius by $O(\rho)$.
Hence the three bounds stay below $0.45$ and the slope below
$0.23$. Once $l$ is constant, multiply the heights by a positive
factor decreasing from one to a sufficiently small constant on an
annulus, with constant collars and derivative in log radius of
modulus at most $1/50$.
This adds at most $0.45/50$ to the radial bound and $0.45/100$ to
the antiholomorphic bound. The slope remains below $1/4$ and the
round levels remain regular and positive transverse. The final
constant makes $|h_j'|$ arbitrarily small, giving the old conical
end \eqref{eq:affine-cone}.

For the new exterior keep the entire model through $2R$ for $R$
large, then freeze $P=w/r$ by the same procedure before $4R$.
Here $P,P_\theta,\partial_{\log r}P=O(R^{-1/2})$ throughout that
interval, so the cone already satisfies \eqref{eq:affine-cone}.
The common evaluation radius and common positive scales preserve
separation, and the geometric markings along $\theta_0$ preserve
both product calculations.

\subsection{Inserting a tuple below the common sphere}

\begin{proof}[Proof of Theorem~\ref{thm:markov}]
Let $(g_1,\ldots,g_\ell)$ represent any class on the left of
\eqref{eq:affine-Markov}. Choose $r_*$ so small that
$\log(\rho/(4r_*))>200$. On $r\le r_*$ use
Lemma~\ref{lem:affine-models} to realize the tuple with the old
graphs on a collar. Their marked product is $\beta$. Contract the
heights there by a constant $0<\lambda\le1$ until their moduli are
below $\rho/4$ and the slope is below $1/4$, using the holomorphic
cores as in Lemma~\ref{lem:affine-scale}. On $r_*\le r\le\rho/4$
multiply the old graphs by a common positive factor rising from
$\lambda$ to one, constant near the ends and with derivative in log
radius bounded by $1/50$. The length of the interval in log radius
suffices for every $\lambda$. The slope on the annulus is at most
$0.22+0.43/100<1/4$ and the heights at most $0.43r$. Thus the
inserted surface over $r\le\rho/4$ lies strictly inside the round
ball of radius $\rho$. This scaling and taper leave its tuple
unchanged.

Continuing by the old exterior gives a braided affine surface with
the original tuple. For the second surface retain the same inserted
data, add $c-a(z)$ over $r\le\rho/4$, and continue by the whole model
with the new exterior. The extra root stays to the right, with real
part greater than $c/2$ over the small disk. It is outside the round
ball of radius $\rho$ throughout the small-radius region. Thus the two
surfaces agree inside that ball and on a neighborhood of its boundary.
Their common germ there is independent of the inserted tuple.

On the second surface approach the inner meridians along the ray
$\theta_0$. To see why we can read the inner system first, cut the
intervening annulus along the ray. The result is a disk with one
puncture. Reading its boundary expresses the outer positive loop
as the transported inner positive loop followed by a meridian of
the new branch, taken on the corresponding side of the cut. Use
small parallel displacements of the common approach. The first
$\ell$ factors are exactly $\iota(g_j)$ since the extra sheet stays
in a disjoint right half-plane over the inner disk and the approach
preserves the real ordering. The outer product calculation now forces
the last factor to be $\sigma_d$.

The two fixed shells from round radius $\rho$ to large spheres on
the respective cones contain no nodes or radial critical points.
This includes the analytic extension at $(0,c)$ in the second shell.
Compactness and the radial submersion give smooth paths of positive
transverse links. Sufficiently large spheres meet only the cones
because the other heights are bounded over compact base disks.
Make the common joins radial on both sides as in
Lemma~\ref{lem:affine-shell}. By stretching each shell, we identify
its action with an invertible transverse transport preserving the
number of nodes. Under Theorem~\ref{thm:ball}, transport backward
along the old shell and forward along the new shell therefore gives
a bijection between the two orbit sets. Since the surfaces agree
inside the common sphere, the calculation above identifies its
value on every inserted tuple with \eqref{eq:affine-Markov}. The
bijection also shows that if the left side is empty, so is the
right side.
\end{proof}

\begin{corollary}\label{cor:affine-extract}
Given $\beta$ and a factorization of $\iota(\beta)\sigma_d$ of the
indicated kind, a terminating search returns a tuple for $\beta$
and a sequence of Hurwitz moves taking the input to its stabilization.
The smaller tuple is unique up to Hurwitz moves.
\end{corollary}

\begin{proof}
If the input has $q$ single half twists, then $q\ge1$ since the last
strand is moved by the product and squares have trivial permutation.
The exponent sum requires $q-1$ single letters and $\nu$ squares
on $d$ strands. Enumerate the following objects together in order
of total length. We need a smaller tuple of conjugate generators
and squares with these counts, a finite word of Hurwitz moves on
the input, and derivations in the Artin presentations verifying
the smaller product and the letter-by-letter equalities after
stabilization. Include the empty cases. By Theorem~\ref{thm:markov}
a finite witness exists, and the smaller orbit is unique.
\end{proof}

The search gives no complexity bound or general test for equivalence
of two orbits. Specified positive stabilizations can be iterated.
A change of geometric marking conjugates all factors, including the
last one.

%% file: links.tex
\section{Fillings of transverse algebraic links}\label{sec:links}

For a general transverse link the classification of fillings still
leaves us with a Hurwitz equivalence problem. When the link comes
from a plane curve singularity, its deformation space gives a
finite answer. To use it, we must bring an \emph{arbitrary} filling
close enough to the analytic germ for local comparison to apply.
We do so by shrinking the filling faster in the fiber direction
than in the base.

Fix a nonempty positive transverse link \(L\) in the standard
contact 3-sphere. Choose a transverse transport identifying it
with the oriented link of a reduced plane curve germ
\(B=\bigcup_{i\in I}B_i\). This labels the boundary circles by \(I\).
Put
\[
    d_i=\delta(B_i),\qquad k_{ij}=(B_i\cdot B_j)_0,\qquad
    m(A)=\sum_{i\in A}d_i+\sum_{\{i,j\}\subset A}k_{ij},\quad m=m(I).
\]
We work in the standard closed ball in \(\mathbb C^2\) with the
standard symplectic form fixed. A filling is a proper symplectic
immersion of a compact surface, possibly disconnected, transverse
to the boundary and inducing \(L\). Its only multiple points are
ordinary positive transverse double points in the interior. An
isotopy is a smooth family of such immersions that starts at the
given map and fixes the boundary pointwise. We prescribe the final
image up to reparameterization. The double points may move. In a
marked comparison we may prescribe how the nodes and their two
preimages are to correspond at the end.

\begin{theorem}\label{thm:links}
For each \(\nu\ge0\), the isotopy classes of fillings with exactly
\(\nu\) nodes are in bijection with the following finite set of data.

\begin{itemize}
\item Partition the actual boundary circles into nonempty blocks \(A\).
\item For each block choose an integer \(s_A\) with \(0\le s_A\le m(A)-|A|+1\).
\item Require
\begin{equation}\label{eq:linkdata}
\nu=\sum_A s_A+\sum_{\{A,C\}}k_{AC},\qquad
                k_{AC}=\sum_{i\in A,\ j\in C} k_{ij}.
\end{equation}
\end{itemize}

Each block records the ends of one normalization component.
That component has genus \(m(A)-|A|+1-s_A\) and \(s_A\) self-nodes.
Two such components meet at \(k_{AC}\) nodes. The isotopy can
realize any matching of the nodes and their normalization preimages
that respects all component incidences. In particular, the number
of unmarked classes is the coefficient of \(u^\nu\) in
\begin{equation}\label{eq:linkcount}
\sum_{\mathcal P}
                  u^{\,m-\sum_{A\in\mathcal P}m(A)}
                    \prod_{A\in\mathcal P}
                       (1+u+\cdots+u^{m(A)-|A|+1}).
\end{equation}
The sum is over set partitions of the labeled ends.
If two fillings agree as germs at the boundary, the isotopy may
be taken stationary on a common collar. For embedded fillings with
the same boundary germ this gives compactly supported Hamiltonian
equivalence in the open ball.
\end{theorem}

The same coefficient counts the analytic components in
Theorem~\ref{thm:severi}. For \(\nu=0\), every pair of distinct
branches must be joined. Thus there is exactly one embedded filling
class, of genus \(m-h+1\), where \(h=|I|\). This applies in particular
to every positive torus link \(T(p,q)\) in its algebraic transverse
class, using \(w^p=z^q\). It gives the symplectic uniqueness in
\cite[Problem 4.104, Remark~2]{Kirby} for algebraic transverse links.
Whether one can find a path through complex curves and whether
other links admit distinct fillings are separate questions.

For an irreducible germ there is exactly one class for each
\(\nu=0,\ldots,m\). For three mutually transverse regular branches
the series is \(1+u+3u^2+u^3\). These counts refer to the specified
transverse class within the smooth link type.

The first step in the proof is to reduce every filling to a choice
of which nodes to keep in a single perturbation of the germ.

\begin{proposition}\label{prop:reduction}
Fix a sufficiently small maximal analytic nodal perturbation of the
germ on the arc constructed below. Every filling with \(\nu\) nodes
is isotopic, with boundary fixed, to a partial smoothing of this
perturbation that retains \(\nu\) nodes, extended by a common collar.
There are no fillings for \(\nu>m\). For \(0\le\nu\le m\) the number
of classes lies between one and \(\binom m\nu\).
\end{proposition}

We prove the proposition first. Throughout the proof we use the
same transverse transport for all fillings. By
Lemma~\ref{lem:affine-shell} we can attach the slow radial trace
of this transport and undo it by attaching the reversed trace.

\subsection{Choosing a common cone}\label{subsec:linkcone}

Choose unitary coordinates so that \(z\) is a generic projection
and let \(d\) be the multiplicity of the germ. Over
\(0<|z|\le \rho_*\) it has \(d\) distinct graphs, labeled locally,
\[
             z=r e^{i\theta},\qquad w=z h_j(r,\theta).
\]
On each normalization disk we have \(z=t^{a_i}\), and \(w(t)\)
has order at least \(a_i\). Thus \(h_j\) is a convergent power
series in a choice of \(z^{1/a_i}\). In particular, the \(h_j\)
are bounded by \(M\), and
\begin{equation}\label{eq:linkbound}
\max_j(|\partial_{\log r}h_j|+|\partial_\theta h_j|)
                          \longrightarrow0\quad (r\longrightarrow0) .
\end{equation}
Repeated tangent directions cause no difficulty here. We use only
that the sheets are distinct at each positive radius. Their
separation may tend to zero with the radius.

Fix a sufficiently small \(\rho_0>0\) and consider the cone
\(w=z h_j(\rho_0,\theta)\). We claim that its link on the unit
sphere is transversely isotopic to the round link of the germ.
For \(0\le t\le1\) solve on each sheet
\[
             r(1+|h_j(r,\theta)|^2)^{t/2}=\rho_0
\]
and take the direction of \((z,w)\). The logarithmic derivative
of the left side with respect to \(\log r\) is uniformly greater
than \(1/2\) by \eqref{eq:linkbound}. The unique solution with
\(\rho_0/\sqrt{1+M^2}\le r\le \rho_0\) varies smoothly and satisfies
\(\partial_\theta\log r=o(1)\). If two directions coincide, the
arguments and the \(h\) values agree. The radii then agree as well,
so the two sheets coincide. The contact form on the angular tangent
has the sign of
\[
             1+|h_j|^2+\operatorname{Im}(\overline{h_j}\, d h_j/d\theta)
\]
where we take the total angular derivative along the solution.
This is positive by \eqref{eq:linkbound}, and the orientation is
that of a positive turn in the base. The endpoints give the cone
link and the round link dilated to unit radius. After decreasing
\(\rho_0\) if necessary, the cone satisfies the inequalities of
Section~\ref{sec:ruling}.

For the binomial germ the two moduli are constant on a small
sphere, and the arguments satisfy \(p\arg w=q\arg z\) modulo
\(2\pi\). This is the positive torus link with its complex
orientation. Varying the two positive moduli on the unit sphere
preserves positive transversality.

Make the collar of the filling radial, transport its boundary, and
extend by the cone. Apply Theorem~\ref{thm:ruling} to braid the
resulting affine surface without boundary, keeping the end fixed.
Write \(F\) for this braided surface. Its projection has nonnegative
oriented area. The surface is holomorphic on disks at the simple
branches and at both preimages of each node. Away from the branch
points the antiholomorphic graph derivatives are bounded. Choose
\(R\) so large that \(F\) equals the cone on a neighborhood of
\(|z|\ge R\), including a collar on the inner side.

\subsection{A family converging to the germ}\label{subsec:linkapproach}

We now shrink the compact part of the surface. Let \(T\) tend to
infinity through positive integers and set \(b=1/T\) and
\(aR=\rho_0 e^{-3T}\). Over \(|z|\le aR\) take the image of the
compact piece of \(F\) under
\begin{equation}\label{eq:linkscale}
(z,w)\longmapsto(az,ab w).
\end{equation}
The distance of its oriented tangent planes from the set of complex
lines tends uniformly to zero. Indeed, on each regular graph the
antiholomorphic derivative is multiplied by \(b\). A graph with
antiholomorphic slope of norm \(c\) admits the triangular structure
of \eqref{eq:affine-J} at distance at most \(2c\) from the standard
one. At the branches and nodes the cores are complex. In particular,
the \emph{same} standard structure works for both planes at a node.
The diameter tends to zero because \(F\) is bounded over the fixed
disk. The scaling also preserves positivity on the surface, since
the pullback of the form divided by \(a^2\) is
\((1-b^2)\omega_z+b^2\omega_0\).

It remains to join the scaled core to a fixed annulus of the analytic
germ and then to the prescribed cone. On the exterior put
\(s=\log(r/(aR))\) and use
\begin{equation}\label{eq:linkjoin}
w=z\,\beta(s)h_j(\rho(s),\theta) .
\end{equation}
The two profiles let us vary the height scale independently of
the radius at which we evaluate the sheets. We choose them as
follows.

\begin{itemize}
\item On \(0\le s\le2T\), let \(\rho=\rho_0\exp(-T\phi(s/T))\).
Take \(\phi\ge0\) on \([0,2]\), vanishing near 0, at least \(1/4\)
on \([1/2,2]\), and equal to \(3-x\) near \(x=2\). Thus \(\rho=r\)
near the right endpoint and \(|d\log\rho/ds|\) is uniformly bounded.
Keep \(\beta=b\) through \(s=T/2\), then increase it smoothly to 1
before the right endpoint with \(|\beta'|\le C/T\). Both profiles
come from fixed smooth cutoffs in \(s/T\).
\item Thereafter set \(\beta=1\) and \(\rho=r\) until
\(r=\rho_0 e^{-2}\). Extend \(\log\rho\) smoothly as a function of
\(\log r\), equal to \(\log\rho_0\) for \(r\ge\rho_0\), never
exceeding \(\log\rho_0\), and with bounded derivative. For this fixed
extension, cut off \(\log(r/\rho_0)\) between \(-2\) and 0. The
derivative bounds are independent of \(\rho_0\).
\end{itemize}

These choices give smooth matching at both collars. In each fiber
the sheets in \eqref{eq:linkjoin} remain distinct because they all
use the same positive factor and the same positive evaluation
radius. On each sheet of \eqref{eq:linkjoin} the antiholomorphic
graph derivative is bounded by
\begin{equation}\label{eq:linkestimate}
\tfrac12\bigl(M|\beta'|+
       \beta(|\partial_\theta h_j|+
         |d\log\rho/ds|\,|\partial_{\log\rho}h_j|)\bigr).
\end{equation}
This follows by differentiating \(z\) times a function of
\((\log r,\theta)\). First choose \(\rho_0\) sufficiently small
using \eqref{eq:linkbound} and the fixed derivative bounds, and
then take \(T\) large. This makes \eqref{eq:linkestimate} less than
\(1/4\). On the first piece the bound even tends uniformly to zero.
For \(s\le T/2\) we use the small factor \(b\), and for \(s\ge T/2\)
on this piece we use \(\rho\le\rho_0 e^{-T/4}\). On the subsequent
analytic annulus the derivative vanishes. The resulting surfaces
are symplectic and agree from radius \(\rho_0 e^{-2}\) outward,
independently of \(T\) and \(F\).

To see that these surfaces are isotopic to \(F\) with the end fixed,
first interpolate \(\log\rho(s)\) to \(\log\rho_0\) along the entire
join, keeping \(\beta\) fixed. The same derivative bound and
the smallness of the sheet derivatives over \(0<\rho\le\rho_0\) ensure positivity by
\eqref{eq:linkestimate}. Next interpolate \(\beta\) to 1 and
simultaneously \(b\) to 1 in \eqref{eq:linkscale}. The projection
on the core is nonnegative, so the convex combination of forms
above remains positive. The sheets on the annulus stay disjoint.
Finally undo the remaining positive dilation. For each fixed \(T\)
these changes have common compact support on the images and give
smooth families on fixed normalizations using the collar
reparameterization of Section~\ref{sec:ball}. The support may
depend on \(T\).

Cut along a sufficiently small fixed regular annulus inside
\(r<\rho_0 e^{-2}\). We check the two approach conditions of
Theorem~\ref{thm:comparison}. On every compact subset of the
comparison box with its buffer, away from the origin, the patches
eventually agree with the original germ. Indeed, the distance of
any changed point from the origin is at most the larger of
\(a\sup_{F\cap\{|z|\le R\}}\|(z,w)\|\) and
\(\sqrt{1+M^2}\rho_0e^{-T}\). Agreement on an entire punctured
neighborhood need not hold. In the region \(s\le2T\), the bound
\(|w|\le M r\) on the join and the shrinking of the core exclude
any other limiting support. The simultaneous plane condition at
the origin follows from \eqref{eq:linkscale}--\eqref{eq:linkestimate}.
Since the core shrinks to zero, we may take a bidisk with a buffer
in which the patches avoid the fiber boundary.

Local comparison now applies with the standard structure and a
tolerance small enough for the fixed Euclidean form. It gives a
relative symplectic nodal isotopy from the patch to a small partial
smoothing of a chosen maximal deformation, joined back to the germ
on a regular collar. For an embedded approach we always obtain the
fully smoothed class. We extend by the unchanged exterior and
reverse the ball correspondence. Throughout, every filling uses
the same transverse transport.

\subsection{Choosing one maximal perturbation for all fillings}\label{subsec:linkarc}

Local comparison may require a different perturbation size for
each filling. To explain why a single perturbation nevertheless
suffices, we first construct an analytic arc of sufficiently small
maximal deformations whose normalizations consist of \(h\) disjoint disks.
We use the rational cap of Section~\ref{subsec:planecaps}.

Realize the singularity on a union of \(h\) rational projective
curves, one for each branch, with only nodes outside its box. Use
the local holomorphic coordinates of that construction. Vary the
homogeneous polynomial triples defining the normalization maps
on the projective lines along a single complex affine line of
coefficients through the original data. Choose the other endpoint
generically, now without jet constraints. For every sufficiently
small nonzero parameter, the maps are immersions with distinct
images of the given degrees, only ordinary nodes, and no higher
coincidences. Indeed, as in the cap construction, incidence with
one, two or three marked source points shows that the exceptional
coefficients form a constructible set. The same interpolation
dimension counts put this set in a proper algebraic subset of
coefficient space. Since the other endpoint lies outside
this subset, the line meets it in only finitely many points.

Each exterior node persists singly by transversality. Local
injectivity and compactness exclude additional nodes on compact
exterior pieces. On each normalization the preimage of the small
inner region remains a disk, by regularity and transverse motion
at the cut and compactness away from it. For a cut in the base,
the local parameterization on the original disk has
\(z=t^{a_i}\), and the rest of the rational curve misses the
smaller box. The curve misses the fiber walls, and the base circle
is a regular level. Thus the cut moves only by a small graph in
the source collar. The resulting inner deformation is analytic in
the chart, with the required closeness on a fixed buffer. Its
equation can equally be obtained from the symmetric functions of
the sheets of the proper projection as in Section~\ref{subsec:perturb}.

By the closed adjunction formula \eqref{eq:planeadj}, the
\emph{total} delta invariant stays constant because the degrees,
genera and number of components stay constant. Subtracting the
unchanged exterior nodes leaves exactly \(m\) interior nodes.
For each pair of distinct disks we can likewise subtract the
exterior intersections from the fixed total intersection number.
The number of nodes between the disks is therefore the original
local intersection multiplicity, which is positive. For one smooth
branch the empty list works as well.

Restrict this arc to small positive real parameters. At any such
parameter, each choice of \(\nu\) nodes to retain gives a filling
with \(\nu\) nodes. Smooth the other \(m-\nu\) pairs using the
complex structures at the crossings and the local product surgery
of Section~\ref{subsec:planesurgery}. Keep the regular exterior
fixed by a cutoff and use \eqref{eq:linkjoin} on the common outer
annulus. Small surgeries on the same subset give the same class.
On any compact subinterval of positive parameters the nodes remain
separate, so the same argument lets us transport the chosen subset
and surgeries with sufficiently small radii and smoothing parameters.
Throughout, use the same outer identification with \(B\) by small
regular graphs. The radii need not be uniform as the parameter tends
to zero.

We can now fix a single small positive parameter. Given a filling,
first choose a parameter small enough for its comparison and then
transport the resulting subset to the fixed parameter. This avoids
any need for estimates uniform over all fillings. The construction
gives existence, and the \(\binom m\nu\) choices give the upper
bound.

When \(\nu=0\), at least one smoothing joins each pair of distinct
initial disks. Thus the result is connected, with \(h\) boundary
circles and Euler characteristic \(h-2m\), since each smoothing
removes two open disks and adds an annulus. Its genus is therefore
\(m-h+1\). For equal boundary germs, the assertion follows from
the stationary collar and the Hamiltonian construction using the
normal velocity in Lemma~\ref{lem:affine-shell}.

This proves Proposition~\ref{prop:reduction}.\nobreak\hfill\hbox{\quad\qedsymbol}

\begin{example}
To see why the upper bound need not be sharp, consider
\(B=\{w^2=z^4\}\), with two branches and \(m=2\). For the deformed
graphs \(w=\pm(z^2-c)\), the two transverse intersections lie over
\(\pm\sqrt c\) for any small \(c\ne0\). As \(c\) travels once around
a small circle centered at zero, the nodes exchange places. Keep
the graphs cut off to the original separate sheets on a common
outer collar throughout. By Section~\ref{subsec:planesurgery} we
can carry a smoothing of just one node around the loop. We return
to the same arrangement with the other node smoothed and the
exterior fixed. Thus two different retained subsets give the
same class.
\end{example}

\subsection{Analytic paths and fixed boundary}\label{subsec:transfer}

\begin{proof}[Proof of Theorem~\ref{thm:links}]
By Proposition~\ref{prop:reduction} we may work at a common maximal
perturbation, as close to the central germ as necessary for
Theorem~\ref{thm:severi}. We explain why paths in the analytic base
give precisely the comparisons needed with the actual boundary fixed.

A nearby analytic perturbation in the bidisk has a monic equation
close to the original one on a buffer. This follows from the
symmetric coefficients on the regular outer annulus and the maximum
principle. As in Section~\ref{subsec:split}, a small change of
coordinates and a small unit carry this equation to a member of
the small miniversal family. Fix the base equation using the
distinguished Weierstrass convention. On a smaller box the coordinate
change and its derivative are arbitrarily close to the identity.
The derivative bound on a convex box therefore lets us interpolate
to the identity through biholomorphic embeddings, keeping a buffer
at the boundary. The scalar unit leaves the images unchanged.

On a smaller regular annulus we use a fixed smooth cutoff to join
the small disjoint graphs back to the original germ. Once the
annulus is fixed, \(C^1\) smallness keeps the interpolation
symplectic, including the insertion and removal of the cutoffs.
The sheets are graphs over the original collars, which need only
be local sheets over the base circle. All inner changes stay away
from these collars, so no crossing passes through them. We thus
preserve the given ends while tracking the intersections on the
normalizations.

At a maximal member, set the parameters of the nodes we wish to
retain to zero and take the others sufficiently small and nonzero.
In a Morse box this gives either the retained crossing or the
product smoothing. The holomorphic Morse chart and the small
exterior graphs identify this construction with the surgery
chosen earlier, up to isotopy of the smoothing parameters and
collars. In particular, Section~\ref{subsec:planesurgery} applies
with the standard complex structure at the analytic nodes.

Conversely, we can work with members of the \(\nu\)-nodal open
stratum itself and the same outer annulus. A nodal path in the
analytic base gives a symplectic isotopy by using the same cutoff
throughout and leaving the exterior fixed. Choose piecewise smooth
paths in the smooth stratum and smooth the joins in time. Using
local branch disks at the nodes and regular graphs elsewhere, lift
time on the family of compact normalizations. The resulting
parameterizations start at the given one. If necessary, correct the
boundary velocity along the fixed boundary. For a loop, the procedure
preserves the permutation of the nodes and the action on the two
preimages of each node, since the changes at the cut never reach a
node.

To realize an admissible pattern \eqref{eq:linkdata}, use the
spanning trees and additional smoothed edges of
Theorem~\ref{thm:severi}, followed by the annulus and ball
construction.
Conversely, the normalization graph of a partial smoothing gives the
indicated partition and counts. A symplectic isotopy of the allowed
immersions preserves these data. The ends are fixed, no nodes
collide, and no new components appear. Nor can a tracked node
disappear by coalescence of its two preimages, since a compact path
of immersions is uniformly locally injective. Exactness rules out
closed components.

If the data agree, Theorem~\ref{thm:severi} gives a nodal path
between the analytic representatives in the common small base.
The preceding construction turns it into the required unmarked
isotopy. If we prescribe a matching, first transport the markings
on both sides through the reductions. The induced matching of the
analytic representatives respects the block incidences, so
Corollary~\ref{cor:localmarks} realizes it. Reversing the second
reduction recovers the prescribed matching. This proves the
classification and the count
\eqref{eq:linkcount}.

When the original boundary germs agree, the construction also
preserves the markings as we make the isotopy stationary on a
common collar. Indeed, the two-sided radialization at an interior
level in Lemma~\ref{lem:affine-shell} takes place away from all
nodes. The fixed shell acts by transport along a specified path of
transverse links. Reversing the path and contracting the excursion
gives the inverse. These comparisons involve only annuli and
dilations, which preserve the labels of the nodes and their
preimages in the core. We can therefore make the same marked
comparison inside and glue on the fixed shell. For embedded fillings
we use the compactly supported extension of the symplectic normal
velocity given there.
\end{proof}

\subsection{Reading the invariant on a braid}\label{subsec:linkbraids}

Let \(\beta\) be any braid whose transverse closure lies in the
specified transverse class, and fix a transport identifying its
cycles with \(I\). Choose a geometric identification of the reference
configuration and label its strands. Consider ordered factorizations
into positive half twists and their squares, counting each square as
one node. As before, a positive half twist is a conjugate of a
positive Artin generator, products are read in traversal order, and
equivalence allows only Hurwitz exchanges and their inverses.

\begin{corollary}\label{cor:alglinks}
For exactly \(\nu\) squares, the based Hurwitz orbits are indexed by
the partitions and integers of Theorem~\ref{thm:links} satisfying
\eqref{eq:linkdata}. To read the invariant, take the orbits of the
subgroup generated by the strand permutations of the factors.
These are unions of cycles of \(\beta\) and give the blocks.
For each square find the unique pair of strands with nonzero
pairwise linking number. Count this square once within the
corresponding block or between the two corresponding blocks. The
partition of the cycles and the internal counts form a complete
invariant. In particular, \eqref{eq:linkcount} counts the orbits
even when the number of strands in the braid differs from the
multiplicity of \(B\).

Moreover, we may choose the exchanges carrying one tuple to another
to induce any prescribed bijections between their squares and
between the corresponding pairs of strand labels, provided the
bijections preserve incidence with the same blocks. We mark the
two labels of \emph{each} square separately. These matchings need
not come from a single permutation of all the strands. More
precisely, under the exchange
\[
                           (a,b)\mapsto(aba^{-1},a),
\]
carry the factor \(a\) unchanged into the second slot. Carry any
mark of the square \(b\) into the first slot, changing each of its
two labels \(j\) to \(\sigma_a^{-1}(j)\), where \(\sigma_a(i)\)
is the arriving label of the strand that started at \(i\) under
\(a\). Use the inverse rule for an inverse exchange. The labels
here are those of the pair belonging to the given square before
and after the exchange. In particular, the stabilizer of a fixed
tuple under Hurwitz moves induces the whole finite group
\eqref{eq:monodromy} of Theorem~\ref{thm:markings} on the square data.
\end{corollary}
\begin{proof}
Theorem~\ref{thm:ball} realizes each tuple with a common thin cone
and a marked outer fiber. It identifies normalization components
with permutation orbits and the two preimages of a node with the
two labels of its square. To see the latter identification, lift
the path from the reference fiber to the exceptional value on the
normalization. At a node both sheets are unbranched, so precisely
two starting labels lift to the two distinct source points over
that node. Circling the node locally does not interchange them.
The local square gives linking number one on that pair and zero
elsewhere.

After the exchange of meridians, the path to the exceptional value
of \(b\) begins with the loop for \(a\), giving exactly the displayed
rule. We may keep the spoke to
\(a\) up to turns around its own small circle. Equivalently,
homotopic based meridians about a given puncture determine the
spoke up to turns about that puncture. Indeed, the centralizer of
a free generator in the free group of the punctured disk consists
of its powers, as one sees by canceling initial and final copies of
the generator in a reduced word. These permutations preserve the
blocks and the two counts, proving necessity. The unmarked
classification follows at once from Theorem~\ref{thm:links} and
the based bijection.

For sufficiency with markings, realize both tuples by braided
surfaces satisfying the slope bound. Truncate them at a common
large sphere with the same boundary. Use the lifting rule to match the node preimages according
to the prescribed pair labels. The markings respect components by
assumption, so Theorem~\ref{thm:links} supplies an isotopy realizing
them. Take the version stationary on a common collar, extend by
the original cone, and undo the common scaling. We obtain an affine
isotopy with fixed end and both endpoints braided as required.

In the invariance proof of Theorem~\ref{thm:ruling} we identify
the projections \(p_t\) by diffeomorphisms fixed on the reference
fiber. The exceptional values in the transported family remain
distinct, so we can follow a system of meridians and their spokes.
Regular lifts depend continuously on time. At a node the two lifts
continue on the separate source disks because the projection on
each is regular. Thus the tuple stays constant in these moving
meridians, with precisely the requested tracking of preimages.

The final fiberwise diffeomorphism over the identity preserves
both the starting labels on the reference fiber and the assignment
of each lifted path to its preimage. As in the proof of
Theorem~\ref{thm:ruling}, contract the base parameter of the fiber
diffeomorphism \(H_z\) to \(z_*\) while continuing to read the
configurations over the regular loop. Thus the based braid elements
are unchanged. Passing from the transported meridians to the
prescribed final ones gives Hurwitz moves realizing the required
matching.
\end{proof}

Once the transverse class and its identification are given, the
unmarked criterion uses only the permutation and linking data of
the tuples. Recognizing the transverse class of an arbitrary braid
is a separate problem. The equivalence proof uses no simultaneous
conjugations, extra strands or extra pairs of factors.

%% file: twists.tex
\section{Full twists and algebraic curves on ruled surfaces}\label{sec:twists}

For a positive power of the full twist, the classification of algebraic
links takes a particularly simple form. Each strand gives one end, and
every pair of branches has the same intersection multiplicity. We will
use this symmetry both to describe the orbits and to realize each of
them by a monic equation with explicit degree bounds.

Let \(d,N\ge1\).
Write \(\Delta_d^2\) for a full positive turn of \(d\) points in the plane, trivial for \(d=1\).
Consider the ordered factorizations
\[
       \Delta_d^{2N}=g_1\cdots g_s,\qquad
       g_j\sim\sigma_1\ \text{or}\ \sigma_1^2\quad\text{in }B_d .
\]
Each factor is conjugate to one of the two indicated powers. For \(d=1\)
we use the empty product. We count a square as a single factor.
Fix a geometric identification and label the reference points \(1,\ldots,d\).

\begin{theorem}\label{thm:twists}
Modulo Hurwitz moves, the classes are in bijection with partitions of the \(d\) labeled points into nonempty blocks, with one integer \(\delta_i\) attached to each block of size \(e_i\), subject precisely to
\begin{equation}\label{eq:full}
0\le \delta_i\le N\binom{e_i}{2}-e_i+1.
\end{equation}
The blocks are the orbits of the group generated by the permutations of the factors.
The unique nonzero pairwise linking number of each pure square
identifies its pair of strands. The number of squares with both ends
in block \(i\) is \(\delta_i\).
There are \(N e_i e_j\) squares joining distinct blocks \(i,j\).
For factorizations with exactly \(\nu\) squares we require
\[
    \nu=\sum_i\delta_i+N\sum_{i<j}e_i e_j .
\]
The number of single positive half twists is \(N d(d-1)-2\nu\).
After allowing simultaneous conjugation, the invariant is precisely the multiset of pairs \((e_i,\delta_i)\) with these constraints.
\end{theorem}

If there are no squares, the partition has only one block, so there
is a single orbit even before we allow simultaneous conjugation.
For \(N=1\), Theorem~\ref{thm:twists} with arbitrary square count
\(\nu\) gives the full case without cusps (\(\kappa=0\)) of
Auroux's Question~4.1 \cite{Auroux}, where simultaneous conjugation
is allowed. The exponent sum then gives \(d(d-1)-2\nu\) half twists.
Section~\ref{subsec:ruled} constructs algebraic representatives on Hirzebruch surfaces.
Here it matters whether we assign one factor to each critical point
or one to each distinct critical \emph{value}.

We give two proofs that the data suffice. The first is an immediate
application of Corollary~\ref{cor:alglinks}. The second explains how
to pass from one smoothing pattern to another by moving sections and
deforming them locally. It uses Proposition~\ref{prop:reduction} and
the based correspondence, and avoids the monodromy calculation for
arbitrary branches.

\subsection{Graphs of polynomial sections}\label{subsec:polys}

Consider the reduced germ
\[
             \prod_{i=1}^d(w-\lambda_i z^N)=0
\]
with distinct complex numbers \(\lambda_i\).
Its branches are smooth and any pair has local intersection number \(N\), so the delta invariant is \(m=N\binom d2\).
On the cone used in the reduction, over the circle of radius
\(\rho_0\), the fiber points are given, up to a common positive
radial factor, by \(\lambda_i e^{iN\theta}\).
For small \(\rho_0>0\) this cone meets the affine slope condition, including when \(N=1\).
In this identification its braid is exactly \(\Delta_d^{2N}\).
Each outside sheet has its own fixed label.
Corollary~\ref{cor:alglinks}
now gives the based classification with \(m(A)=N\binom{|A|}{2}\).

For the geometric proof, perturb the branches to the graphs
\[
          w=q_i(z)=\lambda_i z^N+\sum_{k=0}^{N-1}a_{ik}z^k
\]
with sufficiently small lower coefficients.
Choose the coefficients so that each difference has simple roots and
no two pairs have a root in common. These conditions exclude only
finitely many proper complex algebraic subsets.
For a specified pair one may choose its lower coefficients arbitrarily by varying one of the two polynomials.
For two distinct pairs the differences have independent lower coefficients, including pairs sharing a vertex.
Thus none of the individual discriminants or resultants vanishes identically.
For small coefficients all roots are inside any prescribed small base disk and the graphs converge smoothly on the outer annulus to their respective original sheets.
We obtain a maximal nodal deformation with \(N\) nodes for each pair,
all in the local box.
Cut back to the original graphs on a fixed regular collar, using the same join to the cone as in the reduction.
The sheets are separated there and the cutoff errors can be made arbitrarily small in \(C^1\).
The return to the cone has the bound \eqref{eq:linkestimate}.

By the reduction and the based correspondence, it suffices to compare
partial smoothings of this one arrangement. The point is that
Theorem~\ref{thm:comparison} allows us to choose the maximal deformation.
To make the choice independent of the filling, one may take the arrangements \(t^Nq_i(z/t)\), \(0<t\le1\), with small initial coefficients.
The node positions scale in the base by \(t\), and the coefficients of degree \(k<N\) by \(t^{N-k}\).
For each filling, apply comparison at a sufficiently small positive
\(t\), then transport the surgeries back to \(t=1\) over a compact
interval as in Section~\ref{subsec:linkarc}. Conversely, every partial
smoothing gives a filling and therefore an orbit.

Record a partial smoothing by a multigraph \(G\) on the \(d\) labeled vertices, with \(N\) available edges between each two different vertices and no loops.
Put an edge into \(G\) when the corresponding node is \emph{smoothed}. The other nodes are retained.
The connected components of \(G\) are precisely the blocks of boundary
labels on the components of the normalization.
Initially each vertex is a disk, and a smoothing removes two small disks and adds an annulus.
For a block of \(e\) vertices with \(s'\) included edges, its normalization has \(e\) boundary circles and Euler characteristic \(e-2s'\).
Thus
\[
          g=s'-e+1,\qquad \delta=N\binom e2-s' .
\]
All \(N e_i e_j\) interblock nodes remain.
These counts give \eqref{eq:full}. Every allowed \(s'\) is obtained by taking a spanning tree and then adding enough available edges.
Singletons require no edges.
Proposition~\ref{prop:affine-labels} shows that we can recover the
partition and all these integers from any tuple in the orbit.
Equivalently, a fixed-boundary isotopy tracks the components by the boundary, and the nodes by their two preimages.
Counting exponents gives the number of half twists. It remains to
connect any two smoothing patterns with these data.

\subsection{Moving the intersections}\label{subsec:geometric}

We will permute roots, transfer a smoothing across a triangle of
sections, and turn a spanning tree into a star. These moves have
precedents in Shevchishin's proof of
\cite[Lemma~2.4, pp.~28--29]{ShevSeveri} for the algebraic Severi
problem on a ruled surface. For the based boundary problem we give a
local path of cubics and describe the exchanges of the remaining edges
explicitly.

All paths below take place in a small coefficient ball or are rescaled into it using \(q_i\mapsto t^Nq_i(z/t)\).
We rescale the entire compact path of arrangements at once, choosing
\(t\) small enough for common crossing boxes, separation on the
exterior, and the cutoffs.
To compare with the original reference arrangement use the scale path in Section~\ref{subsec:polys}, preserving all labels.
On a compact path of good arrangements one transports surgeries at small scale using the ordinary product models at transverse nodes.
This gives a smooth symplectic isotopy relative to the outer collar, by Section~\ref{subsec:planesurgery}. The small smoothing parameters may be reduced before any particular compact path.
The complement of the bad algebraic subsets in coefficient space is path connected, also inside a small ball.
Indeed, the complex line through two good points contains only finitely
many bad points, which we can bypass inside the ball. Along a good
path each node stays on its original pair of sheets.

\subsubsection{Independent permutations within each pair}\label{subsec:parallel}

Suppose \(N>1\). We first show that monodromy induces the full
symmetric group on the \(N\) roots of any one difference. At this stage we
place no restriction on the permutations for the other pairs.
Initially exclude only the discriminant of this difference.
The map to its \(N\) lower coefficients is a surjective affine projection with a linear splitting after translation.
In the simple-root space, exchanging two roots along a small disk around a connecting arc disjoint from the other roots realizes their transposition.
The root coordinates modulo permutation identify this space with the coefficient space of simple-root polynomials of the given leading coefficient.
Lift these loops, keeping the other coordinates constant in a splitting.
One can perturb any such based loop by a small homotopy off the finitely many other bad algebraic sets while preserving simple roots of the chosen pair.
To do so, approximate the loop by a polygon with good vertices in
this open set and make arbitrarily small detours in the complex lines
containing its edges. The root permutation is unchanged.

We next construct one transposition for the chosen pair that acts
trivially on all other pairs.
Choose the difference with one ordinary double root and the rest simple.
We can make all remaining roots simple and avoid coincidences between
different pairs by choosing the other polynomials one at a time.
For a new polynomial its difference with any given old one has arbitrary lower coefficients.
At each of the finitely many old collision values, choose the new
section to avoid the values of all the old sections.
Two differences involving the new polynomial could vanish together only at an old collision value.
This gives the required configuration.
Replace the quadratic factor at the double root by
\((z-z_0)^2-\epsilon\), let \(\epsilon\) run around a small circle
centered at zero, and lift the loop by a linear splitting as above.
The other pairs extend as simple-root families over this small disk and have trivial permutations.
Connect this loop to the base arrangement by a good path. Conjugating
the resulting transposition by the loops from the first step gives
every transposition on this pair, still acting trivially on the others.
Scaling the finite paths used for any permutation as explained above gives the same result with arbitrarily small coefficients.
For \(N=1\) there is no choice.
We can therefore permute each family of parallel edges independently.

\subsubsection{Transferring a smoothing near a triple point}\label{subsec:cubic}

Choose one edge on each side of a triangle of distinct vertices.
If exactly two of the three edges belong to \(G\), we can replace
them by \emph{any other two}, leaving every other edge unchanged.

First arrange for the three sections to have one ordinary triple point.
All other intersections should be transverse and lie over distinct
base points away from the triple point.
For \(N=1\) take three lines through the origin with the specified distinct slopes.
For \(N>1\) require the three polynomials to vanish at zero.
After division by \(z\) their leading coefficients are still distinct and the resulting polynomials of degree \(N-1\) have free lower coefficients.
Choose distinct constant terms and apply the conditions of Section~\ref{subsec:polys} to their differences to make all other roots simple, nonzero and distinct.
Add the remaining sections by the argument of Section~\ref{subsec:parallel}. This realizes the required ordinary triple.
Split it by a small constant change of the third section, leaving the pair we wish to retain through the origin.
The three nearby intersections are separate and simple, by the three distinct derivatives.
More explicitly, the first-order displacement of each intersection
involving the shifted branch is the negative of the shift divided by
the corresponding slope difference. These two differences are distinct.
A good path from the reference arrangement, followed by independent
permutations, brings the three chosen edges to these crossings with
the prescribed smoothing pattern.
All other surgeries can be carried to positions away from this triple.

To change the smoothing locally, we first put all three choices of
retained crossing in the same coordinates and fix a common exterior.
In holomorphic coordinates near the triple point we can straighten
the three germs simultaneously to lines with equations \(\ell_i=0,\ell_j=0,\ell_k=0\) through zero.
Straighten two to the axes, write the third as \(y=x u(x)\) with \(u(0)\ne0\) and absorb the unit into the second coordinate.
Use a regular outer annulus about the origin.
All small deformations are cut back there to the same concurrent triple by small graphs in these coordinates.
The ambient form tames the complex structure on this chart, so the small collar changes are symplectic.
All unmoved branches outside this chart stay separate nearby.

We can also make the small shift in these straight coordinates.
In the coordinates in which the unshifted third line is \(y=c x\), with the two retained lines the axes, a small polynomial shift of the third branch becomes \(y=c x+v(x)\) with \(v\) small holomorphic and \(v(0)\ne0\).
Indeed the displaced branch misses the origin and is still a graph on a smaller fixed disk.
Interpolate \(v(x)\) to \(v(0)\).
The branch meets each axis once and transversely by smallness and retains the nonzero shift at zero.
This step and its reverse work for any choice of the retained pair, by a linear change of the straight coordinates.
Carry the two smoothings as before.

Before making this comparison, undo the small coefficient shift
outside the inner neighborhood of the triple point.
Use the family of exteriors tending to the triple configuration, cutting to the concurrent reference on the inner regular collar for the whole family.
Initially insert this cutoff by interpolation.
The other nodes remain transverse throughout, so we can transport
the surgeries there.
No control at the triple itself is needed in these exteriors.
Reverse this procedure with the new shift afterwards.
Thus the same fixed exterior can be used during the local change.

In the common straight coordinates put \(F=\ell_i\ell_j\ell_k\).
A shifted arrangement retaining \(i,j\) through zero has equation
\[
                F-c_0\ell_i\ell_j=0,\qquad c_0\ne0 .
\]
For this fixed small \(c_0\), perturb the homogeneous quadratic term slightly to a quadratic \(Q\) that is nondegenerate and shares no zero direction with \(F\).
The origin remains a node.
There are no other singularities of \(F+Q=0\), since Euler's identity at a singular point would give \(3F+2Q=0\), hence \(F=Q=0\).
The two separated crossings of the shifted third line are therefore smoothed.
To justify that these are exactly the chosen surgeries, take the perturbation sufficiently small on fixed boxes around the three transverse nodes of the shifted arrangement.
Near each, the Hessian is invertible so the critical point moves uniquely, with a holomorphic Morse chart in which the equation is \(xy=t\).
The parameter vanishes at the retained node and is nonzero at the two others.
For instance, translate to the critical point and use Taylor's integral
formula to write the nonconstant part as a quadratic with a holomorphic
symmetric matrix. In fixed normalized coordinates a local holomorphic
matrix square root conjugates this nearly constant nonsingular matrix
to its central value.
The charts can be chosen close to the originals.
On the intervening compact regular pieces use small graph interpolation and the collar cutoff.
The same local surgery argument identifies the result with the two
product smoothings and the retained node.

In a sufficiently small complex ball, the admissible quadratics
\(Q\) form the complement of a discriminant and three linear
hyperplanes. This set is path connected.
Take the ball so small that the outer regular collar works throughout.
The only singular point in the inner box is the origin with two transverse complex branches.
Compactness and the regular collar exclude loss through its boundary.
To obtain a smooth family of normalizations, separate the two local
branches at zero, apply the implicit function theorem on the regular
part, and lift the time coordinate on the compact cut portions.
Hence this is an isotopy with exactly one retained positive node in the box.
Join to the corresponding perturbation for either other retained pair and reverse the local preparation.
The three choices use the same \(F\), rescaling the shifted line equations by nonzero constants as necessary.
Return along good paths and use independent permutations to restore
the other edge labels. The triple point serves only to set up the
coordinates. The local isotopy itself has one node throughout.

\subsection{Connecting the choices}\label{subsec:star}

Work separately on each component with \(e\ge2\) vertices.
The moves preserve connectivity and the number of included edges there.
Choose a root vertex \(r\).
Whenever some vertex is not joined directly to \(r\), take a shortest path from \(r\) to one such vertex, beginning \(r,u,v\).
The pair \(r,v\) is absent.
Keep the edge \(r,u\) and switch the included \(u,v\) to \(r,v\) in this triangle.
The number of distinct neighbors of \(r\) increases.
Repeat to obtain a star, and reserve one included edge on each spoke.

It remains to move the extra edges while preserving their number.
Call each available position outside the reserved star a slot.

For \(N=1\) the remaining slots are the pairs of leaves.
For distinct leaves, we can move an edge from an occupied slot
\(i,j\) to an empty slot \(i,k\).
First replace \(r,i\) by \(i,k\) using \(r,k\) as the second included edge.
Then replace \(i,j\) by \(r,i\) using \(r,j\).
This restores the star.
The graph of slots related by sharing a leaf is connected whenever there are any slots.

For \(N\ge2\) the remaining slots comprise \(N-1\) copies of every spoke and \(N\) copies of each leaf pair.
A spare slot on \(r,i\) exchanges occupancy with one on \(i,j\) by a single triangle move using the reserved \(r,j\), whenever exactly one of those two slots is occupied.
Copies within a pair can be permuted by Section~\ref{subsec:parallel}. The resulting graph of slots is connected for \(e\ge3\), since each leaf pair is linked to the spare spokes at both its ends.
For \(e=2\) there is just the parallel family.

Transpositions along the edges of a finite connected graph generate
every permutation of its vertices, as one sees by following paths.
Apply this to the graph of slots. We can omit any swap of two occupied
or two empty slots, and every remaining swap is an allowed move.
Thus we can pass between any two placements of the same number of
edges, including the empty and full placements. If there are no slots,
there is just one placement.
This proves sufficiency, and hence the based classification.

A simultaneous conjugation permutes the labels as well as changing the geometric marking.
Every permutation occurs because \(B_d\to S_d\) is surjective, and the product is unchanged because it is central.
Applying the based classification after matching labels gives precisely the multiset classification of Theorem~\ref{thm:twists}.\nobreak\hfill\hbox{\quad\qedsymbol}

The proof gives a finite test for equivalence in this case. Once the
product and the types of the factors are given or verified, we need
only the permutations, the block partition, and the pairwise crossing
counts of the pure factors divided by two.
The proof does not bound the word lengths of arbitrary conjugators in a search for factorizations.

\subsection{Algebraic representatives on ruled surfaces}\label{subsec:ruled}

Let \(F_N\) be the complex Hirzebruch surface, with \(F_N\setminus E_N\) the total space of \(\mathcal O_{\mathbb P^1}(N)\) and \(E_N^2=-N\).
We consider \emph{projection-generic} nodal Hurwitz curves of positive
degree \(d\) disjoint from \(E_N\). Such a curve is positively transverse
to the fibers away from a finite critical set. At each critical point
it has one of the complex local models \(y^2=x\) or \(y^2=x^2\) in
coordinates projecting to \(x\). We require distinct critical values
and allow no negative nodes.
Their factorizations have product \(\Delta_d^{2N}\).
To see this, take the point at infinity in the base to be regular.
Its local fiber coordinate is \(w/z^N\).
The separate points there give \(d\) disjoint sections on the outer disk.
In the affine trivialization the loop over a large circle is therefore
a positive \(N\)-fold full rotation, up to a contractible variation of
the configuration.
The local meridians have precisely the exponents in Theorem~\ref{thm:twists}. In the usual braid monodromy type we also allow global conjugation.

A smooth \(H\)-isotopy is a smooth ambient isotopy starting at the
identity, taking fibers to fibers, preserving \(E_N\) setwise and
taking the curve through Hurwitz curves
\cite[Definition~2.4]{AKS}. The induced motion of the base may be
nontrivial. The \emph{monic realizing degree} of a factorization
is the least \(M\ge0\) for which it is realized on a base disk
with regular boundary by an equation
\[
 w^d+a_1(z)w^{d-1}+\cdots+a_d(z)=0,\qquad
                \deg a_j\le Mj .
\]
This is the equation of a curve disjoint from the infinity section
of \(F_M\). Other critical values outside the disk are allowed.

\begin{proposition}\label{prop:ruled}
Every orbit in Theorem~\ref{thm:twists} has an algebraic representative on \(F_N\)
with distinct critical values.
With simultaneous conjugation allowed,
the multiset in that theorem classifies these projection-generic nodal
Hurwitz curves up to smooth \(H\)-isotopy.
The monic realizing degree is
\(N\) for \(d\ge2\).
\end{proposition}

\emph{Algebraic construction.} Fix a graph as in Section~\ref{subsec:polys}.
We will smooth exactly the crossings specified by its edges while
keeping the coefficient degrees within the required bounds. Start with
the same polynomials \(q_i\). Their graphs meet only over the finite
plane and have distinct values \(\lambda_i\) over infinity.
The product \(P=\prod(w-q_i(z))\) is monic with coefficient of \(w^{d-k}\) of degree at most \(Nk\).
We can vary the critical values of the local defining functions
independently at the nodes. For each pair \(i,j\), consider variations
of the form
\begin{equation}\label{eq:variation}
R(z)\prod_{\ell\ne i,j}(w-q_\ell(z)),
                              \qquad \deg R\le N-1.
\end{equation}
At each of the \(N\) crossings of this pair the product without \(R\) is nonzero.
Interpolation of \(R\) thus permits arbitrary values there, and at every other crossing the expression vanishes.
At \(w^{d-k}\), \(k\ge2\), the degree of \eqref{eq:variation} in \(z\) is at most \(N(k-2)+N-1<Nk\).
Consequently these variations preserve the monic equation and its \(d\) distinct infinity values.
After the transition \(z=1/x,\ w=v/x^N\), multiply the equation by \(x^{Nd}\) to see regularity at the other chart.
The fiberwise homogeneous equation has no roots on \(E_N\).

Near a crossing the Hessian of the defining function is invertible, because precisely two factors vanish with independent gradients.
Its critical point moves holomorphically under the small coefficient variations.
The derivative of its critical value is just evaluation of the variation at the original point.
By \eqref{eq:variation} and the finite-dimensional implicit function
theorem, we can prescribe these critical values independently. Set
them to zero at the crossings whose edges are omitted from \(G\) and
to small nonzero values at those whose edges belong to \(G\).

We must also check that the critical values of the projection are distinct.
The local equation near the separated pair is a unit times
\[
                       (w-c(z))^2-D(z)
\]
with \(c,D\) holomorphic, for example by elementary symmetric functions on that cluster.
By Rouché's theorem, the original double zero gives rise to two roots
of \(D\) in the small base disk, counted with multiplicity.
They coincide exactly in the nodal case, since a multiple zero gives a singular point.
Otherwise there are two simple branch values in the disk, with holomorphic branch models.
On the complement of the disjoint disks all sections persist separately over each local chart, by compactness, initial separation and the implicit function theorem, including at infinity.
Thus the critical values are distinct, the local models are as required,
and we have smoothed exactly the chosen crossings.
For \(d=1\) take the section itself.

The normalization partition and self-node counts of the algebraic curve are those of the graph.
Outside the small disks the sheets are identified with the original sections.
A retained node fills two separate disks on the normalization.
At a smoothed crossing, the two simple branch values give an annulus,
as in the local \(xy=t\) model.
The braid tuple detects the same partition and counts, since over the exterior disk at infinity the \(d\) sections are disjoint.
By the multiset classification, every factorization with these data
has the braid monodromy type of the algebraic curve.
One can also prescribe the based orbit by matching the outer sheets.

To pass from equality of braid monodromy types to smooth \(H\)-isotopy,
we use the results of Kharlamov and Kulikov \cite[Corollary~3.2 and Theorem~3.3]{KK} and of Auroux, Kulikov and Shevchishin \cite[Theorem~3.8]{AKS} for the projection-generic case.
These curves are generic for the projection, have only the indicated two power models, and lie in the same ruled surface.
The type is the factorization up to Hurwitz changes and joint conjugation.
Hence every such nodal Hurwitz curve is smoothly \(H\)-isotopic to an algebraic curve, and the multiset classifies them.
Here the smooth isotopy supplied by the cited results suffices.

\subsubsection{Splitting squares and the realizing degree}
Kulikov \cite[p.~1093, Conjecture~5.1]{Kulikov} proposes a sufficient
factorization criterion for algebraicity up to \(H\)-isotopy.
In fact Section~\ref{subsec:polys} realizes every case by a partial smoothing of a generic arrangement of sections.
On the level of factorizations, each smoothing replaces a square of
the arrangement by two equal half twists in the disk of the corresponding
pair, transported along the same distinguished path.
The unperturbed sections have only pairwise crossings in distinct fibers.
For a smoothing use disjoint small disks as above.
Each disk separates the pair from the other sheets throughout and the local group on that pair is \(B_2\), so both transported positive factors are the same half twist.
Outside those disks small changes are homotopies of regular configurations.
This proves the asserted replacement in the based relation as well.
The conclusion gives an affirmative answer to the projection-generic case of the problem of Kharlamov and Kulikov \cite[\S3.3, after Proposition~3.1]{KK} concerning algebraic representatives.

Choose the system of meridians so that the disks in which we smooth
crossings come first. Their squares then form a prefix.
A Hurwitz exchange of \(b,h^2\) is compatible with exchanging \(b\) successively past \(h,h\).
The square determines its positive half twist since the centralizers of \(h\) and \(h^2\) agree by Lemma~\ref{lem:affine-centralizer}. Thus the replacement is the partial re-degeneration of \cite[\S2.4]{Kulikov}. The all-square orbit is unique even with the marking, by \eqref{eq:full}.

For \(d\ge2\) the realizing degree of these factorizations is exactly \(N\) in the monic convention.
On \(F_M\) the discriminant of a monic equation of fiber degree \(d\) is a section of \(\mathcal O(Md(d-1))\) by the squared differences, and its zero count on the realizing disk would already equal \(Nd(d-1)\) by the exponent sum.
Hence \(M\ge N\).
The construction attains equality.
We make no such numerical assertion for the empty tuple when \(d=1\).\nobreak\hfill\hbox{\quad\qedsymbol}

When several critical points lie over one value, a single meridian
carries a product of commuting powers on disjoint pairs. Splitting
that product into separate factors loses the information about which
points share a fiber. We can separate the critical values by an
equisingular perturbation, translating the affected pairs locally and
cutting off the translations on the surrounding regular graphs. This
operation need not be an \(H\)-isotopy preserving the groups of critical
points. The next section shows why the distinction matters.

%% file: groups.tex
\Needspace{10\baselineskip}
\section{Six sections with simultaneous nodes}\label{sec:groups}

For holomorphic sections of \(\mathcal O(N)\), the grouping of
crossings by fiber has an algebraic consequence. Two differences
of sections with the same zero divisor are proportional. We will
arrange the crossings of six smooth sections
so that each pair has the required number of positive intersections,
yet the prescribed coincidences in the base force incompatible
proportionalities for any holomorphic realization.

\begin{theorem}\label{thm:groups}
For every \(N\ge1\) there are six smooth sections of \(\mathcal O_{\mathbb P^1}(N)\) whose union in the Hirzebruch surface \(F_N\) has the following properties.

\begin{itemize}
\item The only singularities are ordinary positive nodes, and the sections are complex analytic near every node.
Every pair meets at \(N\) points.
The projection on each component has degree one.
\item Over one round base disk the six sections can be taken to be complex \emph{polynomial} graphs.
Outside the disk they are pairwise disjoint smooth sections.
Thus the union is a nodal almost-algebraic Hurwitz curve.
For any given Kähler form on \(F_N\), the sections can all be made symplectic for that form.
\item No ambient isotopy preserving the negative section and keeping
each original group of nodes in a single fiber can carry the union
to an algebraic curve.
This holds even if the base points of the groups are free to move
and different groups may come to lie in the same fiber. In particular,
it holds for a fiber-preserving isotopy covering a moving base
diffeomorphism.
\end{itemize}

For the factorization with one factor per critical value,
the least monic realizing degree is finite and at least \(N+1\).
\end{theorem}

Here \(F_N\) is the completion of the line bundle by its infinity section \(E_N\), of square \(-N\).
On the finite chart we use fiber coordinate \(w\) and base coordinate \(z\).
At base infinity the coordinates are \(1/z,\ w/z^N\).
A section of this line bundle is holomorphic precisely when its finite-chart function is a polynomial of degree at most \(N\).
Our Hurwitz curves are disjoint from \(E_N\) and intersect regular
fibers positively. At each critical point the local model is
\(y^2=x^2\) in analytic coordinates projecting to \(x\).
All branch orientations are the positive ones for the base.

\subsection{The incidence pattern}\label{subsec:pattern}

Label the six sections \(0,\ldots,5\).
First consider \(N=1\). Each pair of digits in the middle column
denotes a crossing. Crossings in the same row occur at distinct
points of a single fiber. The last column gives the labels in order
of increasing height after the indicated exchanges.

\smallskip
\begin{center}
\begin{tabular}{ccc}
\toprule
Fiber & Crossing pairs & Order after crossing\\
\midrule
Initial & & \(012345\)\\
1 & \(34,01\) & \(102435\)\\
2 & \(24,35\) & \(104253\)\\
3 & \(25,04\) & \(140523\)\\
4 & \(05,14,23\) & \(415032\)\\
5 & \(15,03\) & \(451302\)\\
6 & \(02,13,45\) & \(543120\)\\
7 & \(12\) & \(543210\)\\
\bottomrule
\end{tabular}
\hspace{.055\linewidth}
\begin{tikzpicture}[x=.86cm,y=.59cm,baseline=(mid)]
\coordinate (mid) at (0,2.45);
\foreach \x in {1,...,7}{
  \draw[black!20,dashed] (\x,-.28)--(\x,5.28);
  \node[font=\scriptsize] at (\x,5.68){\x};
}
\foreach \i/\a/\b/\c/\d/\e/\f/\g in {
 0/1/1/2/3/4/5/5,1/0/0/0/1/2/3/4,2/2/3/4/5/5/4/3,
 3/4/5/5/4/3/2/2,4/3/2/1/0/0/1/1,5/5/4/3/2/1/0/0}{
 \node[left,font=\scriptsize] at (.45,\i){\i};
 \draw[thick,blue!\the\numexpr100-18*\i\relax!black]
 (.48,\i)--(.74,\i)--(1.26,\a)--(1.74,\a)--(2.26,\b)--(2.74,\b)
 --(3.26,\c)--(3.74,\c)--(4.26,\d)--(4.74,\d)--(5.26,\e)--(5.74,\e)
 --(6.26,\f)--(6.74,\f)--(7.26,\g)--(7.52,\g);
 \node[right,font=\scriptsize] at (7.52,\g){\i};
}
\end{tikzpicture}
\end{center}
\smallskip
Read the diagram from left to right. Height increases from bottom
to top, and each dashed line represents one fiber. At each step we
exchange disjoint pairs of adjacent heights. Since the final order
reverses the initial order and there are 15 exchanges, each pair
crosses exactly once.

For general \(N\) use \(N\) copies of each row of pairs, each copy in its own fiber.
We need the order column only to construct the initial six sections
before base change.

\subsubsection{Smooth sections}\label{subsec:sixsmooth}

We first realize the diagram on the real axis. Fix real numbers
\(\alpha_0>\cdots>\alpha_5\). We seek six smooth real functions
\(f_i(x)\) with the indicated order and precisely the prescribed
crossings at seven successive positive numbers \(x_j\).
In a neighborhood of \(x_j\) use real affine functions with slopes \(\alpha_i\), giving each designated pair one equal value there and using strictly increasing values for the groups and singletons in their order.
These functions have the required order on both sides of each
crossing in a sufficiently small interval. Indeed, the smaller label
starts lower and has greater slope.
At both extremes of the real axis use \(f_i(x)=\alpha_i x\) beyond a large interval.
We can interpolate smoothly across each gap, including the two outer
ones. Extend each local prescription a little into the adjacent open
order chamber and smoothly bring its argument to a constant. Join the
resulting constant tuples by convex interpolation with flat ends in
that chamber.

For \(z=x+\mathrm i y\) define
\begin{equation}\label{eq:six}
w_i(z)=\alpha_i z+\chi(|z|)\bigl(f_i(x)-\alpha_i x\bigr),
\end{equation}
where \(\chi\) is real, smooth, 1 on a disk containing the whole interval of changes on the real axis in its interior, and zero outside a larger disk.
The imaginary parts of the graphs are \(\alpha_i y\), all distinct when \(y\ne0\).
On the real axis the graphs are exactly the \(f_i\).
Near every critical value they are affine holomorphic, and each crossing has distinct complex slopes.
The formulas are \(\alpha_i z\) near infinity, hence give six sections of \(\mathcal O(1)\) with precisely the desired nodes and no other coincidences.
Projection has identity derivative in the graph coordinate.
This verifies the Hurwitz conditions directly.

On a large positively oriented base circle, the \emph{ordered} values
trace a full turn of the configuration of the \(\alpha_i\), up to a
common positive scaling. The same free homotopy class in ordered
configuration space occurs on the positively oriented boundary of any
smaller disk containing all the critical values in its interior.
Indeed, the annulus between the two boundaries gives the homotopy.
The inner boundary may be a smooth Jordan curve.

\subsubsection{Polynomial graphs over a disk}\label{subsec:sixpoly}

We now realize the same groups of crossings by polynomial graphs.
We first work over a thin complex neighborhood of a real segment
containing all seven numbers in its interior, then pass to a round
disk. At both steps we must preserve the ordered boundary loop up
to free homotopy.

Approximate each \(f_i\) on a slightly larger compact interval in \(C^1\) by real polynomials \(P_i\) matching the seven values \(f_i(x_j)\).
For this, approximate the derivative uniformly by a polynomial,
integrate, and correct the small errors at the marked points by fixed
Lagrange interpolation.
Each pairwise difference still has exactly one simple zero on the
interval, at its assigned value. We control the difference away
from the zero and its derivative near the zero.

The boundary loop on a sufficiently thin disk around the segment is still the full turn as a free loop of \emph{ordered} points.
To see this, take a thin rectangle about the segment in the region \(\chi=1\), and use the straight homotopy from \eqref{eq:six} to \(P_i(z)\).
At each real \(x\) the pair differences have the same sign at both ends, except at their prescribed zero.
On a fixed small complex disk about that zero the original difference is \((\alpha_i-\alpha_j)(z-x_k)\) for the relevant pair \(i,j\).
The derivative of the new difference is close to
\(\alpha_i-\alpha_j\) at the center. Once we have fixed the
approximations, continuity gives the same control on a sufficiently
small disk.
Dividing by \(z-x_k\) proves nonvanishing away from the center uniformly throughout the homotopy.
The other pair differences are controlled in the same way at their own zeros and by compact separation off these little neighborhoods along the real segment.
Thus a single thin rectangle works for all pairs. The only
coincidences in its interior are the prescribed ones, grouped as
before.
The loop assertion follows by the homotopy and Section~\ref{subsec:sixsmooth}.

Take a conformal map \(\psi\) of the open unit disk onto this open rectangle, with \(\psi(0)\) regular.
For \(r<1\) sufficiently close to one, the image of \(|z|<r\) contains all seven numbers.
The functions \(P_i(\psi(rz))\) are holomorphic across the closed
unit disk. Their only coincidences occur at the seven corresponding
preimages, with the same groups and with simple zeros of the
differences.
The loop assertion follows as above or by the annulus between the enclosing boundaries.

Approximate these functions by Taylor polynomials on the closed disk,
again correcting by interpolation at the seven marked points. This
preserves the prescribed coincidences, and sufficiently close
approximation preserves separation on the boundary. For each pair,
Rouché's theorem gives exactly one zero counted with multiplicity.
Hence the assigned zero is simple and there are no others.
Nonparticipating values in every grouped fiber are distinct, since all the values are interpolated.
The straight homotopy on the boundary preserves the ordered loop class.
Denote the resulting polynomial graphs by \(p_i(z)\).
They remain distinct on a thin annulus just outside the unit disk.

Join them on an exterior annulus to \(w_i(z)=\alpha_i z\).
Such a join exists because the two boundary loops are freely homotopic as ordered configurations.
Keep the given formulas on collars of both boundary circles. Use
smooth radial reparameterizations to make each loop constant in the
radial direction, then fill the middle by a smooth homotopy constant
near its endpoints. We can obtain such a homotopy by approximating a
continuous one relative to smaller collars, since the ordered
configuration space is open and the image is compact.
Any outer positive radial scaling of the loop can be absorbed before matching the exterior.
This gives global smooth sections, polynomial on the disk and disjoint
outside it. The restriction to the disk is important.
The closures of those polynomial graphs as algebraic curves in \(F_1\) can meet \(E_1\) at infinity when their degrees exceed one.
The \emph{constructed smooth sections} stay disjoint from \(E_1\) everywhere.

\subsubsection{Pullback to degree \(N\)}\label{subsec:sixpull}

Pull this configuration back by \(z\mapsto z^N\), using \(w_i(z^N)\) in a finite chart.
The two branch values of the base map when \(N>1\) are 0 and infinity, both regular for the arrangement.
The \(N\) preimages of each nonzero finite critical value are distinct, and all local crossings remain transverse and holomorphic.
At infinity each new graph is \(\alpha_i z^N\), giving distinct values in the new bundle chart.
Over the unit disk the graphs are \(p_i(z^N)\).
They extend outside by smooth disjoint sections as required.

To finish the second assertion of the theorem, multiply the fiber
coordinates by a common small positive scalar.
As the scalar tends to zero, each graph converges smoothly to the
complex zero section over a compact base. The graphs are therefore
symplectic for the chosen Kähler form for all sufficiently small
positive scalars.
All crossing models, simultaneous groups and polynomial descriptions persist.

\subsection{Why no six holomorphic sections work}\label{subsec:det}

Suppose an ambient isotopy as in the theorem has an algebraic
endpoint. Give this curve its reduced structure. We have imposed no
singularity type on this endpoint, so we first show that it must
itself be a nodal union of six sections.

Every original node is a nonmanifold point, hence is sent to a singular point.
Delete the whole finite singular set of the target curve and its inverse image on the original union.
On the original side this deletes every crossing and possibly some additional smooth points.
What remains is a disjoint union of six connected punctured spheres.
On the target side the regular part of each irreducible component
is connected, as one sees by passing to the normalization.
Taking closures identifies the six original spheres individually with the target components, transporting all incidences.
In particular no triple intersection can appear.

Each component has homological intersection of absolute value one with the fiber by invariance under ambient isotopy.
Indeed its topological fundamental class, up to orientation, agrees with the complex fundamental class on the regular part and hence on the whole component, since the omitted set is finite.
In the complex orientation the intersection is positive.
The projection on the normalization is therefore a holomorphic map of degree one to \(\mathbb P^1\) and an isomorphism.
Disjointness from \(E_N\) implies each component is a smooth graph section.
For each pair the \(N\) transported intersections lie over distinct
points of the base.
The difference of the two sections is a nonzero section of degree \(N\), so its zeros are all simple and no further ones exist.
Thus the endpoint is necessarily nodal.
The rest of the argument also works if the component and node data are carried by a family of the indicated immersions preserving degree and groupings.

Write the six holomorphic sections as \(v_i\) in the complex vector space
\[
                V=H^0(\mathbb P^1,\mathcal O(N)).
\]
Every nonzero difference \(v_i-v_j\) has exactly \(N\) zeros, counted with multiplicity.
The \(N\) nodes of the corresponding two sections lie in distinct fibers, since in a fiber a section has just one point.
If two pairs are in one row, their differences have the \emph{same divisor} of \(N\) distinct points by the grouping hypothesis.
Hence their differences are proportional in \(V\), as their quotient extends to a nowhere vanishing holomorphic function on the projective line.
Write \(\parallel\) for proportionality of nonzero vectors.
No three \(v_i\) are collinear.
Otherwise two differences sharing a label would vanish together somewhere, by \(N>0\), giving a triple point.

Translate all six vectors so \(v_0=0\).
Put \(v_2=A,\ v_4=B\), linearly independent.
Row 3 gives \(v_5-A\parallel B\), and row 6 gives \(v_5-B\parallel A\).
Hence \(v_5=A+B\).
From row 4, \(v_1-B\) and \(v_3-A\) are both parallel to \(A+B\).
Write
\[
          v_1=xA+(1+x)B,\qquad v_3=(1+y)A+yB.
\]
Row 6 gives \(v_3-v_1\parallel A\), so \(y=1+x\).
Row 2 gives
\[
            -y A+(1-y)B=v_5-v_3\ \parallel\ B-A .
\]
It follows that \(y=1/2,\ x=-1/2\).
But row 1 requires \(v_1\parallel B-v_3\), and in the basis \(A,B\) their determinant is
\[
                x(1-y)+(1+x)(1+y)=1+2x+y=1/2 .
\]
This nonzero determinant contradicts the required proportionality.
The argument uses only the condition that each prescribed group stay
together. Neither the order of the seven base values nor their cross
ratios enter the calculation, which works in any dimension of \(V\)
at least two.

\subsection{Recovering the groups from braid factors}\label{subsec:degree}

We now show that the obstruction can be read from the factorization
itself. Use the \emph{grouped} factors, one meridian for each
critical value.
Each factor is a product of conjugated positive squares on disjoint local pairs, taken in a common local trivialization and then transported to the base.
The outer product is \(\Delta_6^{2N}\) by the sections at infinity.
All these factors are pure.
For every pure factor its pairwise linking numbers record exactly which pairs collide in its fiber.
Indeed a local simple difference winds once around zero and all others wind zero times.
The paths to and from the small circle cancel for ordered pairs since the inner permutation is the identity.
A Hurwitz move thus merely exchanges the two vectors of pairwise linking numbers, since these numbers are homomorphisms on pure braids.
A simultaneous conjugation permutes their coordinates by a common permutation of the labels.
Thus the grouped factorization type determines the pattern of
Section~\ref{subsec:pattern}, with \(N\) copies of every row, up to
reordering the rows and relabeling the sections.

For the two-level notation of Kharlamov and Kulikov \cite[\S\S1.1--1.2, 2.3]{KK}, keep one outer letter \(s_i\) per critical value.
Evaluate each separately at its total braid \(\alpha(s_i)\).
This respects the outer Hurwitz moves and joint conjugation by equivariance, and equality of the outer types implies equality of the resulting grouped types.
We need no injectivity assertion.

Concatenating the inner words, on the other hand, would discard the
grouping.
For example, let \(u,v\) be the inner letters \(\sigma_1^2,\sigma_3^2\) on four strands.
The outer lists \([u\cdot v]\) and \([u][v]\) have lengths one and two.
Both local patterns occur, by using the graphs \(w=-1\pm z,\ 1\pm z\) near zero or by shifting the second pair's crossing slightly in the base.
Their concatenations agree, although only the first list records the
two crossings in a common fiber.

To bound the monic realizing degree, suppose we have a realization
over a disk by a monic algebraic equation of fiber degree six whose
coefficient of \(w^{6-j}\) has base degree at most \(Mj\).
This means the closure is disjoint from \(E_M\).
Its discriminant is a nonzero section of \(\mathcal O(30M)\), as seen from the product of the squared root differences in the two base charts.
The winding on the regular outer circle is \(30N\), since the exponent sum of the product is \(30N\), equivalently by the full rotation of six points \(N\) times.
Thus \(M\ge N\), and for \(M=N\) no other zeros on the sphere are
possible.

In the equality case every meridian permutation is trivial and the roots define separate single-valued holomorphic functions away from the finitely many critical values.
They extend as holomorphic sections over those values by monicity, boundedness in a local bundle chart and removability.
The pairwise linking numbers give precisely the vanishing orders of their differences at each value.
Each row is a disjoint matching and the indicated orders are one.
This would give the six holomorphic sections ruled out in
Section~\ref{subsec:det}. Thus \emph{\(M\ge N+1\)}. On the other hand,
some finite \(M\) works. The polynomial graphs on the disk extend to
global algebraic sections of a bundle of sufficiently high degree,
and we allow further collisions outside the disk.
No upper bound on their degrees is needed here.

If we allow the critical values to separate, we can move the crossings
in each local pair to slightly different base points by small holomorphic
translations cut off on regular collars. The resulting meridians no
longer record the groups, and the determinant argument gives no
obstruction for this equivalence relation.
This proves Theorem~\ref{thm:groups}.\nobreak\hfill\hbox{\quad\qedsymbol}

\subsection{Two formulations of algebraicity}\label{subsec:conj}

The answer to the algebraicity question depends on what an isotopy
must preserve when a fiber contains several nodes. We spell out how
the two formulations enter the literature.

\begin{itemize}
\item Kharlamov and Kulikov \cite[Definitions~3.3 and~3.4]{KK} use a fiberwise ambient isotopy and algebraicity over a disk with disjoint sections outside.
The problem at the end of \cite[\S3.3]{KK} asks about deficiency zero and algebraic representatives of nodal almost-algebraic curves.
If one admits grouped critical fibers and keeps them grouped, these examples give a negative answer, with strictly positive deficiency for the full grouped factors in the monic degree convention of Section~\ref{subsec:degree} above.
See also the published version \cite[pp.~521, 527--528]{KK}. Definition 3.3(ii) takes fibers on the original curve to fibers on the moving one.
The degree minimum in \cite[\S3.3]{KK} uses the linear system \(|6E_M+6M F|\) here, where \(F\) is a fiber.
The leading fiber coefficient is a constant, nonzero since a regular fiber on the disk has six distinct finite points.
This gives the monic convention of Section~\ref{subsec:degree}. The extra algebraic intersections outside the realization disk in a higher bundle are allowed.
\item Kulikov \cite[\S1.1, pp.~1051--1052]{Kulikov} defines the local models.
Condition~2 in \cite[\S5.2, p.~1084]{Kulikov} explicitly keeps the images of all critical points originally in one fiber together.
For comparison, six holomorphic sections with separate critical values exist for every \(N\).
Take \(v_i=t_i z^N+t_i^2\) for \(t_i=2^i\).
Binary expansion makes the sums \(t_i+t_j\) for distinct pairs different, so their roots \(z^N=-(t_i+t_j)\) are simple and disjoint.
Our example rules out an interpretation of Theorem~5.5 and
Conjecture~5.1, p.~1093, that includes arbitrary grouped critical
fibers subject to this requirement.
The algebraic factorization formulation following that conjecture instead uses individual powers, one half twist or one square at a time, as in the projection-generic case.
In our example several individual factors are products of squares,
so the obstruction does not apply to the separated formulation.
\item Suciu \cite[Remark~9.6]{Suciu} explicitly distinguishes the case of distinct fibers when discussing the conjecture for nodal curves of degree three.
Our two conclusions concern the specified equivalence relations independently of how one reads the conjecture.
\end{itemize}

In particular the obstruction concerns incidence with fibers of the chosen ruling.
It gives no counterexample to ordinary symplectic isotopy in the projective plane or to any result permitting these critical points to separate.

%% file: applications.tex
\Needspace{10\baselineskip}
\section{Applications and counts}\label{sec:applications}

\subsection{Counting plane curves and based factorizations}
For \(N=1\), Theorems~\ref{thm:plane} and~\ref{thm:twists} give the
same classification once we forget the strand labels. The counts
can nevertheless differ considerably, even at the first node count
for which a reducible curve occurs.

For \(d=18\), curves with connected normalization give one class
for each genus from 0 to 136. A reducible curve must have at least
17 nodes, since splitting off degree \(a\) requires at least
\(a(18-a)\) mutual nodes. At this minimum there are exactly two classes.
One consists of irreducible curves of genus 119 and the other of unions
of a smooth degree-17 curve and a line. In the based braid problem
any of the 18 strand labels can belong to the line, giving
\(1+18=19\) orbits.

\smallskip
\begin{center}
\begin{tabular}{rrr}
\toprule
Nodes or squares & Plane classes & Based orbits for \(\Delta_{18}^2\)\\
\midrule
0 & 1 & 1\\
16 & 1 & 1\\
17 & 2 & 19\\
32 & 3 & 172\\
136 & \(1\,393\) & \(3\,319\,852\,453\,329\)\\
152 & 1 & 153\\
153 & 1 & 1\\
\midrule
All counts & \(48\,274\) & \(36\,032\,626\,369\,905\)\\
\bottomrule
\end{tabular}
\end{center}
\smallskip

The table comes from two generating functions, one for each counting
problem. For arbitrary \(d\) and \(N\), let \(M_e=N\binom e2\).
A block of \(e\) points has internal square count \(s\), which
ranges from zero to \(M_e-e+1\). It accounts for \(q=M_e-s\) smoothed
crossings. Since a block of each type can occur with arbitrary
multiplicity, the number of orbits modulo simultaneous conjugation is
\[
 [z^d u^{M_d-\nu}]
 \prod_{e=1}^{d}\prod_{q=e-1}^{M_e}
 \frac{1}{1-z^e u^q}.
\]
At \(N=1\) this also counts isotopy classes of plane curves.

When we keep the labels, a multiset containing \(h_{e,s}\) blocks of
each type has weight
\[
             \frac{d!}{\prod_{e,s}(e!)^{h_{e,s}}h_{e,s}!}.
\]

The denominator accounts for permutations within blocks and for
permutations of blocks of the same type. Equivalently, the labeled
count is
\[
 d!\,[z^d u^{M_d-\nu}]\exp\left(
   \sum_{e=1}^d\frac{z^e}{e!}\sum_{q=e-1}^{M_e}u^q
 \right).
\]
Both expressions can be evaluated by multiplying truncated polynomials,
retaining only powers of \(z\) up to \(d\).

\subsection{Complements}\label{subsec:complement}

The comparison in \cite[Problem 4.103, Remark~5]{Kirby} depends on
the position of the line at infinity. We first treat the case in which
adjoining the line leaves the curve nodal. We then allow tangencies
at infinity for a smooth connected curve.

\begin{corollary}\label{cor:complement}
Let \(C\) be a positive nodal curve with \(s\) normalization components of degrees \(d_1,\ldots,d_s\), including the smooth case.
Let \(L\) be a symplectic line distinct from the components of \(C\) such that \(C\cup L\) is still positive nodal, so that \(L\) misses the nodes of \(C\).
With generators given by oriented meridians of the components of \(C\),
\[
 \begin{aligned}
 \pi_1(\mathbb{CP}^2\setminus C)
   &\cong \mathbb Z^s/\langle(d_1,\ldots,d_s)\rangle
    \cong \mathbb Z^{s-1}\oplus\mathbb Z/\gcd(d_1,\ldots,d_s),\\
 \pi_1(\mathbb{CP}^2\setminus(C\cup L))&\cong\mathbb Z^s .
 \end{aligned}
\]
Every surjection from the second group to \(\mathbb Z\) has Alexander polynomial \((t-1)^{s-1}\) using the characteristic polynomial of the deck transformation on first homology over \(\C\).
In particular the irreducible case gives the cyclic projective group of order \(d\), infinite cyclic affine group and polynomial \(1\).
\end{corollary}
\begin{proof}
Apply Theorem~\ref{thm:plane} to the full union, including \(L\)
when present. In this case the distinguished degree-one component
becomes an algebraic line.

To compare the complements it suffices to extend the isotopy smoothly
to the ambient plane. Label the moving nodes locally in time.
At each such point use time-dependent coordinates with the two transverse sheets given by the coordinate planes.
Such coordinates are obtained by combining defining submersions for
the two sheets.
Differentiating their inverses at fixed coordinates gives a velocity field carrying both sheets.
Use ordinary submanifold charts on the remaining regular parts.
The condition on the space-time vector \((1,V_t)\) to be tangent to each sheet trace is affine in \(V_t\), so partitions of unity combine the local choices.
Integrating the resulting field on the compact ambient manifold gives
a smooth isotopy respecting the components and their oriented meridians.
There is no need for the ambient maps to be symplectic near the nodes.

In both cases the resulting algebraic curve has only nodes. By the
classical Fulton--Deligne theorem its projective complement has
abelian fundamental group, even when the curve is reducible.
See Orevkov \cite[Introduction and Theorem~A]{OrevkovGroup}. 
To compute the abelianization, remove the finitely many nodes from
the ambient plane.
This changes neither its first nor its second integral homology, by excision in dimension four.
The punctured components are disjoint closed submanifolds there, each connected and with oriented normal bundle.
The Thom isomorphism identifies relative homology in degree two with one \(\mathbb Z\) per component.
The generator from absolute degree two maps to the vector of degrees by intersection.
The exact sequence now gives the first formula.
Including \(L\) appends a final coordinate 1 to the relation, so that its meridian can be eliminated.

For any of the stated surjections, the fundamental group of the
infinite cyclic cover is the kernel, \(\mathbb Z^{s-1}\).
The deck action on its abelianization is conjugation by a lift of 1 and hence trivial.
This proves the formula over \(\mathbb C\), including the empty determinant for \(s=1\).
\end{proof}

\subsubsection{Tangencies at infinity}
Suppose the curve is smooth and connected and meets the line \(L\)
in positive transverse crossings and regular positive contacts.
For every such partition of the intersection the affine group is
still \(\mathbb Z\) and the Alexander polynomial is still \(1\).

Use the smooth case of Theorem~\ref{thm:plane} and Hamiltonian
extension to make \(L\) complex.
Move the finitely many contact points
by Hamiltonians on the line, extended with zero normal derivative.
We may arrange that they are the marked points of an algebraic model
from Section~\ref{sec:contacts}. Apply Theorem~\ref{thm:contacts} relative to the line.
Even prescribing the entire divisor costs only \(d<3d\) conditions.

At a multiple contact it suffices to extend the motion on the open
complement. In a fixed adapted chart, take \(L=\{w=0\}\), \(C_t=\{w=f_t(z)\}\) with \(f_t(z)\ne0\) for \(0<|z|\) small and \(f_t(0)=0\).
In the punctured chart use the vertical velocity \(\partial_t f_t(z)\) times a cutoff equal to one at \(w=f_t(z)\) and supported in \(|w-f_t(z)|<|f_t(z)|/2\).
It vanishes around \(w=0\) over each nonzero \(z\).
It extends smoothly by zero at \(z=0,w\ne0\).
Patch it to ordinary extension fields away from the centers while retaining this exact choice in smaller neighborhoods.
No trajectory can reach a center in finite time, since near the
center \(z\) is constant and the field on \(z=0,w\ne0\) vanishes.
The same argument applies in reverse time.
This proves equivalence of the open complements through the fixed-contact portion of the deformation.

The algebraic affine endpoint satisfies Orevkov's negativity condition \cite[\S1]{OrevkovGroup}. Indeed choose affine coordinates \(x,y\) so the vertical direction misses all the points of \(C\) at infinity.
At a contact of order \(a>1\), in coordinates \(u=1/x,\ v=y/x\) the smooth curve admits a parameter with \(u=t^a,\ v=c+c_1t+O(t^2)\), \(c_1\ne0\).
Distinct sheets there differ in \(y\) by a nonzero leading multiple of \(x^{1-1/a}\).
Distinct points at infinity have different \(c\), hence differences of order \(x\).
A transverse point has only one sheet.
Thus every distinct difference has a pole after a common root substitution.
The affine curve is smooth and irreducible.
Orevkov's Theorem A gives a single generator, and the meridian calculation gives the infinite cyclic abelianization.
The argument relies on the prescribed behavior at infinity and does
not address arbitrary singularities there.

For comparison, Awada and Golla \cite[\S\S1.1--1.2]{AG} discuss Alexander polynomials in the symplectic setting and a broader comparison problem.
For the calculations here, the singularities in the affine chart
alone do not specify the behavior of the projective union at infinity.

\subsection{Simple branched coverings}
The complement group severely restricts the possible monodromy of a
branched covering. Suppose the branch curve is nonempty and positive
nodal and the covering is \emph{connected} and simple in Auroux's
convention \cite[pp.~7, 10 of the preprint]{Auroux}. Then the covering
must be a double cover and the branch curve must be smooth of even
degree.

Indeed, by Corollary~\ref{cor:complement}, all meridians on one component give the same element of the abelian complement group.
Their common image must be a transposition. A node requires disjoint
transpositions on its two branches, so there can be no self-node.
Distinct components meet and their transpositions must be disjoint.
These transpositions generate a transitive action only when there is
one component and the cover has two sheets.
The relation on its meridian requires even degree.

Conversely, a smooth even-degree algebraic curve has the usual double cover by taking a square root of its homogeneous equation in the half-degree line bundle.
The monodromy to \(S_2\) is unique.
The smooth plane isotopy carries the same compatible monodromy throughout.

Thus, in the case of connected covers with only positive nodes and
no cusps, there is at most one class in \cite[Question~3.11]{Auroux}.
It exists precisely in the smooth double-cover case above. The
question also allows negative nodes. The argument does not classify
homotopies whose endpoints have those more general singularities.

\subsection{Half twists and Lagrangian disks}
Remark~4 of Problem~4.101 in \cite[p.~274]{Kirby} asks about the full twist \(\Delta_d^2\) written as a product of conjugates of positive Artin generators.
The classification in Theorem~\ref{thm:twists} at \(N=1,\ \nu=0\) gives a single orbit under Hurwitz moves alone.
Indeed, two different blocks of sizes \(e_i,e_j\) would require \(e_i e_j>0\) squares.
Hence there is one block, with zero internal squares, and those data determine the orbit.
A representative is the concatenation of \(d\) copies of
\((\sigma_1,\ldots,\sigma_{d-1})\), whose product is \(\Delta_d^2\).
The exponent homomorphism also forces exactly \(d(d-1)\) entries.
The empty list covers \(d=1\).

This answers the question even with the reference fiber fixed,
by Theorem~\ref{thm:ball}. Passing only to plane curves would lose the
marking needed in this argument.

Remark~5 of the same problem concerns a collection of Lagrangian disks
on a smooth degree-\(d\) surface.
The existence of the complete
collection follows from the smooth case by Starkston's criterion
\cite[Definition~1.1 and Theorem~1.2 of v2]{Starkston}.
We give an explicit construction on one representative, placing the
disks in disjoint balls. An ambient Hamiltonian isotopy then transports
the whole collection to the given surface. Compare
\cite[\S5]{Starkston}.

Take \(d\) complex projective lines in general position.
Put disjoint small coordinate balls at their \(\binom d2\) crossings, each meeting only the two incident lines.
In each ball use standard symplectic coordinates \((z,w)\) in which the lines are complex linear.
Indeed a projective unitary map sends the crossing to the center of an affine chart.
For coordinates \(v\) there the Fubini--Study primitive is a constant times \(\operatorname{Im}\langle v,dv\rangle/(1+|v|^2)\).
The radial map \(v\mapsto c v/\sqrt{1+|v|^2}\) pulls the standard primitive back to this one with the appropriate positive scale \(c\), as its radial derivative contributes no imaginary part.
It preserves the complex lines through zero.

By a unitary change the lines have equations \(w=0\) and \(z=a w\) for some complex \(a\).
Replace the second disk near zero by \(z=a\chi(|w|)w\) where \(\chi\) rises smoothly from zero to one between two small positive radii.
With \(r=|w|\), the area density for this graph is
\[
              1+|a|^2\chi(r)(\chi(r)+r\chi'(r))>0 .
\]
The graph meets the first disk just at the origin, with orthogonal tangent planes, and equals the second coordinate axis on an inner ball.
Its modification can be supported in the chosen ball by taking the larger cutoff radius sufficiently small.

Smooth the axes in the inner ball by the neck \(zw=\epsilon\) for small \(\epsilon>0\).
To join the neck smoothly to the axes, take a fixed smooth cutoff \(\eta(r)\) equal to one for \(r\le R\) and zero for \(r\ge 2R\), taking values in \([0,1]\), with \(3R\) inside the axis model.
Use \(w=\epsilon\eta(|z|)/z\) on \(|z|\ge\sqrt\epsilon\), and the interchanged graph on \(|w|\ge\sqrt\epsilon\), keeping the axes beyond the cutoff.
These halves agree smoothly along the waist since both are part of the same holomorphic neck there.
They have no other common points.
On the two fixed transition annuli each graph is \(C^1\)-small over a symplectic plane for sufficiently small \(\epsilon\).
This gives a smooth symplectic surface of degree \(d\) since each replacement is relative to the outside of a ball.
It is connected since the incidence graph of the lines is connected.

The waist of each neck bounds a Lagrangian disk. In each inner ball
take
\[
                   D=\{(z,\bar z): |z|\le\sqrt\epsilon\}.
\]
Complex conjugation reverses area, so the two coordinate area forms cancel on \(D\).
Its boundary is precisely the waist.
Its interior has both coordinate norms strictly below \(\sqrt\epsilon\), hence misses the whole surface.
All disks are embedded and pairwise disjoint since their balls are disjoint.
Cutting the surface at their boundaries recovers the \(d\) punctured lines with annular collars.
Each is a sphere with \(d-1\) holes, and each pair is joined by exactly one neck.

By Theorem~\ref{thm:plane} the given smooth symplectic surface is
isotopic to this representative. The normal part \(V_t\) of the velocity in the symplectic normal bundle extends to a Hamiltonian motion of the images.
For the convention \(\iota_{X_H}\omega=-dH\), take \(H_t=0\) along the surface and first derivative \(-\omega(V_t,\cdot)\) there.
This covector annihilates the tangent bundle, so the prescription is realized by a fiberwise linear function with a cutoff in a moving normal neighborhood.
Its flow carries the images, since the discrepancy in velocity is tangential.
The inverse of the time-one map pulls the entire collection of disks
back to the prescribed starting surface.
At \(d=1\) the empty family suffices.
At \(d=18\) there are 153 disks and 18 spheres with 17 holes each.

%% file: hamiltonian.tex
\appendix
\section{Marked nodes and Hamiltonian isotopy}\label{sec:ham}

At a positive node the two branches may be symplectically orthogonal.
An isotopy through symplectic curves can destroy this orthogonality,
whereas an ambient Hamiltonian isotopy preserves it. What else must
the derivative of the ambient map preserve? In the plane, the answer
gives a complete criterion for realizing a prescribed matching by
a Hamiltonian isotopy.

Consider two positive nodal curves in \((\CP^2,\omega_{\FS})\)
as in Theorem~\ref{thm:plane}. A \emph{matching} pairs the components
of their normalizations by degree and self-node count. It also pairs
the nodes and specifies how to pair the two preimages of each node
with those of its partner. These bijections must respect incidence.
In particular, at a self-node we can specify which branch goes to
which.

Write \(\omega=\omega_{\FS}\). At each node choose bases \(u_1,u_2\)
and \(v_1,v_2\) of the two tangent planes with
\(\omega(u_1,u_2)=\omega(v_1,v_2)=1\). Set
\[
        C_{ij}=\omega(u_i,v_j),\qquad
        \mathcal I=(\operatorname{rank}C,\det C).
\]

\begin{theorem}[Marked nodal curves]\label{thm:ham}
Every matching is realized by a smooth symplectic isotopy through
positive nodal curves, starting at the given immersion. Between
complex algebraic curves the path of images can be taken in the
complex nodal locus.

An ambient Hamiltonian isotopy realizes the matching if and only if
\(\mathcal I\) agrees at every pair of matched nodes. At each initial
node one may prescribe the terminal germ of the ambient map to be
any local symplectomorphism carrying the branch germs as matched.
Within a symplectic nodal isotopy class the possible values of
\(\mathcal I\), chosen independently at the nodes, are
\[
       (0,0),\qquad (1,0),\qquad (2,c)\quad(c<1,\ c\ne0).
\]

For the symplectic and Hamiltonian conclusions one may prescribe
any smooth paths of the nodes between their matched positions,
provided the positions remain distinct at each time. At any subset of nodes
where the positions and branch germs agree with identity matching,
one may keep the motion stationary on neighborhoods by choosing
constant tracks and, in the Hamiltonian case, identity terminal
germs there. In the algebraic conclusion the path of curves
determines the node tracks. In all cases the final parameterization
away from the marked preimages is free.
\end{theorem}

We first realize the matching by monodromy in the complex nodal
locus, using Theorem~\ref{thm:plane} to reach this locus from
symplectic curves. To pass to an ambient Hamiltonian isotopy, we
need to understand the ordered pairs of branch germs. The local
invariant above classifies these pairs. It may vary along the path even when
it agrees at the two ends. We will therefore modify the intermediate
curves near the nodes so that a Hamiltonian flow can carry them.

\subsection{Markings on algebraic plane curves}\label{subsec:hammarks}

Fix an ordering of the components, their degrees \(d_i\) and their
numbers \(s_i\) of self-nodes. By Section~\ref{subsec:planeclassification},
the ordered algebraic locus is path connected for
\(0\le s_i\le (d_i-1)(d_i-2)/2\). This uses the plane Severi theorem
\cite{CHT}. For the ordering of nodes on irreducible curves, see also
\cite[Definition~6.2 and Theorem~7.1]{CHT}. Here we must also follow
the mutual intersections and the two preimages of each node.

Transport both curves to a single ordered algebraic representative.
Let \(a,b\) identify their respective marks with those of the
representative. To realize a matching \(m\), we need a loop acting
by \(bma^{-1}\). This permutation fixes the components.

To realize a path on the given source, separate the two disks in
every persistent node chart and use the regular graphs elsewhere.
The resulting compact family of normalizations over the interval
can be trivialized by lifting time along the marked sections and
extending the lift. Start with the given immersion and flatten time
at the joins. For algebraic endpoints we can work entirely in the
complex nodal locus.

Put \(d=\sum d_i\). The empty curve needs no argument. Begin with
\(d\) general lines, labeled and divided into blocks of sizes \(d_i\).
Regard the lines as vertices and their crossings as edges. Call an
edge occupied if we smooth its crossing. In each block choose a root
and occupy all the edges of the spanning star centered at that root.
This leaves \(\binom{d_i-1}{2}\) pairs of leaves. Occupy all but
\(s_i\) of these pairs and retain every crossing between blocks.

The degree-\(d\) sections in \eqref{eq:planesections} give independent
smoothing parameters at the nodes, so all these choices are possible.
Each smoothing joins two punctured disks by an annulus. Thus each
block gives exactly one component, whose degree is the number of
its lines, as one sees by intersecting with a test line avoiding
the node boxes.

To follow this pattern along a compact path of general line
arrangements, cover the path by finitely many parameter charts with
independent node coordinates. Keep the coordinates of the retained
nodes zero and take sufficiently small nonzero values for the others.
In the overlaps, join these choices in smaller common charts using
the connectedness of products of punctured disks. The two preimages
of each retained node have local sections extending to the central
arrangement, so continuation respects their line labels.

We can bring any three selected lines close to an ordinary triple
point while keeping all other singularities nodal. Choose a general
arrangement with those lines concurrent, then split the triple
slightly. We can reach the resulting arrangement by a path in the connected
open space of ordered general lines. For each operation below, fix
a sufficiently small splitting and return along the reverse path
with the new smoothing choices. Whenever the pattern returns to its
initial value, we can join the remaining small coordinates back to
their original values without further permuting the marks.

To use the triple point we must be able to vary its local equation
independently of every other crossing. At the arrangement with one
triple point, the degree-\(d\) system maps submersively to the product
of a miniversal deformation of the triple point and the smoothing
parameters of the other nodes.

Indeed, the triple point has homogeneous local equation \(F_3\), a
product of three distinct linear forms. The quotient of the local
ring by \((F_3,(F_3)_x,(F_3)_y)\) has representatives of degree at
most two. The two quadratic derivatives are coprime by isolatedness
and Euler's identity, so their multiples by the two variables span
all cubics. Take arbitrary cubics homogenized to degree three and
multiply them by the product of the \(d-3\) exterior line equations.
These sections span the quotient at the triple point and vanish at
every other node. Conversely, for a remaining node on lines \(i,j\),
multiply the other \(d-2\) line equations by the square of a linear
form vanishing at the triple point and nonzero at the chosen node.
This section vanishes to at least fourth order at the triple point
and singles out the desired node evaluation elsewhere.

For the local chart, first divide out the nonvanishing local unit,
then apply the section constructed in Section~\ref{subsec:split}.
Use critical values at the other nodes. By the derivative calculation
and the submersion theorem, these local parameters extend to
coordinates on the plane linear system. They also work in projective
parameters, since the central equation represents zero in each
quotient. Outside the boxes compactness excludes other singularities.
Comparison of regular graphs shows that small coordinate changes
preserve the branch labels and the ends of the three disks. We enter
and leave this chart near a split arrangement by the transport
described above.

The moves of Sections~\ref{subsec:markone} and~\ref{subsec:marktwo}
now have the following effect.
\begin{itemize}
\item With two sides smoothed, the one-node part of the triple
discriminant connects the three choices of retained side. The mark
moves to the new side. To switch just its two preimages, go to the
loop \(F_3+\eta(L^2-vM^2)=0\) of Section~\ref{subsec:markone} and
return along the reverse path. The two tangent lines
\(L\pm\sqrt v M=0\) exchange as \(v\) circles zero.
\item With one side smoothed, take the corresponding lines as axes
and split the triple by moving only the third line to \(y=x+c\).
The union of \(xy=t\) and \(y=x+c\), for \(0<|t|\ll |c|^2\)
at the start, has two nodes with \(x^2+cx-t=0\). At fixed \(t\)
a loop of \(c\) around just one zero of \(c^2+4t\) exchanges them.
Compare the triangle transposition in \cite[p.~28]{ShevSeveri}.
\end{itemize}

For both the split arrangement and the varying cubic, use the same
exterior unit and the same section into miniversal parameters. In
the product chart, hold the remaining smooth coordinates at their
split values. Choose the other node parameters last, setting them
to zero or to sufficiently small nonzero values as required. The
joins then lie in the ordinary split charts. The regular exterior
and the unused node charts keep all other marks fixed, including
the separate branch labels.

The regular pieces outside the boxes also identify the components.
In the first move the two smoothings connect all three disks. In
the second, the hyperbola connects the first two ends while the third
remains separate inside the box. The partition of the ends persists
along the connecting paths by local triviality of the normalizations
with their boundary collars.

We first permute the nodes between two different blocks. We can
exchange the retained edge \(uw\) with \(vw\) whenever \(uv\) belongs
to the occupied tree of the first block. Moving either end this way
gives transpositions on a connected graph and hence every permutation
of the nodes between the blocks.

Within a block, the edges outside the reserved star are the pairs
of leaves. We use the exchange of Section~\ref{subsec:markedslots}.
Write \(r\) for the root and consider two such pairs \(ij,ik\). If
\(ij\) is occupied and \(ik\) carries a mark, move the mark to \(ri\)
using the occupied edge \(rk\), then to \(ij\) using \(rj\). If both
carry marks, move the first to \(ri\) using \(rj\), exchange \(ri\)
and \(ik\) using \(rk\), then undo the first move. Each exchange
restores the star. Two occupied positions need no move.

Whenever there are pairs of leaves, the graph joining pairs that
share an endpoint is connected. We can therefore permute all the
marks and restore every occupied position. Blocks with one or two
lines have no self-nodes.

Finally, for each marked pair of leaves the two occupied spokes let
us switch just the two preimages of that mark, even in a block of
three lines. These switches correct any unwanted branch interchanges
introduced by lifting the permutations. At mutual nodes the component
matching already determines the preimage matching. This proves the first assertion
of Theorem~\ref{thm:ham}.

\subsection{The local invariant}\label{subsec:hampair}

Golla and Starkston \cite[Remark~2.12]{GollaStarkston} discuss the
obstruction from symplectic angles. For two transverse sheets, the
reduction of germ equivalence to linear equivalence is the case
\(k=n=2\) of Domitrz, Janeczko and Zhitomirskii
\cite[Theorem~2.6]{DJZ}. We give the calculation here to keep track
of both the branch order and the prescribed derivative.

In the concatenated bases, the matrix of the form has Pfaffian
\(1-\det C\). For a transverse pair this number is positive precisely
when the crossing is positive. Changing the two bases acts by
determinant-one matrices on the left and right, and interchanging
the planes gives \(-C^{\mathsf T}\). For invertible matrices the
determinant classifies the orbits even under left multiplication
alone. A rank-one matrix is the product of a nonzero column and a
nonzero row, and the two actions are transitive on nonzero vectors.
Thus the stated data are necessary and sufficient for a linear
symplectic isomorphism respecting either specified order.

Every matrix with \(\det C<1\) gives a nondegenerate form with the
positive orientation on the two standard summands and hence occurs
by a symplectic linear identification. For example, \(C=0\) and \(C=\operatorname{diag}(1,0)\)
have the same determinant, but only the first pair is symplectically
orthogonal. This is why we need the rank as well.

We next realize any such linear isomorphism as the derivative of a
local symplectomorphism of the two disk configurations. Choose area
coordinates on both sheets with the indicated derivatives, by
integrating the positive density in the second coordinate of a chart
normalized at the origin. In a local coordinate vector space, the sum
of the two parameterizations gives one chart for each configuration,
with the sheets as coordinate axes. The two pulled-back forms agree
at zero and induce the same forms on both axes. Let \(\theta\) be
their difference. Radial homotopy gives \(d\alpha=\theta\), where
\[
       \alpha_z(w)=\int_0^1 t\,\theta_{tz}(z,w)\,dt,\qquad
       \alpha_z=O(|z|^2),\qquad z=(x,y).
\]
By construction, \(\alpha\) annihilates the tangent vectors to each
axis. We need it to vanish there as an ambient covector. In real
two-vector coordinates its full values on the axes are \(A(x)\,dy\)
and \(B(y)\,dx\). Replace it by
\[
                   \alpha-d\big(A(x)y+B(y)x\big).
\]
Since \(A,B\) have zero first jets, this primitive vanishes as an
ambient covector on both axes and still vanishes to second order at
zero. The linear interpolation of the forms is symplectic on a small
common neighborhood. With this primitive, Moser's equation gives a
diffeomorphism germ fixing both axes pointwise and having identity
derivative at zero. Composing the charts proves the claim.

\subsection{From a marked path to an ambient Hamiltonian}\label{subsec:hampath}

The remaining construction works in any symplectic four-manifold
\(X\), possibly with boundary. Suppose we have a smooth marked isotopy
of positive nodal curves on compact sources. The source interiors
must map to the interior of \(X\). If the sources have boundary, it
maps to \(\partial X\) and the isotopy is fixed on a common embedded
boundary collar. All nodes lie in the interior. At each initial node,
suppose we are given a symplectomorphism germ taking the ordered
branch germs to the corresponding final ones.

We seek a Hamiltonian isotopy with compact support in the interior
that realizes the matching, follows the given node tracks and has
exactly the prescribed terminal germs. Since \(\mathcal I\) may vary
along the original path, we allow the intermediate images to change
in arbitrarily small neighborhoods of the node trajectories.

For Hamiltonian realization after deformation near the nodes see
Dimitroglou Rizell, Goodman and Ivrii
\cite[preprint, Corollary~3.7]{DGI}. When corresponding sheets agree at the
two ends, Dimitroglou Rizell \cite[Proposition~4.9(2)]{DRWhitney}
gives the relative deformation near fixed transverse double points
for closed sources. We reduce to coincident ordered germs and give
the construction explicitly to keep control of the tracks, the
terminal map and the collar.

\smallskip
\noindent\emph{Moving the points and realizing the germs.}
First carry the nodes along their given paths by an ambient Hamiltonian
flow. At the finitely many moving points, prescribe the differential
\(-\omega(\dot p,\cdot)\) of a time-dependent function using linear
functions and cutoffs in disjoint charts. Compactness allows us to
choose charts, radii and time subdivisions. Since the differential
is prescribed along each path, we can combine the functions with a
smooth partition of unity in time.
Write \(D_t\) for this flow and \(g_j\) for the germ prescribed
at \(p_j(0)\). Then \(h_j=D_1^{-1}\circ g_j\) fixes \(p_j(0)\).
In centered Darboux coordinates the symplectic germs
\[
    z\longmapsto h_j(sz)/s
       =\int_0^1 Dh_j(us z)\,z\,du,\qquad 0<s\le1,
\]
extend smoothly to \(Dh_j(0)\) at \(s=0\).
Join the identity to this derivative in the symplectic group by
polar decomposition and smooth the join by reparameterization.
On smaller uniform balls the velocities of these paths are
Hamiltonian by the Poincar\'e lemma. Cut off their generating
functions in disjoint charts. By compactness, the trajectories of
a still smaller ball about each center stay where the cutoff equals
one for the entire time. The resulting flow \(K_t\) fixes the centers.
Consequently
\[
       \Phi_t=D_t\circ K_t,\qquad
       \Phi_t(p_j(0))=p_j(t),\qquad
       (\Phi_1)_{p_j(0)}=g_j
\]
where the last equality is one of germs.

Pull the family back by \(\Phi_t^{-1}\). The nodes are now fixed,
and the ordered branch germs agree at the two ends of the path,
even if the matching interchanges two branches. Compactness away
from the two marked preimages and uniform transversality give
disjoint small neighborhoods containing just the two disks at each
node. We will make these disks stationary on smaller neighborhoods
throughout the isotopy.

\smallskip
\noindent\emph{Contracting the tangent pairs.}
Choose a chart flattening the common endpoint germs to two planes
and a Euclidean metric compatible with the form at the center. The
form in this chart need only agree with the chosen constant form
at the center. The ordered tangent pairs trace a based loop in
the space of positive pairs. We will show that this space is simply
connected.

Fix the first plane \(U\). Positivity of the intersection makes
projection of the second plane to \(U^\omega\) orientation preserving.
Write the second plane as the graph of \(F\colon U^\omega\to U\).
The area factor on the graph of \(sF\) is \(1+s^2\det F\), using
the respective area forms. It is positive at \(s=1\), hence on
\([0,1]\). Scaling \(F\) to zero retracts the space of pairs
onto the pairs \((U,U^\omega)\).
To describe the possible \(U\), identify the Grassmannian of all
oriented two-planes in real dimension four with \(S^2\times S^2\)
by taking the normalized self-dual and anti-self-dual parts of the
unit simple bivector. The inverse adds the two unit parts with factor
\(1/\sqrt2\). Equal lengths give zero wedge square, hence simplicity.
The compatible metric makes the form at the center self-dual.
Positivity therefore restricts the first sphere to an open hemisphere
and leaves the second unrestricted. The resulting space is simply
connected.

By smooth approximation the loop admits a smooth contraction through
positive pairs relative to its endpoints. We can arrange smoothness
up to all four edges of the square while keeping the given loop as
boundary data. For instance, first use a smooth homotopy of the time
parameter to make the loop constant near its endpoints. Then fill the
square with constant collars along the reparameterized boundary.

\smallskip
\noindent\emph{Making the germs stationary.}
At each time, write the branch disks as graphs over their respective
tangent planes. The remainders and their derivatives are uniformly
\(O(r^2)\) and \(O(r)\) in the radius \(r\). Cut the remainders to zero
inside a small disk, using a cutoff with derivative \(O(1/r)\) on
the transition annulus. The derivative error is \(O(r)\), so both
sheets stay symplectic. The two sets of unit tangent directions have
a uniform positive separation at every time. The punctured disks
therefore stay disjoint, since their directions change by only
\(O(r)\). This first change leaves the two endpoint configurations
untouched.

We now use the contraction to interpolate radially between the moving
planes and the fixed pair. In the inner region where the sheets are
linear, choose a concentric annulus. Write \(P_i(t,s)\), \(i=1,2\),
for the contraction of pairs, with \(s=0\) the given loop and \(s=1\)
the constant pair. On the sphere of radius \(r\), take the two great
circles of the planes \(P_i(t,\chi(\log r))\), scaled to radius \(r\).
The cutoff \(\chi\) goes from zero outside to one inside and is
constant on collars. A sufficiently long interval in log radius makes
its derivative arbitrarily small. Use the common constant pair in
the inner ball.

For an oriented orthonormal frame in a varying plane, let
\(v(t,s,\theta)\) be its unit circle.
The ordered derivatives in \(r,\theta\) are
\[
               v+\chi' v_s,\qquad r v_\theta .
\]
Such frames exist smoothly over the contractible square. The central value
\(\omega(0)(v,v_\theta)\) has a positive uniform lower bound
over this compact family.
The difference between the area density divided by \(r\) and this
central value is bounded in absolute value by
\[
                 K\bigl(|\chi'|+r(1+|\chi'|)\bigr)
\]
for a fixed \(K\), by smoothness of the form and boundedness of
the frame derivatives. Choose the outer radius small and the log
interval long. This gives positive area everywhere on the annulus.
The circles are disjoint on each sphere and different radii cannot
meet. At either time endpoint the planes are constant in \(s\),
so even a rotating frame gives the original disks as images.

The separate disk graphs and the polar parameterizations on
overlapping collars give a smooth family of normalizations.
Choose the time lift to keep points fixed on the stationary inner
disks and on a smaller boundary collar. The frames need only
be chosen on the square, since the final parameterization is free.

The same calculation realizes the local data of
Theorem~\ref{thm:ham} independently at the nodes. For a single
image, flatten its germs in a chart as above. Choose a smooth path
\(Q\) from the initial tangent pair to a pair realizing the desired
value. Use \(P(t,s)=Q(ts)\) in the annulus and \(Q(t)\) inside.
This deformation starts at the given disks, and the finitely many
changes can be made in disjoint neighborhoods.

\smallskip
\noindent\emph{Extending the velocity.}
In the modified family the normal velocity now vanishes near every
node. Outside smaller neighborhoods the surfaces are embedded,
so the construction of Lemma~\ref{lem:relative-Ham} applies. For
the symplectic normal representative \(v_t\) of the velocity modulo
tangential motion, prescribe
\[
              H_t=0,\qquad dH_t=-\omega(v_t,\cdot)
              \quad\text{on the surface}.
\]
The covector annihilates tangent vectors. Linear functions in normal
tube coordinates realize these first jets. Extend by zero near the
centers and glue with a smooth partition of unity in space and time.
Since the functions vanish on the surface, the derivatives of the
partition contribute nothing there. We may take compact support away
from the centers and a smaller boundary collar.

For the parameterizations \(f_t\) of the modified
family, solve on the normalization
\[
       df_t(W_t)=X_{H_t}\circ f_t-\partial_t f_t,\qquad
       \iota_{X_{H_t}}\omega=-dH_t .
\]
The right side is tangential and vanishes on the stationary inner
disks and collar. Integrating \(W_t\) gives a reparameterization
\(\psi_t\) for which \(f_t\circ\psi_t\) follows the Hamiltonian
flow. This flow is the identity near the centers. Composing on
the left by \(\Phi_t\) therefore restores the tracks and all
the prescribed terminal germs.

We changed the pulled-back images only inside the small balls. By
taking the balls small enough we can ensure that their images under
\(\Phi_t\) lie in any prescribed open neighborhood of the trajectories
in \([0,1]\times X\). Thus if we apply the argument to a union of
components and the other sheets miss these neighborhoods, we can
leave the other sheets unchanged in the family of images. The ambient
flow is required to carry only the selected union.

\smallskip
\noindent\emph{Prescribing tracks.}
Before carrying out this construction, we may replace the node paths
by any system homotopic to them relative to the endpoints in the
ordered configuration space of \(\operatorname{int}X\). Smooth the
homotopy relative to its boundary data. For each time \(t\), lift the
homotopy in its other variable by the cutoff linear Hamiltonians
used for \(D_t\). Choose the functions to depend linearly on
the point velocities. They vanish identically at \(t=0,1\) because
the homotopy fixes the endpoints. The image of the homotopy is
compact in the interior configuration space, so a smaller boundary
collar remains undisturbed. The resulting maps give the new tracks
and leave both endpoint maps unchanged. The preceding support
comparison applies to the path after this preliminary change.

\begin{proof}[Conclusion of the proof of Theorem~\ref{thm:ham}]
In \(\CP^2\) any two systems of tracks with the given endpoints are
homotopic relative to those endpoints. Indeed, simple connectivity
lets us fill the resulting loop in the Cartesian power. Perturb the
disk relative to its boundary to avoid the diagonals, which have real
codimension four. Thus the marked path from
Section~\ref{subsec:hammarks} can be given the prescribed tracks.
Equality of \(\mathcal I\) is necessary by differentiation and
supplies the required terminal germs by
Section~\ref{subsec:hampair}. The construction above proves
sufficiency.

For stationarity at the specified nodes use constant tracks there.
In the Hamiltonian case take the identity germs and choose \(D_t\)
and \(K_t\) trivial on smaller balls there. All other tracks have
uniform positive distance from these centers. For symplectic
isotopy alone, make the disk replacements just at the specified
fixed nodes and lift time there with the disks stationary.
This uses no agreement of \(\mathcal I\) at the other nodes.
\end{proof}

\begin{samepage}The argument also applies to positive nodal fillings
of the standard ball. Given a matched symplectic isotopy fixed on a
common outer collar, a compactly supported Hamiltonian isotopy in the
open ball realizes the matching if and only if \(\mathcal I\) agrees
at every matched node.\par\end{samepage}